\documentclass{monograph}

\usepackage[utf8]{inputenc}

\usepackage{amsmath,bm}
 \usepackage{amsfonts}
\usepackage{color}

\usepackage{mathrsfs}
\usepackage{graphicx} 
\usepackage{subcaption}
\usepackage{float}
\usepackage[english]{babel}

\usepackage{tcolorbox}
\usepackage{enumerate}
\usepackage{bm}
\usepackage{url}
\usepackage{algorithm} 
\usepackage{algorithmic} 
\usepackage{mathtools}
\usepackage[mathcal]{euscript}
\usepackage{amssymb}

\DeclareMathOperator*{\argmin}{arg\,min}
\DeclareMathOperator{\Reg}{\texttt{Reg}}
\DeclareMathOperator{\Sreg}{\texttt{SReg}}
\DeclareMathOperator{\Nreg}{\texttt{NReg}}

\DeclareMathOperator{\st}{s. t.}

\DeclareFontFamily{OT1}{pzc}{}
\DeclareFontShape{OT1}{pzc}{m}{it}{<-> s * [1.200] pzcmi7t}{}
\DeclareMathAlphabet{\mathpzc}{OT1}{pzc}{m}{it}

\newcommand{\BIT}{\begin{itemize}}
\newcommand{\EIT}{\end{itemize}}
\newcommand{\eg}{{e.g.}}
\newcommand{\ie}{{i.e.}}
\newcommand{\reals}{\mathbb{R}}
\newcommand{\expect}{\mathbb{E}}
\newcommand{\ts}{\top}

\newcommand{\grad}{\nabla}
\newcommand{\proj}{\mathpzc{P}}
\newcommand{\bfW}{\mathbf{W}}
\newcommand{\bfx}{\mathbf{x}}
\newcommand{\bfy}{\mathbf{y}}
\newcommand{\bfz}{\mathbf{z}}
\newcommand{\bfp}{\mathpzc{P}}
\newcommand{\bfr}{\mathbf{r}}
\newcommand{\bfe}{\mathbf{e}}
\newcommand{\bfg}{\mathbf{g}}

\newcommand{\bfu}{\mathbf{u}}
\newcommand{\bfv}{\mathbf{v}}

\newcommand{\sfL}{\mathsf{L}}
\newcommand{\calX}{\mathcal{X}}

\newcommand{\calV}{\mathcal{V}}

\newcommand{\calO}{\mathcal{O}}

\newcommand{\BEAN}{\begin{eqnarray*}}
\newcommand{\EEAN}{\end{eqnarray*}}
\newcommand{\BEA}{\begin{eqnarray}}
\newcommand{\EEA}{\end{eqnarray}}
\newcommand{\BEQ}{\begin{equation}}
\newcommand{\EEQ}{\end{equation}}
\newcommand{\nn}{{\nonumber}}
\newcommand{\ones}{\mathbf{1}}
\newcommand{\tp}{\top}

\newcommand{\R}{\mathbb{R}}
\newcommand{\E}{\mathbb{E}}
\newcommand{\V}{\mathcal{V}}

\usepackage{nicefrac}

\newcommand{\bmx}{\mathbf{x}}

\newcommand{\bmh}{\mathbf{b}}
\newcommand{\bmu}{\mathbf{u}}

\newcommand{\bmH}{\mathbf{B}}

\newcommand{\reg}{\mathrm{Regret}}

\usepackage{color}
\def\mathcolor#1#{\mathcoloraux{#1}}
\newcommand*{\mathcoloraux}[3]{%
  \protect\leavevmode
  \begingroup
    \color#1{#2}#3%
  \endgroup
}
\newcommand{\sts}{\mathcolor{white}{\st}}

\newtheorem{assumption}{Assumption}[chapter]

\newenvironment{mybox}[1]{%
\tcolorbox[savedelimiter=mybox,
savelowerto=\jobname_bspsave2.tex,
lowerbox=ignored,
colback=red!5,colframe=red!75!black,fonttitle=\bfseries,title=#1]}%
{\endtcolorbox}

\title{Multi-agent Online Optimization}

\maintitleauthorlist{
Deming Yuan \\
Nanjing University of Science and Technology \\
dmyuan1012@njust.edu.cn
\and
Alexandre Proutiere\\
KTH Royal Institute of Technology \\
alepro@kth.se
\and
Guodong Shi\\
The University of Sydney \\
guodong.shi@sydney.edu.au
}

\usepackage[backend=biber,style=authoryear,dashed=false,natbib=true,giveninits,
            uniquename=false,uniquelist=false,maxcitenames=2]{biblatex}
\usepackage{monograph-biblatex}
\usepackage{mwe}

\author[1]{Yuan,Deming}
\author[2]{Proutiere,Alexandre}
\author[3]{Shi,Guodong}
\affil[1]{Nanjing University of Science and Technology; dmyuan1012@njust.edu.cn}
\affil[2]{KTH Royal Institute of Technology; alepro@kth.se}
\affil[3]{The University of Sydney; guodong.shi@sydney.edu.au}

\begin{document}

\makeabstracttitle

\begin{abstract}
This monograph provides an overview of distributed online optimization in multi-agent systems. Online optimization approaches planning and decision problems from a robust learning perspective, where one learns through feedback from sequentially arriving costs, resembling a game between a learner (agent) and the environment. Recently, multi-agent systems have become important in diverse areas including smart power grids, communication networks, machine learning, and robotics, where agents work with decentralized data, costs, and decisions to collectively minimize a system-wide cost. In such settings, agents make distributed decisions and collaborate with neighboring agents through a communication network, leading to scalable solutions that often perform as well as centralized methods. The monograph offers a unified introduction, starting with fundamental algorithms for basic problems, and gradually covering state-of-the-art techniques for more complex settings. The interplay between individual agent learning rates, network structure, and communication complexity is highlighted in the overall system performance. 
\end{abstract}

\chapter{Introduction}
\label{c-intro} 

\section{Online Optimization}
 
Online optimization treats the optimization process as one where data and cost functions are introduced sequentially. This approach traces back to classical work on sequential decision-making, particularly in multi-armed bandit problems. Recently, online optimization has become an important tool in machine learning, addressing problems such as recommender systems and spam filtering (\cite{hazan-2016-NOW-BOOK}). In this framework, decisions are made to optimize time-varying cost functions, with the process evolving through feedback, allowing the learner to improve over time. Performance is typically evaluated against a static optimal decision that could have been made in hindsight. Formally, online optimization is modeled as a game between a learner and an adversary, played over a finite time horizon $t=1,\dots,T$.  

\medskip

\begin{mybox}{Online Optimization Paradigm \cite{Orabona2019AMI}}
{\bf Initialize} $\calX$ as a convex subset of $\reals^d$.\\
For $t=1,\dots,T$, DO
\begin{itemize}
\item[(i)] The adversary selects a convex cost function $\ell_t(\cdot):\mathcal{X}\subseteq \mathbb{R}^d\to \mathbb{R}$ and keeps it to itself;
\item[(ii)] The learner makes a decision $\mathbf{x}_t\in \mathcal{X}$;
\item[(iii)] The learner suffers a loss $\ell_t(\mathbf{x}_t)$, and receives the cost function $\ell_t(\cdot)$ (full information), or just the value of the loss  $\ell_t(\mathbf{x}_t)$ (bandit information).
\end{itemize}
\tcblower
\end{mybox}

In classical optimization (i.e., a classical learner), the loss function $\ell_t(\cdot)$ at step $t$ is revealed before the learner attempts to minimize it. In contrast, online optimization acknowledges the difficulty in knowing  $\ell_t(\cdot)$ or even a model of it before decisions are made. The learner receives information about $\ell_t(\cdot)$ after she has taken a decision and this information can be the whole function, a scenario referred to as {\em full information}; or the learner only experiences losses at selected decisions, and in this case, we talk about {\em bandit information}. The loss functions $\ell_t(\cdot)$ are generally assumed to be arbitrary (but chosen from a given function class). Hence, it is impossible for the learner to infer $\ell_t(\cdot)$ before the decisions are made. As a result, it is sensible for the learner to identify $\mathbf{x}_1,\dots,\mathbf{x}_T \in \mathcal{X}$ so that the {\em regret}, i.e.,
\begin{align}
\Reg(T):= \sum_{t=1}^T \ell_t (\mathbf{x}_t)- \min_{\mathbf{x}\in \mathcal{X}} \sum_{t=1}^T \ell_t (\mathbf{x})
\end{align}
is minimized. In the above definition, $\min_{\mathbf{x}\in \mathcal{X}} \sum_{t=1}^T \ell_t (\mathbf{x})
$ is the minimal accumulated loss of an oracle making a static decision to whom all $\ell_t(\cdot)$ are known before $t=1$. Therefore, $\Reg(T)$ represents the difference between the actual accumulated loss experienced by the learner compared to that of such an oracle.

The central premise of online optimization lies in the possibility of  achieving an infinitesimal regret on average in the asymptotic sense, i.e., 
$$
\Reg(T)/T=o(1)
$$
for carefully crafted algorithms as $T$ grows large. Typically, one may achieve $\Reg(T)=\mathcal{O} (T^\alpha)$ for some $0<\alpha <1$, implying a robust learning process.

\section{Multi-agent Optimization}
Multi-agent optimization arises from emerging applications in smart grids, machine learning, robotics, etc., where data and decisions are spread over physically separated subsystems represented by agents. The agents are interconnected through a communication network, aiming to minimize a system-level cost \cite{2200000016}. In the simplest form, the communication network is modeled as an undirected graph $\mathcal{G}=(\mathcal{V},\mathcal{E})$, where $\mathcal{V}$ is a finite set of indices representing agents, and $\{i,j\}\in\mathcal{E}$ indicates that nodes $i$ and $j$ can communicate.

\medskip

\noindent{\em Example 1.} (Optimal Power Flow \cite{Erseghe2014Distributed}) Consider an electrical network with $n$ nodes indexed in $\mathcal{V}=\{1,\dots,n\}$. Let $\mathbf{v}_i\in\mathbb{C}$ and $\mathbf{i}_i \in\mathbb{C}$ be the voltage and inflow current at node $i$. The network structure is captured by an admittance matrix $\mathbf{A}\in \mathbb{C}^{n\times n}$. Then $\mathbf{x}_i:={\rm Re} (\mathbf{v}_i \mathbf{i}_i^\dag)$ defines the active power at node $i$, where $^\dag$ is the complex conjugate. Let $\ell_i(\mathbf{x}_i)$ denote the cost associated with the power allocation at node $i$. An optimal power flow problem seeks to  minimize the cost of electric
power generation while satisfying operating constraints:  
\begin{align}
    \begin{split}
        \min_{\mathbf{x}} & \  \sum_{i=1}^{n} \ell_i(\mathbf{x}_{i}) \\
        \st &\ \  \mathbf{x}_{i}={\rm Re} \left(\mathbf{v}_i \mathbf{i}_i^\dag\right), \  i=1,\dotsc,n \\
        \sts &\ \   \mathbf{v}_i \mathbf{i}_i^\dag= \mathbf{v}_i\sum_{j=1}^n \mathbf{A}_{ij}^\dag \mathbf{v}_j^\dag, \  i=1,\dotsc,n.
    \end{split}\label{ex2}
    \end{align}

\medskip

    \noindent{\em Example 2.} (Collaborative  Learning \cite{DBLP}) Consider $n$ data owners indexed in $\mathcal{V}=\{1,\dots,n\}$. Each data owner $i$ holds a private data set $\{(\mathbf{y}_{ik},\mathbf{z}_{ik}):k=1,\dots,K_i\}$, where $\mathbf{y}_{ik}$ represents input data, and $\mathbf{z}_{ik}$ is the corresponding label. When $\mathbf{x}_i$ is a local model for the learning representation, the local cost for agent $i$ is
    $$
    \ell_i(\mathbf{x}_i)=\sum_{k=1}^{K_i} g(\mathbf{x}_i;\mathbf{y}_{ik},\mathbf{z}_{ik}),
    $$
    where $g$ is a loss function quantifying the accuracy of the local models.
A collaborative learning problem is then described by
\begin{align}
    \begin{split}
        \min_{\mathbf{x}} & \  \sum_{i=1}^{n} \ell_i(\mathbf{x}_{i}) \\
        \st &\ \  \mathbf{x}_{1}=\mathbf{x}_{2}=\dots=\mathbf{x}_{n} \\
    \end{split}
    \end{align}
where the agents collectively train a model from all data sets.

\medskip

    \noindent{\em Example 3.} (Multi-robot Localization and Mapping (\cite{shorinwa2023distributedoptimizationmethodsmultirobot})) Consider a team of robots indexed in $\mathcal{V}=\{1,\dots,n\}$. Each robot $i$ is modeled as a 3D rigid body described by a pose $\mathbf{x}_i$. A conventional representation of $\mathbf{x}_i$ is via a $4\times 4$ transformation matrix that combines the translation of the center of the mass $x_i\in \mathbb{R}^3$ and the rotation of the robot body $R_i\in {\rm SO}(3)$:
    $$
    \mathbf{x}_i:=\begin{bmatrix}
   R_i & x_i \\
    0_{3\times 1} & 1
\end{bmatrix}.
    $$
    There are also $k$ features $m_1,\dots,m_k$ used as landmarks for the environment.  Each robot $i$ observes its relative pose  $y_{is}$ to landmark $s$. The   robots aim to solve the following optimization problem 
    \begin{align}
    \begin{split}
        \min_{\mathbf{x},m_1,\dots,m_k} & \  \sum_{i=1}^{n} \sum_{s=1}^k \|\ell_i(\mathbf{x}_{i},m_s) - y_{is}\|_2^2\\
    \end{split}\label{ex3}
    \end{align}
to estimate the robot poses and map features in the ground frame. Here $\ell_i(\mathbf{x}_{i},m_s) $ is the measurement model. For example, if the observation $y_{is}$  is from a monocular camera (\cite{YI2022110639}), we have
\begin{align*}
    \ell_i(\mathbf{x}_{i},m_s) = R_i ^\top (m_s- x_i)/\|R_i ^\top (m_s- x_i)\|_2 . 
\end{align*}

\medskip

The premise of multi-agent optimization lies in the possibility that all agents in $\mathcal{V}$, only knowing their local cost functions, solve the network-level optimization problem by exchanging their decisions with neighbors (i.e., nodes that share a link) over the communication graph $\mathcal{G}=(\mathcal{V},\mathcal{E})$. For a large-scale network where nodes are physically separated, multi-agent optimization brings scalability while providing global optimality.

\section{Multi-agent Online Optimization}

The multi-agent online optimization attempts to combine the strengths of online optimization and multi-agent optimization, creating robust and scalable optimization frameworks for complex multi-agent systems. The agents in $\calV = \{1,\ldots,n \}$ experience local and sequential losses $\ell_{i,t}(\cdot)$ for $t=1,\dots,T$, and they locally implement and exchange their local decisions $\bfx_{i}(t)\in \calX$  with neighbors over the communication graph $\mathcal{G}$. Now the network-level goal is to  minimize the accumulated system-wide loss, defined as the worst possible regret among agents:
\begin{equation}
\begin{aligned}
\Sreg(T)
&:= \max_{i\in \mathcal{V}} \left[ \sum_{t=1}^{T} \sum_{j=1}^{n} \ell_{j,t}(\bfx_{i}(t)) - \sum_{t=1}^{T} \sum_{j=1}^{n} \ell_{j,t}(\bfx^{\star})\right ]
\label{regret}
\end{aligned}
\end{equation}
where $\bfx^\star = \arg\min_{\bfx\in\calX} \sum_{t=1}^{T} \sum_{j=1}^{n} \ell_{j,t}(\bfx)$ is the system-level decision taken by a static optimal oracle.


\medskip

\begin{mybox}{Multi-agent Online Convex Optimization }

{\bf Initialize} $\calX$ as a convex subset of $\reals^d$.

\medskip

For $t=1,\dots,T$, agents in $\mathcal{V}$ DO
\begin{itemize}
\item Each agent $i\in \calV$ selects $\bfx_i(t)\in\mathcal{X}$, and a local adversary chooses $\ell_{i,t}(\cdot): \mathbb{R}^d \to \mathbb{R}$ as a convex cost function;
\item Each agent experiences a loss $\ell_{i,t}(\bfx_i(t))$;
\item The function $\ell_{i,t}$ is revealed to agent $i$; 
\item The decisions of the neighbors of the agent $i$ are revealed to $i$ from the communication network $\mathcal{G}$, i.e., $\bfx_{j}(t)$ for $j\in \mathcal{N}_i:=\{j:\{i,j\}\in\mathcal{E}\}$.
\end{itemize}
\tcblower
\end{mybox}

The first challenge in multi-agent online optimization is whether and how the robustness of online optimization and the scalability of distributed multi-agent optimization comply with each other in the algorithm design. Multi-agent online optimization algorithms delicately adapt existing online optimization algorithms to the new decentralized settings, and the achievable global performance  $\Sreg(T)$ depends on the learning rate, network structure, and communication complexity, leading to new challenges in performance evaluations.

\section{Scope and Organization}
We present a unified introduction to the state-of-the-art distributed optimization algorithms for multi-agent systems under full information or bandit information feedback. We also provide a full and self-contained analysis for their achievable regret bounds, where distributed decisions planned and executed by agents over a communication graph provide scalable solutions with performances often matching their centralized counterparts. For the majority of the monograph, we adopt a simple problem setting, where the cost functions are continuously differentiable, and the communication graph does not change over time. This allows us to present the fundamental algorithms and their analysis as directly as possible. We then move to more complex settings and report the state-of-the-art results in the literature.

The remainder of the monograph is organized as follows. Chapter 2 presents the technical preliminaries on graph theory, distributed multi-agent optimization, and online optimization that will be used in subsequent discussions. Chapter 3 presents three fundamental distributed online gradient-based algorithms under full information feedback: the Distributed Online Gradient Descent, Distributed Online Mirror Descent, and Distributed Online Dual Averaging algorithms. Chapter 4 then moves to bandit feedback and presents the bandit variations of the three algorithms, where gradient estimators allow gradient descent without access to the true gradient information. Chapter 5 and Chapter 6 explore two important extensions of the basic problem settings on long-term constraints and online linear regressions, respectively. Finally, Chapter 7 and Chapter 8 move to recently reported results for compressed node-to-node communications and dynamic networks.

\section{Notation and Basic Definitions}
We denote scalars and vectors with lowercase letters (\eg, $a$) and boldface letters (\eg, $\bfx$), respectively.  We use $\reals$ to denote the set of real numbers, $\reals_+$ to denote the set of nonnegative real numbers. The set of $d$-dimensional real vectors is denoted $\reals^d$. We use $\reals^d_+$ to denote the nonnegative orthant, \ie, $\reals^d_+ = \{ \bfx\in\reals^d \mid [\bfx]_i \geq 0, i=1,\ldots,d\}$. The $i$-th element of a vector $\bfx$ is denoted $[\bfx]_i$. The set of real $n\times n$ matrices is denoted $\reals^{n\times n}$. We use $\| \bfx \|_2$ and $\| \bfx \|_1$ to denote the Euclidean (or $\ell_2$) norm and $\ell_1$ norm of a vector $\bfx\in\reals^d$, respectively; for the Euclidean norm, we omit the subscript when it is clear from the context. A generic norm of a vector is denoted by $\| \bfx \|$ and its dual norm is defined by $\| \bfx  \|_\ast = \sup_{\| \bfy \| = 1} \bfx^{\ts}\bfy$. The definition of the dual norm immediately implies $\bfx^{\ts}\bfy \leq \| \bfx \| \| \bfy \|_{\ast}$. We use $[N]$ to denote the set $\{1,\ldots,N\}$ for any $N\geq 2$.  We denote $\mathbb{B}_R = \{ \bfx\in\reals^d: \| \bfx \|_2 \leq R   \}$ with $0<R<\infty$. Denote $\mathbf{0}$, $\mathbf{1}$, and $\mathbf{I}$ as the all-zero vector, the all-one vector, and the identity matrix, respectively, where their dimensions are implied in the context. 

A set $\calX$ is convex if for any $\bfx_1,\bfx_2\in\calX$ and any $\theta \in [0,1]$, we have $\theta \bfx_1 + (1-\theta) \bfx_2 \in \calX$. When $\calX$ is closed, $\proj_{\calX}(\bfx)$ denotes the Euclidean projection of point $\bfx$ onto a convex set $\calX$, \ie, $\proj_{\calX}(\bfx) = \arg\min_{\bfy\in\calX} \|  \bfy - \bfx \|_2$. A function $\ell:\reals^d \rightarrow \reals$ is convex if its domain is a convex set and for any $\bfx_1$ and $\bfx_2$ in the domain and $\theta \in [0,1]$, we have
\[
\ell(\theta \bfx_1 + (1-\theta) \bfx_2)
\leq
\theta \ell( \bfx_1) + (1-\theta) \ell( \bfx_2).
\]
When $\ell$ is differentiable, it is convex if and only if for any $\bfx_1,\bfx_2\in\calX$,
\[
\ell(\bfx_1) \geq \ell(\bfx_2) + \nabla \ell(\bfx_2)^{\ts} (\bfx_1 - \bfx_2).
\]
A function is called $G$-Lipschitz over $\calX$ with respect to a norm $\| \cdot \|$ if for all $\bfx_1,\bfx_2\in\calX$ we have
\[
\left| \ell(\bfx_1) - \ell(\bfx_2) \right|
\leq
G \| \bfx_1 - \bfx_2 \|. 
\]

\chapter{Preliminaries}
In this chapter, we present some preliminary concepts, algorithms, and results that will be frequently used in the subsequent chapters. 
\section{Graph Theory}
\subsection{Undirected graphs and Laplacian }
An {\em undirected  graph} (or simply, a {\em graph}), denoted $\mathcal{G}=(\mathcal{V}, \mathcal{E})$, consists of a node set $\mathcal{V}=\{1,\dots,n\}$ and an edge set $\mathcal{E}$. Each element $i$ in the set $\mathcal{V}$ represents a {\em node}. Each element $\{i,j\}$ in the  set $\mathcal{E}$ is an unordered pair of two  nodes $i,j\in\mathcal{V}$, representing an {\em edge}. An edge $\{i,j\}\in\mathcal{E}$ is called a {\em self edge} if $i=j$. A  graph $\mathcal{G}$ is called a {\em simple} graph if it does not contain self-edges. 

The neighbor set of node $i$ is defined as $\mathcal{N}_i:=\{j\in\mathcal{V}:\{i,j\}\in \mathcal{E}\}$. The cardinality of $\mathcal{N}_i$, denoted $d_i=|\mathcal{N}_i|$, reflects the number of nodes that share a link with node $i$, and it is termed the degree of node $i$. A {\em path} in a graph $\mathcal{G}$ is a sequence of nodes
$
v_0v_1\dots v_{m-1}v_m
$
with $v_k\in\mathcal{V}$ for all $k=0,\dots,m$ and $\{v_k, v_{k+1}\}\in\mathcal{E}$ for all $k=0,\dots,m-1$. A path $v_1v_2\dots v_m$ is called a {\em simple path} if the edges $\{v_k, v_{k+1}\}\in\mathcal{E}, k=0,\dots,m-1$ are distinct (in this case $m$ is  the {\em length} of the path), and a  {\em cycle} if $v_0=v_m$. A graph $\mathcal{G}$ is called {\it connected} if for every two distinct nodes in the set $\mathcal{V}$, there is a path between them. The graph $\mathcal{G}$ is called a complete graph if it is a simple graph containing every pair of nodes in $\mathcal{E}$; a cycle graph if all edges in $\mathcal{E}$ form a cycle; a star graph if one node in $\mathcal{V}$ has degree $n-1$ and all other nodes have degree one. 

Associated with a graph $\mathcal{G}$, its {\em degree matrix} is the diagonal matrix $\mathbf{D}(\mathcal{G})={\rm diag}(d_1,\dots,d_n)$, and {\em adjacency matrix} is an $n\times n$ matrix $\mathbf{A}(\mathcal{G})$, where $[\mathbf{A}(\mathcal{G})]_{ij}=1$ if $\{i,j\}\in\mathcal{E}$ and $[\mathbf{A}(\mathcal{G})]_{ij}=0$ otherwise. The {\em Laplacian} of $\mathcal{G}$, denoted $\mathbf{L}(\mathcal{G})$, is defined as
$$
\mathbf{L}(\mathcal{G})=\mathbf{D}(\mathcal{G})-\mathbf{A}(\mathcal{G}).
$$

\subsection{Directed graphs and Laplacian}
A {\em directed graph} (or simply, a {\em digraph}) $\mathcal{G}=(\mathcal{V},\mathcal{E})$ has a finite node set $\mathcal{V}=\{1,\dots,n\}$ and a set of {\em arcs} $\mathcal{E}$, each of which is an ordered pair of nodes in the set $\mathcal{V}$. A directed arc $(i,j)\in\mathcal{E}$ is said to start from {\em tail} $i$ and enter {\em head} $j$. Similarly, $(i,j)\in\mathcal{E}$ is called a {\em self arc} if $i=j$, and   $\mathcal{G}$ is called a {\em simple} digraph if it does not contain self arcs.

A {\em directed  path} from $v_0\in \mathcal{V}$ to $v_m\in \mathcal{V}$ in a digraph $\mathcal{G}$ is a sequence of nodes $v_0v_1\dots v_{m-1}v_m$ with $v_k\in\mathcal{V}$ for all $k=0,\dots,m$ and $(v_k, v_{k+1})\in\mathcal{E}$ for all $k=0,\dots,m-1$. A directed path $v_0v_1\dots v_{m-1}v_m$ is a {\em directed cycle} if $v_0=v_m$. A node $i$ is called {\it reachable} from node $j$ if there is a directed path from $j$ to $i$, and particularly, every node is supposed to be reachable from itself.   A digraph $\mathcal{G}$ is called {\em strongly connected} if any two nodes in the set $\mathcal{V}$ are reachable from each other;  {\em weakly connected} if  $\mathcal{G}$ is connected as an undirected graph when the directions of all arcs are ignored.

For a digraph $\mathcal{G}$,  we may also define the neighbor set  of node $i$ as $\mathcal{N}_i:=\{j:(j,i)\in \mathcal{E}\}$, and then  the degree   node $i$ as $d_i=|\mathcal{N}_i|$.  The {\em Laplacian} of the diagraph $\mathcal{G}$ is again defined as
$
\mathbf{L}(\mathcal{G})=\mathbf{D}(\mathcal{G})- \mathbf{A}(\mathcal{G})
$
where $\mathbf{D}(\mathcal{G})={\rm diag}(d_1 ,\dots,d_n )$ and $[\mathbf{A}(\mathcal{G})]_{ij}=1$ if $(j,i)\in\mathcal{E}$ and $[\mathbf{A}(\mathcal{G})]_{ij}=0$ otherwise.


\section{Distributed Averaging Algorithms}
Let each node in the set  $\mathcal{V}=\{1,\dots,n\}$ be equipped a state $x_i(t)\in \mathbb{R}$ for $t=0,1,\dots$.  A distributed averaging algorithm provides an efficient way of computing the average of the $x_i(0)$ over a graph $\mathcal{G}$ in a distributed fashion, where each node $i$ only communicates with neighbors in the set $\mathcal{N}_i$. 
\subsection{Distributed averaging over undirected graphs}

Consider a simple, undirected graph $\mathcal{G}$. We assign a weight $\mathbf{W}_{ij}>0$ to each   edge $\{i,j\}\in \mathcal{E}$ and $\mathbf{W}_{ij}=0$ for $\{i,j\}\notin \mathcal{E}$. Assuming  $\sum_{j=1,j\neq i}\mathbf{W}_{ij}<1$ for all $i$, we  define $\mathbf{W}_{ii}=1-\sum_{j=1,j\neq i}\mathbf{W}_{ij}$. In this way, we obtain a symmetric matrix $\mathbf{W}$ with non-negative entries that comply with the topology of $\mathcal{G}$.  

 Denoting $\mathbf{x}(t)=(x_1(t) \dots x_n(t))^\top \in\mathbb{R}^n$, a distributed averaging algorithm over $\mathcal{G}$ is given by 
\begin{align}\label{ave_undirected_vec}
\mathbf{x}(t+1) = \mathbf{W}\mathbf{x}(t)=(\mathbf{I}-\mathbf{L}(\mathcal{G}))\mathbf{x}(t),
\end{align}
where $\mathbf{L}(\mathcal{G})$ is  the weighted Laplacian\footnote{Here $\mathbf{L}(\mathcal{G})$ may still be written as $\mathbf{L}(\mathcal{G})=\mathbf{D}(\mathcal{G})-\mathbf{A}(\mathcal{G})$, where $[\mathbf{A}(\mathcal{G})]_{ij} =\mathbf{W}_{ij}$ for $i\neq j\in\mathcal{V}$, $[\mathbf{A}(\mathcal{G})]_{ii}=0$ for $i\in \mathcal{V}$, and $\mathbf{D}(\mathcal{G})={\rm diag}(d_1, \dots, d_n)$ with $d_i= \sum_{j=1,j\neq i}^n\mathbf{W}_{ij}$. } of the graph $\mathcal{G}$.  At each time $t$, each node $i$ only needs to know the $x_j(t)$ for $j\in \mathcal{N}_i$ for its state update, implying the distributed nature of the algorithm.

The eigenvalues of $\mathbf{L}(\mathcal{G})$ can be sorted as 
$$
0=\lambda_1(\mathbf{L}(\mathcal{G}))\leq \lambda_2(\mathbf{L}(\mathcal{G}))\leq \dots \leq \lambda_n(\mathbf{L}(\mathcal{G}))\leq 1
$$
where $\lambda_2(\mathbf{L}(\mathcal{G}))>0$ if and only if $\mathcal{G}$ is a connected graph from classical algebraic graph theory (\cite{godsil01}). Then, the following statement holds. 
\begin{lemma}\label{prop1}
Suppose $\mathcal{G}$ is connected. 
There holds along  (\ref{ave_undirected_vec}) that
$
\lim_{t \to \infty} x_i(t) =x_{\rm ave}(0):=\sum_{j=1}^n x_j(0)/n. 
$ Moreover, the convergence is exponential with $$
\Big\|\mathbf{x}(t) -x_{\rm ave}(0)  \mathbf{1}\Big\|_2 \leq  c(\mathbf{x}(0))e^{- t \log\big(1-\lambda_2(\mathbf{L}(\mathcal{G}))\big)^{-1}}, \ \ t\geq 0
$$
for some constant $c(\mathbf{x}(0))>0$. 
\end{lemma}
\noindent{\it Proof.} Denote $\mathbf{J}=\mathbf{1} \mathbf{1}^\top/n$ and $\mathbf{y}(t)=\mathbf{x}(t) -x_{\rm ave}(0) \mathbf{1}$. Then we have
\begin{align*}
\mathbf{y}(t+1)&=  \mathbf{W}\mathbf{x}(t)  -x_{\rm ave}(0) \mathbf{1}\\
&=  (\mathbf{W} -\mathbf{J})(\mathbf{x}(t) -x_{\rm ave}(0) \mathbf{1})\\
&= (\mathbf{W} -\mathbf{J})\mathbf{y}(t),
\end{align*}
where the second identity follows from the facts that 
\begin{align*}
-\mathbf{J} \mathbf{x}(t) +\mathbf{J} x_{\rm ave}(0) \mathbf{1} &= - \mathbf{J}\mathbf{W}^t \mathbf{x}(0)  +x_{\rm ave}(0) \mathbf{1} =0\\
\mathbf{W}x_{\rm ave}(0) \mathbf{1}&= x_{\rm ave}(0) \mathbf{1}
\end{align*}
and noting that $\mathbf{J} \mathbf{W}=\mathbf{J}, \mathbf{J} \mathbf{1}= \mathbf{1}, \mathbf{W} \mathbf{1}=\mathbf{1}$. Now, $\mathbf{L}(\mathcal{G})$ and $\mathbf{J}/n$ commute, sharing  a common eigenvector $\mathbf{1}$ at the eigenvalues $0$ and $1$, respectively, and all other eigenvalues of $\mathbf{J}$ are zero.   We conclude that when  $\mathcal{G}$ is connected, there holds
$$
0\leq \lambda_{\rm min} (\mathbf{W} -\mathbf{J}) \leq \lambda_{\rm max} (\mathbf{W} -\mathbf{J})=1-\lambda_2(\mathbf{L}(\mathcal{G}))<1.
$$
We can now conclude  that there exists $c(\mathbf{x}(0))>0$ such that
$$
\|\mathbf{y}(t)\|_2 = \|(\mathbf{W} -\mathbf{J})^t\mathbf{y}(0)\|_2 \leq c(\mathbf{x}(0)) \Big( 1-\lambda_2(\mathbf{L}(\mathcal{G}))\Big)^t
$$ 
for all $t$ and the desired conclusion follows immediately.  \hfill$\square$

\subsection{Distributed averaging over directed graphs}
The idea of distributed averaging can also be extended to directed graphs. Now let $\mathcal{G}=(\mathcal{V},\mathcal{E})$ be a directed graph. It is essential to have a matrix $\mathbf{W}$ that complies with the topology of $\mathcal{G}$, and inherits the spectral properties for undirected graphs. 

\medskip

\begin{mybox}{Weights Rule} Suppose $\mathcal{G}$ is strongly connected. We impose the following conditions on a weight matrix $\mathbf{W}$ over $\mathcal{G}$:
\begin{itemize}
\item[(i)] (Topology compliance) $\mathbf{W}_{ij}>0$ if $(j,i)\in \mathcal{E}$, and  $\mathbf{W}_{ij}=0$ if $(j,i)\notin \mathcal{E}$ for $i\neq j\in \mathcal{V}$;
\item[(ii)] (Diagonal positivity) $\mathbf{W}_{ii}>0$ for all $i\in\mathcal{V}$;
\item[(iii)] (Double stochasticity) $\sum_{j=1}^n \mathbf{W}_{ij}=1$ and $\sum_{j=1}^n \mathbf{W}_{ji}=1$ for all $i\in\mathcal{V}$. 
\end{itemize}
\end{mybox}

\medskip

Under this Weights Rule, the matrix $\mathbf{W}$ is an irreducible and aperiodic, doubly stochastic matrix (Chapter 8, \cite{Horn_Johnson_1985}). When it is satisfied,  by the Gershgorin Circle Theorem (Theorem 6.1.1, \cite{Horn_Johnson_1985}),  the (possibly complex) eigenvalues of $\mathbf{W}$ can be sorted  by their magnitudes 
$$
0\leq |\lambda_1(\mathbf{W})| \leq \dots \leq |\lambda_{n-1}(\mathbf{W})| < |\lambda_n(\mathbf{W})|=1.
$$
This leads to the following result.
\begin{lemma}\label{prop2}
Suppose $\mathcal{G}$ is strongly connected and the Weights Rule holds. 
There holds along  iteration $\mathbf{x}(t+1) = \mathbf{W}\mathbf{x}(t)$ that
$
\lim_{t \to \infty} x_i(t) =x_{\rm ave}(0):=\sum_{j=1}^n x_j(0)/n. 
$ Moreover, the convergence is exponential with $$
\|\mathbf{x}(t) -x_{\rm ave}(0) \mathbf{1}\|_2 \leq  c(\mathbf{x}(0))e^{- t \log |\lambda_{n-1}(\mathbf{W})|^{-1}}, \ \ t\geq 0
$$
for some constant $c(\mathbf{x}(0))>0$. 
\end{lemma}
\noindent{\it Proof.} With the Weights Rule, similar to Lemma \ref{prop1}, we can verify that for $\mathbf{y}(t)=\mathbf{x}(t) -x_{\rm ave}(0) \mathbf{1}$, we continue to have
\begin{align*}
\mathbf{y}(t+1)= (\mathbf{W} -\mathbf{J})\mathbf{y}(t). 
\end{align*}
The matrices $\mathbf{W}$ and $\mathbf{J}$ still commute, and the largest eigenvalue in magnitude of $(\mathbf{W} -\mathbf{J})$ is  $|\lambda_{n-1}(\mathbf{W})|$. The desired result holds. \hfill$\square$

In Lemma \ref{prop1} and Lemma \ref{prop2}, $|\lambda_{n-1}(\mathbf{W})|$ is the second largest singular value of $\mathbf{W}$, denoted $\sigma_2(\mathbf{W})$. The convergence is a result of the classical Perron-Frobenius theory for positive matrices. The connectivity condition and the Weights Rule ensure that $1$ is the unique eigenvalue with the largest magnitude. As a result, along $\mathbf{x}(t+1) = \mathbf{W}\mathbf{x}(t)$, $\mathbf{x}(t)$ will converge to the eigenspace corresponding to the eigenvalue  $1$, where all entries of $\mathbf{x}(t)$ have to be equal. 

\section{Distributed Multi-agent Optimization}

\subsection{Distributed gradient descent}
Let $\mathcal{X} \subseteq \mathbb{R}^d$ be a closed convex set. Let each node $i$ in $\mathcal{V}$ hold a decision variable $\mathbf{x}_i \in \mathcal{X}$ and a cost function $\ell_i(\cdot): \mathcal{X} \to \mathbb{R}$. A distributed multi-agent optimization problem can be formulated  as 
\begin{align}\label{MAS-Consensus-Opt}
    \begin{split}
        \min_{\mathbf{x}} & \  \sum_{i=1}^{n} \ell_i(\mathbf{x}_{i}) \\
        \st  & \ \ \mathbf{x}_i \in \mathcal{X},  \ i\in \mathcal{V}; \\ 
        &\ \  \mathbf{x}_{1}=\mathbf{x}_{2}=\dots=\mathbf{x}_{n}. \\
    \end{split}
    \end{align}
In this formulation,   the agents in $\mathcal{V}$ hold a consensus decision as part of the constraint. The Collaborative Training problem (Example 2, Chapter 1) falls exactly into this formulation. Other types of multi-agent optimization problems are often equivalent to or variations of this basic formulation. For example, the Optimal Power Flow problem (Example 1, Chapter 1) is a variation where the consensus constraint is replaced by other equality constraints on the agent decisions; the Multi-robot Localization and Mapping problem (Example 3, Chapter 1) is a variation where only part of the agent decisions (the map features $m_s,s=1,\dots,k$) admits the consensus constraint.

The agents in $\mathcal{V}$ are interconnected by a strongly connected digraph $\mathcal{G}$, for which a matrix $\mathbf{W}$ satisfying the Weights Rule presented in Section 2.2 has been assigned. We present the following Distributed Projected Gradient  Descent algorithm to solve (\ref{MAS-Consensus-Opt}).  This algorithm is a simplified version of the algorithm in \cite{nedic-2010-TAC}, which deals with time-varying communication networks and individual constraint sets. 
\medskip
\begin{mybox}{Distributed Projected Gradient Descent (\cite{nedic-2010-TAC})}
{\bf Initialize} $\bfx_i(1) \in \calX$, $i=1,\dots,n$,  $\eta_t > 0$, $t=1,2,\ldots$.

\medskip
For $t=1,2,\ldots$, each agent $i\in\mathcal{V}$ DO
\begin{itemize}
\item Receive  $\bfx_j(t)$ from its neighbors in $\mathcal{N}_i$, and  compute 
$$
\bfy_{i}(t) = \sum_{j=1}^{n} \mathbf{W}_{ij} \bfx_{j}(t);
$$
\item Update 
$$
\bfx_{i}(t+1) = \proj_{\calX} \left[  \bfy_{i}(t) - \eta_t \nabla \ell_i(\bfy_{i}(t)) \right].
$$
\end{itemize}
\tcblower
\end{mybox}

\begin{remark}
The Distributed Projected Gradient Descent algorithm presented in the current form alternates between two steps: an averaging step devoted to aligning the states of nodes with their neighbors first, and then a gradient descent step for each agent's local objective function. It is important to note that because the algorithm runs iteratively, we can also switch the order of the two steps with the averaging step following the completion of the gradient descent. The algorithm is then written as 
$$
\bfx_{i}(t+1) =  \sum_{j=1}^n \mathbf{W}_{ij} 
 \Big(\proj_{\calX}   \left[  \bfx_{j}(t) - \eta_t \nabla \ell_j(\bfx_{j}(t)) \right] \Big).
$$
This is an equivalent form of  Distributed Projected Gradient Descent. 
\end{remark}

\subsection{Convergence of the algorithm}

 The following proposition characterizes the convergence of the distributed projected gradient descent algorithm for diminishing and fixed step sizes. Denote  $\sigma_2 (\mathbf{W})=|\lambda_{n-1}(\mathbf{W})|$ as the second largest singular value of $\mathbf{W}$.

\begin{assumption}\label{c2-1}
(i) $\mathcal{G}$ is strongly connected and the Weights Rule holds; (ii) each $\ell_i(\cdot)$ is a convex function on the convex domain $\mathcal{X}$; (iii) the gradients of the objective functions are bounded by $G$, \ie, $\| \nabla \ell_i(\bfx) \|_2 \leq G$, $\forall i\in\calV$ and $\bfx\in\calX$.
\end{assumption}

Under the above assumption, we can define $\bfx^\star \in \arg \min_{\bfx \in \calX} \sum_{i=1}^{n} \ell_i(\bfx) $. 

\begin{proposition}\label{chap2-thm-dpsa} (\textit{Diminishing step size}) Let Assumption \ref{c2-1} hold. Suppose the domain $\mathcal{X}$ has a finite radius $D$, \ie, $\max_{\bfx,\bfy\in\calX}\|  \bfx - \bfy \|_2 \leq D$. Select $$\eta_t = \frac{\sqrt{n}D}{2\sqrt{c(n,G,\sigma_2(\mathbf{W})) t} }.
$$
With this choice, under the Distributed Projected Gradient Descent algorithm, we have
\begin{equation*}
\begin{aligned}
&\sum_{i=1}^{n}  \left[\ell_i\left(\frac{1}{T}\sum_{t=1}^{T}  \bfx_{j}(t)\right) - \ell_i(\bfx^\star)\right]   \leq   \frac{c(\mathbf{x}_i(1))}{T} + 2 \sqrt{n} D \sqrt{c(n,G,\sigma_2(\mathbf{W}))} \frac{1}{\sqrt{T}}
\end{aligned}
\end{equation*}
where $c(\mathbf{x}_i(1)) = 2 n G \sum_{i=1}^{n}\left\| \mathbf{x}_i(1) - {\bfx}_{\rm ave}(1) \right\|_2 + \frac{2 n \sqrt{n} G}{1-\sigma_2(\mathbf{W})} \sum_{i=1}^{n} \| \bfx_i(1) \|_2 $ and $c(n,G,\sigma_2(\mathbf{W})) =  \frac{n G^2}{2} + 4 n^2 G^2 + \frac{2 n^2 \sqrt{n} G^2}{1-\sigma_2(\mathbf{W})}$ with ${\bfx}_{\rm ave}(1) = \frac{1}{n} \sum_{i=1}^{n} \mathbf{x}_i(1)$.

\end{proposition}

\begin{proposition}\label{chap2-thm-dpsa-2}
 (\textit{Fixed step size})  Let Assumption \ref{c2-1} hold. Select $$ \eta_t = \sqrt{\frac{\sum_{i=1}^{n} \|\bfx_i(1) - \bfx^\star \|_2^2}{2 c(n,G,\sigma_2(\mathbf{W}))} \frac{1}{T}}.
 $$
With this choice, under the Distributed Projected Gradient Descent algorithm, we have 
\begin{equation*}
\begin{aligned}
&\sum_{i=1}^{n}  \left[\ell_i\left(\frac{1}{T}\sum_{t=1}^{T}  \bfx_{j}(t)\right) - \ell_i(\bfx^\star)\right] \\
&\leq   \frac{c(\mathbf{x}_i(1))}{T} + 2 \sqrt{c(n,G,\sigma_2(\mathbf{W})) \sum_{i=1}^{n} \|\bfx_i(1) - \bfx^\star \|_2^2  } \frac{1}{\sqrt{T}}.
\end{aligned}
\end{equation*}
\end{proposition}
\subsection{Proofs}

Before proving the statements, we provide the following lemma that characterizes the mixing property of the weight matrix (see \cite{duchi-2011-tac}) as a generalization of Lemma \ref{prop2}. 
\begin{lemma}\label{chap2-lem-minxing}
For a stochastic matrix $\mathbf{P}\in\reals^{n\times n}$, we have that for any $t\geq 1$ and $\bfu \in \Delta_n = \{ \bfv\in\reals^n:[\bfv]_i \geq 0, \| \bfv \|_1 = 1 \}$,
\begin{equation*}
\begin{aligned}
\| \mathbf{P}^t \bfu - \mathbf{1}/n\|_1
&\leq
\sqrt{n} \sigma_2(\mathbf{P})^t.
\end{aligned}
\end{equation*}
\end{lemma}

To simplify the presentation, we introduce
\begin{equation*}
\begin{aligned}
\mathbf{e}_i(t) &= \proj_{\calX} \left[  \bfy_{i}(t) - \eta_t \nabla \ell_i(\bfy_{i}(t)) \right] -  \bfy_{i}(t)
\end{aligned}
\end{equation*}
which implies that $\bfx_{i}(t+1) =  \bfy_{i}(t) + \mathbf{e}_i(t)$. Applying this recursively, we get
\begin{equation*}
\begin{aligned}
\mathbf{x}_i(t+1) 
&= \sum_{j=1}^{n} [\mathbf{W}^t]_{ij} \bfx_j(1) + \sum_{s=1}^{t-1} \sum_{j=1}^{n} [\mathbf{W}^{t-s}]_{ij} \mathbf{e}_j(s)  + \mathbf{e}_i(t).
\end{aligned}
\end{equation*}
Similarly, the average state ${\bfx}_{\rm ave}(t) = \frac{1}{n} \sum_{i=1}^{n} \mathbf{x}_i(t)$ evolves as
\begin{equation*}
\begin{aligned}
{\bfx}_{\rm ave}(t+1) 
&= {\bfx}_{\rm ave}(1) + \sum_{s=1}^{t} \frac{1}{n} \sum_{i=1}^{n} \mathbf{e}_i(s)
\end{aligned}
\end{equation*}
where we have used the double stochasticity of the weight matrix. Consequently, it
follows that
\begin{align}
&\sum_{i=1}^{n}\left\| \mathbf{x}_i(t+1) - {\bfx}_{\rm ave}(t+1) \right\|_2 \leq \sum_{i=1}^{n} \sum_{j=1}^{n} \left|  [\mathbf{W}^t]_{ij}  - 1/n  \right|  \| \bfx_j(1) \|_2 \nonumber\\
&\quad+ \sum_{s=1}^{t-1} \sum_{i=1}^{n} \sum_{j=1}^{n} \left|  [\mathbf{W}^{t-s}]_{ij}  - 1/n  \right|  \| \mathbf{e}_j(s) \|_2  + 2 \sum_{i=1}^{n} \| \mathbf{e}_i(t) \|_2 .
\label{c2-DPSA-a}
\end{align}
To upper bound $\sum_{i=1}^{n} |  [\mathbf{W}^{t-s}]_{ij}  - 1/n  |$, we set $\mathbf{P} = \mathbf{W}$ and $\bfu = \mathbf{e}_j$ ($\mathbf{e}_j$ is the $j$th standard basis vector) in Lemma \ref{chap2-lem-minxing} to get
\begin{equation}
\begin{aligned}
\| \mathbf{W}^t \mathbf{e}_j - \mathbf{1}/n\|_1
&=
\sum_{i=1}^{n} \left|  [\mathbf{W}^{t}]_{ij}  - 1/n  \right| 
\leq 
\sqrt{n} \sigma_2 (\mathbf{W})^{t}.
\label{c2-DPSA-b}
\end{aligned}
\end{equation}
This, combined with (\ref{c2-DPSA-a}), yields
\begin{equation}
\begin{aligned}
&\sum_{i=1}^{n}\left\| \mathbf{x}_i(t+1) - {\bfx}_{\rm ave}(t+1) \right\|_2  \leq \sqrt{n}  \left( \sum_{i=1}^{n} \| \bfx_i(1) \|_2 \right) \sigma_2 (\bfW)^{t} \\
&\quad+ \sqrt{n} \sum_{s=1}^{t-1} \left( \sum_{i=1}^{n} \| \mathbf{e}_i(s) \|_2 \right) \sigma_2 (\bfW)^{t-s} + 2 \sum_{i=1}^{n} \| \mathbf{e}_i(t) \|_2.
\label{c2-DPSA-1}
\end{aligned}
\end{equation}
This relation shows that the ``disagreement'' depends on the mixing property of the weight matrix and the error induced by the Euclidean projection. Now, following the standard analysis, we investigate the evolution of $\Delta_{t+1}(\bfx) = \sum_{i=1}^{n} \|\bfx_i(t+1) - \bfx \|_2^2$ for any $\bfx\in\calX$,
\begin{equation*}
\begin{aligned}
\Delta_{t+1}(\bfx) &=  \sum_{i=1}^{n} \| \proj_{\calX} \left[  \bfy_{i}(t) - \eta_t \nabla \ell_i(\bfy_{i}(t)) \right]- \bfx \|_2^2 \\
&\leq \sum_{i=1}^{n} \| \bfy_{i}(t) - \eta_t \nabla \ell_i(\bfy_{i}(t))  - \bfx \|_2^2 \\
&=  \sum_{i=1}^{n} \| \bfy_{i}(t)  - \bfx \|_2^2 + \sum_{i=1}^{n} \|  \eta_t \nabla \ell_i(\bfy_{i}(t)) \|_2^2 \\
&\quad - 2 \eta_t \sum_{i=1}^{n} \nabla \ell_i(\bfy_{i}(t))^{\ts} (\bfy_{i}(t) - \bfx) \\
&\leq \Delta_{t}(\bfx) + n G^2 \eta_t^2 - 2 \eta_t \sum_{i=1}^{n} \left[ \ell_i(\bfy_{i}(t)) - \ell_i(\bfx) \right]
\end{aligned}
\end{equation*}
where the first inequality follows from the non-expansiveness of the Euclidean projection and the last from the double stochasticity of $\mathbf{W}$, Assumption \ref{c2-1}, and convexity of $\ell_i$. Regrouping the terms gives
\begin{equation}
\begin{aligned}
\sum_{i=1}^{n} [ \ell_i(\bfy_{i}(t)) - \ell_i(\bfx) ]
&\leq \frac{1}{2 \eta_t} (\Delta_{t}(\bfx) - \Delta_{t+1}(\bfx)) + \frac{n G^2}{2} \eta_t.
\label{c2-DPSA-2}
\end{aligned}
\end{equation}
The term $\sum_{i=1}^{n}  \ell_i(\bfy_{i}(t))$ can be lower bounded as follows
\begin{equation}
\begin{aligned}
\sum_{i=1}^{n}  \ell_i(\bfy_{i}(t)) 
&\geq \sum_{i=1}^{n}  \ell_i(\bfx_{j}(t)) 
- \sum_{i=1}^{n} G \| \bfy_{i}(t)-\bfx_{j}(t) \|_2 \\
&\geq \sum_{i=1}^{n}  \ell_i(\bfx_{j}(t)) 
- G  \sum_{h=1}^{n} \| \bfx_{h}(t)-\bfx_{j}(t) \|_2 \\
&\geq \sum_{i=1}^{n}  \ell_i(\bfx_{j}(t)) 
-  2 n G \sum_{i=1}^{n} \| \bfx_{i}(t)-{\bfx}_{\rm ave}(t) \|_2
\label{c2-DPSA-3}
\end{aligned}
\end{equation}
where in the first inequality we recalled Assumption \ref{c2-1} and in the second inequality we used the relation that $\sum_{i=1}^{n} \| \bfy_{i}(t)-\bfx_{j}(t) \|_2 \leq \sum_{i=1}^{n} \sum_{h=1}^{n} \mathbf{W}_{ih} \| \bfx_{h}(t)-\bfx_{j}(t) \|_2 = \sum_{h=1}^{n} \| \bfx_{h}(t)-\bfx_{j}(t) \|_2$, due to the double stochasticity of $\mathbf{W}$. Combining the inequalities in (\ref{c2-DPSA-1}), (\ref{c2-DPSA-2}), and (\ref{c2-DPSA-3}), we have that, for any random but fixed $j\in\calV$,
\begin{equation*}
\begin{aligned}
\sum_{t=1}^{T} \sum_{i=1}^{n}  [\ell_i(\bfx_{j}(t)) - \ell_i(\bfx)]
&\leq \sum_{t=1}^{T} \frac{1}{2 \eta_t} (\Delta_{t}(\bfx) - \Delta_{t+1}(\bfx))
+ \frac{n G^2}{2} \sum_{t=1}^{T} \eta_t \\
&\quad+ 2 n G \sum_{i=1}^{n}\left\| \mathbf{x}_i(1) - {\bfx}_{\rm ave}(1) \right\|_2 \\
&\quad+ 2 n\sqrt{n} G  \left( \sum_{i=1}^{n} \| \bfx_i(1) \|_2 \right) \sum_{t=1}^{T-1} \sigma_2 (\bfW)^{t}   \\
&\quad+ 2 n \sqrt{n} G \sum_{t=1}^{T-1} \sum_{s=1}^{t-1} \left( \sum_{i=1}^{n} \| \mathbf{e}_i(s) \|_2 \right) \sigma_2 (\bfW)^{t-s} \\
&\quad+ 4 n G \sum_{t=1}^{T-1} \sum_{i=1}^{n} \| \mathbf{e}_i(t) \|_2
\end{aligned}
\end{equation*}
the error $\| \mathbf{e}_i(t) \|_2$, can be simply bound as $\| \mathbf{e}_i(t) \|_2 \leq \eta_t \| \nabla \ell_i(\bfy_{i}(t)) \|_2 \leq  G \eta_t$, due to the non-expansiveness of the Euclidean projection. This further implies
\begin{equation}
\begin{aligned}
\sum_{t=1}^{T} \sum_{i=1}^{n}  [\ell_i(\bfx_{j}(t)) - \ell_i(\bfx)]
&\leq \sum_{t=1}^{T} \frac{1}{2 \eta_t} (\Delta_{t}(\bfx) - \Delta_{t+1}(\bfx))
 \\
&\quad + c(\mathbf{x}_i(1)) +  c(n,G,\sigma_2(\mathbf{W})) \sum_{t=1}^{T} \eta_t
\label{c2-DPSA-4}
\end{aligned}
\end{equation}
where $c(\mathbf{x}_i(1)) = 2 n G \sum_{i=1}^{n}\left\| \mathbf{x}_i(1) - {\bfx}_{\rm ave}(1) \right\|_2 + \frac{2 n \sqrt{n} G}{1-\sigma_2(\mathbf{W})} \sum_{i=1}^{n} \| \bfx_i(1) \|_2 $ and $c(n,G,\sigma_2(\mathbf{W})) =  \frac{n G^2}{2} + 4 n^2 G^2 + \frac{2 n^2 \sqrt{n} G^2}{1-\sigma_2(\mathbf{W})} $. 

\noindent {\em Proof of Proposition \ref {chap2-thm-dpsa}.}  For the case of diminishing step size, we rewrite the first term on the right-hand side of (\ref{c2-DPSA-4}) as
\begin{equation*}
\begin{aligned}
&\frac{1}{2 \eta_1} \Delta_{1}(\bfx) - \frac{1}{2 \eta_T} \Delta_{T+1}(\bfx) 
+ \sum_{t=1}^{T-1} \left( \frac{1}{2 \eta_{t+1}} - \frac{1}{2 \eta_{t}}  \right) \Delta_{t+1}(\bfx) \\
&\leq \frac{1}{2 \eta_1} n D^2 + \sum_{t=1}^{T-1} \left( \frac{1}{2 \eta_{t+1}} - \frac{1}{2 \eta_{t}}  \right) n D^2 \\
&= \frac{1}{2 \eta_T} n D^2
\end{aligned}
\end{equation*}
which implies
\begin{equation*}
\begin{aligned}
\sum_{t=1}^{T} \sum_{i=1}^{n}  [\ell_i(\bfx_{j}(t)) - \ell_i(\bfx)]
&\leq \frac{1}{2 \eta_T} n D^2 + c(\mathbf{x}_i(1)) +  c(n,G,\sigma_2(\mathbf{W})) \sum_{t=1}^{T} \eta_t.
\end{aligned}
\end{equation*}
The desired upper bound follows by setting $\eta_t = \frac{\sqrt{n} D}{2\sqrt{c(n,G,\sigma_2(\mathbf{W})) t} }$, and by using the convexity of the functions $\ell_i$.

\noindent {\em Proof of Proposition \ref {chap2-thm-dpsa-2}.} For the case of fixed step size, the first term on the right-hand side of (\ref{c2-DPSA-4}) is a telescoping sum, which gives
\begin{equation*}
\begin{aligned}
\sum_{t=1}^{T} \sum_{i=1}^{n}  [\ell_i(\bfx_{j}(t)) - \ell_i(\bfx)]
&\leq c(\mathbf{x}_i(1)) + \frac{\Delta_1(\bfx)}{2 \eta} + c(n,G,\sigma_2(\mathbf{W})) \eta T
\end{aligned}
\end{equation*}
set $\bfx = \bfx^{\star}$ and the optimal choice of $\eta$ is $\eta = \sqrt{\frac{\Delta_1(\bfx^\star)}{2 c(n,G,\sigma_2(\mathbf{W}))} \frac{1}{T}}$. \hfill$\square$

\section{Online Optimization}


The standard  online convex optimization paradigm can be described as the following game:
\begin{itemize}
\item[(i)] At time $t = 1,\ldots,T$, the decision maker chooses $\mathbf{x}_t \in \mathcal{X}$;
\item[(ii)] After committing to this decision, a convex loss function $\ell_t: \mathcal{X} \rightarrow \mathbb{R}$ is revealed to the decision maker;
\item[(iii)] The decision maker suffers the loss $\ell_t(\mathbf{x}_t)$. 
\end{itemize}

The performance of an algorithm is assessed through the notion of the {\em regret}, which is the difference between the total loss the decision maker has incurred and that of the best fixed decision in hindsight. Formally, the regret after $T$ iterations is defined  as:
\begin{equation}
\begin{aligned}
\Reg(T)
&:= \sum_{t=1}^{T} \ell_{t}(\mathbf{x}_t) - \min_{\mathbf{x}\in\mathcal{X}}\sum_{t=1}^{T}  \ell_{t}(\mathbf{x}).
\label{c-regret}
\end{aligned}
\end{equation}
In the following, we present a few foundational algorithms and regret bounds established in the literature for online convex optimization. 
\subsection{Full information feedback}
In full information feedback, the entire loss function is revealed to the decision maker after  a decision has been made at every iteration. In particular, the decision maker can compute the gradient (or subgradient when the loss function is non-smooth) of the loss function to form the next decision. 


\subsubsection{Online gradient descent}
We first present the following online gradient descent algorithm under full information feedback. 

\medskip
\begin{mybox}{Online Gradient Descent}

{\bf Initialize} convex set $\calX\in\reals^d$, $\bfx_1 \in \calX$, $\eta_1,\ldots,\eta_T > 0$.

\medskip

For $t=1,\dots,T$, the learner DO
\begin{itemize}
\item Select  $\bfx_t$;
\item Receive   $\ell_t$ and suffers loss $\ell_t (\bfx_t)$;
\item Compute  $\nabla \ell_t(\bfx_t)$ and update 
$$
\bfx_{t+1} = \proj_{\calX} \left[ \bfx_{t} - \eta_t \nabla \ell_t(\bfx_t) \right].
$$
\end{itemize}
\tcblower
\end{mybox}
\medskip

\begin{proposition}(\cite{zinkevich2003online})\label{chap2-thm-ogd-cvx}
Let $\calX$ be a non-empty closed convex set with diameter $D$, i.e., $\max_{\bfx,\bfy\in\calX} \| \bfx - \bfy \|_2 \leq D$. Let $\ell_1,\ldots,\ell_T$ be an arbitrary sequence of convex functions with bounded gradients, i.e., $\| \nabla \ell_t(\bfx) \|_2 \leq G, \forall \bfx\in\calX$. Then, online gradient descent with step size $\eta_t = \frac{D}{G\sqrt{t}}$ guarantees the following regret bound for all $T\geq 1$:
$$
\Reg(T) \leq \calO ( G D \sqrt{T} ).
$$ 
\end{proposition}

In fact, online gradient descent can achieve regret logarithmic in the number of iterations when the loss functions are further strongly convex. To be precise, a function $\ell$ is called $\alpha$-strongly convex if for all $\bfx,\bfy\in\calX$:
$$
\ell(\bfx) \geq \ell(\bfy) + \nabla \ell(\bfy)^{\ts}(\bfx - \bfy) + \frac{\alpha}{2} \| \bfx - \bfy \|^2 .
$$

\begin{proposition}(\cite{hazan2007logarithmic})\label{chap2-thm-ogd-sc}
Let $\ell_1,\ldots,\ell_T$ be an arbitrary sequence of $\alpha$-strongly convex function with bounded gradients. Then, online gradient descent with step size $\{\eta_t = \frac{1}{\alpha t}, t = 1\ldots,T \}$ guarantees the following regret bound for all $T\geq 1$:
$$
\Reg(T)
\leq \calO \big(  (G^2/\alpha) \log T \big).
$$ 
\end{proposition}

\subsubsection{Online mirror descent}
Another important first-order algorithm for online optimization is the online mirror descent, which generalizes online gradient descent by utilizing a more general measure of distance. The Bregman divergence is defined as 
$$
D_{\Phi}(\bfx||\bfy) :=  \Phi(\bfx) -  \Phi(\bfy) - \nabla\Phi(\bfy)^{\ts}(\bfx-\bfy) 
$$
where $\Phi:\calX \mapsto \reals$ is the distance generating function that is $\alpha_{\Phi}$-strongly convex and smooth over $\calX$. The following lemma provides the basic properties of the Bregman divergence.
\begin{lemma}(\cite{hazan-2016-NOW-BOOK})\label{chap3-lem-bregman}
Let $D_\Phi$ be the Bregman divergence with respect to $\Phi$.  

(i) (\textit{Three-point Identity}) We have for all $\bfx \in \calX$ and $\bfy,\bfz \in \mathrm{int} \calX$ that  $D_{\Phi}(\bfx || \bfy) + D_{\Phi}(\bfy || \bfz) - D_{\Phi}(\bfx || \bfz) = (\nabla \Phi (\bfz) - \nabla \Phi(\bfy) )^{\ts}(\bfx-\bfy)$.

(ii)  (\textit{The Pythagorean Theorem}) We have for
all $\bfz\in\calX$ and   $\bfx^{\star} \in \arg\min_{\bfx\in\calX} D_{\Phi} (\bfx || \bfy)$  that $D_{\Phi} (\bfz || \bfy) \geq D_{\Phi} (\bfz || \bfx^{\star}) + D_{\Phi} (\bfx^{\star} || \bfy).$
\end{lemma}

If we take a close look at online gradient descent, the last step in online gradient descent can be written equivalently as:
\begin{equation*}
\begin{aligned}
\bfx_{t+1} &= \proj_{\calX} \left[ \bfx_{t} - \eta_t \nabla \ell_t(\bfx_t) \right] 
= \argmin_{\bfx\in\calX} \left\{ \nabla \ell_t(\bfx_t)^{\ts} \bfx + \frac{1}{2 \eta_t} \| \bfx_t  - \bfx \|_2^2 \right\}.
\end{aligned}
\end{equation*}
The basic intuition behind online mirror descent is to replace the Euclidean distance term $\frac{1}{2} \| \bfx_t  - \bfx \|_2^2$ with $D_{\Phi}(\bfx||\bfx_t)$. 

\medskip
\begin{mybox}{Online Mirror Descent}

{\bf Initialize} convex set $\calX\in\reals^d$, $\bfx_1 = \argmin_{\bfx\in\calX} D_{\Phi}(\bfx||\bfy_1)$ with $\nabla \Phi(\bfy_1) = 0$, $\eta_1,\ldots,\eta_T > 0$.

\medskip

For $t=1,\dots,T$, the learner DO
\begin{itemize}
\item Select $\bfx_t$;
\item Receive  $\ell_t$ and suffer loss $\ell_t (\bfx_t)$;
\item Compute $\nabla \ell_t(\bfx_t)$ and update:
$$
\bfx_{t+1} = \argmin_{\bfx\in\calX} \left\{ \nabla \ell_t(\bfx_t)^{\ts} \bfx + \frac{1}{\eta_t} D_{\Phi}(\bfx||\bfx_t) \right\}.
$$
\end{itemize}
\tcblower
\end{mybox}
\medskip

Overall, with online mirror descent, the regret bounds still scale as $\calO(\sqrt{T})$ for Lipschitz convex functions and $\calO(\log T)$ for strongly convex functions (with respect to the Bregman divergence), respectively ({\cite{hazan-2016-NOW-BOOK}). However, for online mirror descent, the Lipschitz constant is now measured with a different norm. This allows us to choose appropriate distance-generating functions that better capture the underlying geometry of the constraint set.

\begin{remark}
A notable special case is called Exponentiated Gradient, for which the constraint set is the $d$-dimensional probability simplex, $\Delta_d = \{ \bfx\in\reals^d \mid [\bfx]_i \geq 0, \| \bfx \|_1 = 1 \}$. In this case, the distance-generating function is defined as the negative entropy $\Phi(\bfx) = \sum_{i=1}^{d} [\bfx]_i \ln [\bfx]_i$, and the associate Bregman divergence is the Kullback-Leibler divergence
$$
D_{\Phi}(\bfx||\bfy) = \sum_{i=1}^d [\bfx]_i \ln \frac{[\bfx]_i}{[\bfy]_i}.
$$
Accordingly, the last step in online mirror descent becomes:
$$
[\bfx_{t+1}]_s = \frac{[\bfx_{t}]_s \exp(-\eta_t [\nabla \ell_t(\bfx_t)]_s)}{  \sum_{i=1}^d [\bfx_{t}]_i \exp(-\eta_t [\nabla \ell_t(\bfx_t)]_i)},
\quad s = 1,\ldots,d.
$$
\end{remark}

\subsection{Bandit feedback}

With bandit feedback, the decision maker only observes the value of the loss function at or around the decision after each decision has been made. The general paradigm of bandit online convex optimization is as follows (see, \eg, \cite{hazan-2016-NOW-BOOK}).
\medskip
\begin{mybox}{Bandit Online Optimization}

{\bf Initialize} convex set $\calX\subseteq\reals^d$, first order online optimization algorithm $\mathcal{A}_{\calX}$, and shrinkage coefficient $\pi$. Set $\bfx_1 = \mathcal{A}_{\calX}(\varnothing)$.

\medskip

For $t=1,\dots,T$, DO
\begin{itemize}
\item Generate $\bfy_t$ according to distribution $\mathcal{D}_t$ with $\expect[\bfy_t] = \bfx_t$;
\item Play $\bfy_t$; Receive  $\ell_t(\bfy_t)$ and suffer loss $\ell_t (\bfy_t)$;
\item Construct $\mathbf{g}_t$ with $\expect[\mathbf{g}_t] = \nabla \ell_t(\bfx_t)$ and update:
$$
\bfx_{t+1} =  \mathcal{A}_{(1-\pi)\calX}(\{\mathbf{g}_1,\ldots,\mathbf{g}_t\}).
$$
\end{itemize}
\tcblower
\end{mybox}
\medskip

\begin{remark}
    An important example of bandit feedback is the multi-armed bandit problem, where at each iteration, the decision maker chooses one arm $a_t \in \{1,\ldots,K\}$ from the $K$ options (which could be a random variable). Then, the decision maker receives a loss for choosing this arm, $\ell_t(a_t) \in [0,1]$. The decision maker only gets to see the loss of the arm it pulls and observes nothing else. This problem is also similar to prediction with expert advice. The  goal of the decision maker is to attain low regret for not always pulling the best arm in hindsight,
\begin{equation}
\begin{aligned}
\Reg(T)
&:= \expect \left[ \sum_{t=1}^{T}  \ell_{t}(a_t) \right] - \min_{i\in\{1,\ldots,K\}}\sum_{t=1}^{T}  \ell_{t}(i)
\label{mab-regret}
\end{aligned}
\end{equation}
where the expectation is taken over the decision maker's own randomness.
\end{remark}

\subsubsection{Gradient estimators}
We now present some standard methods to create estimators for the gradients. Let $\mathbb{B}_{\delta}$ and $\mathbb{S}_{\delta}$ denote the $d$-dimensional ball and sphere with radius $\delta$:
\begin{equation*}
\begin{aligned}
\mathbb{B}_{\delta} & = \{ \bfx \mid \| \bfx \|_2 \leq \delta \}\\
\mathbb{S}_{\delta} & = \{ \bfx \mid \| \bfx \|_2 = \delta \}.
\end{aligned}
\end{equation*}
Define $\tilde{\ell}(\bfx)$ to be the smoothed version of $\ell(\bfx)$, that is,
\begin{equation*}
\begin{aligned}
\tilde{\ell}(\bfx) = \expect [\ell (\bfx + \varepsilon \mathbf{v})]
\end{aligned}
\end{equation*}
where $\mathbf{v}$ is a random variable drawn uniformly from the unit ball $\mathbb{B}_1$.

\medskip
\begin{mybox}{Point-wise Gradient Estimators}
Let $k>2$, $\mathbf{u}$, $\mathbf{u}_1,\ldots,\mathbf{u}_{\left\lfloor k/2 \right\rfloor}$ be random vectors drawn uniformly from the unit sphere $\mathbb{S}_1$, and $\varepsilon$ be some positive constant.
\begin{itemize}
\item[$\bullet$] (\textit{one-point})  
$
\mathbf{g}^{(1)}(\bfx) = \frac{d}{\varepsilon}  \ell(\bfx + \varepsilon \mathbf{u}) \mathbf{u} ;
$
\item[$\bullet$] (\textit{two-point}) 
$
\mathbf{g}^{(2)}(\bfx) = \frac{d}{2 \varepsilon} \left( \ell(\bfx + \varepsilon \mathbf{u}) - \ell(\bfx - \varepsilon \mathbf{u}) \right) \mathbf{u} ;
$
\item[$\bullet$] (\textit{$k$-point}) 
$\mathbf{g}^{(k)}(\bfx) = \frac{1}{\left\lfloor k/2 \right\rfloor} \sum\limits_{i = 1}^{\left\lfloor k/2 \right\rfloor}  \frac{d}{2 \varepsilon} \left( \ell(\bfx + \varepsilon \mathbf{u}_i) - \ell(\bfx - \varepsilon \mathbf{u}_i) \right) \mathbf{u}_i   . $
\end{itemize} 
\tcblower
\end{mybox}
\medskip
We have the following lemma characterizing the basic property of the point-wise gradient estimators.
\begin{lemma}(\cite{flaxman-2004-one-point})\label{lem-multi-point}
$\expect \big[  \mathbf{g}^{(i)}(\bfx) \big] = \nabla \tilde{\ell}(\bfx)$, for $i = 1,2,k.$
\end{lemma}

Lemma \ref{lem-multi-point} plays a crucial role in establishing the regret bounds for bandit online convex optimization. It characterizes the connection between point-wise gradient estimators and the smoothed loss functions. Therefore, the basic idea of the proof is to derive the regret bound for the new loss function $\tilde{\ell}(\bfx)$, and then establish the regret bound for the true losses by utilizing the relation between $\tilde{\ell}(\bfx)$ and $\ell(\bfx)$.

\subsubsection{Achievable regrets under bandit feedback}

\begin{proposition}\label{chap2-thm-bandit-1} (\cite{flaxman-2004-one-point})
Assume that there exist $r,R$ such that $\mathbb{B}_r \subseteq \calX \subseteq \mathbb{B}_R$. Let $\ell_1,\ldots,\ell_T$ be an arbitrary sequence of convex functions that are bounded over $\calX$ (\ie, $|\ell_i| \in [-C,C], \forall i=1,\ldots,T$) and $G$-Lipschitz with respect to the Euclidean norm over $\calX$.  Then, for one-point gradient estimator $\mathbf{g}^{(1)}(\bfx)$, online gradient descent with step size $\eta_t = \frac{R}{C \sqrt{T}}$, exploration coefficient $\varepsilon = T^{-.25} \sqrt{\frac{R d C r}{3(G r + C)}}$ and shrinkage coefficient $\xi = \frac{\varepsilon}{r}$ guarantees the following regret bound for sufficiently large $T$:
$$
\Reg(T) \leq \calO (\sqrt{RdC(G+C/r)} T^{3/4})   .
$$ 
\end{proposition}

For two- and $k$-point gradient estimators, the regret bounds for bandit online convex optimization running with first-order algorithms are of the same order as those of full information feedback, but the price to pay is the dependence of the regret bounds on problem dimension $d$. The details are summarized in the following proposition (see, \cite{shamir-2017-JMLR,agarwal-2010-COLT}).
\begin{proposition}\label{chap2-thm-bandit-k}
Let $\calX$ be a non-empty closed convex set with diameter $D$. Let $\ell_1,\ldots,\ell_T$ be an arbitrary sequence of convex functions that are $G$-Lipschitz with respect to the Euclidean norm over $\calX$.  Then, online gradient descent with step size $\eta_t = \calO (\frac{D}{G \sqrt{d T}})$ and exploration coefficient $\varepsilon \leq \calO (D \sqrt{d/T})$ guarantees the following regret bounds for all $T\geq 1$:
\begin{itemize}
\item[(i)] For two-point gradient estimator $\mathbf{g}^{(2)}(\bfx)$, there holds
$$
\Reg(T) \leq \calO(G D \sqrt{d T})  ;
$$ 
\item[(ii)] For $k$-point gradient estimator $\mathbf{g}^{(k)}(\bfx)$, there holds
$$
\Reg(T) \leq \calO \Big(G D \sqrt{ dT /  k} \Big)  .
$$
\end{itemize}
\end{proposition}

The regret bounds for bandit online convex optimization running with online mirror descent have the same scaling of $T$, with the exception that the Lipschitz constant is measured with a different norm, which would either produce a simplified algorithm implementation or yield tighter dependence of the regret bounds on problem parameter (\cite{duchi2010composite,xiao2009dual}).

\section{Bibliographic Remarks}
The study of distributed optimization can be traced to the seminal work of \cite{tsitsiklis1986distributed}. \cite{nedic2009distributed} developed the framework of multi-agent optimization and proposed the now well-known distributed projected subgradient method. The effects of stochastic subgradients were thoroughly investigated in \cite{sundhar2010distributed}. \cite{duchi-2011-tac} designed the distributed dual averaging algorithm and characterized the explicit convergence rate. To tackle global inequality and equality constraints, \cite{zhu2011distributed} proposed a class of distributed primal-dual subgradient algorithms. \cite{chang2014multi} proposed a distributed optimization algorithm using alternating direction method of multipliers (ADMM) (see, \cite{boyd2011distributed}). \cite{shi2015extra} proposed a decentralized exact first-order algorithm with a large fixed step size and established linear convergence of the algorithm for strongly convex objective functions. Distributed optimization remains an interesting and active area of research, see \cite{nedic2018network,nedic2018distributed,yang2019survey} for recent developments.

The study of online convex optimization  was introduced in \cite{zinkevich2003online}, where the online gradient descent algorithm was proposed and analyzed. \cite{hazan2007logarithmic} introduced and analyzed the first logarithmic regret algorithms for online convex optimization.  Online bandit convex optimization was first introduced by \cite{flaxman-2004-one-point}, where the one-point gradient estimator was designed and a low-regret bound was established. \cite{agarwal-2010-COLT} proposed the two-point gradient estimator and established regret scalings of $T$ that are identical to those of full-information algorithms. Online convex optimization is also  an interesting and active research field, see \cite{hazan-2016-NOW-BOOK,Orabona2019AMI,shalev2012online,bubeck2011introduction,cesa2006prediction,cesa2021online} for comprehensive texts on online convex optimization as well as its connections to learning in games.

The delays and asynchronous operation between nodes in a network present significant challenges for both distributed optimization and online convex optimization. The foundational work by \cite{tsitsiklis1986distributed} introduced an asynchronous model for decentralized computation, where each node or processor maintains its own load estimate along with those of its neighbors. They demonstrated that asynchronous distributed algorithms can achieve convergence rates comparable to centralized algorithms, provided the intervals between consecutive communications between nodes, combined with communication delays, are not too large. For in-depth treatment of the delays and asynchronous operation between nodes in distributed optimization and online convex optimization, numerous studies are available, e.g., \cite{cesa2020cooperative,de2020open,franceschelli2020stability,hendrickx2017open,hsieh2022multi,hsieh2021optimization,joulani2013online,quanrud2015online}.

\chapter{Full Information Feedback}
In this chapter, we present three fundamental multi-agent online optimization algorithms, the Distributed Online Gradient Descent, Distributed Online Mirror Descent, and Distributed Online Dual Averaging algorithms with full information feedback. We focus on a fixed, strongly connected digraph $\mathcal{G}=(\mathcal{V},\mathcal{E})$.  
\begin{mybox}{Multi-agent Online Optimization }

{\bf Initialize} $\calX$ as a convex subset of $\reals^d$.

\medskip

For $t=1,\dots,T$, agents in $\mathcal{V}=\{1,\dots,n\}$ DO
\begin{itemize}
\item Each agent $i\in \calV$ selects $\bfx_i(t)\in\mathcal{X}$, and a local adversary chooses a loss function $\ell_{i,t}(\cdot): \mathbb{R}^d \to \mathbb{R}$;
\item Each agent experiences a loss $\ell_{i,t}(\bfx_i(t))$;
\item The function $\ell_{i,t}$ is revealed to agent $i$; 
\item From the communication network each node $i$ receives $\bfx_{j}(t)$ for $j\in \mathcal{N}_i:=\{j:(j,i)\}\in\mathcal{E}\}$.
\end{itemize}
\tcblower
\end{mybox}

A multi-agent online optimization algorithm computes $\bfx_i(t)$ for each agent $i$ at each time step based on the information available to node $i$. The performance of such an algorithm is evaluated by the regret at a fixed node $j\in\calV$, defined by
\begin{equation}
\begin{aligned}
\Nreg(j,T)
&:= \sum_{t=1}^{T} \sum_{i=1}^{n} \ell_{i,t}(\mathbf{x}_j(t)) - \sum_{t=1}^{T}  \sum_{i=1}^{n} \ell_{i,t}(\mathbf{x}^\star)
\label{dis-regret-dfn}
\end{aligned}
\end{equation}
where $\mathbf{x}^\star \in \arg\min_{\mathbf{x}\in\mathcal{X}} \sum_{t=1}^{T}  \sum_{i=1}^{n} \ell_{i,t}(\mathbf{x})$.

We adopt the following standard assumption. 
\begin{assumption}\label{chapter3-1}
    (i) The digraph $\mathcal{G}$ is strongly connected, and it admits a doubly stochastic weight matrix $\mathbf{W}$ with the second largest singular value $\sigma_2 (\mathbf{W})<1$; (ii) The loss functions $\ell_{i,t}(\cdot)$ are convex over the domain $\mathcal{X}$. 
\end{assumption}

\section{Distributed Online Gradient Descent}
 The first approach proposed in the literature that deals with online optimization in a distributed setting is the following  Distributed Online Gradient Descent algorithm (\cite{yan-2012-TKDE}). 
\medskip
\begin{mybox}{Distributed Online Gradient Descent (\cite{yan-2012-TKDE})}

{\bf Initialize} convex set $\calX\subseteq\reals^d$, $\bfx_i(1) \in \calX$, $\eta_1,\ldots,\eta_T > 0$.

\medskip

For $t=1,\dots,T$ and $i\in\calV$, DO
\begin{itemize}
\item Select $\bfx_i(t)$;
\item Receive  $\ell_{i,t}$ and suffer loss $\ell_{i,t} (\bfx_i(t))$; receive $\{ \bfx_j(t), j\in {\cal N}_i\}$;
\item Compute $\nabla \ell_{i,t}(\bfx_i(t))$ and update:
\begin{equation*}
\begin{aligned}
\bfx_{i}(t+1) &= \proj_{\calX} \left[\sum_{j=1}^{n} \mathbf{W}_{ij} \bfx_j(t) - \eta_t \nabla \ell_{i,t} (\bfx_i(t))\right].
\end{aligned}
\end{equation*}
\end{itemize}
\tcblower
\end{mybox}
\medskip 
 
This Distributed Online Gradient Descent brings together the Distributed Projected Gradient Descent algorithm and the Online Gradient Descent algorithm introduced in Chapter 2. Compared to the Distributed Projected Gradient Descent algorithm, a slight difference lies in computing the gradient of point $\bfx_{i}(t)$, instead of the aggregated point $\bfy_{i}(t) = \sum_{j=1}^{n} \mathbf{W}_{ij} \bfx_{j}(t)$. Since all $\bfx_{i}(t)$ tend to get close to each other as $t$ increases, due to the strong consensus effect in the averaging step (e.g., Lemma \ref{prop2}), each  $\bfx_{i}(t)$ should get close to $\bfy_{i}(t)$ asymptotically. Therefore, such a difference is not significant. 

We impose two additional assumptions. 
\begin{assumption}\label{chapter3-2}
    There exists $G>0$ such that $\| \nabla \ell_{i,t}(\bfx) \|_2 \leq G$,  for all $ i\in\calV$, $t\in[T]$ and $\bfx\in\calX$.
    \end{assumption}
    \begin{assumption}\label{chapter3-3}
    There exists $D>0$ such that  $\max_{\bfx,\bfy\in\calX}\|  \bfx - \bfy \|_2 \leq D$.
\end{assumption}

Denoting
\begin{align*}
&c_{\texttt{dogd}}(\mathbf{x}_i(1)) = 4 n G \sum_{i=1}^{n}\left\| \mathbf{x}_i(1) - {\bfx}_{\rm ave}(1) \right\|_2 + \frac{4 n \sqrt{n} G}{1-\sigma_2(\mathbf{W})} \sum_{i=1}^{n} \| \bfx_i(1) \|_2, \\
&c_{\texttt{dogd}}(n,G,\sigma_2(\mathbf{W})) =  \frac{n G^2}{2} + 8 n^2 G^2 + \frac{4 n^2 \sqrt{n} G^2}{1-\sigma_2(\mathbf{W})}.
\end{align*}

\begin{theorem}\label{chap3-thm-dogd}
Let   Assumptions \ref{chapter3-1}, \ref{chapter3-2}, and \ref{chapter3-3} hold. The Distributed Online Gradient Descent with step size $ \eta_t = \frac{\sqrt{n}D}{2\sqrt{c_{\texttt{dogd}}(n,G,\sigma_2(\mathbf{W})) t} }$ yields a regret satisfying for all $T\geq 1$:
\begin{equation*}
\begin{aligned}
\Nreg(j,T)
&\leq c_{\texttt{dogd}}(\mathbf{x}_i(1)) + 2 \sqrt{n}D \sqrt{c_{\texttt{dogd}}(n,G,\sigma_2(\mathbf{W}))} \sqrt{T}. 
\end{aligned}
\end{equation*}
\end{theorem}
\begin{proof}
The proof follows the same principles as that of Proposition \ref{chap2-thm-dpsa}. To simplify the presentation, we introduce
\begin{equation*}
\begin{aligned}
\widehat{\bfe}_i(t) &= \proj_{\calX} \left[  \bfy_{i}(t) - \eta_t \nabla \ell_{i,t}(\bfx_{i}(t)) \right] -  \bfy_{i}(t)
\end{aligned}
\end{equation*}
with $\bfy_{i}(t) = \sum_{j=1}^{n} \mathbf{W}_{ij} \bfx_j(t)$. Then, we have the following similar estimate as that of (\ref{c2-DPSA-1}),
\begin{equation}
\begin{aligned}
&\sum_{i=1}^{n}\left\| \mathbf{x}_i(t+1) - {\bfx}_{\rm ave}(t+1) \right\|_2 
\leq \sqrt{n}  \left( \sum_{i=1}^{n} \| \bfx_i(1) \|_2 \right) \sigma_2 (\bfW)^{t} \\
&\quad+ \sqrt{n} \sum_{s=1}^{t-1} \left( \sum_{i=1}^{n} \| \widehat{\bfe}_i(s) \|_2 \right) \sigma_2 (\bfW)^{t-s} + 2 \sum_{i=1}^{n} \| \widehat{\bfe}_i(t) \|_2.
\label{c3-dogd-1}
\end{aligned}
\end{equation}
On the other hand, we have
\begin{equation}
\begin{aligned}
\Delta_{t+1}(\bfx) &=  \sum_{i=1}^{n} \| \proj_{\calX} \left[  \bfy_{i}(t) - \eta_t \nabla \ell_{i,t}(\bfx_{i}(t)) \right]- \bfx \|_2^2 \\
&\leq \sum_{i=1}^{n} \| \bfy_{i}(t) - \eta_t \nabla \ell_{i,t}(\bfx_{i}(t))  - \bfx \|_2^2 \\
&=  \sum_{i=1}^{n} \| \bfy_{i}(t)  - \bfx \|_2^2 + \sum_{i=1}^{n} \|  \eta_t \nabla \ell_{i,t}(\bfx_{i}(t)) \|_2^2 \\
&\quad - 2 \eta_t \sum_{i=1}^{n} \nabla \ell_{i,t}(\bfx_{i}(t))^{\ts} (\bfy_{i}(t) - \bfx) \\
&\leq \Delta_{t}(\bfx) + n G^2 \eta_t^2 - 2 \eta_t \sum_{i=1}^{n} \nabla \ell_{i,t}(\bfx_{i}(t))^{\ts} (\bfy_{i}(t) - \bfx)
\label{c3-dogd-2}
\end{aligned}
\end{equation}
where $\Delta_{t}(\bfx) = \sum_{i=1}^{n} \|\bfx_i(t) - \bfx \|_2^2$ and in the last inequality we used the double stochasticity of $\bfW$ and the boundedness of the  gradients. The last term on the right-hand side can be bounded as the following,
\begin{equation}
\begin{aligned}
&\sum_{i=1}^{n} \nabla \ell_{i,t}(\bfx_{i}(t))^{\ts} (\bfy_{i}(t) - \bfx) \\
&= \sum_{i=1}^{n} \nabla \ell_{i,t}(\bfx_{i}(t))^{\ts} (\bfx_{i}(t) - \bfx)
+ \sum_{i=1}^{n} \nabla \ell_{i,t}(\bfx_{i}(t))^{\ts} (\bfy_{i}(t) - \bfx_{i}(t)) \\
&\geq \sum_{i=1}^{n} [ \ell_{i,t}(\bfx_{i}(t)) -  \ell_{i,t}(\bfx)]
- G \sum_{i=1}^{n} \| \bfy_{i}(t) - \bfx_{i}(t) \|_2 \\
&\geq \sum_{i=1}^{n} [ \ell_{i,t}(\bfx_{j}(t)) -  \ell_{i,t}(\bfx)] 
- G \sum_{i=1}^{n} \left( \| \bfx_{i}(t) - \bfx_{j}(t) \|_2 + \| \bfy_{i}(t) - \bfx_{i}(t) \|_2 \right)
\label{c3-dogd-3}
\end{aligned}
\end{equation}
where the second-to-last inequality follows from the convexity of $\ell_{i,t}$ and the last from the boundedness of the subgradients of $\ell_{i,t}$. The last term can be related to (\ref{c3-dogd-1}) by some simple algebra,
\begin{equation}
\begin{aligned}
\sum_{i=1}^{n} \| \bfx_{i}(t) - \bfx_{j}(t) \|_2 
&\leq 2 n \sum_{i=1}^{n} \| \bfx_{i}(t) - {\bfx}_{\rm ave}(t) \|_2  \\
\sum_{i=1}^{n} \| \bfy_{i}(t) - \bfx_{i}(t) \|_2
&\leq \sum_{i=1}^{n} \sum_{j=1}^{n} \bfW_{ij} \| \bfx_{i}(t) - \bfx_{j}(t) \|_2\\
&\leq 2 \sum_{i=1}^{n} \| \bfx_{i}(t) - {\bfx}_{\rm ave}(t) \|_2.
\label{c3-dogd-4}
\end{aligned}
\end{equation}
Combining the inequalities in (\ref{c3-dogd-1}), (\ref{c3-dogd-2}), (\ref{c3-dogd-3}) and (\ref{c3-dogd-4}) to get that
\begin{equation}
\begin{aligned}
&\sum_{t=1}^{T}\sum_{i=1}^{n} [ \ell_{i,t}(\bfx_{j}(t)) -  \ell_{i,t}(\bfx)] \\
&\leq  \sum_{t=1}^{T} \frac{1}{2\eta_t} (\Delta_{t}(\bfx) - \Delta_{t+1}(\bfx)) 
+ \frac{n G^2}{2} \sum_{t=1}^{T} \eta_t \\
&\quad+ 4 n G  \sum_{i=1}^{n} \| \bfx_{i}(1) - {\bfx}_{\rm ave}(1) \|_2 + 4 n \sqrt{n} G    \left( \sum_{i=1}^{n} \| \bfx_i(1) \|_2 \right) \sum_{t=1}^{T-1}  \sigma_2 (\bfW)^{t} \\
&\quad+  4 n \sqrt{n} G \sum_{t=1}^{T-1} \sum_{s=1}^{t-1} \left( \sum_{i=1}^{n} \| \widehat{\bfe}_i(s) \|_2 \right) \sigma_2 (\bfW)^{t-s}  +  8 n G  \sum_{i=1}^{n} \| \widehat{\bfe}_i(t) \|_2
\label{c3-dogd-5}
\end{aligned}
\end{equation}
it remains to bound 
\begin{align*}
\| \widehat{\bfe}_i(t) \|_2 &= \| \proj_{\calX} \left[  \bfy_{i}(t) - \eta_t \nabla \ell_{i,t}(\bfx_{i}(t)) \right] -  \bfy_{i}(t) \|_2\\
&\leq \eta_t \| \nabla \ell_{i,t}(\bfx_{i}(t)) \|_2\\
&\leq G \eta_t
\end{align*}
which, in combination with the proof of Theorem \ref{chap2-thm-dpsa} and the above inequality, gives
\begin{equation*}
\begin{aligned}
&\sum_{t=1}^{T} \sum_{i=1}^{n}  [\ell_{i,t}(\bfx_{j}(t)) - \ell_{i,t}(\bfx)] \\
&\leq \frac{1}{2 \eta_T} n D^2 + c_{\texttt{dogd}}(\mathbf{x}_i(1)) + c_{\texttt{dogd}}(n,G,\sigma_2(\mathbf{W})) \sum_{t=1}^{T} \eta_t.
\end{aligned}
\end{equation*}
Then, substituting $\eta_t = \frac{\sqrt{n}D}{2\sqrt{c_{\texttt{dogd}}(n, G,\sigma_2(\mathbf{W})) t} }$ into the above estimate yields the desired regret upper bound.
\end{proof}

The regret bound can be improved to $\calO(\log T)$ if the loss functions are strongly convex, that is, for all $i\in\calV$ and $t\in[T]$,
\begin{equation*}
\begin{aligned}
\ell_{i,t}(\bfx) \geq \ell_{i,t}(\bfy) + \nabla \ell_{i,t}(\bfy)^{\ts} (\bfx - \bfy) + \frac{\alpha}{2} \| \bfx - \bfy \|_2^2,\quad \forall \bfx,\bfy\in\calX.
\end{aligned}
\end{equation*}

\begin{theorem}\label{chap3-thm-dogd-sc}
Under the same conditions of Theorem \ref{chap3-thm-dogd}, and assuming that the loss functions are $\alpha$-strongly convex, the Distributed Online Gradient Descent with step size $\eta_t = \frac{1}{\alpha t}$ yields a regret satisfying for all $T\geq 3$:
\begin{equation*}
\begin{aligned}
\Nreg(j,T)
&\leq c_{\texttt{dogd}}(\mathbf{x}_i(1)) + ( 2 c_{\texttt{dogd}}(n,G,\sigma_2(\mathbf{W})) /\alpha ) \log T .
\end{aligned}
\end{equation*}
\end{theorem}
\begin{proof}
Applying the strong convexity of $\ell_{i,t}$ to get a refined lower bound on $\sum_{i=1}^{n} \nabla \ell_{i,t}(\bfx_{i}(t))^{\ts} (\bfy_{i}(t) - \bfx)$,
\begin{equation}
\begin{aligned}
&\sum_{i=1}^{n} \nabla \ell_{i,t}(\bfx_{i}(t))^{\ts} (\bfy_{i}(t) - \bfx) \\
&\geq \sum_{i=1}^{n} [ \ell_{i,t}(\bfx_{j}(t)) -  \ell_{i,t}(\bfx)] 
+ \frac{\alpha}{2} \Delta_{t}(\bfx) - 4 n G \sum_{i=1}^{n}  \| \bfx_{i}(t) - {\bfx}_{\rm ave}(t) \|_2 
\label{c3-dogd-sc-1}
\end{aligned}
\end{equation}
where we used (\ref{c3-dogd-3}). Following an argument similar to that of the proof of Theorem \ref{chap3-thm-dogd}, we have
\begin{equation*}
\begin{aligned}
&\sum_{t=1}^{T} \sum_{i=1}^{n}  [\ell_{i,t}(\bfx_{j}(t)) - \ell_{i,t}(\bfx)]
\leq \sum_{t=1}^{T} \frac{1}{2\eta_t} (\Delta_{t}(\bfx) - \Delta_{t+1}(\bfx)) - \frac{\alpha}{2} \Delta_{t}(\bfx)  \\
&\quad+ c_{\texttt{dogd}}(\mathbf{x}_i(1)) + c_{\texttt{dogd}}(n,G,\sigma_2(\mathbf{W})) \sum_{t=1}^{T} \eta_t \\
&\leq \left( \frac{1}{2\eta_1} - \frac{\alpha}{2} \right) \Delta_{1}(\bfx)  -  \frac{\Delta_{T+1}(\bfx)}{2\eta_{T}}  + \sum_{t=1}^{T-1} \frac{1}{2} \left( \frac{1}{\eta_{t+1}} - \frac{1}{\eta_{t}} - \alpha \right) \Delta_{t+1}(\bfx) \\
&\quad+ c_{\texttt{dogd}}(\mathbf{x}_i(1)) + c_{\texttt{dogd}}(n,G,\sigma_2(\mathbf{W})) \sum_{t=1}^{T} \eta_t
\end{aligned}
\end{equation*}
substituting $\eta_t = \frac{1}{\alpha t}$ into the estimate and noticing that $\sum_{t=1}^{T} \frac{1}{t} \leq 1 + \log T \leq 2 \log T$ for any $T\geq 3$, we obtain the theorem statement.
\end{proof}

\section{Distributed Online Mirror Descent}
Mirror descent has been known as a powerful tool that better exploits the underlying geometry and covers gradient descent as a special case. Recall that the Bregman divergence is defined as 
\begin{equation}
\begin{aligned}
D_\Phi(\bfx||\bfy) = \Phi(\bfx) - \Phi(\bfy) - \nabla \Phi(\bfy)^{\ts}(\bfx-\bfy)
\label{chap3-bregman}
\end{aligned}
\end{equation}
where $\Phi: \mathbb{R}^d \to \mathbb{R}$ is the distance generating function that is $\alpha_{\Phi}$-strongly convex and smooth over $\calX$ with respect to a norm $\| \cdot \|$. We present the following Distributed Online Mirror Descent algorithm.

\medskip
\begin{mybox}{Distributed Online Mirror Descent}

{\bf Initialize} convex set $\calX\subseteq\reals^d$, distance generating function $\Phi: \calX \rightarrow \reals$, $\bfx_i(1) \in \calX$, $\eta_1,\ldots,\eta_T > 0$.

\medskip

For $t=1,\dots,T$ and $i\in\calV$, DO
\begin{itemize}
\item Select $\bfx_i(t)$;
\item Receive  $\ell_{i,t}$ and suffer loss $\ell_{i,t} (\bfx_i(t))$;
\item Compute $\nabla \ell_{i,t}(\bfx_i(t))$ and update:
\begin{equation*}
\begin{aligned}
\nabla \Phi(\bfy_i(t)) &= \nabla \Phi(\bfx_i(t)) - \eta_t \nabla \ell_{i,t}(\bfx_i(t)) \\
\bfz_i(t) &= \argmin_{\bfx\in\calX} D_\Phi (\bfx || \bfy_i(t)) \\
\bfx_i(t+1) &= \sum_{j=1}^{n} \bfW_{ij} \bfz_j(t).
\end{aligned}
\end{equation*}
\end{itemize}
\tcblower
\end{mybox}
\medskip 

The Distributed Online Mirror Descent algorithm is an online variant of the distributed stochastic mirror descent in \cite{yuan-2018-AUTO}. It can also be viewed as a simplified version of the distributed online composite mirror descent in \cite{yuan2020distributed-tac}, where the objective consists of a time-varying loss function and a fixed regularization function. We recall the following basic result on convex functions. 

\begin{lemma}(\cite{Nesterov})\label{chap3-lem-1st-order}
Let $f$ be a convex function over $\calX \subseteq \mathbb{R}^d$. The point $\bfx$ minimizes $f$ over a convex set $\calX$ if and only if there exists a subgradient $\mathbf{g} \in \partial f(\bfx)$ such that for all $\bfy\in\calX$,
\begin{equation*}
\begin{aligned}
\mathbf{g}^{\ts} (\bfy - \bfx) \geq 0.
\end{aligned}
\end{equation*}
\end{lemma}

\begin{assumption}\label{chapter3-2-general-norm}
    There exists $G>0$ such that $\| \nabla \ell_{i,t}(\bfx) \|_\ast \leq G$,  for all $ i\in\calV$, $t\in[T]$ and $\bfx\in\calX$.
\end{assumption}

\subsection{Achievable regret}
The achievable regrets for Distributed Online Mirror Descent with diminishing or fixed step size are summarized in the following results. 

\begin{theorem}\label{chap3-thm-domd} (\textit{Diminishing Step Size}) 
Let   Assumptions \ref{chapter3-1} and \ref{chapter3-2-general-norm}  hold. Suppose the Bregman divergence $D_{\Phi}$ is convex in its second argument, and $D_{\Phi}(\bfx || \bfy) $ is bounded for any $\bfx,\bfy\in\calX$. There holds along the Distributed Online Mirror Descent algorithm for $$\eta_t = \sqrt{\frac{\max_{1\leq t\leq T} \sum_{i=1}^{n}   D_{\Phi}( \bfx^{\star} || \bfx_i(t) )}{2 c_{\texttt{domd}}(n,G,\sigma_2(\mathbf{W})) t}}$$ that
 \begin{equation*}
\begin{aligned}
&\Nreg(j,T) \\
&\leq   c_{\texttt{domd}}(\mathbf{x}_i(1)) + 2 \sqrt{2 c_{\texttt{domd}}(n,G,\sigma_2(\mathbf{W})) \max_{1\leq t\leq T} \sum_{i=1}^{n}   D_{\Phi}( \bfx^{\star} || \bfx_i(t) )} \sqrt{T}
\end{aligned}
\end{equation*}
where $c_{\texttt{domd}}(\mathbf{x}_i(1)) = 2 n G \sum_{i=1}^{n}\left\| \mathbf{x}_i(1) - {\bfx}_{\rm ave}(1) \right\| + \frac{2 n \sqrt{n} G}{1-\sigma_2(\mathbf{W})} \sum_{i=1}^{n} \| \bfx_i(1) \| $ and $c_{\texttt{domd}}(n,G,\sigma_2(\mathbf{W})) =  \frac{n G^2 }{2\alpha_\Phi} + \frac{2 n^2 \sqrt{n} G^2}{(1-\sigma_2(\mathbf{W})) \alpha_\Phi} $.
\end{theorem}

\begin{theorem}\label{chap3-thm-domd-2}(\textit{Fixed Step Size})
Let   Assumptions \ref{chapter3-1} and \ref{chapter3-2-general-norm}  hold. Suppose the Bregman divergence $D_{\Phi}$ is convex in its second argument. There holds along the Distributed Online Mirror Descent algorithm for
 $$\eta_t = \sqrt{\frac{\sum_{i=1}^{n}   D_{\Phi}( \bfx^{\star} || \bfx_i(1) )}{c_{\texttt{domd}}(n,G,\sigma_2(\mathbf{W}))} \frac{1}{T}}
 $$
 that
\begin{equation*}
\begin{aligned}
&\Nreg(j,T)  \leq   c_{\texttt{domd}}(\mathbf{x}_i(1)) + 2 \sqrt{c_{\texttt{domd}}(n,G,\sigma_2(\mathbf{W}))  \sum_{i=1}^{n}   D_{\Phi}( \bfx^{\star} || \bfx_i(1) )} \sqrt{T}.
\end{aligned}
\end{equation*}
\end{theorem}
In contrast to the Distributed Online Gradient Descent, the regret scaling is of the same order, but the Distributed Online Mirror Descent allows us to prove regret guarantees that depend on an arbitrary couple of dual norms $\|\cdot\|$ and $\| \cdot \|_{\ast}$. Specifically, the primal norm is used to measure the distance between the decisions of nodes and the optimal one, while the dual norm is used to measure the gradients of the loss functions.

\subsection{Proofs}
The proof consists of three parts. We first derive the disagreement among agents and then establish the basic convergence of the algorithm, and finally, we establish the convergence results by combining the derived results. 

Denote:
\begin{equation*}
\begin{aligned}
\bfr_i(t) = \bfz_i(t) - \bfx_i(t).
\end{aligned}
\end{equation*}
We derive the general evolutions for the average decision ${\bfx}_{\rm ave}(t)$ and node $i$'s decision, that is, for $t\geq 2$,
\begin{equation*}
\begin{aligned}
{\bfx}_{\rm ave}(t)
&=
{\bfx}_{\rm ave}(1) + \sum_{s=1}^{t-1}\frac{1}{n} \sum_{i=1}^{n} \bfr_i(s)    \\
\bfx_{i}(t)
&= \sum_{j=1}^{n} [\mathbf{W}^{t-1}]_{ij}  \bfx_{j}(1) + \sum_{s=1}^{t-1} \sum_{j=1}^{n}  [\mathbf{W}^{t-s}]_{ij}  \bfr_j(s).
\end{aligned}
\end{equation*}
It leads to 
\begin{equation}
\begin{aligned}
&\sum_{i=1}^{n}  \| \bfx_{i}(t) - {\bfx}_{\rm ave}(t) \|
\leq
\sum_{i=1}^{n} \sum_{j=1}^{n} \left| [\mathbf{W}^{t-1}]_{ij} - 1/n \right| \| \bfx_{j}(1) \|     \\
&\quad+ 
\sum_{s=1}^{t-1}  \sum_{i=1}^{n} \sum_{j=1}^{n} \left| [\mathbf{W}^{t-s}]_{ij} - 1/n \right| \| \bfr_{j}(s) \| \\
&\leq
\sqrt{n} \left( \sum_{i=1}^{n} \| \bfx_{i}(1)  \| \right) \sigma_2 (\mathbf{W})^{t-1}    +
\sqrt{n} \sum_{s=1}^{t-1} \left( \sum_{i=1}^{n} \| \bfr_{i}(s)  \| \right) \sigma_2 (\mathbf{W})^{t-s}
\label{chap3-domd-1} 
\end{aligned}
\end{equation}
where in the last inequality we used $\sum_{i=1}^{n} |  [\mathbf{W}^{t-s}]_{ij}  - 1/n  | \leq \sqrt{n} \sigma_2 (\mathbf{W})^{t-s}$, due to (\ref{c2-DPSA-b}). It remains to bound the term $\| \bfr_{i}(s)  \|$ for all $s\geq 1$. To this end, we apply the first-order optimality condition in Lemma \ref{chap3-lem-1st-order}  for the update of $\bfz_i(t)$ to get that
$
\nabla D_\Phi (\bfz_i(t) || \bfy_i(t))^{\ts} (\bfz_i(t)-\bfx_i(t)) \leq 0,
$
which is equivalent to
\begin{equation*}
\begin{aligned}
&(\nabla \Phi(\bfz_i(t)) - \nabla \Phi(\bfy_i(t)))^{\ts} (\bfz_i(t)-\bfx_i(t)) \\
&= (\nabla \Phi(\bfz_i(t)) - \nabla \Phi(\bfx_i(t)) + \eta_t \nabla \ell_{i,t}(\bfx_i(t))  )^{\ts} (\bfz_i(t)-\bfx_i(t)) \\
&\leq 0
\end{aligned}
\end{equation*}
where we have used $\nabla D_\Phi (\bfz_i(t) || \bfy_i(t)) = \nabla \Phi(\bfz_i(t)) - \nabla \Phi(\bfy_i(t))$ and the update rule $\nabla \Phi(\bfy_i(t)) = \nabla \Phi(\bfx_i(t)) - \eta_t \nabla \ell_{i,t}(\bfx_i(t))$. By reordering the terms and using the strong convexity of $\Phi$ it follows that
\begin{equation*}
\begin{aligned}
\eta_t \nabla \ell_{i,t}(\bfx_i(t))^{\ts} (\bfx_i(t)-\bfz_i(t))
&\geq
(\nabla \Phi(\bfz_i(t)) - \nabla \Phi(\bfx_i(t))  )^{\ts} (\bfz_i(t)-\bfx_i(t)) \\
&\geq
\alpha_{\Phi} \| \bfz_i(t)-\bfx_i(t) \|^2
\end{aligned}
\end{equation*}
which further implies
\begin{equation*}
\begin{aligned}
\| \bfz_i(t)-\bfx_i(t) \|^2
\leq \frac{\eta_t}{\alpha_{\Phi}} \| \bfz_i(t)-\bfx_i(t) \| \| \nabla \ell_{i,t}(\bfx_i(t)) \|_\ast
\end{aligned}
\end{equation*}
where we used the Cauchy-Schwartz inequality. Thus, it follows from Assumption \ref{chapter3-2-general-norm} that
\begin{equation}
\begin{aligned}
\|\bfr_i(t)\| 
&\leq
\frac{G}{\alpha_{\Phi}} \eta_t.
\label{chap3-domd-2}
\end{aligned}
\end{equation}
Combining (\ref{chap3-domd-1}) and (\ref{chap3-domd-2}), we get
\begin{equation}
\begin{aligned}
&\sum_{t=1}^{T} \sum_{i=1}^{n}  \| \bfx_{i}(t) - {\bfx}_{\rm ave}(t) \| \\
&\leq
\sum_{i=1}^{n}  \| \bfx_{i}(1) - {\bfx}_{\rm ave}(1) \| +
\sqrt{n} \left( \sum_{i=1}^{n} \| \bfx_{i}(1)  \| \right)  \sum_{t=2}^{T}  \sigma_2 (\mathbf{W})^{t-1}   \\
&\quad+
\sqrt{n}  \sum_{t=2}^{T}  \sum_{s=1}^{t-1} \left( \sum_{i=1}^{n} \| \bfr_{i}(s)  \| \right) \sigma_2 (\mathbf{W})^{t-s} \\
&\leq
\sum_{i=1}^{n}  \| \bfx_{i}(1) - {\bfx}_{\rm ave}(1) \| +
\frac{\sqrt{n} }{1-\sigma_2 (\mathbf{W})}   \sum_{i=1}^{n} \| \bfx_{i}(1)  \|  \\
&\quad+
\frac{n \sqrt{n} G}{ (1-\sigma_2 (\mathbf{W})) \alpha_\Phi}  \sum_{t=1}^{T-1} \eta_t.
\label{chap3-domd-3} 
\end{aligned}
\end{equation}
where the last inequality follows from $\sigma_2(\mathbf{W}) \in (0,1)$.

We now establish the basic convergence of the algorithm. By referring to the update $\nabla \Phi(\bfy_i(t)) = \nabla \Phi(\bfx_i(t)) - \eta_t \nabla \ell_{i,t}(\bfx_i(t)) $, we can expand $\sum_{i=1}^{n} \nabla \ell_{i,t}(\bfx_i(t))^{\ts} (\bfx_i(t) - \bfx^{\star})$ as
\begin{equation}
\begin{aligned}
&\sum_{i=1}^{n} \nabla \ell_{i,t}(\bfx_i(t))^{\ts} (\bfx_i(t) - \bfx^{\star}) \\
&=
\frac{1}{\eta_t} \sum_{i=1}^{n} ( \nabla \Phi(\bfy_i(t)) - \nabla \Phi(\bfx_i(t)) )^{\ts}  (\bfx^{\star} - \bfx_i(t) ) \\
&=
\frac{1}{\eta_t} \sum_{i=1}^{n} \left(    D_{\Phi}( \bfx^{\star} || \bfx_i(t) )   +   D_{\Phi}( \bfx_i(t) || \bfy_i(t) ) -  D_{\Phi}( \bfx^{\star} || \bfy_i(t) )  \right) \\
&\leq
\frac{1}{\eta_t} \sum_{i=1}^{n} \left(    D_{\Phi}( \bfx^{\star} || \bfx_i(t) )   +   D_{\Phi}( \bfx_i(t) || \bfy_i(t) ) -  D_{\Phi}( \bfx^{\star} || \bfz_i(t) )  \right)
\label{chap3-domd-3a}
\end{aligned}
\end{equation}
where the last equation follows from the three-point identity and the last inequality from the Pythagorean Theorem in Lemma \ref{chap3-lem-bregman}. We proceed to bound $\sum_{i=1}^{n} D_{\Phi}( \bfx^{\star} || \bfz_i(t) )$,
\begin{equation}
\begin{aligned}
\sum_{j=1}^{n} D_{\Phi}( \bfx^{\star} || \bfz_j(t) ) 
&=
\sum_{j=1}^{n} \left(\sum_{i=1}^{n} \mathbf{W}_{ij}\right) D_{\Phi}( \bfx^{\star} || \bfz_j(t) ) \\
&= 
\sum_{i=1}^{n} \sum_{j=1}^{n} \mathbf{W}_{ij}  D_{\Phi}( \bfx^{\star} || \bfz_j(t) ) \\
&\geq
\sum_{i=1}^{n}  D_{\Phi}\left( \bfx^{\star} \Bigg|\Bigg| \sum_{j=1}^{n} \mathbf{W}_{ij}  \bfz_j(t) \right) \\
&=
\sum_{i=1}^{n}  D_{\Phi}\left( \bfx^{\star} ||  \bfx_i(t+1) \right)
\label{chap3-domd-4}
\end{aligned}
\end{equation}
where the first equality follows from the double stochasticity of $\mathbf{W}$, the first inequality follows from the assumption that $D_{\Phi}$ is convex in its second argument, and the last equality follows just from the last algorithm update. By definition of Bregman divergence and the generalized Cauchy-Schwartz inequality,
\begin{equation*}
\begin{aligned}
&D_{\Phi}( \bfx_i(t) || \bfy_i(t) ) + D_{\Phi}( \bfy_i(t) || \bfx_i(t) ) \\
&=
( \nabla\Phi(\bfx_i(t)) - \nabla\Phi(\bfy_i(t)) )^{\ts} (\bfx_i(t) - \bfy_i(t)) \\
&=
\eta_t \nabla\ell_{i,t}(\bfx_{i}(t))^{\ts} (\bfx_i(t) - \bfy_i(t)) \\
&=
\eta_t \left( \sqrt{\frac{\eta_t}{\alpha_\Phi}} \nabla\ell_{i,t}(\bfx_{i}(t)) \right)^{\ts} \left( \sqrt{\frac{\alpha_\Phi}{\eta_t}}   (\bfx_i(t) - \bfy_i(t)) \right)  \\
&\leq
\frac{G^2}{2\alpha_\Phi}   \eta_t^2 + \frac{\alpha_\Phi}{2} \| \bfx_i(t) - \bfy_i(t) \|^2
\end{aligned}
\end{equation*}
where the last inequality follows from the Fenchel-Young inequality and $\| \nabla\ell_{i,t}(\bfx_{i}(t)) \|_\ast \leq G$. Thus, we have
\begin{equation}
\begin{aligned}
&D_{\Phi}( \bfx_i(t) || \bfy_i(t) ) \\
&\leq
\frac{G^2 }{2\alpha_\Phi}  \eta_t^2 + \frac{\alpha_\Phi}{2} \| \bfx_i(t) - \bfy_i(t) \|^2 - D_{\Phi}( \bfy_i(t) || \bfx_i(t) ) \\
&\leq
\frac{G^2}{2\alpha_\Phi}  \eta_t^2
\label{chap3-domd-5}
\end{aligned}
\end{equation}
where the last inequality follows from the strong convexity of $D_{\Phi}$ with respect to norm $\| \cdot \|$. Substituting (\ref{chap3-domd-4}) and (\ref{chap3-domd-5}) into (\ref{chap3-domd-3a}) and then summing both sides over $t=1,\ldots,T$, we get
\begin{equation}
\begin{aligned}
&\sum_{t=1}^{T} \sum_{i=1}^{n} \nabla \ell_{i,t}(\bfx_i(t))^{\ts} (\bfx_i(t) - \bfx^{\star}) \\
&\leq
\sum_{t=1}^{T} \frac{1}{\eta_t} \left(  \Delta^{D}_t (\bfx^{\star})  -  \Delta^{D}_{t+1} (\bfx^{\star})  \right) + \frac{n G^2 }{2\alpha_\Phi} \sum_{t=1}^{T} \eta_t
\label{chap3-domd-6}
\end{aligned}
\end{equation}
where we denote: $ \Delta^{D}_t (\bfx^{\star}) = \sum_{i=1}^{n}   D_{\Phi}( \bfx^{\star} || \bfx_i(t) )$ for $t\in [T]$. The left-hand side on (\ref{chap3-domd-6}) can be related to the network regret, by using the convexity of the loss function,
\begin{equation}
\begin{aligned}
&\sum_{t=1}^{T} \sum_{i=1}^{n} \nabla \ell_{i,t}(\bfx_i(t))^{\ts} (\bfx_i(t) - \bfx^{\star}) \\
&\geq
\sum_{t=1}^{T} \sum_{i=1}^{n} \ell_{i,t}(\bfx_i(t)) - \sum_{t=1}^{T} \sum_{i=1}^{n} \ell_{i,t}(\bfx^{\star}) \\
&\geq
\Nreg(j,T)  - G \sum_{t=1}^{T} \sum_{i=1}^{n}  \| \bfx_i(t) - \bfx_j(t) \|.
\label{chap3-domd-7}
\end{aligned}
\end{equation}
Combining the disagreement estimate in (\ref{chap3-domd-3}), the basic convergence result in (\ref{chap3-domd-6}), and (\ref{chap3-domd-7}), we get
\begin{equation}
\begin{aligned}
\Nreg(j,T) 
&\leq
c_{\texttt{domd}}(\mathbf{x}_i(1)) + \left( \frac{n G^2 }{2\alpha_\Phi} + \frac{2 n^2 \sqrt{n} G^2}{(1-\sigma_2(\mathbf{W})) \alpha_\Phi} \right) \sum_{t=1}^{T} \eta_t   \\
&\quad+
\sum_{t=1}^{T} \frac{1}{\eta_t} \left(  \Delta^{D}_t (\bfx^{\star})  -  \Delta^{D}_{t+1} (\bfx^{\star})  \right).
\label{chap3-domd-8}
\end{aligned}
\end{equation}

\medskip

 \noindent {\em Proof of Theorem \ref{chap3-thm-domd}.} In the case of diminishing step size, we proceed to bound the last term on the right-hand side of (\ref{chap3-domd-8}) as
\begin{equation*}
\begin{aligned}
&\sum_{t=1}^{T} \frac{1}{\eta_t} \left(  \Delta^{D}_t (\bfx^{\star})  -  \Delta^{D}_{t+1} (\bfx^{\star})  \right) \\
&\leq
\frac{1}{\eta_1} \Delta^{D}_1 (\bfx^{\star}) - \frac{1}{\eta_T} \Delta^{D}_{T+1} (\bfx^{\star})  + \sum_{t=1}^{T-1} \left( \frac{1}{\eta_{t+1}} -  \frac{1}{\eta_{t}}  \right)  \Delta^{D}_{t+1} (\bfx^{\star}) \\
&\leq
\frac{1}{\eta_T} \max_{1\leq t\leq T} \Delta^{D}_{t} (\bfx^{\star})
\end{aligned}
\end{equation*}
this together with the choice of step size gives the desired regret bound.

\medskip

 \noindent {\em Proof of Theorem \ref{chap3-thm-domd-2}.} In the case of fixed step size, the last term on the right-hand side of (\ref{chap3-domd-8}) can be bounded as follows:
$
\sum_{t=1}^{T} \frac{1}{\eta_t} (  \Delta^{D}_t (\bfx^{\star})  -  \Delta^{D}_{t+1} (\bfx^{\star})  ) \leq \frac{1}{\eta_t} \Delta^{D}_1 (\bfx^{\star}).
$
This together with the choice of step size yields the desired regret bound.

\section{Distributed Online Dual Averaging}

Another important multi-agent online optimization algorithm is the Distributed Online Dual Averaging presented below, which relies on the following projection operator 
\begin{equation}
\begin{aligned}
\proj_{\calX}^{\psi}(\bfz,\eta) 
=
\arg\min_{\bfx\in\calX} \left\{ \bfz^{\ts}\bfx  + \frac{1}{\eta} \psi(\bfx)  \right\}.
\label{chap3-proximal}
\end{aligned}
\end{equation}

\medskip
\begin{mybox}{Distributed Online Dual Averaging (\cite{duchi-2011-tac,hosseini-2013-cdc})}

{\bf Initialize}
a proximal function $\psi(\bfx) : \mathbb{R}^d \rightarrow \reals$, $\bfz_{i}(1) = \mathbf{0}\in\reals^d$, $\bfx_{i}(1) = \arg\min_{\bfx\in\calX} \psi(\bfx)$, $i\in\calV$, $\eta_0,\eta_1,\ldots,\eta_T>0$.

\medskip

For $t=1,\dots,T$ and $i\in\mathcal{V}$, DO
\begin{itemize}
\item  Select $\bfx_i(t)$;
\item Receive  $\ell_{i,t}$ and suffer loss $\ell_{i,t} (\bfx_i(t))$;
\item Compute $\nabla \ell_{i,t}(\bfx_i(t))$ and update:
\begin{equation*}
\begin{aligned}[b]
\bfz_i(t+1)
&=
\sum_{j=1}^{n} \bfW_{ij} \bfz_j(t) + \nabla \ell_{i,t}(\bfx_i(t)) \\
\bfx_i(t+1)
&=
\proj_{\calX}^{\psi}(\bfz_i(t+1),\eta_t).
\end{aligned}
\end{equation*}
\end{itemize}
\tcblower
\end{mybox}
\medskip

The intuition behind the distributed online dual averaging algorithm is to choose the next decision to minimize the averaged first-order approximation to the loss function, and the proximal function $\psi(\bfx)$ and the step size $\eta_t$ are adopted to enforce that the decision sequence converges to the optimal value in a stable way. As opposed to distributed online mirror descent, the distributed online dual averaging algorithm utilizes a global proximal function $\psi(\bfx)$ instead of the local divergence $D_\Phi(\bfx || \bfy_i(t))$.

\begin{assumption}\label{chapter3-4}
    The proximal function $\psi$ is $\alpha$-strongly convex over $\mathbb{R}^d$ with respect to some norm $\| \cdot \|$, $\psi > 0$ over $\calX$, and $\psi(0) = 0$.
\end{assumption}

We provide two standard examples of the proximal and norm pairs in the following.
\begin{itemize}
\item[$\bullet$]
The quadratic function: $\psi(\bfx) = \frac{1}{2} \| \bfx \|_2^2$. Clearly, $\psi(0) = 0$ and $\psi(\bfx)$ is strongly convex with constant $\alpha =1$.
\item[$\bullet$]
The entropic function: $\psi(\bfx) = \sum_{i=1}^{d} [\bfx]_i \log [\bfx]_i - [\bfx]_i$, which is strongly convex with respect to the $\ell_1$ norm over the probability simplex $\Delta_d = \{ \bfx\in\reals^d \mid [\bfx]_i \geq 0, \| \bfx \|_1 = 1 \}$.
\end{itemize}

\begin{theorem}\label{chap3-thm-doda}
    Let Assumptions \ref{chapter3-1}, \ref{chapter3-2-general-norm} and  \ref{chapter3-4} hold. Suppose that $\psi(\bfx) \leq R_\psi^2$ for all $\bfx$. There holds along the Distributed Online Dual Averaging algorithm for
    \[
    \eta_t = \frac{R_\psi}{G} \sqrt{\frac{1-\sigma_2(\mathbf{W})}{ \left( 13(1-\sigma_2(\mathbf{W})) + 6\sqrt{n} \right) t} }
    \]
    that
    \[
    \Nreg(j,T) \leq 2 n G R_\psi \sqrt{13 + \frac{6\sqrt{n}}{1-\sigma_2(\mathbf{W})} } \sqrt{T}.
    \]
\end{theorem}
\begin{proof}
First, we provide the following result that is crucial to the convergence analysis\footnote{Its proof is standard and can be found in \cite{nesterov2009primal} or \cite{duchi-2011-tac}.}. Let $\{ \bfg(t) \}_{t=1}^{\infty}$ be an arbitrary sequence of vectors in $\reals^d$, and consider the sequence  $\{ \bfx(t) \}_{t=1}^{\infty}$ given by
\begin{equation}
\begin{aligned}
\bfx(t+1)
&=
\mathop{\arg\min}_{\bfx\in\calX} \left\{  \sum_{s=1}^{t} \bfg(s)^{\ts}\bfx  + \frac{1}{\eta_t} \psi(\bfx) \right\} \\
&= 
\proj_{\calX}^{\psi}\left(\sum_{s=1}^{t} \bfg(s),\eta_t\right). 
\label{chap3-doda-1}
\end{aligned}
\end{equation}
Then, for any non-increasing sequence $\{ \eta_t \}_{t=0}^{\infty}$ of positive step sizes and any $\widehat{\bfx}\in\calX$,
\begin{equation}
\begin{aligned}
\sum_{t=1}^{T} \bfg(t)^{\ts} (\bfx(t) - \widehat{\bfx})
&\leq
\frac{1}{2}  \sum_{t=1}^{T} \eta_{t-1} \| \bfg(t) \|_{\ast}^2 + \frac{1}{\eta_T} \psi(\widehat{\bfx}).
\label{chap3-doda-2}
\end{aligned}
\end{equation}
To facilitate the analysis, we denote the following two auxiliary sequences:
\begin{equation}
\begin{aligned}
\bfz_{\rm ave}(t)
&=
\frac{1}{n} \sum_{i=1}^{n} \bfz_i(t) \\
\bfy(t)
&=
\proj_{\calX}^{\psi}\left(\bfz_{\rm ave}(t),\eta_{t-1}\right).
\label{chap3-doda-3}
\end{aligned}
\end{equation}
The proof is based on analyzing the sequence $\{ \bfy_t \}_{t=1}^{\infty}$,
\begin{equation}
\begin{aligned}
&\sum_{t=1}^{T} \sum_{i=1}^{n} \left[ \ell_{i,t}(\bfy(t)) - \ell_{i,t}(\bfx^\star)\right] \\
&\leq 
\sum_{t=1}^{T} \sum_{i=1}^{n} \left[ \ell_{i,t}(\bfx_i(t)) - \ell_{i,t}(\bfx^\star) + \ell_{i,t}(\bfy(t)) - \ell_{i,t}(\bfx_i(t))\right] \\
&\leq
\sum_{t=1}^{T} \sum_{i=1}^{n} \left[ \ell_{i,t}(\bfx_i(t)) - \ell_{i,t}(\bfx^\star) + G \| \bfy(t) - \bfx_i(t) \| \right] \\
&\leq
\sum_{t=1}^{T} \sum_{i=1}^{n} \left[ \nabla \ell_{i,t}(\bfx_i(t))^{\ts} (\bfx_i(t)-\bfx^\star) + G \| \bfy(t) - \bfx_i(t) \| \right]
\label{chap3-doda-4}
\end{aligned}
\end{equation}
where the second inequality follows from Assumption \ref{chapter3-2-general-norm}. The first term on the right-hand side of (\ref{chap3-doda-4}) can be written as
\begin{equation}
\begin{aligned}
&\sum_{t=1}^{T} \sum_{i=1}^{n} \nabla \ell_{i,t}(\bfx_i(t))^{\ts} (\bfx_i(t)-\bfx^\star) \\ 
&=
\sum_{t=1}^{T} \sum_{i=1}^{n} \nabla \ell_{i,t}(\bfx_i(t))^{\ts} (\bfy(t)-\bfx^\star) \\
&\quad+ 
\sum_{t=1}^{T} \sum_{i=1}^{n} \nabla \ell_{i,t}(\bfx_i(t))^{\ts} (\bfx_i(t)-\bfy(t)). 
\label{chap3-doda-5}
\end{aligned}
\end{equation}
On the other hand, $\bfz_{\rm ave}(t)$ evolves in the following way:
\begin{equation*}
\begin{aligned}
\bfz_{\rm ave}(t)
=
\frac{1}{n} \sum_{i=1}^{n} \bfz_i(t) 
&= 
\frac{1}{n} \sum_{i=1}^{n}  \left(  \bfW_{ij} \bfz_j(t-1) + \nabla \ell_{i,t-1}(\bfx_i(t-1))  \right) \\
&=
\bfz_{\rm ave}(t-1) + \frac{1}{n} \sum_{i=1}^{n} \nabla \ell_{i,t-1}(\bfx_i(t-1))  \\
&=
\bfz_{\rm ave}(1) + \frac{1}{n} \sum_{s=1}^{t-1} \sum_{i=1}^{n} \nabla \ell_{i,s}(\bfx_i(s)) 
\end{aligned}
\end{equation*}
where the second line follows from the double stochasticity of $\mathbf{W}$. Thus, we have
\begin{equation*}
\begin{aligned}
\bfy(t)
&=
\proj_{\calX}^{\psi}\left(\bfz_{\rm ave}(t),\eta_{t-1}\right) 
=
\proj_{\calX}^{\psi}\left(\frac{1}{n} \sum_{s=1}^{t-1} \sum_{i=1}^{n} \nabla \ell_{i,s}(\bfx_i(s)),\eta_{t-1}\right)
\end{aligned}
\end{equation*}
where we used $\bfz_{i}(1) = \mathbf{0}$ for all $i\in\calV$. This, combined with the statement in (\ref{chap3-doda-1}) and (\ref{chap3-doda-2}), gives (set $\bfg(s) = \frac{1}{n} \sum_{i=1}^{n} \nabla \ell_{i,s}(\bfx_i(s))$ and $\widehat{\bfx} = \bfx^{\star}$)
\begin{equation}
\begin{aligned}
&\frac{1}{n}\sum_{t=1}^{T} \sum_{i=1}^{n} \nabla \ell_{i,t}(\bfx_i(t))^{\ts} (\bfy(t)-\bfx^\star) \\
&\leq
\frac{1}{2}  \sum_{t=1}^{T} \eta_{t-1} \left\|\frac{1}{n} \sum_{i=1}^{n} \nabla \ell_{i,t}(\bfx_i(t)) \right\|_{\ast}^2 + \frac{1}{\eta_T} \psi(\bfx^{\star}) \\
&\leq
\frac{G^2}{2}  \sum_{t=1}^{T} \eta_{t-1}  + \frac{1}{\eta_T} \psi(\bfx^{\star}).
\label{chap3-doda-6}
\end{aligned}
\end{equation}
Putting all the results in (\ref{chap3-doda-4}), (\ref{chap3-doda-5}), and (\ref{chap3-doda-6}) all together, we get
\begin{equation}
\begin{aligned}
&\sum_{t=1}^{T} \sum_{i=1}^{n} \left[ \ell_{i,t}(\bfy(t)) - \ell_{i,t}(\bfx^\star)\right] \\
&\leq 
\frac{n G^2}{2}  \sum_{t=1}^{T} \eta_{t-1}  + \frac{n}{\eta_T} \psi(\bfx^{\star})  + 2 G \sum_{t=1}^{T} \sum_{i=1}^{n}  \| \bfy(t) - \bfx_i(t) \|  \\
&\leq
\frac{n G^2}{2}  \sum_{t=1}^{T} \eta_{t-1}  + \frac{n}{\eta_T} \psi(\bfx^{\star})  + 2 G \sum_{t=1}^{T} \sum_{i=1}^{n} \eta_t \| \bfz_{\rm ave}(t) - \bfz_i(t) \|_{\ast}
\label{chap3-doda-7}
\end{aligned}
\end{equation}
where the last inequality follows from the $\eta$-Lipschitz continuity of $\proj_{\calX}^{\psi}(\cdot,\eta)$\footnote{For an arbitrary pair $\bfx,\bfy\in\reals^d$, we have $\| \proj_{\calX}^{\psi}(\bfx,\eta) - \proj_{\calX}^{\psi}(\bfy,\eta) \| \leq \eta \| \bfx - \bfy \|_{\ast}$ (see Lemma 2 in \cite{duchi-2011-tac}).}. Now we relate the left-hand side to regret,
\begin{equation*}
\begin{aligned}
&\sum_{t=1}^{T} \sum_{i=1}^{n} \left[ \ell_{i,t}(\bfx_j(t)) - \ell_{i,t}(\bfx^\star)\right] \\
&\leq 
\sum_{t=1}^{T} \sum_{i=1}^{n} \left[ \ell_{i,t}(\bfy(t)) - \ell_{i,t}(\bfx^\star) + \ell_{i,t}(\bfx_j(t)) - \ell_{i,t}(\bfy(t)) \right] \\
&\leq
\sum_{t=1}^{T} \sum_{i=1}^{n} \left[ \ell_{i,t}(\bfy(t)) - \ell_{i,t}(\bfx^\star) + G \| \bfx_j(t) - \bfy(t) \| \right] \\
&\leq
\sum_{t=1}^{T} \sum_{i=1}^{n} \left[ \ell_{i,t}(\bfy(t)) - \ell_{i,t}(\bfx^\star) \right] + n G \sum_{t=1}^{T} \eta_t \| \bfz_{\rm ave}(t) - \bfz_j(t) \|_{\ast}
\end{aligned}
\end{equation*}
where the last inequality follows from the same reasoning as that of (\ref{chap3-doda-7}). This, together with (\ref{chap3-doda-7}), yields
\begin{equation}
\begin{aligned}
&\Nreg(j,T) \leq
\frac{n G^2}{2}  \sum_{t=1}^{T} \eta_{t-1}  + \frac{n}{\eta_T} \psi(\bfx^{\star}) \\
&\quad+
G  \sum_{t=1}^{T}  \eta_t \left(   2 \sum_{i=1}^{n} \| \bfz_{\rm ave}(t) - \bfz_i(t) \|_{\ast}  + n  \| \bfz_{\rm ave}(t) - \bfz_j(t) \|_{\ast} \right).
\label{chap3-doda-8}
\end{aligned}
\end{equation}
Now we are left to upper bound the last term on the right-hand side of (\ref{chap3-doda-8}), \ie, the network error term. To this end, we write the general evolution of $\bfz_i(t)$ as follows:
\begin{equation}
\begin{aligned}
\bfz_{i}(t)
&=
\sum_{j=1}^{n} [\mathbf{W}^s]_{ij} \bfz_{j}(t-s) + \sum_{k=t-s}^{t-2}  \sum_{j=1}^{n} [\mathbf{W}^{t-k-1}]_{ij} \nabla \ell_{j,k} (\bfx_j(k)) \\
&\quad
+ \nabla \ell_{i,t-1} (\bfx_i(t-1))
\label{chap3-doda-9}
\end{aligned}
\end{equation}
and similarly for $\bfz_{\rm ave}(t)$ we have
\begin{equation}
\begin{aligned}
\bfz_{\rm ave}(t)
&= 
\bfz_{\rm ave}(t-s) + \frac{1}{n} \sum_{k=t-s}^{t-1} \sum_{i=1}^{n} \nabla \ell_{i,k}(\bfx_i(k)).
\label{chap3-doda-10}
\end{aligned}
\end{equation}
By setting $s=t$ in (\ref{chap3-doda-9}) and (\ref{chap3-doda-10}) and assuming $\bfz_i(0) = \mathbf{0}$ it follows that
\begin{equation*}
\begin{aligned}
\bfz_{i}(t) - \bfz_{\rm ave}(t)
&=
\sum_{k=0}^{t-2} \left( \sum_{j=1}^{n} \left( [\mathbf{W}^{t-k-1}]_{ij} - 1/n  \right) \nabla \ell_{j,k} (\bfx_j(k))  \right) \\
&\quad+
\nabla \ell_{i,t-1} (\bfx_i(t-1)) - \frac{1}{n} \sum_{i=1}^{n} \nabla \ell_{i,t-1}(\bfx_i(t-1))
\end{aligned}
\end{equation*}
which further implies
\begin{equation*}
\begin{aligned}
\| \bfz_{i}(t) - \bfz_{\rm ave}(t) \|_{\ast}
&\leq
G \sum_{k=0}^{t-2} \left\| [\mathbf{W}^{t-k-1}]_{ij} - 1/n  \right\|_1 + 2 G  \\
&\leq
\sqrt{n} G \sum_{k=1}^{t-1} \sigma_2(\mathbf{W})^k + 2 G \\
&\leq
\frac{\sqrt{n} G} { 1 - \sigma_2(\mathbf{W}) }  + 2 G
\end{aligned}
\end{equation*}
where the second inequality follows from the same reasoning as that of (\ref{c2-DPSA-b}). By choice of $\eta_t$ and together with (\ref{chap3-doda-8}), we obtain the theorem statement.
\end{proof}

\section{Bibliographic Remarks}
In this chapter, the results of Distributed Online Gradient Descent are collected from \cite{yan-2012-TKDE}; the Distributed Online Mirror Descent algorithm extends the algorithm in \cite{yuan-2018-AUTO} to online setting, and the convergence results are based on \cite{yuan-2018-AUTO} and \cite{yuan2020distributed-tac}; the Distributed Online Dual Averaging algorithm is due to \cite{duchi-2011-tac} and \cite{hosseini-2013-cdc}. \cite{duchi-2011-tac} presented a thorough analysis of the distributed dual averaging method in an offline setting and first shed light on the dependence of the error bounds on the underlying topology, while \cite{hosseini-2013-cdc} extended it to distributed multi-agent setting. \cite{tsianos2012push} designed a distributed push-sum dual averaging algorithm that removes the need for doubly stochastic weight matrices. To replace the expensive projection operation with a simpler linear optimization, \cite{zhang2017projection}  proposed a distributed online conditional gradient method that is based on dual averaging and established a regret  $\mathcal{O}(T^{\frac{3}{4}})$ for convex losses. \cite{han2021privacy} developed a privacy-preserving distributed dual-averaging algorithm that involves the use of a correlated perturbation mechanism to preserve the privacy of the normal agents. \cite{shahrampour2017distributed} considered distributed online optimization in dynamic environments using mirror descent. \cite{lu2023online} considered the problem of distributed online optimization with nonconvex loss functions and proposed a class of distributed mirror descent algorithms. For recent advances in distributed online optimization using first-order algorithms see \cite{li2023survey}.

\chapter{Bandit Feedback}
This chapter presents variations of the three gradient-based multi-agent online optimization algorithms reported in Chapter 3 under bandit feedback. We recall below the general paradigm of bandit online convex optimization (see, \eg, \cite{hazan-2016-NOW-BOOK}) adapted to the distributed setting.   
 
\begin{mybox}{Distributed Online Bandit  Optimization}

{\bf Initialize} convex set $\calX\subseteq\reals^d$, distributed first-order online optimization algorithm $\mathcal{A}_{\calX}^{\prime}$, and shrinkage coefficient $\pi$. Set $\bfx_i(1) = \mathcal{A}^{\prime}_{\calX}(\varnothing)$, $i\in\calV$.

\medskip

For $t=1,\dots,T$, the agents in $\mathcal{V}$ DO
\begin{itemize}
\item Generate $\bfy_i(t)$ according to distribution $\mathcal{D}_t$ with $\expect[\bfy_i(t)] = \bfx_i(t)$;
\item Play $\bfy_i(t)$;
\item Receive $\ell_{i,t} (\bfy_i(t))$ and suffer loss $\ell_{i,t} (\bfy_i(t))$;
\item Construct $\mathbf{g}_i(t)$ with $\expect[\mathbf{g}_i(t)] = \nabla \ell_{i,t}(\bfx_i(t))$ and update:
$$
\bfx_{i}(t+1) =  \mathcal{A}^{\prime}_{(1-\pi)\calX}(\{\mathbf{g}_i(1),\ldots,\mathbf{g}_i(t)\}).
$$
\end{itemize}
\tcblower
\end{mybox}
\medskip

With bandit feedback, agents only observe the value of the loss functions at or around the decisions after they are made.  The key idea is to utilize the observed function values to establish unbiased gradient estimators, which replace the true gradients in the gradient-based algorithms. The achievable regret may still be sublinear after absorbing the error between the true and estimated gradients in the algorithm. Any of the three (one-point, two-point, or $k$-point) gradient estimators presented in Chapter 2.4 would work (achieving perhaps different regret bounds), and we adopt the two-point gradient estimator in the current chapter.

\section{Distributed Online Bandit Gradient Descent}
We first present the following Distribute Online Bandit Gradient Descent algorithm. 
\begin{mybox}{Distributed Online Bandit Gradient Descent}

{\bf Initialize} convex set $\calX\subseteq\reals^d$, $\bfx_1 \in \calX$, $\eta_1,\ldots,\eta_T > 0$, $\varepsilon_1,\ldots,\varepsilon_T>0$, $\pi_1,\ldots,\pi_T > 0$.

\medskip

For $t=1,\dots,T$ and $i\in\calV$, DO
\begin{itemize}
\item Select $\bfx_i(t) \pm \varepsilon_t \bfu_i(t)$ with $\bfu_i(t)$ being randomly and uniformly generated from the unit sphere ($\| \bfu_i(t) \|_2 = 1$);
\item Observe the losses $\ell_{i,t} (\bfx_i(t) \pm \varepsilon_t \bfu_i(t))$;
\item Construct the following \textit{two-point} gradient estimator:
\begin{equation*}
\begin{aligned}
&\widehat{\nabla} \ell_{i,t} (\bfx_i(t)) \\
&= 
\frac{d}{2 \varepsilon_t} \left( \ell_{i,t} (\bfx_i(t) + \varepsilon_t \bfu_i(t)) - \ell_{i,t} (\bfx_i(t) - \varepsilon_t \bfu_i(t)) \right) \bfu_i(t)
\end{aligned}
\end{equation*}
and update:
\begin{equation*}
\begin{aligned}
\bfx_{i}(t+1) &= \proj_{(1-\pi_t)\calX} \left[\sum_{j=1}^{n} \mathbf{W}_{ij} \bfx_j(t) - \eta_t \widehat{\nabla} \ell_{i,t} (\bfx_i(t))\right].
\end{aligned}
\end{equation*}
\end{itemize}
\tcblower
\end{mybox}
\medskip


Compared to the Distributed Online Gradeint Descent algorithm, the bandit variant has the gradient replaced by a two-point gradient estimator, which requires observing the loss function twice. The Bregman projection is onto a shrunk decision set $(1-\pi_t) \calX$, which is introduced to guarantee that the query points $\bfx_i(t) \pm \varepsilon_t \bfu_i(t)$ are inside the decision set $\calX$. As pointed out in \cite{flaxman-2004-one-point}  that under Assumption \ref{chap4-amp-decision-set}, it holds that $\ell_{i,t} (\bfx_i(t) \pm \varepsilon_t \bfu_i(t)) \in \calX$ for any $\varepsilon_t \in [0,\pi_t r]$.

The following lemma establishes the properties of the two-point gradient estimator, and the connection between the original loss functions and their smoothed variants, defined as
\begin{equation}
\begin{aligned}
\widetilde{\ell}_{i,t}(\bfx;\varepsilon) = \expect_{\bfv} \left[  \ell_{i,t}(\bfx + \varepsilon \bfv) \right]
\label{chap4-smoothed-loss}
\end{aligned}
\end{equation}
where $\bfv \in \reals^d$ is a vector uniformly distributed over the unit sphere.

\begin{lemma}\label{chap4-lem-two-point}
For any $i\in\calV$, the following statements hold. 
\begin{itemize}
\item[(i)]
$\widetilde{\ell}_{i,t}$ is $G$-Lipschitz continuous over $\calX$;
\item[(ii)]
$\left| \widetilde{\ell}_{i,t} (\bfx;\varepsilon) - \ell_{i,t} (\bfx)   \right| \leq  G \varepsilon, \forall \bfx\in\calX$;
\item[(iii)]
$\expect \left[  \widehat{\grad} \ell_{i,t} (\bfx_{i}(t))  \right]  =  \grad \widetilde{\ell}_{i,t} (\bfx_{i}(t);\varepsilon_t)$;
\item[(iv)]
For $\ell_2$ norm, $\| \nabla \ell_{i,t}(\bfx) \|_2 \leq G$ implies that $\big\| \widehat{\nabla} \ell_{i,t}(\bfx_{i}(t)) \big\|_2 \leq d G$; for general norm $\| \cdot \|$, $\| \nabla \ell_{i,t}(\bfx) \| \leq G$ implies the following,
$$
\big\|   \widehat{\grad} \ell_{i,t} (\bfx_{i}(t)) \big\|_\ast \leq \sigma d G
$$
with $\sigma = \rho \rho_\ast$, where $\rho$ and $\rho_\ast$ are positive constants that satisfy $\| \bfx \|  \leq \rho \| \bfx \|_2$ and $\| \bfx \|_\ast  \leq \rho_\ast \| \bfx \|_2$ for any $\bfx \in \reals^d$, respectively.
\end{itemize}
\end{lemma}
\begin{proof}
Properties (i)--(iii) can be directly derived from \cite{agarwal-2010-COLT}. We proceed to prove (iv). For $\ell_2$ norm, we have
\begin{equation*}
\begin{aligned}
\|   \widehat{\grad} \ell_{i,t} (\bfx_{i}(t))  \|_2
&=
\left\| \frac{d}{2 \varepsilon_t} \left( \ell_{i,t} (\bfx_i(t) + \varepsilon_t \bfu_i(t)) \!-\! \ell_{i,t} (\bfx_i(t) - \varepsilon_t \bfu_i(t)) \right) \bfu_i(t) \right\|_2 \\
&\leq
\frac{d}{2 \varepsilon_t} \left| \ell_{i,t} (\bfx_i(t) + \varepsilon_t \bfu_i(t)) \!-\! \ell_{i,t} (\bfx_i(t) - \varepsilon_t \bfu_i(t))  \right|  \left\|  \bfu_i(t) \right\|_2 \\
&\leq
\frac{d}{2 \varepsilon_t}  2  G \varepsilon_t \left\|  \bfu_i(t) \right\|_2 \left\|  \bfu_i(t) \right\|_2 \\
&=
d G 
\end{aligned}
\end{equation*}
because $\|  \bfu_i(t) \|_2 = 1$. For general norm $\| \cdot \|$,
\begin{equation*}
\begin{aligned}
\|   \widehat{\grad} \ell_{i,t} (\bfx_{i}(t))  \|_\ast
&=
\left\| \frac{d}{2 \varepsilon_t} \left( \ell_{i,t} (\bfx_i(t) + \varepsilon_t \bfu_i(t)) \!-\! \ell_{i,t} (\bfx_i(t) - \varepsilon_t \bfu_i(t)) \right) \bfu_i(t) \right\|_\ast \\
&\leq
\frac{d}{2 \varepsilon_t} \left| \ell_{i,t} (\bfx_i(t) + \varepsilon_t \bfu_i(t)) \!-\! \ell_{i,t} (\bfx_i(t) - \varepsilon_t \bfu_i(t))  \right|  \left\|  \bfu_i(t) \right\|_\ast \\
&\leq
\frac{d}{2 \varepsilon_t}  2  G \varepsilon_t \left\|  \bfu_i(t) \right\| \left\|  \bfu_i(t) \right\|_\ast \\
&\leq
\sigma d G 
\end{aligned}
\end{equation*}
where the second inequality follows from the $G$-Lipschitz continuity of $\ell_{i,t}$ and the last inequality from $\|  \bfu_i(t) \|_2 = 1$.
\end{proof}

\subsection{Achievable regret}
To establish rigorous regret for the Distributed Online Bandit Gradient Descent algorithm, the following assumption is required (\cite{agarwal-2010-COLT,hazan-2016-NOW-BOOK}). 
\begin{assumption}\label{chap4-amp-decision-set}
The decision set $\calX$ satisfies $\mathbb{B}_r \subseteq \calX  \subseteq\mathbb{R}_R$ with $1<r<R<\infty$.
\end{assumption}

Define
\begin{align*}
&c_{\texttt{dobgd}}(\mathbf{x}_i(1)) \\
&= 2 (d+n) G \left( \sum_{i=1}^{n}\left\| \mathbf{x}_i(1) - {\bfx}_{\rm ave}(1) \right\|_2 + \frac{\sqrt{n}}{1-\sigma_2(\mathbf{W})} \sum_{i=1}^{n} \| \bfx_i(1) \|_2 \right),  \\
&c_{\texttt{dobgd}}(n,G,\sigma_2(\mathbf{W})) =  \frac{1}{2} n d^2 G^2 + 2(d+n) d n G^2 \left( \frac{\sqrt{n}}{1-\sigma_2(\mathbf{W})} + 2\right).
\end{align*}
The following result holds. 

\begin{theorem}{\em (Convex Losses)}\label{chap4-thm-dobgd}
Let   Assumptions \ref{chapter3-1}, \ref{chapter3-2} and \ref{chap4-amp-decision-set} hold. For all $T\geq 1$ and $j\in\calV$, there holds along the Distributed Online Bandit Gradient Descent algorithm for
\[
\varepsilon_t = \frac{1}{\sqrt{t}}, \quad \pi_t = \frac{\varepsilon_t}{r}, \quad  \eta_t = R \sqrt{ \frac{n \left(1  + \frac{1}{r}\right) }{c_{\texttt{dobgd}}(n,G,\sigma_2(\mathbf{W})) t} }
\]
that
\begin{equation*}
\begin{aligned}
&\Nreg(j,T)
\leq
c_{\texttt{dobgd}}(\mathbf{x}_i(1)) + \Bigg( 2 n G \left(2 + \frac{R}{r}\right) \\
&\hspace{8em}
+ 4 R \sqrt{n \left(1  + \frac{1}{r}\right) c_{\texttt{dobgd}}(n,G,\sigma_2(\mathbf{W}))} \Bigg) \sqrt{T}. 
\end{aligned}
\end{equation*}
\end{theorem}

The regret bound can be improved to $\calO(\log T)$ if the loss functions are strongly convex.

\begin{theorem}{\em (Strongly Convex Losses)}\label{chap4-thm-dobgd-sc}
Under the same conditions as those of Theorem \ref{chap4-thm-dobgd}, and suppose that the loss functions are $\alpha$-strongly convex. For all $T\geq 3$ and $j\in\calV$, there holds along the Distributed Online Bandit Gradient Descent algorithm for 
\[
\varepsilon_t = \frac{1}{t},\quad  \pi_t = \frac{\varepsilon_t}{r}, \quad  \eta_t = \frac{1}{\alpha t}
\]
that
\begin{equation*}
\begin{aligned}
\expect[\Nreg(j,T)]
&\leq c_{\texttt{dobgd}}(\mathbf{x}_i(1)) + 2 \alpha n \frac{R^2}{r}  \\
& + \left( \frac{2}{\alpha} c_{\texttt{dogd}}(n,G,\sigma_2(\mathbf{W})  + 2 n G \left(2 + \frac{R}{r}\right)  +  4 \alpha n \frac{R^2}{r}  \right) \log T .
\end{aligned}
\end{equation*}
\end{theorem}

\subsection{Proof of Theorem \ref{chap4-thm-dobgd}} The proof follows the same lines as that of Theorem \ref{chap3-thm-dogd}. To simplify the presentation, we introduce
\begin{equation*}
\begin{aligned}
\widetilde{\bfe}_i(t) &= \proj_{(1-\pi_t)\calX} \left[  \bfy_{i}(t) - \eta_t \widehat{\nabla} \ell_{i,t}(\bfx_{i}(t)) \right] -  \bfy_{i}(t).
\end{aligned}
\end{equation*}
with $\bfy_{i}(t) = \sum_{j=1}^{n} \mathbf{W}_{ij} \bfx_j(t)$. Then, we have the following estimate similar to that of (\ref{c3-dogd-1}),
\begin{equation*}
\begin{aligned}
&\sum_{i=1}^{n}\left\| \mathbf{x}_i(t+1) - {\bfx}_{\rm ave}(t+1) \right\|_2 \\
&\leq 
\sqrt{n}  \left( \sum_{i=1}^{n} \| \bfx_i(1) \|_2 \right) \sigma_2 (\bfW)^{t} \\
&\quad+ \sqrt{n} \sum_{s=1}^{t-1} \left( \sum_{i=1}^{n} \| \widetilde{\bfe}_i(s) \|_2 \right) \sigma_2 (\bfW)^{t-s} + 2 \sum_{i=1}^{n} \| \widetilde{\bfe}_i(t) \|_2.
\end{aligned}
\end{equation*}
This leads to
\begin{equation}
\begin{aligned}
&\sum_{t=1}^{T}\sum_{i=1}^{n}\left\| \mathbf{x}_i(t) - {\bfx}_{\rm ave}(t) \right\|_2 \\
&\leq 
\sum_{i=1}^{n}\left\| \mathbf{x}_i(1) - {\bfx}_{\rm ave}(1) \right\|_2 + \frac{\sqrt{n}}{1-\sigma_2(\mathbf{W})} \sum_{i=1}^{n}  \|  \mathbf{x}_i(1) \|_2\\
&\quad+
\left( \frac{\sqrt{n}}{1-\sigma_2(\mathbf{W})} +2 \right) \sum_{t=1}^{T}\sum_{i=1}^{n} \| \widetilde{\bfe}_i(t) \|_2.
\label{chap4-thm-dobgd-1}
\end{aligned}
\end{equation}
Denote:
\begin{equation*}
\begin{aligned}
\bfx_{\pi_t}^{\star} &= (1-\pi_t) \bfx^{\star}, \quad t\geq 1 \\
\bfx_{\pi_0}^{\star} &= (1-\pi_0) \bfx^{\star}, \quad \hbox{where }\pi_0 := \pi_1.
\end{aligned}
\end{equation*}
Thus, we have
\begin{equation}
\begin{aligned}
\Delta_{t+1}(\bfx_{\pi_t}^{\star}) 
&=
\sum_{i=1}^{n} \| \bfx_i(t+1) - \bfx_{\pi_t}^{\star} \|_2^2  \\
&=
\sum_{i=1}^{n} \left\| \proj_{(1-\pi_t)\calX} \left[  \bfy_{i}(t) - \eta_t \widehat{\nabla} \ell_{i,t}(\bfx_{i}(t)) \right]- \bfx_{\pi_t}^{\star} \right\|_2^2 \\
&\leq \sum_{i=1}^{n} \| \bfy_{i}(t) - \eta_t \nabla \ell_{i,t}(\bfx_{i}(t))  - \bfx_{\pi_t}^{\star} \|_2^2 \\
&=  \sum_{i=1}^{n} \| \bfy_{i}(t)  - \bfx_{\pi_t}^{\star} \|_2^2 + \sum_{i=1}^{n} \big\|  \eta_t \widehat{\nabla} \ell_{i,t}(\bfx_{i}(t)) \big\|_2^2 \\
&\quad - 2 \eta_t \sum_{i=1}^{n} \widehat{\nabla} \ell_{i,t}(\bfx_{i}(t))^{\ts} (\bfy_{i}(t) -\bfx_{\pi_t}^{\star}) 
\label{chap4-thm-dobgd-2}
\end{aligned}
\end{equation}
where the first inequality follows by combining the non-expansiveness of the Euclidean projection with the fact that $\bfx_{\pi_t}^{\star} \in (1-\pi_t) \calX$. We proceed to derive upper bound on the first term on the right-hand of (\ref{chap4-thm-dobgd-2}), 
\begin{equation}
\begin{aligned}
\sum_{i=1}^{n} \| \bfy_{i}(t)  - \bfx_{\pi_t}^{\star} \|_2^2 
&=
\sum_{i=1}^{n} \bigg\|  \sum_{j=1}^{n} \mathbf{W}_{ij} \bfx_j(t)  - \bfx_{\pi_t}^{\star} \bigg\|_2^2 \\
&\leq
\sum_{i=1}^{n} \left\|   \bfx_i(t)  - \bfx_{\pi_t}^{\star}\right\|_2^2 \\
&=
\sum_{i=1}^{n} \left\|   \bfx_i(t)  - \bfx_{\pi_{t-1}}^{\star} + (\pi_{t} - \pi_{t-1})  \bfx^{\star}  \right\|_2^2 \\
&\leq
\sum_{i=1}^{n} \bigg(  \left\|   \bfx_i(t)  - \bfx_{\pi_{t-1}}^{\star} \right\|_2^2 + \| (\pi_{t} - \pi_{t-1})  \bfx^{\star} \|_2  \\
&\qquad\qquad
\times \|  2 \bfx_i(t) -  (2 - \pi_{t-1} - \pi_{t}) \bfx^{\star} \|_2   \bigg) \\
&\leq
\Delta_{t}(\bfx_{\pi_{t-1}}^{\star}) + 4 n R^2 (\pi_{t-1} - \pi_{t})
\label{chap4-thm-dobgd-3}
\end{aligned}
\end{equation}
where the first inequality follows from the double stochasticity of $\mathbf{W}$, the second inequality follows from that for any $\| \bfu \|_2^2 - \| \bfv \|_2^2 = (\bfu + \bfv)^{\ts}(\bfu - \bfv) \leq \| \bfu + \bfv \|_2 \| \bfu - \bfv \|_2$, and the last inequality follows from Assumption \ref{chap4-amp-decision-set}. It is worth noting that the preceding inequality holds for $t\geq 1$, due to the choice of $\bfx_{\pi_0}^{\star}$. For the last term on the right-hand of (\ref{chap4-thm-dobgd-2}), we have
\begin{equation}
\begin{aligned}
&\sum_{i=1}^{n} \widehat{\nabla} \ell_{i,t}(\bfx_{i}(t))^{\ts} (\bfy_{i}(t) - \bfx_{\pi_t}^{\star}) \\
&=
\sum_{i=1}^{n} \widehat{\nabla} \ell_{i,t}(\bfx_{i}(t))^{\ts} (\bfx_{i}(t) - \bfx_{\pi_t}^{\star})
+ \sum_{i=1}^{n} \widehat{\nabla} \ell_{i,t}(\bfx_{i}(t))^{\ts} (\bfy_{i}(t) - \bfx_{i}(t)) \\
&\geq
\sum_{i=1}^{n} \widehat{\nabla} \ell_{i,t}(\bfx_{i}(t))^{\ts} (\bfx_{i}(t) - \bfx_{\pi_t}^{\star}) - d G \sum_{i=1}^{n} \| \bfy_{i}(t) - \bfx_{i}(t) \|_2 
\label{chap4-thm-dobgd-3a}
\end{aligned}
\end{equation}
where we used Lemma \ref{chap4-lem-two-point} (iv). Taking the expectation on the first term on the right-hand side, we get
\begin{equation}
\begin{aligned}
&\sum_{i=1}^{n} \expect \left[ \widehat{\nabla} \ell_{i,t}(\bfx_{i}(t))^{\ts} (\bfx_{i}(t) - \bfx_{\pi_t}^{\star}) \right] \\
&=
\sum_{i=1}^{n} \expect \left[ \nabla \widetilde{\ell}_{i,t}(\bfx_{i}(t);\varepsilon_t)^{\ts} (\bfx_{i}(t) - \bfx_{\pi_t}^{\star}) \right] \\
&\geq 
\sum_{i=1}^{n} \expect \left[ \widetilde{\ell}_{i,t}(\bfx_{i}(t);\varepsilon_t) - \widetilde{\ell}_{i,t}( \bfx_{\pi_t}^{\star};\varepsilon_t) \right] \\
&\geq
\sum_{i=1}^{n} \expect \left[ \widetilde{\ell}_{i,t}(\bfx_{j}(t);\varepsilon_t) - \widetilde{\ell}_{i,t}( \bfx_{\pi_t}^{\star};\varepsilon_t) \right]  - G \sum_{i=1}^{n} \expect \left[ \| \bfx_{i}(t) - \bfx_{j}(t)  \|_2  \right]
\label{chap4-thm-dobgd-4}
\end{aligned}
\end{equation}
where the equality follows from Lemma \ref{chap4-lem-two-point} (iii) and the last inequality from Lemma \ref{chap4-lem-two-point} (i). Putting the results in (\ref{chap4-thm-dobgd-2})--(\ref{chap4-thm-dobgd-4}) all together, we get
\begin{equation}
\begin{aligned}
&\sum_{t=1}^{T} \sum_{i=1}^{n} \expect \left[ \widetilde{\ell}_{i,t}(\bfx_{j}(t);\varepsilon_t) - \widetilde{\ell}_{i,t}( \bfx_{\pi_t}^{\star};\varepsilon_t) \right] \\
&\leq
\frac{1}{2} n d^2 G^2 \sum_{t=1}^{T} \eta_t + 2 n R^2 \sum_{t=1}^{T} \frac{\pi_{t-1} - \pi_t}{\eta_t} \\
&\quad+
\sum_{t=1}^{T} \frac{1}{2 \eta_t} \left( \Delta_{t}(\bfx_{\pi_{t-1}}^{\star}) - \Delta_{t+1}(\bfx_{\pi_{t}}^{\star}) \right) \\
&\quad+
2 (d+n) G \sum_{t=1}^{T} \sum_{i=1}^{n}\left\| \mathbf{x}_i(t) - {\bfx}_{\rm ave}(t) \right\|_2
\label{chap4-thm-dobgd-5}
\end{aligned}
\end{equation}
where we used the following estimates based on the double stochasticity of $\mathbf{W}$,
\begin{equation*}
\begin{aligned}
\sum_{i=1}^{n} \| \bfx_{i}(t) - \bfx_{j}(t) \|_2 
&\leq 2 n \sum_{i=1}^{n} \| \bfx_{i}(t) - {\bfx}_{\rm ave}(t) \|_2  \\
\sum_{i=1}^{n} \| \bfy_{i}(t) - \bfx_{i}(t) \|_2
&\leq 2 \sum_{i=1}^{n} \| \bfx_{i}(t) - {\bfx}_{\rm ave}(t) \|_2.
\end{aligned}
\end{equation*}
We proceed to bound the disagreement, which can be achieved by using (\ref{chap4-thm-dobgd-1}) and the following bound on $\widetilde{\bfe}_i(t)$,
\begin{equation}
\begin{aligned}
\left\|  \widetilde{\bfe}_i(t) \right\|_2 
&= 
\left\|  \proj_{(1-\pi_t)\calX} \left[  \bfy_{i}(t) - \eta_t \widehat{\nabla} \ell_{i,t}(\bfx_{i}(t)) \right] -  \bfy_{i}(t)  \right\|_2 \\
&\leq
\left\|    \bfy_{i}(t) - \eta_t \widehat{\nabla} \ell_{i,t}(\bfx_{i}(t))  -  \bfy_{i}(t)  \right\|_2 \\
&\leq
d G \eta_t
\label{chap4-thm-dobgd-6}
\end{aligned}
\end{equation}
where the first inequality follows from $ \bfy_{i}(t) = \sum_{j=1}^{n} \mathbf{W}_{ij} \bfx_{j}(t)$ and $\bfx_{j}(t) \in (1-\pi_{t-1})\calX \subseteq (1-\pi_{t})\calX$, because $\pi_{t} \leq \pi_{t-1}$, and the last inequality follows from Lemma \ref{chap4-lem-two-point} (iv). Thus, combining the inequalities in (\ref{chap4-thm-dobgd-1}), (\ref{chap4-thm-dobgd-5}) and (\ref{chap4-thm-dobgd-6}), we obtain
\begin{equation}
\begin{aligned}
&\sum_{t=1}^{T} \sum_{i=1}^{n} \expect \left[ \widetilde{\ell}_{i,t}(\bfx_{j}(t);\varepsilon_t) - \widetilde{\ell}_{i,t}( \bfx_{\pi_t}^{\star};\varepsilon_t) \right] \\
&\leq
c_{\texttt{dobgd}}(\mathbf{x}_i(1)) +  c_{\texttt{dobgd}}(n,G,\sigma_2(\mathbf{W})) \sum_{t=1}^{T} \eta_t  \\
&\quad+ 
2 n R^2 \sum_{t=1}^{T} \frac{\pi_{t-1} - \pi_t}{\eta_t}+
\sum_{t=1}^{T} \frac{1}{2 \eta_t} \left( \Delta_{t}(\bfx_{\pi_{t-1}}^{\star}) - \Delta_{t+1}(\bfx_{\pi_{t}}^{\star}) \right) .
\label{chap4-thm-dobgd-7}
\end{aligned}
\end{equation}
The left-hand side can be related to the regret by using the connections between the original loss functions and their smoothed variants, that is
\begin{equation}
\begin{aligned}
\widetilde{\ell}_{i,t}(\bfx_{j}(t);\varepsilon_t) - \widetilde{\ell}_{i,t}( \bfx_{\pi_t}^{\star};\varepsilon_t)
&=
\ell_{i,t}(\bfx_{j}(t)) - \ell_{i,t}( \bfx_{\pi_t}^{\star}) \\
&\quad+
\widetilde{\ell}_{i,t}(\bfx_{j}(t);\varepsilon_t) - \ell_{i,t}(\bfx_{j}(t)) \\
&\quad+
\ell_{i,t}( \bfx_{\pi_t}^{\star}) -  \widetilde{\ell}_{i,t}( \bfx_{\pi_t}^{\star};\varepsilon_t) \\
&\geq 
\ell_{i,t}(\bfx_{j}(t)) - \ell_{i,t}( \bfx_{\pi_t}^{\star}) - 2 G \varepsilon_t \\
&\geq 
\ell_{i,t}(\bfx_{j}(t)) - \ell_{i,t}( \bfx^{\star}) \!-\! G R \pi_t \!-\! 2 G \varepsilon_t
\label{chap4-thm-dobgd-8}
\end{aligned}
\end{equation}
where in the first inequality we used Lemma \ref{chap4-lem-two-point} (ii) and in the last inequality we used $ \ell_{i,t}( \bfx_{\pi_t}^{\star})  \leq \ell_{i,t}( \bfx^{\star}) + G \|  \bfx_{\pi_t}^{\star} - \bfx^{\star}  \|_2 \leq \ell_{i,t}( \bfx^{\star}) + G R \pi_t $, because $\ell_{i,t}$ is $G$-Lipschitz continuous and $\| \bfx^{\star} \|_2 \leq R$. Substituting (\ref{chap4-thm-dobgd-8}) into (\ref{chap4-thm-dobgd-7}) yields
\begin{equation}
\begin{aligned}
&\expect \left[ \Nreg(j,T) \right] \\
&\leq
c_{\texttt{dobgd}}(\mathbf{x}_i(1)) + n G R \sum_{t=1}^{T} \pi_t + 2 n G \sum_{t=1}^{T} \varepsilon_t +   c_{\texttt{dobgd}}(n,G,\sigma_2(\mathbf{W})) \sum_{t=1}^{T} \eta_t  \\
&\quad+ 
2 n R^2 \sum_{t=1}^{T} \frac{\pi_{t-1} - \pi_t}{\eta_t}+
\sum_{t=1}^{T} \frac{1}{2 \eta_t} \left( \Delta_{t}(\bfx_{\pi_{t-1}}^{\star}) - \Delta_{t+1}(\bfx_{\pi_{t}}^{\star}) \right) .
\label{chap4-thm-dobgd-9}
\end{aligned}
\end{equation}
The last two terms can be respectively bounded as follows:
\begin{equation*}
\begin{aligned}
& 2 n R^2 \sum_{t=1}^{T} \frac{\pi_{t-1} - \pi_t}{\eta_t}
\leq 
2 n R^2 \frac{1}{\eta_T} \sum_{t=1}^{T} (\pi_{t-1} - \pi_t )
\leq 
2 \pi_1 n R^2 \frac{1}{\eta_T}
=
2 n\frac{R^2}{r} \frac{1}{\eta_T}
\end{aligned}
\end{equation*}
because $\pi_0 = \pi_1$. And,
\begin{equation*}
\begin{aligned}
&\sum_{t=1}^{T} \frac{1}{2\eta_t} \left(  \Delta_{t}(\bfx_{\pi_{t-1}}^{\star}) - \Delta_{t+1}(\bfx_{\pi_{t}}^{\star})  \right) \\
&\leq
\frac{1}{2\eta_1} \Delta_1 (\bfx^{\star}_{\pi_{0}}) - \frac{1}{2\eta_T} \Delta_{T+1} (\bfx^{\star}_{\pi_{T}})  + \frac{1}{2} \sum_{t=1}^{T-1} \left( \frac{1}{\eta_{t+1}} -  \frac{1}{\eta_{t}}  \right)  \Delta_{t+1}(\bfx_{\pi_{t}}^{\star})  \\
&\leq
\frac{1}{2\eta_T} \max_{1\leq t\leq T} \Delta_{t} (\bfx^{\star}_{\pi_{t-1}}) \\
&\leq
2 n R^2 \frac{1}{\eta_T}.
\end{aligned}
\end{equation*}
Substituting the preceding two estimates into (\ref{chap4-thm-dobgd-9}) and using the expressions for the parameters, we obtain the theorem statement. \hfill$\square$

\subsection{Proof of Theorem \ref{chap4-thm-dobgd-sc}}
We assume that the loss functions $\ell_{i,t}$ are $\alpha$-strongly convex. It follows that the smoothed variants $\widetilde{\ell}_{i,t}(\cdot;\varepsilon)$ are also $\alpha$-strongly convex. Then, we can provide a refined analysis of $\ref{chap4-thm-dobgd-4}$ as follows:
\begin{equation*}
\begin{aligned}
&\sum_{i=1}^{n} \expect \left[ \widehat{\nabla} \ell_{i,t}(\bfx_{i}(t))^{\ts} (\bfx_{i}(t) - \bfx_{\pi_t}^{\star}) \right] \\
&\geq 
\sum_{i=1}^{n} \expect \left[ \widetilde{\ell}_{i,t}(\bfx_{i}(t);\varepsilon_t) - \widetilde{\ell}_{i,t}( \bfx_{\pi_t}^{\star};\varepsilon_t) + \frac{\alpha}{2} \| \bfx_{i}(t) -  \bfx_{\pi_t}^{\star} \|_2^2 \right] \\
&\geq
\sum_{i=1}^{n} \expect \left[ \widetilde{\ell}_{i,t}(\bfx_{j}(t);\varepsilon_t) - \widetilde{\ell}_{i,t}( \bfx_{\pi_t}^{\star};\varepsilon_t) \right]  + \frac{\alpha}{2}  \expect \left[ \Delta_{t}(\bfx_{\pi_{t-1}}^{\star}) \right] \\
&\quad-
\alpha n R^2 (\pi_{t-1} - \pi_{t}) - G \sum_{i=1}^{n} \expect \left[ \| \bfx_{i}(t) - \bfx_{j}(t)  \|_2  \right]
\end{aligned}
\end{equation*}
where the last inequality follows from providing a lower bound on $\| \bfx_{i}(t) -  \bfx_{\pi_t}^{\star} \|_2^2$ similar to that of (\ref{chap4-thm-dobgd-3}). Then, it follows from the proof of Theorem \ref{chap4-thm-dobgd} that
\begin{equation*}
\begin{aligned}
&\expect \left[ \Nreg(j,T) \right] \\
&\leq
c_{\texttt{dobgd}}(\mathbf{x}_i(1)) + n G R \sum_{t=1}^{T} \pi_t + 2 n G \sum_{t=1}^{T} \varepsilon_t +   c_{\texttt{dobgd}}(n,G,\sigma_2(\mathbf{W})) \sum_{t=1}^{T} \eta_t  \\
&\quad+ 
2 \alpha n R^2 \sum_{t=1}^{T} (\pi_{t-1} - \pi_t) + 2 n R^2 \sum_{t=1}^{T} \frac{\pi_{t-1} - \pi_t}{\eta_t} \\
&\quad+
\sum_{t=1}^{T} \frac{1}{2 \eta_t} \left( (1-\alpha \eta_t) \Delta_{t}(\bfx_{\pi_{t-1}}^{\star}) - \Delta_{t+1}(\bfx_{\pi_{t}}^{\star}) \right) .
\end{aligned}
\end{equation*}
To get the $\log T$ regret scaling, we need to provide a refined upper bound on $\sum_{t=1}^{T} \frac{\pi_{t-1} - \pi_t}{\eta_t}$,
\begin{equation*}
\begin{aligned}
\sum_{t=1}^{T} \frac{\pi_{t-1} - \pi_t}{\eta_t}
= \sum_{t=2}^{T} \frac{\pi_{t-1} - \pi_t}{\eta_t}
= \frac{\alpha}{r} \sum_{t=2}^{T} \left( \frac{1}{t-1} - \frac{1}{t} \right) t 
&= \frac{\alpha}{r} \sum_{t=2}^{T} \frac{1}{t-1} \\
&\leq
\frac{\alpha}{r} \sum_{t=1}^{T} \frac{1}{t}
\end{aligned}
\end{equation*}
where the first equality follows from $\pi_0 = \pi_1$. Hence, following an argument similar to that of the proof of Theorem \ref{chap3-thm-dogd-sc} and combining the preceding two inequalities with the choice of $\eta_t = \frac{1}{\alpha t}$, we get the desired regret bound. \hfill$\square$

\section{Distributed Online Bandit Mirror Descent}
The bandit variation of the Distributed Online Mirror Descent is presented below. 
\begin{mybox}{Distributed Online Bandit Mirror Descent}

{\bf Initialize} convex set $\calX\subseteq\reals^d$,  distance generating function $\Phi: \calX \rightarrow \reals$, $\bfx_i(1) \in (1-\pi_1)\calX$, $\eta_1,\ldots,\eta_T > 0$, $\varepsilon_1,\ldots,\varepsilon_T>0$, $\pi_1,\ldots,\pi_T > 0$.

\medskip

For $t=1,\dots,T$ and $i\in\calV$, DO
\begin{itemize}
\item Select $\bfx_i(t) \pm \varepsilon_t \bfu_i(t)$ with $\bfu_i(t)$ being randomly and uniformly generated from the unit sphere ($\| \bfu_i(t) \|_2 = 1$);
\item Observe the losses $\ell_{i,t} (\bfx_i(t) \pm \varepsilon_t \bfu_i(t))$;
\item Construct the following \textit{two-point} gradient estimator:
\begin{equation*}
\begin{aligned}
&\widehat{\nabla} \ell_{i,t} (\bfx_i(t)) \\
&= 
\frac{d}{2 \varepsilon_t} \left( \ell_{i,t} (\bfx_i(t) + \varepsilon_t \bfu_i(t)) - \ell_{i,t} (\bfx_i(t) - \varepsilon_t \bfu_i(t)) \right) \bfu_i(t)
\end{aligned}
\end{equation*}
and update:
\begin{equation*}
\begin{aligned}
\nabla \Phi(\bfy_i(t)) &= \nabla \Phi(\bfx_i(t)) - \eta_t \widehat{\nabla} \ell_{i,t}(\bfx_i(t)) \\
\bfz_i(t) &= \argmin_{\bfx\in(1-\pi_t)\calX} D_\Phi (\bfx || \bfy_i(t)) \\
\bfx_i(t+1) &= \sum_{j=1}^{n} \bfW_{ij} \bfz_j(t).
\end{aligned}
\end{equation*}
\end{itemize}
\tcblower
\end{mybox}
\medskip

For the case of adaptive parameters, we impose the following assumption on the distance-generating function $\Phi$.
\begin{assumption}\label{chap4-amp-dgf}
The distance-generating function$\Phi$ is $G_\Phi$-Lipschitz continuous over $\calX$.
\end{assumption}
Denoting
\[
R_\Phi^{\star} =\max_{1\leq t\leq T} \sum_{i=1}^{n}   D_{\Phi}( (1-\pi_t) \bfx^{\star} || \bfx_i(t) )
\]
  it follows from Assumptions \ref{chap4-amp-decision-set} and \ref{chap4-amp-dgf} that $R_\Phi^{\star} \leq 2 n G_\Phi \| (1-\pi_t) \bfx^{\star} - \bfx_i(t) \| \leq  4 n G_\Phi R$.  

\subsection{Achievable regret}

The achievable regrets for Distributed Online Mirror Descent with adaptive or fixed parameters are summarized in the following theorems. 

\begin{theorem}\label{chap4-thm-dobmd-I} (\textit{Adaptive Parameters}) 
Let   Assumptions \ref{chapter3-1}, \ref{chapter3-2-general-norm}, \ref{chap4-amp-decision-set} and \ref{chap4-amp-dgf}  hold. Suppose the Bregman divergence $D_{\Phi}$ is convex in its second argument. There holds along the Distributed Online Bandit Mirror Descent algorithm for 
$$
\varepsilon_t = \frac{1}{\sqrt{t}}, \quad \pi_t = \frac{\varepsilon_t}{r},\quad \eta_t = \sqrt{\frac{R_\Phi^{\star} + n G_\Phi \frac{R}{r} }{2 c_{\texttt{dobmd}}(n,G,\sigma_2(\mathbf{W})) t}}
$$ 
that
\begin{equation*}
\begin{aligned}
\expect [ \Nreg(j,T) ] 
&\leq   c_{\texttt{domd}}(\mathbf{x}_i(1)) + \Bigg( 2 n G \left( 2 + \frac{R}{r} \right)  \\
&\quad+
2 \sqrt{2 c_{\texttt{dobmd}}(n,G,\sigma_2(\mathbf{W})) \left( R_\Phi^{\star} + n G_\Phi \frac{R}{r} \right) }   \Bigg) \sqrt{T}
\end{aligned}
\end{equation*}
where $c_{\texttt{domd}}(\mathbf{x}_i(1))$ is given in Theorem \ref{chap3-thm-domd} and $c_{\texttt{dobmd}}(n,G,\sigma_2(\mathbf{W})) =  \frac{n (\sigma d G)^2 }{2\alpha_\Phi}  + \frac{2 n^2 \sqrt{n} \sigma d G^2}{(1-\sigma_2(\mathbf{W})) \alpha_\Phi} $.
\end{theorem}

\begin{theorem}\label{chap4-thm-dobmd-II}(\textit{Fixed Parameters})
Let   Assumptions \ref{chapter3-1}, \ref{chapter3-2-general-norm} and \ref{chap4-amp-decision-set} hold. Suppose the Bregman divergence $D_{\Phi}$ is convex in its second argument. There holds along the Distributed Online Bandit Mirror Descent algorithm for
\[
\varepsilon_t = \frac{1}{\sqrt{T}}, \quad \pi_t = \frac{\varepsilon_t}{r}, \quad \eta_t = \sqrt{\frac{\sum_{i=1}^{n}   D_{\Phi}( (1-\pi) \bfx^{\star} || \bfx_i(1) )}{c_{\texttt{dobmd}}(n,G,\sigma_2(\mathbf{W}))} \frac{1}{T}}
\]
 that
\begin{equation*}
\begin{aligned}
\expect [ \Nreg(j,T) ] 
&\leq   c_{\texttt{domd}}(\mathbf{x}_i(1)) + \Bigg( n G \left( 2 + \frac{R}{r} \right)  \\
&\quad+
2 \sqrt{c_{\texttt{dobmd}}(n,G,\sigma_2(\mathbf{W})) \sum_{i=1}^{n}   D_{\Phi}( (1-\pi) \bfx^{\star} || \bfx_i(1) ) }   \Bigg) \sqrt{T}.
\end{aligned}
\end{equation*}
\end{theorem}

\subsection{Proofs}
We first assess the disagreement among agents.  Denote:
\begin{equation*}
\begin{aligned}
\bfr_i(t) = \bfz_i(t) - \bfx_i(t).
\end{aligned}
\end{equation*}
It follows from the proof of Theorem \ref{chap3-thm-domd} that
\begin{equation}
\begin{aligned}
\sum_{i=1}^{n}  \| \bfx_{i}(t) - {\bfx}_{\rm ave}(t) \|
&\leq
\sqrt{n} \left( \sum_{i=1}^{n} \| \bfx_{i}(1)  \| \right) \sigma_2 (\mathbf{W})^{t-1}    \\
&\quad+
\sqrt{n} \sum_{s=1}^{t-1} \left( \sum_{i=1}^{n} \| \bfr_{i}(s)  \| \right) \sigma_2 (\mathbf{W})^{t-s}
\label{chap4-dobmd-1} 
\end{aligned}
\end{equation}
and 
\begin{equation*}
\begin{aligned}
\| \bfz_i(t)-\bfx_i(t) \|^2
&\leq 
\frac{\eta_t}{\alpha_{\Phi}} \| \bfz_i(t)-\bfx_i(t) \| \left\| \widehat{\nabla} \ell_{i,t}(\bfx_i(t)) \right\|_\ast \\
&\leq
\sigma d G \frac{\eta_t}{\alpha_{\Phi}} \| \bfz_i(t)-\bfx_i(t) \|
\end{aligned}
\end{equation*}
where we used Lemma \ref{chap4-lem-two-point}(iv). This implies
\begin{equation}
\begin{aligned}
\|\bfr_i(t)\| 
&\leq
\frac{\sigma d G}{\alpha_{\Phi}} \eta_t.
\label{chap4-dobmd-2}
\end{aligned}
\end{equation}
Combining the inequalities in (\ref{chap4-dobmd-1}) and (\ref{chap4-dobmd-2}), we get
\begin{equation}
\begin{aligned}
&\sum_{t=1}^{T} \sum_{i=1}^{n}  \| \bfx_{i}(t) - {\bfx}_{\rm ave}(t) \| \\
&\leq
\sum_{i=1}^{n}  \| \bfx_{i}(1) - {\bfx}_{\rm ave}(1) \| +
\frac{\sqrt{n} }{1-\sigma_2 (\mathbf{W})}   \sum_{i=1}^{n} \| \bfx_{i}(1)  \|  \\
&\quad+
\frac{n \sqrt{n} \sigma d G}{ (1-\sigma_2 (\mathbf{W})) \alpha_\Phi}  \sum_{t=1}^{T-1} \eta_t.
\label{chap4-dobmd-3} 
\end{aligned}
\end{equation}
where the last inequality follows from $\sigma_2(\mathbf{W}) \in (0,1)$.

Now, we establish the basic convergence for the algorithm. Denote:
\[
\bfx^{\star}_{\pi_t} = (1-\pi_t) \bfx^{\star}.
\]
We focus on analyzing the term $\sum_{i=1}^{n} \widehat{\nabla} \ell_{i,t}(\bfx_i(t))^{\ts} (\bfx_i(t) - \bfx^{\star}_{\pi_t})$. It follows from (\ref{chap3-domd-3a}) that 
\begin{equation}
\begin{aligned}
&\sum_{i=1}^{n} \widehat{\nabla} \ell_{i,t}(\bfx_i(t))^{\ts} (\bfx_i(t) - \bfx^{\star}_{\pi_t}) \\
&\leq
\frac{1}{\eta_t} \sum_{i=1}^{n} \left(    D_{\Phi}( \bfx^{\star}_{\pi_t} || \bfx_i(t) )   +   D_{\Phi}( \bfx_i(t) || \bfy_i(t) ) -  D_{\Phi}( \bfx^{\star}_{\pi_t} || \bfz_i(t) )  \right).
\label{chap4-dobmd-4}
\end{aligned}
\end{equation}
Combining the inequalities (\ref{chap3-domd-4}), (\ref{chap3-domd-5}), and (\ref{chap4-dobmd-4}), and then summing over $t=1,\ldots,T$, yields
\begin{equation}
\begin{aligned}
&\sum_{t=1}^{T} \sum_{i=1}^{n} \widehat{\nabla} \ell_{i,t}(\bfx_i(t))^{\ts} (\bfx_i(t) - \bfx^{\star}_{\pi_t}) \\
&\leq
\sum_{t=1}^{T} \frac{1}{\eta_t} \left(  \Delta^{D}_t (\bfx^{\star}_{\pi_t})  -  \Delta^{D}_{t+1} (\bfx^{\star}_{\pi_t})  \right) + \frac{n (\sigma d G)^2 }{2\alpha_\Phi} \sum_{t=1}^{T} \eta_t
\label{chap4-dobmd-5}
\end{aligned}
\end{equation}
where $ \Delta^{D}_t (\mathbf{a}) = \sum_{i=1}^{n}   D_{\Phi}( \mathbf{a} || \bfx_i(t) )$ for $t\in [T]$ and we replace the bound $\| \nabla \ell_{i,t}(\bfx_i(t)) \|_\ast \leq G $ with $\| \widehat{\nabla} \ell_{i,t}(\bfx_i(t)) \|_\ast \leq \sigma d G $. The left-hand side can be related to the regret (with respect to the smoothed variant) as follows:
\begin{equation}
\begin{aligned}
&\sum_{t=1}^{T} \sum_{i=1}^{n} \expect \left[ \widehat{\nabla} \ell_{i,t}(\bfx_i(t))^{\ts} (\bfx_i(t) - \bfx^{\star}_{\pi_t}) \right] \\
&=
\sum_{t=1}^{T} \sum_{i=1}^{n} \expect \left[  \grad \widetilde{\ell}_{i,t} (\bfx_{i}(t);\varepsilon_t)^{\ts} (\bfx_i(t) - \bfx^{\star}_{\pi_t}) \right]  \\
&\geq
\sum_{t=1}^{T} \sum_{i=1}^{n} \expect \left[ \widetilde{\ell}_{i,t}(\bfx_i(t);\varepsilon_t) - \widetilde{\ell}_{i,t}(\bfx^{\star}_{\pi_t};\varepsilon_t) \right]
\\
&\geq
\sum_{t=1}^{T} \sum_{i=1}^{n} \expect \left[ \widetilde{\ell}_{i,t}(\bfx_i(t);\varepsilon_t) - \widetilde{\ell}_{i,t}(\bfx^{\star}_{\pi_t};\varepsilon_t) \right] \\
&\quad-
G \sum_{t=1}^{T} \sum_{i=1}^{n}  \| \bfx_i(t) - \bfx_j(t) \|
\label{chap4-dobmd-6}
\end{aligned}
\end{equation}
where the equality follows from Lemma \ref{chap4-lem-two-point}(iii) and the last inequality follows from Lemma \ref{chap4-lem-two-point}(i). Putting the results in (\ref{chap4-dobmd-3}), (\ref{chap4-dobmd-5}) and (\ref{chap4-dobmd-6}) all together, we further get 
\begin{equation}
\begin{aligned}
&\sum_{t=1}^{T} \sum_{i=1}^{n} \expect \left[ \widetilde{\ell}_{i,t}(\bfx_i(t);\varepsilon_t) - \widetilde{\ell}_{i,t}(\bfx^{\star}_{\pi_t};\varepsilon_t) \right] \\
&\leq
c_{\texttt{domd}}(\mathbf{x}_i(1))  + \left( \frac{n (\sigma d G)^2 }{2\alpha_\Phi}  + \frac{2 n^2 \sqrt{n} \sigma d G^2}{(1-\sigma_2(\mathbf{W})) \alpha_\Phi} \right) \sum_{t=1}^{T}  \eta_t \\
&\quad+ 
\sum_{t=1}^{T} \frac{1}{\eta_t} \left(  \expect \left[ \Delta^{D}_t (\bfx^{\star}_{\pi_t}) \right] -  \expect \left[ \Delta^{D}_{t+1} (\bfx^{\star}_{\pi_t}) \right] \right)
\label{chap4-dobmd-7}
\end{aligned}
\end{equation}
where $c_{\texttt{domd}}(\mathbf{x}_i(1))$ is given in Theorem \ref{chap3-thm-domd}. The left-hand side can be related to the expected regret by using Lemma \ref{chap4-lem-two-point} (ii),
\begin{equation*}
\begin{aligned}
& \widetilde{\ell}_{i,t}(\bfx_i(t);\varepsilon_t) - \widetilde{\ell}_{i,t}(\bfx^{\star}_{\pi_t};\varepsilon_t) \\
&=
\ell_{i,t}(\bfx_i(t)) - \ell_{i,t}(\bfx^{\star}_{\pi_t})  + \widetilde{\ell}_{i,t}(\bfx_i(t);\varepsilon_t) - \ell_{i,t}(\bfx_i(t)) \\
&\quad+
\ell_{i,t}(\bfx^{\star}_{\pi_t})  - \widetilde{\ell}_{i,t}(\bfx^{\star}_{\pi_t};\varepsilon_t) \\
&\geq
\ell_{i,t}(\bfx_i(t)) - \ell_{i,t}(\bfx^{\star}_{\pi_t}) - 2 G \varepsilon_t \\
&\geq
\ell_{i,t}(\bfx_i(t)) - \ell_{i,t}(\bfx^{\star}) - G R \pi_t - 2 G \varepsilon_t
\end{aligned}
\end{equation*}
where in the last inequality we used $\ell_{i,t}(\bfx^{\star}_{\pi_t}) \leq \ell_{i,t}(\bfx^{\star}) + G \| \bfx^{\star} - \bfx^{\star}_{\pi_t} \| \leq G R \pi_t$. Substituting the above inequality into (\ref{chap4-dobmd-7}), we have
\begin{equation}
\begin{aligned}
\expect[\Nreg(j,T)] 
&\leq
c_{\texttt{domd}}(\mathbf{x}_i(1))  + n G R \sum_{t=1}^{T}  \pi_t + 2 n G \sum_{t=1}^{T}  \varepsilon_t \\
&\quad+
\left( \frac{n (\sigma d G)^2 }{2\alpha_\Phi}  + \frac{2 n^2 \sqrt{n} \sigma d G^2}{(1-\sigma_2(\mathbf{W})) \alpha_\Phi} \right) \sum_{t=1}^{T}  \eta_t \\
&\quad+ 
\sum_{t=1}^{T} \frac{1}{\eta_t} \left(  \expect \left[ \Delta^{D}_t (\bfx^{\star}_{\pi_t}) \right] -  \expect \left[ \Delta^{D}_{t+1} (\bfx^{\star}_{\pi_t} ) \right] \right).
\label{chap4-dobmd-8}
\end{aligned}
\end{equation}

\medskip

 \noindent {\em Proof of Theorem \ref{chap4-thm-dobmd-I}.} In the case of adaptive parameters, we proceed to bound the last term on the right-hand side of (\ref{chap4-dobmd-8}) as
\begin{equation*}
\begin{aligned}
&\sum_{t=1}^{T} \frac{1}{\eta_t} \left(  \Delta^{D}_t (\bfx^{\star}_{\pi_t})  -   \Delta^{D}_{t+1} (\bfx^{\star}_{\pi_t} )  \right) \\
&=
\sum_{t=1}^{T} \frac{1}{\eta_t} \left(  \Delta^{D}_t (\bfx^{\star}_{\pi_t})  -   \Delta^{D}_{t+1} (\bfx^{\star}_{\pi_{t+1}} )  \right) + \sum_{t=1}^{T} \frac{1}{\eta_t} \left(  \Delta^{D}_{t+1} (\bfx^{\star}_{\pi_{t+1}} ) - \Delta^{D}_{t+1} (\bfx^{\star}_{\pi_{t}} ) \right) \\
&\leq
\frac{1}{\eta_1} \Delta^{D}_1 (\bfx^{\star}_{\pi_1}) - \frac{1}{\eta_T} \Delta^{D}_{T+1} (\bfx^{\star}_{\pi_{T+1}})  + \sum_{t=1}^{T-1} \left( \frac{1}{\eta_{t+1}} -  \frac{1}{\eta_{t}}  \right)  \Delta^{D}_{t+1} (\bfx^{\star}_{\pi_{t+1}}) \\
&\quad+
\sum_{t=1}^{T} \frac{1}{\eta_t} \left(  \Delta^{D}_{t+1} (\bfx^{\star}_{\pi_{t+1}} ) - \Delta^{D}_{t+1} (\bfx^{\star}_{\pi_{t}} ) \right) \\
&\leq
\frac{1}{\eta_T} \max_{1\leq t\leq T} \Delta^{D}_{t} (\bfx^{\star}_{\pi_{t}}) + \sum_{t=1}^{T} \frac{1}{\eta_t} \left(  \Delta^{D}_{t+1} (\bfx^{\star}_{\pi_{t+1}} ) - \Delta^{D}_{t+1} (\bfx^{\star}_{\pi_{t}} ) \right)
\end{aligned}
\end{equation*}
the second term on the right-hand side can be further bounded as follows:
\begin{equation*}
\begin{aligned}
&\sum_{t=1}^{T} \frac{1}{\eta_t} \left(  \Delta^{D}_{t+1} (\bfx^{\star}_{\pi_{t+1}} ) - \Delta^{D}_{t+1} (\bfx^{\star}_{\pi_{t}} ) \right) \\
&=
\sum_{t=1}^{T} \frac{1}{\eta_t} \left(  \sum_{i=1}^{n}   D_{\Phi}( \bfx^{\star}_{\pi_{t+1}} || \bfx_i(t+1) ) -  \sum_{i=1}^{n}   D_{\Phi}( \bfx^{\star}_{\pi_{t}} || \bfx_i(t+1) ) \right) \\
&\leq
\sum_{t=1}^{T} \frac{1}{\eta_t} \sum_{i=1}^{n} G_\Phi \|  \bfx^{\star}_{\pi_{t+1}}  - \bfx^{\star}_{\pi_{t}}  \| \\
&=
n G_\Phi \sum_{t=1}^{T} \frac{1}{\eta_t} (\pi_{t} - \pi_{t+1})  \| \bfx^{\star} \| \\
&\leq
n G_\Phi R \frac{1}{\eta_T} \sum_{t=1}^{T} (\pi_{t} - \pi_{t+1}) \\
&\leq
n G_\Phi \frac{R}{r} \frac{1}{\eta_T}
\end{aligned}
\end{equation*}
where the first inequality follows from Assumption \ref{chap4-amp-dgf} (because the $G_\Phi$-Lipschitz continuity of $\Phi$ implies the $G_\Phi$-Lipschitz continuity of $D_\Phi$ with respect to its first argument), the second inequality follows from Assumption \ref{chap4-amp-decision-set} and the fact that $\{\eta_t\}$ is a diminishing sequence, and the last inequality follows from $\pi_1 = \frac{1}{r}$. Combining the above inequalities with the choice of the parameters gives the desired regret bound. \hfill$\square$

\medskip

 \noindent {\em Proof of Theorem \ref{chap4-thm-dobmd-II}.} In the case of fixed parameters, we denote $\pi_t = \pi$ for all $t\in[T]$. Thus, the last term on the right-hand side of (\ref{chap4-dobmd-8}) can be bounded by
$
\sum_{t=1}^{T} \frac{1}{\eta_t} (  \Delta^{D}_t (\bfx^{\star}_{\pi})  -  \Delta^{D}_{t+1} (\bfx^{\star}_{\pi})  ) \leq \frac{1}{\eta_t} \Delta^{D}_1 (\bfx^{\star}_{\pi}).
$
This together with the choice of the parameters yields the desired regret bound.\hfill$\square$

\section{Distributed Online Bandit Dual Averaging}
The Distribute Online Dual Averaging can also be adapted to the bandit setting. 
\begin{mybox}{Distributed Online Bandit Dual Averaging }

{\bf Initialize}
a proximal function $\psi : \calX \rightarrow \reals$, $\bfz_{i}(1) = \mathbf{0}\in\reals^d$, $\bfx_{i}(1) = \arg\min_{\bfx\in\calX} \psi(\bfx)$, $i\in\calV$, $\eta_0,\eta_1,\ldots,\eta_T>0$, $\varepsilon_1,\ldots,\varepsilon_T>0$, $\pi > 0$.

\medskip

For $t=1,\dots,T$ and $i\in\mathcal{V}$, DO
\begin{itemize}
\item Select $\bfx_i(t) \pm \varepsilon_t \bfu_i(t)$ with $\bfu_i(t)$ being randomly and uniformly generated from the unit sphere ($\| \bfu_i(t) \|_2 = 1$);
\item Observe the losses $\ell_{i,t} (\bfx_i(t) \pm \varepsilon_t \bfu_i(t))$;
\item Construct the following \textit{two-point} gradient estimator:
\begin{equation*}
\begin{aligned}
&\widehat{\nabla} \ell_{i,t} (\bfx_i(t)) \\
&= 
\frac{d}{2 \varepsilon_t} \left( \ell_{i,t} (\bfx_i(t) + \varepsilon_t \bfu_i(t)) - \ell_{i,t} (\bfx_i(t) - \varepsilon_t \bfu_i(t)) \right) \bfu_i(t)
\end{aligned}
\end{equation*}
and update:
\begin{equation*}
\begin{aligned}[b]
\bfz_i(t+1)
&=
\sum_{j=1}^{n} \bfW_{ij} \bfz_j(t) + \widehat{\nabla} \ell_{i,t}(\bfx_i(t)) \\
\bfx_i(t+1)
&=
\proj_{(1-\pi)\calX}^{\psi}(\bfz_i(t+1),\eta_t)
\end{aligned}
\end{equation*}
\end{itemize}
\tcblower
\end{mybox}
\medskip


\begin{theorem}\label{chap4-thm-b-da}
    Let Assumptions \ref{chapter3-1},  \ref{chapter3-2-general-norm}, \ref{chapter3-4} and \ref{chap4-amp-decision-set} hold. Suppose that $\psi(\bfx) \leq R^2_\psi$ for all $\bfx$. There holds along the Distributed Online Bandit Dual Averaging algorithm for
    \[
    \varepsilon_t = \frac{1}{\sqrt{T}}, \pi = \frac{\varepsilon_t}{r}, \eta_t = \frac{R_\psi}{G} \sqrt{ \frac{2}{  \sigma^2 d^2  + 2 (2+\sigma d) \sigma d  \left(\frac{\sqrt{n}}{1-\sigma_2(\mathbf{W})} + 2\right)  t } }
    \]
    that
    \[
    \expect \left[ \Nreg(j,T) \right] \leq c_{\texttt{dobda}} \sqrt{T}
    \]
    where $c_{\texttt{dobda}} = n G \left(2 \!+\! \frac{R}{r} \!+\! \sqrt{2} \sigma d R_\psi + 2 R_\psi \sqrt{(2 \!+\! \sigma d) \sigma d \left(\frac{\sqrt{n}}{1-\sigma_2(\mathbf{W})} + 2\right)}\right)$.
\end{theorem}
\begin{proof}
The proof is similar to that of its full information variant. Denote:
\begin{equation}
\begin{aligned}
\bfz_{\rm ave}(t)
&=
\frac{1}{n} \sum_{i=1}^{n} \bfz_i(t) \\
\bfy(t)
&=
\proj_{(1-\pi)\calX}^{\psi}\left(\bfz_{\rm ave}(t),\eta_{t-1}\right).
\label{chap4-thm-b-da-1}
\end{aligned}
\end{equation}
Based on Lemma \ref{chap4-lem-two-point}(iii), the proposed algorithm can be viewed as performing deterministic dual averaging on functions $\widetilde{\ell}_{i,t}$. Denote $\bfx_\pi^{\star} = (1-\pi) \bfx^{\star}$, we have 
\begin{equation}
\begin{aligned}
&\sum_{t=1}^{T} \sum_{i=1}^{n} \left[ \widetilde{\ell}_{i,t}(\bfy(t);\varepsilon_t) - \widetilde{\ell}_{i,t}(\bfx^\star_\pi;\varepsilon_t)\right] \\
&\leq 
\sum_{t=1}^{T} \sum_{i=1}^{n} \left[ \widetilde{\ell}_{i,t}(\bfx_i(t);\varepsilon_t) - \widetilde{\ell}_{i,t}(\bfx_\pi^{\star};\varepsilon_t) + \widetilde{\ell}_{i,t}(\bfy(t);\varepsilon_t) - \widetilde{\ell}_{i,t}(\bfx_i(t);\varepsilon_t)\right] \\
&\leq
\sum_{t=1}^{T} \sum_{i=1}^{n} \left[ \widetilde{\ell}_{i,t}(\bfx_i(t);\varepsilon_t) - \widetilde{\ell}_{i,t}(\bfx_\pi^{\star};\varepsilon_t) + G \| \bfy(t) - \bfx_i(t) \| \right] \\
&\leq
\sum_{t=1}^{T} \sum_{i=1}^{n} \left[ \grad \widetilde{\ell}_{i,t} (\bfx_{i}(t);\varepsilon_t)^{\ts} (\bfx_i(t)-\bfx_\pi^{\star}) + G \| \bfy(t) - \bfx_i(t) \| \right] \\
&=
\sum_{t=1}^{T} \sum_{i=1}^{n} \left[ \expect \left[  \widehat{\grad} \ell_{i,t} (\bfx_{i}(t))  \right] ^{\ts} (\bfx_i(t)-\bfx_\pi^{\star}) +  G \| \bfy(t) - \bfx_i(t) \| \right] 
\label{chap4-thm-b-da-2}
\end{aligned}
\end{equation}
where the second inequality follows from Lemma \ref{chap4-lem-two-point}(i) and the equality follows from \ref{chap4-lem-two-point}(iii). The first term on the right-hand side of (\ref{chap4-thm-b-da-2}) can be expanded as
\begin{equation}
\begin{aligned}
&\sum_{t=1}^{T} \sum_{i=1}^{n} \left[ \expect \left[  \widehat{\grad} \ell_{i,t} (\bfx_{i}(t))  \right] ^{\ts} (\bfx_i(t)-\bfx^{\star}_{\pi}) \right]  \\
&\leq
\sum_{t=1}^{T} \sum_{i=1}^{n} \left[ \expect \left[  \widehat{\grad} \ell_{i,t} (\bfx_{i}(t))  \right] ^{\ts} (\bfy(t)-\bfx^{\star}_{\pi}) \right] \\
&\quad+
\sum_{t=1}^{T} \sum_{i=1}^{n} \left[ \expect \left[  \widehat{\grad} \ell_{i,t} (\bfx_{i}(t))  \right] ^{\ts} (\bfx_{i}(t) - \bfy(t)) \right].
\label{chap4-thm-b-da-3}
\end{aligned}
\end{equation}
On the other hand, $\bfz_{\rm ave}(t)$ evolves in the following way,
\begin{equation*}
\begin{aligned}
\bfz_{\rm ave}(t)
=
\frac{1}{n} \sum_{i=1}^{n} \bfz_i(t) 
&= 
\frac{1}{n} \sum_{i=1}^{n}  \left(  \bfW_{ij} \bfz_j(t-1) + \widehat{\nabla} \ell_{i,t-1}(\bfx_i(t-1))  \right) \\
&=
\bfz_{\rm ave}(t-1) + \frac{1}{n} \sum_{i=1}^{n} \widehat{\nabla} \ell_{i,t-1}(\bfx_i(t-1))  \\
&=
\bfz_{\rm ave}(1) + \frac{1}{n} \sum_{s=1}^{t-1} \sum_{i=1}^{n}  \widehat{\nabla} \ell_{i,s}(\bfx_i(s)) 
\end{aligned}
\end{equation*}
where we used the double stochasticity of $\mathbf{W}$. This, together with $\bfz_{\rm ave}(1) = \mathbf{0}$, implies
\begin{equation*}
\begin{aligned}
\bfy(t)
&=
\proj_{(1-\pi)\calX}^{\psi}\left(\bfz_{\rm ave}(t),\eta_{t-1}\right) 
=
\proj_{(1-\pi)\calX}^{\psi}\left(\frac{1}{n} \sum_{s=1}^{t-1} \sum_{i=1}^{n} \widehat{\nabla} \ell_{i,s}(\bfx_i(s)),\eta_{t-1}\right).
\end{aligned}
\end{equation*}
This, combined with the statement in (\ref{chap3-doda-1}) and (\ref{chap3-doda-2}), gives (set $\bfg(s) = \frac{1}{n} \sum_{i=1}^{n} \widehat{\nabla} \ell_{i,s}(\bfx_i(s))$ and $\widehat{\bfx} = \bfx_{\pi}^{\star} \in (1-\pi) \calX$)
\begin{equation}
\begin{aligned}
&\frac{1}{n}\sum_{t=1}^{T} \sum_{i=1}^{n} \widehat{\nabla} \ell_{i,t}(\bfx_i(t))^{\ts} (\bfy(t)-\bfx_{\pi}^{\star}) \\
&\leq
\frac{1}{2}  \sum_{t=1}^{T} \eta_{t-1} \left\|\frac{1}{n} \sum_{i=1}^{n} \widehat{\nabla} \ell_{i,t}(\bfx_i(t)) \right\|_{\ast}^2 + \frac{1}{\eta_T} \psi(\bfx_{\pi}^{\star}) \\
&\leq
\frac{1}{2} \sigma^2 d^2 G^2 \sum_{t=1}^{T} \eta_{t-1}  + \frac{1}{\eta_T} \psi(\bfx_{\pi}^{\star})
\label{chap4-thm-b-da-4}
\end{aligned}
\end{equation}
where the last inequality follows from Lemma \ref{chap4-lem-two-point}(iv). Combining the inequalities in (\ref{chap4-thm-b-da-2}), (\ref{chap4-thm-b-da-3}), and (\ref{chap4-thm-b-da-4}), we  get
\begin{equation}
\begin{aligned}
&\sum_{t=1}^{T} \sum_{i=1}^{n} \expect \left[ \widetilde{\ell}_{i,t}(\bfy(t);\varepsilon_t) - \widetilde{\ell}_{i,t}(\bfx_{\pi}^{\star};\varepsilon_t)\right] \\
&\leq 
\frac{1}{2} n \sigma^2 d^2 G^2 \sum_{t=1}^{T} \eta_{t-1}  + \frac{n}{\eta_T} \psi(\bfx_{\pi}^{\star}) +
(1 + \sigma d ) G \sum_{t=1}^{T}  \sum_{i=1}^{n} \expect\left[   \| \bfy(t) - \bfx_i(t) \| \right] \\
&\leq
\frac{1}{2} n \sigma^2 d^2 G^2 \sum_{t=1}^{T} \eta_{t-1}  + \frac{n}{\eta_T} \psi(\bfx_{\pi}^{\star})  \\
&\quad +
(1 + \sigma d ) G \sum_{t=1}^{T} \sum_{i=1}^{n} \eta_t \expect\left[ \| \bfz_{\rm ave}(t) - \bfz_i(t) \|_{\ast} \right]
\label{chap4-thm-b-da-5}
\end{aligned}
\end{equation}
where the last inequality follows from the $\eta$-Lipschitz continuity of $\proj_{(1-\pi)\calX}^{\psi}(\cdot,\eta)$. We proceed to relate the left-hand side to the original loss functions,
\begin{equation*}
\begin{aligned}
&\sum_{t=1}^{T} \sum_{i=1}^{n} \left[ \widetilde{\ell}_{i,t}(\bfy(t);\varepsilon_t) - \widetilde{\ell}_{i,t}(\bfx_{\pi}^{\star};\varepsilon_t)\right]  \\
&=
\sum_{t=1}^{T} \sum_{i=1}^{n} \left[ \ell_{i,t}(\bfy(t)) - \ell_{i,t}(\bfx_{\pi}^{\star})\right] + 
\sum_{t=1}^{T} \sum_{i=1}^{n} \left[ \widetilde{\ell}_{i,t}(\bfy(t);\varepsilon_t) - \ell_{i,t}(\bfy(t)) \right] \\
&\quad+
\sum_{t=1}^{T} \sum_{i=1}^{n} \left[ \ell_{i,t}(\bfx_{\pi}^{\star}) - \widetilde{\ell}_{i,t}(\bfx_{\pi}^{\star};\varepsilon_t)\right]  \\
&\geq
\sum_{t=1}^{T} \sum_{i=1}^{n} \left[ \ell_{i,t}(\bfx_j(t)) \!- \!\ell_{i,t}(\bfx_{\pi}^{\star})\right] \!+\! \sum_{t=1}^{T} \sum_{i=1}^{n} \left[ \ell_{i,t}(\bfx_j(t)) \!-\! \ell_{i,t}(\bfy(t))\right] \!-\! 2 n G \sum_{t=1}^{T} \varepsilon_t \\
&\geq
\Nreg(j,T) -  n G \sum_{t=1}^{T}  \eta_t \| \bfz_{\rm ave}(t) - \bfz_j(t) \|_{\ast} - n G R \pi T - 2 n G \sum_{t=1}^{T} \varepsilon_t    
\end{aligned}
\end{equation*}
where the first inequality follows from applying Lemma \ref{chap4-lem-two-point}(ii) twice and the last inequality follows from the $\eta$-Lipschitz continuity of $\proj_{(1-\pi)\calX}^{\psi}(\cdot,\eta)$ and the following estimate,
\begin{equation*}
\begin{aligned}
\ell_{i,t}(\bfx_{\pi}^{\star})
&=
\ell_{i,t}(\bfx^{\star}) + \ell_{i,t}(\bfx_{\pi}^{\star}) - \ell_{i,t}(\bfx^{\star}) \\
&\leq
\ell_{i,t}(\bfx^{\star}) + G \| \bfx_{\pi}^{\star} - \bfx^{\star} \| \\
&\leq
\ell_{i,t}(\bfx^{\star}) + G R \pi.
\end{aligned}
\end{equation*}
Combining the above two inequalities with (\ref{chap4-thm-b-da-5}) further leads to
\begin{equation*}
\begin{aligned}
&\expect\left[ \Nreg(j,T) \right] \\
&\leq
n G R \pi T + 2 n G \sum_{t=1}^{T} \varepsilon_t + \frac{1}{2}  n \sigma^2 d^2 G^2\sum_{t=1}^{T} \eta_{t-1}  + \frac{n}{\eta_T} \psi(\bfx_\pi^{\star}) \\
&\quad+
G \sum_{t=1}^{T}  \eta_t \left( (1 + \sigma d )   \sum_{i=1}^{n} \expect [ \| \bfz_{\rm ave}(t) - \bfz_i(t) \|_{\ast} ] +  n   \expect[ \| \bfz_{\rm ave}(t) - \bfz_j(t) \|_{\ast} ] \right) 
\end{aligned}
\end{equation*}
we are left to upper bound the disagreement, which can be easily derived from the proof of Theorem \ref{chap3-thm-doda}, 
\begin{equation*}
\begin{aligned}
\expect[\| \bfz_{i}(t) - \bfz_{\rm ave}(t) \|_{\ast}]
\leq
\left( \frac{\sqrt{n} } { 1 - \sigma_2(\mathbf{W}) }  + 2 \right) \sigma d G.
\end{aligned}
\end{equation*}
Thus, the regret bound follows by combining the results in the above two inequalities.
\end{proof}

 \section{Bibliographic Remarks}
 In this chapter, the convergence analysis is based on the construction of the two-point gradient estimators, which can be viewed as the distributed variant of the one in \cite{agarwal-2010-COLT}. The idea of projecting the current decision onto a shrunk decision set is due to \cite{flaxman-2004-one-point}. It is worth noticing that the results presented in this chapter use adaptive shrunk and exploration parameters in the Distributed Online Bandit Gradient Descent and the Distributed Online Bandit Mirror Descent algorithms, as opposed to the fixed ones in \cite{agarwal-2010-COLT,flaxman-2004-one-point,shamir-2017-JMLR}.

Distributed online bandit optimization has a natural connection to zeroth-order optimization, as both rely on feedback from the environment to construct gradient estimators that guide their optimization processes, e.g., \cite{nesterov2017random,duchi2015optimal,liu2020primer,berahas2022theoretical,}. Distributed online bandit optimization involves making sequential decisions in an environment where the objective function may change over time, while zeroth-order optimization focuses on static environments where the objective functions remain fixed. For recent advances in distributed zeroth-order optimization see \cite{YUAN2024111328}.

\chapter{Decisions under Long-term Constraints}
In this chapter, we turn our attention to the important scenario  where the decision set $\calX$ is characterized by a family of convex inequalities: 
\[
\calX = \{ \bfx\in\reals^{d}: g_s(\bfx)\leq 0,\ s = 1,\ldots,p\}
\] 
where without loss of generality we assume $\mathbf{0}\in\calX \subseteq \mathbb{B}_R$. In this case,  agents performing projections onto $\calX$ at each step of an algorithm  can be extremely computationally expensive. 

\section{Long-term Constraints}

To circumvent this computational difficulty, the {\it long-term constraints} (\cite{mahdavi-2012-JMLR})  focus on  constraint satisfactions in the long run rather than in each time-step, i.e., $$
\sum_{t=1}^{T} \sum_{i=1}^{n} \sum_{s=1}^{p} g_s(\bfx_{i}(t))  \leq 0.
$$
This relaxation allows agents to violate the constraints by projecting onto a simpler set that contains $\calX$.  Besides the accumulated regret 
\begin{align*}
\Nreg(j,T)
&:= \sum_{t=1}^{T} \sum_{i=1}^{n} \ell_{i,t}(\mathbf{x}_j(t)) - \min_{\mathbf{x}\in\mathcal{X}} \sum_{t=1}^{T}  \sum_{i=1}^{n} \ell_{i,t}(\mathbf{x})
\label{dis-regret-dfn}
\end{align*}
 at an arbitrarily fixed node $j$, the performance of such an algorithm with relaxed projections  is further characterized by the so-called cumulative absolute constraint violation defined by: (here $\left[a\right]_+ =\max\{ 0,a\}$)
\begin{equation}
\begin{aligned}
\texttt{CACV}(T) = \sum_{t=1}^{T}\sum_{i=1}^{n} \sum_{s=1}^{p} [g_s(\bfx_{i}(t))]_{+}.
\label{cacv-dfn}
\end{aligned}
\end{equation}
\begin{remark}
This definition of constraint violation is more strict (and thus places stronger performance requirements to the system) than those in \cite{mahdavi-2012-JMLR,jenatton-2016-ICML}, as it excludes the case when the violations of infeasible decisions can be compensated by strictly feasible decisions.
\end{remark}

We adopt the following standing assumption for the discussion of this chapter. 
\begin{assumption}\label{chapter5-1}
    (i) The digraph $\mathcal{G}$ is strongly connected, and it admits a doubly stochastic weight matrix $\mathbf{W}$ with the second largest singular value $\sigma_2 (\mathbf{W})<1$; (ii)  The loss functions $\ell_{i,t}$ and the constraint functions $g_s$ are convex, differentiable,
and Lipschitz continuous over $\mathbb{B}_R$ with Lipschitz constant $G$.
\end{assumption}

\section{Full Information Feedback Under Long-term Constraints}
The intuition stems from the standard inequality-constrained convex optimization technique, which takes the inequality constraints into account by augmenting the objective function with a weighted sum of the constraint functions. Specifically,   the following \emph{online regularized Lagrangian function} is associated with each node $i\in\calV$, 
\begin{equation}
\begin{aligned}
&\sfL_{i,t}(\bfx,\bm{\lambda}) := \ell_{i,t}(\bfx) + \sum_{s=1}^{p} [\bm{\lambda}]_s [g_s(\bfx)]_+ - \frac{\beta_t}{2} \| \bm{\lambda} \|^2_2
\label{doo-ltc-ada-Lag}
\end{aligned}
\end{equation}
where $\bm{\lambda} = [ [\bm{\lambda}]_1, \ldots, [\bm{\lambda}]_p ]^{\ts} \in \reals_{+}^{p}$ is the vector of Lagrangian multipliers with $[\bm{\lambda}]_s$ being associated with the $s$th inequality constraint $g_s(\bfx) \leq 0$ and $\beta_t$ is the regularization parameter.

Here the time-varying regularizer $\frac{\beta_t}{2} \| \bm{\lambda} \|^2_2$ is introduced to prevent the dual variables $[\bm{\lambda}]_s$ from being too large.  This is because when $[\bm{\lambda}]_s$ is large, we may encounter a large gradient for the primal variable since $\grad_{\bfx} \sfL_{i,t}(\bfx,\bm{\lambda}) $ is proportional to $[\bm{\lambda}_{i}(t)]_s$, which leads to a large regret bound.  In particular, we note that
$$
\grad_{\bfx} \sfL_{i,t}(\bfx_i(t),\bm{\lambda}_{i}(t))=\grad \ell_{i,t} (\bfx_{i}(t)) + \sum_{s=1}^{p} [\bm{\lambda}_{i}(t)]_s \partial [ g_s(\bfx_{i}(t)) ]_{+}
$$
where $\partial [ g_s(\bfx_{i}(t)) ]_{+}$ can be calculated as follows for $s=1,\ldots,p$:
\begin{align*}
\partial [ g_s(\bfx_{i}(t)) ]_{+}
=
\left\{
\begin{array}{ll}
\grad g_s(\bfx_{i}(t)),        & \mathrm{if}\ g_s(\bfx_{i}(t)) > 0 \\
0 ,                            & \mathrm{otherwise} .
\end{array}
\right.
\end{align*}
The dual update $\bm{\lambda}_{i}(t+1)$  can be calculated explicitly as follows:
\begin{equation}
\begin{aligned}
\left[\bm{\lambda}_{i}(t+1)\right]_{s} &= \frac{[g_s(\bfx_{i}(t+1))]_+}{\beta_t}, \qquad s = 1,\ldots,p .
\label{dual-update-full}
\end{aligned}
\end{equation}

\medskip
\begin{mybox}{Distributed Online Primal-Dual Gradient (\cite{yuan-2021-TAC})}

{\bf Initialize} 
$\bfx_{i}(1) = \mathbf{0}\in\reals^d, \bm{\lambda}_{i}(1) = \mathbf{0}\in\reals^p$, $\eta_1,\ldots,\eta_T > 0$, $\beta_1,\ldots,\beta_T > 0$.

\medskip

For $t=1,\dots,T$ and $i\in\calV$, DO
\begin{itemize}
\item Select $\bfx_i(t)$;
\item Receive  $\ell_{i,t}$ and suffer loss $\ell_{i,t} (\bfx_i(t))$;
\item Compute $\nabla \ell_{i,t}(\bfx_i(t))$ and update:
\begin{equation*}
\begin{aligned}[b]
&\bfy_i(t) 
=
\bfx_i(t)-\eta_t \left( \grad \ell_{i,t} (\bfx_{i}(t))
+ \sum_{s=1}^{p} [\bm{\lambda}_{i}(t)]_s \partial [ g_s(\bfx_{i}(t)) ]_{+} \right) \\
&\bfx_{i}(t+1) 
=
\proj_{\mathbb{B}_R} \left(  \sum\limits_{j=1}^{n}  \mathbf{W}_{ij}  \bfy_j(t) \right) \\
&\bm{\lambda}_{i}(t+1) = \mathop{\arg\max}_{\bm{\lambda}\in\reals^d_{+}}  \sfL_{i,t}((\bfx_{i}(t+1),\bm{\lambda})
\end{aligned}
\end{equation*}
\end{itemize}
\tcblower
\end{mybox}
\medskip 
 
In this Distributed Online Primal-Dual Gradient algorithm, each agent only needs to perform Euclidean projection of its primal decision onto the ball $\mathbb{B}_R$ (which can be carried out by analytical computations due to the structure of a ball), instead of onto the decision space $\calX$.

\subsection{Regret bounds}

\begin{theorem}\label{chap5-thm-LTC}(\textit{Convex Losses}) 
Let Assumption \ref{chapter5-1} hold. There holds along the DOPDG algorithm for $\eta_t = \frac{a}{p G^2 T^{\theta}}$ ($a,\theta\in (0,1)$) and $\beta_t = \frac{1}{T^{\theta}}$ that
\begin{equation*}
\begin{aligned}
\Nreg(j,T)
&\leq
c_{\texttt{ltc}} T^{\max\{\theta,1-\theta\}} \\
\texttt{CACV}(T)
&\leq
c^{\prime}_{\texttt{ltc}} T^{1-\frac{\theta}{2}}
\end{aligned}
\end{equation*}
 where $c_{\texttt{ltc}} = \max\left\{ \frac{4 a^2 n^3 }{(1-a)p} \left(\frac{\sqrt{n}}{1-\sigma_2(\mathbf{W}}) \!+\! 1\right)^2 \!+\! \frac{a n^2}{p} \left(\frac{4\sqrt{n}}{1-\sigma_2(\mathbf{W})} \!+\! 5\right) , \frac{n p G^2 R^2}{2 a} \right\} $ and $c^{\prime}_{\texttt{ltc}} = \frac{n p G R}{\sqrt{2 a (1-a)}} + \sqrt{\frac{a}{1-a}} n + \sqrt{ \frac{2 p G R}{1-a} } n$.
\end{theorem}
\begin{theorem}\label{chap5-thm-LTC-SC}
(\textit{Strongly Convex Losses}) Let Assumption \ref{chapter5-1} hold. Suppose each loss function $\ell_{i,t}$ is $\alpha$-strongly convex.  There holds along the DOPDG algorithm  for $\eta_t = \frac{1}{\alpha t}$ and $\beta_t = \frac{2 p G^2}{\alpha t}$, and any $T\geq 3$ that 
\begin{equation*}
\begin{aligned}
\Nreg(j,T)
&\leq
\bar{c}_{\texttt{ltc}} \log T \\
\texttt{CACV}(T)
&\leq
\bar{c}^{\prime}_{\texttt{ltc}} \log T  + \bar{c}^{\prime\prime}_{\texttt{ltc}} \sqrt{T \log T}
\end{aligned}
\end{equation*}
where $\bar{c}_{\texttt{ltc}} = \frac{1}{\alpha} \left( 8 n^3 G^2 \left(\frac{\sqrt{n}}{1-\sigma_2(\mathbf{W})} + 1\right)^2 + 8 n^2 G^2 \left(\frac{\sqrt{n}}{1-\sigma_2(\mathbf{W})} +1 \right)  + 2 n G^2  \right)$, $\bar{c}^{\prime}_{\texttt{ltc}} =  \frac{4 n p G^2}{\alpha} $, and $\bar{c}^{\prime\prime}_{\texttt{ltc}} =  4 n p G \sqrt{\frac{G R}{\alpha}}  $.
\end{theorem}
\subsection{Proofs}
  To simplify the presentation, we denote:
\begin{equation*}
\begin{aligned}
\grad_{i}(t) &= \grad_{\bfx} \sfL_{i,t}(\bfx_i(t),\bm{\lambda}_{i}(t)) \\
\mathbf{p}_{i}(t) &= \sum\limits_{j=1}^{n}  \mathbf{W}_{ij}  \bfy_j(t).
\end{aligned}
\end{equation*}
We proceed to derive the general expression for $\Delta_{t+1}(\bfx^{\star}) = \sum_{i=1}^{n} \|\bfx_i(t) - \bfx^{\star} \|_2^2  $,
\begin{equation*}
\begin{aligned}
\Delta_{t+1}(\bfx^{\star})  
&= 
\sum_{i=1}^{n} \| \proj_{\mathbb{B}_R} \left(  \mathbf{p}_{i}(t) \right) - \bfx^{\star} \|^2_2
\leq \sum_{i=1}^{n} \| \mathbf{p}_{i}(t) - \bfx^{\star} \|^2_2
\end{aligned}
\end{equation*}
where the inequality follows from the non-expansiveness of the Euclidean projection and $\bfx^{\star} \in \calX \subseteq \mathbb{B}_R$. Expanding the right-hand side, we get
\begin{equation}
\begin{aligned}
&\Delta_{t+1}(\bfx^{\star}) \leq \sum_{i=1}^{n} \left\| \sum\limits_{j=1}^{n} \bfW_{ij} \left( \bfx_{j}(t) - \eta_t \grad_j(t) \right) - \bfx^{\star} \right\|^2_2  \\
&\leq \sum_{i=1}^{n} \sum\limits_{j=1}^{n} \mathbf{W}_{ij} \|  \bfx_{j}(t)  - \bfx^{\star} - \eta_t \grad_j(t)  \|^2_2 \\
&\leq \Delta_{t}(\bfx^{\star}) + \eta_t^2 \sum_{i=1}^{n} \| \grad_i(t)  \|^2_2  - 2 \eta_t \sum_{i=1}^{n}  \left( \sfL_{i,t}(\bfx_i(t),\bm{\lambda}_{i}(t)) - \sfL_{i,t}(\bfx^{\star},\bm{\lambda}_{i}(t)) \right)
\label{chap3-thm-LTC-1}
\end{aligned}
\end{equation}
where we used the double stochasticity of $\mathbf{W}$ and the convexity of $\sfL_{i,t}(\bfx,\bm{\lambda}) $ with respect to $\bfx$. The previous inequality, together with the definition of $\sfL_{i,t}$ in (\ref{doo-ltc-ada-Lag}), further implies
\begin{equation}
\begin{aligned}
&\sum_{i=1}^{n}  \Bigg( \ell_{i,t}(\bfx_i(t)) + \sum_{s=1}^{p} [\bm{\lambda}_{i}(t)]_s [g_s(\bfx_i(t))]_+ - \frac{\beta_t}{2}  \| \bm{\lambda}_{i}(t) \|_2^2  \\
&\qquad- \left( \ell_{i,t}(\bfx^{\star}) + \sum_{s=1}^{p} [\bm{\lambda}_{i}(t)]_s [g_s(\bfx^{\star})]_+ - \frac{\beta_t}{2}  \| \bm{\lambda}_{i}(t) \|_2^2 \right) \Bigg) \\
&\leq   \frac{1}{2 \eta_t}  \left( \Delta_{t}(\bfx^{\star})  -  \Delta_{t+1}(\bfx^{\star}) \right) + \frac{\eta_t}{2} \sum_{i=1}^{n} \| \grad_i(t)  \|_2^2.
\label{chap3-thm-LTC-2}
\end{aligned}
\end{equation}
We proceed to bound $\| \grad_i(t)  \|_2^2$,
\begin{equation}
\begin{aligned}
\| \grad_i(t)  \|_2^2 
&= \left\|  \grad \ell_{i,t} (\bfx_{i}(t)) + \sum_{s=1}^{p} [\bm{\lambda}_{i}(t)]_s \partial [ g_s(\bfx_{i}(t)) ]_{+}  \right\|_2^2 \\
&\leq 2 \|\grad \ell_{i,t} (\bfx_{i}(t))\|^2 + 2 p \sum_{s=1}^{p} [\bm{\lambda}_{i}(t)]_s^2 \| \partial [ g_s(\bfx_{i}(t)) ]_{+}   \|_2^2 \\
&\leq 2 G^2  + 2 p G^2 \sum_{s=1}^{p} [\bm{\lambda}_{i}(t)]_s^2 \\
&= 2 G^2 + 2 p G^2 \sum_{s=1}^{p} \frac{[g_s(\bfx_{i}(t))]_+^2}{\beta_{t-1}^2}
\label{chap3-thm-LTC-3}
\end{aligned}
\end{equation}
where the last inequality follows from the fact that $\ell_{i,t}$ is Lipschitz continuous over $\mathbb{B}_R$ with constant $G$ and the last equality follows from the dual update (\ref{dual-update-full}). Combining the inequalities (\ref{chap3-thm-LTC-2}) and (\ref{chap3-thm-LTC-3}), and using the fact that $[\bm{\lambda}_{i}(t)]_s = \frac{[g_s(\bfx_{i}(t))]_+}{\beta_{t-1}}$, we obtain
\begin{equation}
\begin{aligned}
&\sum_{i=1}^{n}  \left[ \ell_{i,t}(\bfx_i(t)) - \ell_{i,t}(\bfx^{\star}) \right]  \leq 
\frac{1}{2 \eta_t}  \left( \Delta_{t}(\bfx^{\star})  -  \Delta_{t+1}(\bfx^{\star}) \right) + n  G^2 \eta_t \\
&\quad \quad \quad - \sum_{i=1}^{n} \sum_{s=1}^{p} [g_s(\bfx_{i}(t))]_+^2 \left( \frac{1}{\beta_{t-1}} - p G^2 \frac{\eta_t}{\beta_{t-1}^2}  \right).
\label{chap3-thm-LTC-3a}
\end{aligned}
\end{equation}
Summing the inequalities in (\ref{chap3-thm-LTC-3a}) over $t=1,\ldots,T$ and then relating the left-hand side to the regret, we get
\begin{equation}
\begin{aligned}
\Nreg(j,T)
&\leq  
G  \sum_{t=1}^{T} \sum_{i=1}^{n} \| \bfx_i(t) - \bfx_j(t) \|_2 \\
&\quad+
\sum_{t=1}^{T}\frac{1}{2 \eta_t}  \left( \Delta_{t}(\bfx^{\star})  -  \Delta_{t+1}(\bfx^{\star}) \right) + n  G^2 \sum_{i=1}^{n} \eta_t \\
&\quad -  \sum_{t=1}^{T} \sum_{i=1}^{n} \sum_{s=1}^{p} [g_s(\bfx_{i}(t))]_+^2 \left( \frac{1}{\beta_{t-1}} - p G^2 \frac{\eta_t}{\beta_{t-1}^2}  \right).
\label{chap3-thm-LTC-4}
\end{aligned}
\end{equation}
We proceed to upper bound the disagreement $\sum_{t=1}^{T} \sum_{i=1}^{n} \| \bfx_i(t) - \bfx_j(t) \|_2$. Denote:
\begin{equation*}
\begin{aligned}
\mathbf{e}_i^{\proj}(t) = \proj_{\mathbb{B}_R} (\mathbf{p}_{i}(t)) - \mathbf{p}_{i}(t).
\end{aligned}
\end{equation*}
Thus, following the same argument as that of Theorem \ref{chap3-thm-domd}, we get
\begin{equation}
\begin{aligned}
&\sum_{i=1}^{n} \| \bar{\bfx}(t+1) - \bfx_{i}(t+1) \|_2 \\
&\leq \sum_{i=1}^{n} \sum_{s=1}^{t}  \sum_{j=1}^{n} \left|  [\mathbf{W}^{t-s+1}]_{i,j} - 1/n  \right| \eta_s \| \grad_j(s) \|_2 \\
&\quad+ \sum_{i=1}^{n} \sum_{s=1}^{t-1} \sum_{j=1}^{n} \left|  [\mathbf{W}^{t-s}]_{i,j} - 1/n \right| \| \mathbf{e}_j^{\proj}(s) \|_2 + 2 \sum_{i=1}^{n} \| \mathbf{e}_i^{\proj}(t) \|_2.
\label{chap3-thm-LTC-5}
\end{aligned}
\end{equation}
We have the following bound on the term $\sum_{i=1}^{n} \| \mathbf{e}_i^{\proj}(t) \|_2$:
\begin{equation}
\begin{aligned}
\sum_{i=1}^{n} \| \mathbf{e}_i^{\proj}(t) \|_2
&=
\sum_{i=1}^{n} \left\| \proj_{\mathbb{B}_R} (\bfp_{i}(t)) - \bfp_{i}(t) \right\|_2 \\
&\leq 
\sum_{i=1}^{n} \left\| \sum_{j=1}^{n} \mathbf{W}_{ij} \bfx_{j}(t) - \bfp_{i}(t)  \right\|_2    \\
&\leq \eta_t \sum_{i=1}^{n} \sum_{j=1}^{n} \mathbf{W}_{ij}  \| \grad_j(t) \|_2  \\
&= \eta_t \sum_{i=1}^{n}  \| \grad_i(t) \|_2
\label{chap3-thm-LTC-6}
\end{aligned}
\end{equation}
where the first inequality follows by combining the property of the Euclidean projection (that is, $ \| \proj_{\mathbb{B}_R} (\bfx) - \bfx \|_2  \leq \| \bfy - \bfx \|_2$, for any $\bfy \in \mathbb{B}_R$) with the fact that $ \mathbf{W}_{ij} \bfx_{j}(t)  \in \mathbb{B}_R$, the last inequality follows from the double stochasticity of $\mathbf{W}$. Putting the results in (\ref{chap3-thm-LTC-5}) and (\ref{chap3-thm-LTC-6}) together, and recall that $\sum_{i=1}^{n} |  [\mathbf{W}^{t-s}]_{ij}  - 1/n  | \leq \sqrt{n} \sigma_2 (\mathbf{W})^{t-s}$, we obtain
\begin{equation*}
\begin{aligned}
&\sum_{t=1}^{T} \sum_{i=1}^{n} \| \bar{\bfx}(t) - \bfx_{i}(t) \|_2 \\
&\leq
2 \left( \frac{\sqrt{n}}{1-\sigma_2(\mathbf{W})} + 1\right) \sum_{t=1}^{T-1}  \eta_t \sum_{i=1}^{n}  \| \grad_i(t) \|_2 \\
&\leq
2 \left( \frac{ \sqrt{n}}{1-\sigma_2(\mathbf{W})} + 1\right) \sum_{t=1}^{T-1} \eta_t \left( nG +  G \sum_{i=1}^{n} \sum_{s=1}^{p} [g_s(\bfx_i(t)]_+ \frac{1}{\beta_{t-1}} \right)
\end{aligned}
\end{equation*}
where the last inequality follows from the same reasoning as that of (\ref{chap3-thm-LTC-3}). This further implies
\begin{equation}
\begin{aligned}
&\sum_{t=1}^{T} \sum_{i=1}^{n} \| \bfx_{i}(t) - \bfx_{j}(t) \|_2 \\
&\leq
4 n^2 G \left( \frac{\sqrt{n}}{1-\sigma_2(\mathbf{W})} + 1\right) \sum_{t=1}^{T-1} \eta_t \\
&\quad+
4 n G \left( \frac{\sqrt{n}}{1-\sigma_2(\mathbf{W})} + 1\right) \sum_{t=1}^{T-1} \sum_{i=1}^{n} \sum_{s=1}^{p} [g_s(\bfx_i(t)]_+ \frac{\eta_t}{\beta_{t-1}} 
\label{chap3-thm-LTC-6a0}
\end{aligned}
\end{equation}
where we assume without loss of generality that $\beta_0$ be any positive scalar, since $[g_s(\bfx_i(1))]_+ = [g_s(\mathbf{0})]_+ = 0$. This together with (\ref{chap3-thm-LTC-4}) gives
\begin{equation}
\begin{aligned}
\Nreg(j,T)
&\leq  
b_1 \sum_{t=1}^{T-1} \eta_t +
\sum_{t=1}^{T}\frac{1}{2 \eta_t}  \left( \Delta_{t}(\bfx^{\star})  -  \Delta_{t+1}(\bfx^{\star}) \right) \\
&\quad+
b_2 \sum_{t=1}^{T-1} \sum_{i=1}^{n} \sum_{s=1}^{p} [g_s(\bfx_i(t)]_+ \frac{\eta_t}{\beta_{t-1}}  \\
&\quad -  \sum_{t=1}^{T} \sum_{i=1}^{n} \sum_{s=1}^{p} [g_s(\bfx_{i}(t))]_+^2 \left( \frac{1}{\beta_{t-1}} - p G^2 \frac{\eta_t}{\beta_{t-1}^2}  \right).
\label{chap3-thm-LTC-6a}
\end{aligned}
\end{equation}
where $b_1 = n^2 G^2 \left( \frac{4 \sqrt{n} }{1-\sigma_2(\mathbf{W})} +5 \right)$ and $b_2 = 4 n G^2 \left( \frac{\sqrt{n}}{1-\sigma_2(\mathbf{W})} + 1\right)$. 

\medskip

\noindent {\em Proof of Theorem \ref{chap5-thm-LTC}}. Substituting $\eta_t = \frac{a}{p G^2 T^{\theta}}$ and $\beta_t = \frac{1}{T^{\theta}}$ into the previous inequality, we get
\begin{equation*}
\begin{aligned}
\Nreg(j,T)
&\leq  
\frac{a b_1}{p G^2} T^{1-\theta} + \frac{p G^2}{2 a}  \Delta_{1}(\bfx^{\star}) T^{\theta} +
\frac{a b_2}{p G^2} \sum_{t=1}^{T} \sum_{i=1}^{n} \sum_{s=1}^{p} [g_s(\bfx_i(t)]_+ \\
&\quad-
(1-a) T^{\theta} \sum_{t=1}^{T} \sum_{i=1}^{n} \sum_{s=1}^{p} [g_s(\bfx_{i}(t))]_+^2  \\
&\leq
\frac{a b_1}{p G^2} T^{1-\theta} + \frac{p G^2}{2 a}  \Delta_{1}(\bfx^{\star}) T^{\theta} \\
&\quad+
\underbrace{\frac{a b_2}{p G^2} \texttt{CACV}(T) -
\frac{1-a}{p n  T^{1-\theta}} (\texttt{CACV}(T) )^2}_{f(\texttt{CACV}(T))}
\end{aligned}
\end{equation*}
where the last inequality follows from $ ( \sum_{t=1}^{T} \sum_{i=1}^{n} \sum_{s=1}^{p} [g_s(\bfx_{i}(t))]_+ )^2 \leq p n T \sum_{t=1}^{T} \sum_{i=1}^{n} \sum_{s=1}^{p} [g_s(\bfx_{i}(t))]_+^2 $. The maximum of $f(\texttt{CACV}(T))$ can be obtained by some simple algebra,
\begin{equation}
\begin{aligned}
f(\texttt{CACV}(T))
&\leq
\frac{(\frac{a b_2}{p G^2})^2}{4 \frac{(1-a)}{p n  T^{1-\theta}} }
=
\frac{n a^2 b_2^2}{4 (1-a) p G^4}  T^{1-\theta}
\label{chap3-thm-LTC-6b}
\end{aligned}
\end{equation}
which, together with the previous regret estimate, yields the regret upper bound. We are left to bound $\texttt{CACV}(T)$. Summing the inequalities in (\ref{chap3-thm-LTC-3a}) over $t=1,\dots,T$ and combining $\eta_t = \frac{a}{p G^2 T^{\theta}}$ and $\beta_t = \frac{1}{T^{\theta}}$, we get
\begin{equation}
\begin{aligned}
&\sum_{t=1}^{T} \sum_{i=1}^{n}  \left[ \ell_{i,t}(\bfx_i(t)) - \ell_{i,t}(\bfx^{\star}) \right]  \\
&\leq 
\frac{n p G^2 R^2}{2 a} T^{\theta} + \frac{a n}{p} T^{1-\theta}   - (1-a) T^{\theta} \sum_{t=1}^{T} \sum_{i=1}^{n} \sum_{s=1}^{p} [g_s(\bfx_{i}(t))]_+^2 .
\label{chap3-thm-LTC-7}
\end{aligned}
\end{equation}
This together with the fact that $\sum_{t=1}^{T} \sum_{i=1}^{n}  \left[ \ell_{i,t}(\bfx_i(t)) - \ell_{i,t}(\bfx^{\star}) \right] \geq - G \sum_{t=1}^{T} \sum_{i=1}^{n} \| \bfx_i(t) - \bfx^{\star} \|_2 \geq  - 2 n G R T$ gives
\begin{equation*}
\begin{aligned}
\sum_{t=1}^{T} \sum_{i=1}^{n} \sum_{s=1}^{p} [g_s(\bfx_{i}(t))]_+^2
&\leq
\frac{n p G^2 R^2}{2 a (1-a)} + \frac{a n}{(1-a)p} T^{1-2\theta} + \frac{2 n G R}{1-a} T^{1-\theta}.
\end{aligned}
\end{equation*}
Combining this bound with $ ( \sum_{t=1}^{T} \sum_{i=1}^{n} \sum_{s=1}^{p} [g_s(\bfx_{i}(t))]_+ )^2 \leq p n T \sum_{t=1}^{T} \sum_{i=1}^{n} \sum_{s=1}^{p} [g_s(\bfx_{i}(t))]_+^2 $, we obtain the theorem statement. \hfill$\square$

\medskip

\noindent{\em Proof of Theorem  \ref{chap5-thm-LTC-SC}}.  When the loss functions are strongly convex, we can get the following inequality similar to that of (\ref{chap3-thm-LTC-1}),
\begin{equation}
\begin{aligned}
\Delta_{t+1}(\bfx^{\star}) 
&\leq 
(1- \alpha \eta_t ) \Delta_{t}(\bfx^{\star}) + \eta_t^2 \sum_{i=1}^{n} \| \grad_i(t)  \|^2_2 \\
&\quad- 
2 \eta_t \sum_{i=1}^{n}  \left( \sfL_{i,t}(\bfx_i(t),\bm{\lambda}_{i}(t)) - \sfL_{i,t}(\bfx^{\star},\bm{\lambda}_{i}(t)) \right) \\
&\leq 
(1- \alpha \eta_t ) \Delta_{t}(\bfx^{\star}) + \eta_t^2 \sum_{i=1}^{n} \| \grad_i(t)  \|^2_2 \\
&\quad- 
2 \eta_t \sum_{i=1}^{n}  \left( \sfL_{i,t}(\bfx_i(t),\bm{\lambda}) - \sfL_{i,t}(\bfx^{\star},\bm{\lambda}_{i}(t)) \right)
\label{chap3-thm-LTC-8}
\end{aligned}
\end{equation}
where in the last inequality we used $\sfL_{i,t}(\bfx_i(t),\bm{\lambda}_{i}(t)) \geq \sfL_{i,t}(\bfx_i(t),\bm{\lambda}) $ for any $\bm{\lambda} \in \reals^d_{+}$. Combining this with the definition of $\sfL_{i,t}$ in (\ref{doo-ltc-ada-Lag}) and $\| \grad_i(t)  \|^2_2 \leq 2 G^2  + 2 p G^2 \| \bm{\lambda}_{i}(t)\|_2^2$ (according to (\ref{chap3-thm-LTC-3})), we obtain that for any  $\bm{\lambda} \in \reals^d_{+}$, 
\begin{equation}
\begin{aligned}
&\sum_{t=1}^{T} \sum_{i=1}^{n}  \Bigg( \ell_{i,t}(\bfx_i(t)) + \sum_{s=1}^{p} [\bm{\lambda}]_s [g_s(\bfx_i(t))]_+ - \frac{\beta_t}{2}  \| \bm{\lambda} \|_2^2  \\
&\qquad- \left( \ell_{i,t}(\bfx^{\star}) + \sum_{s=1}^{p} [\bm{\lambda}_{i}(t)]_s [g_s(\bfx^{\star})]_+ - \frac{\beta_t}{2}  \| \bm{\lambda}_{i}(t) \|_2^2 \right) \Bigg) \\
&\leq   \sum_{t=1}^{T} \frac{1}{2 \eta_t}  \left( (1- \alpha \eta_t ) \Delta_{t}(\bfx^{\star})  -  \Delta_{t+1}(\bfx^{\star}) \right) \\
&\quad+
n G^2 \sum_{t=1}^{T} \eta_t + p G^2 \sum_{t=1}^{T} \eta_t \sum_{i=1}^{n} \| \bm{\lambda}_{i}(t)\|_2^2 \\
&\leq
\frac{1}{2} \left( \frac{1}{\eta_1} -  \alpha \right) \Delta_{1}(\bfx^{\star}) + \frac{1}{2} \sum_{t=2}^{T} \left( \frac{1}{\eta_t} - \frac{1}{\eta_{t-1}} - \alpha \right) \Delta_{t}(\bfx^{\star}) \\
&\quad-
\frac{1}{2 \eta_T}  \Delta_{T+1}(\bfx^{\star}) + n G^2 \sum_{t=1}^{T} \eta_t + p G^2 \sum_{t=1}^{T} \eta_t \sum_{i=1}^{n} \| \bm{\lambda}_{i}(t)\|_2^2.
\label{chap3-thm-LTC-9}
\end{aligned}
\end{equation}
Substituting the expressions for $\eta_t = \frac{1}{\alpha t}$ and $\beta_t = \frac{2 p G^2}{\alpha t}$ into (\ref{chap3-thm-LTC-9}) and rearranging the term, gives
\begin{equation}
\begin{aligned}
\sum_{s=1}^{p}  h([\bm{\lambda}]_s)  
&\leq
\sum_{t=1}^{T} \sum_{i=1}^{n} \left( \ell_{i,t}(\bfx^{\star}) - \ell_{i,t} (\bfx_i(t)) \right) + n G^2 \sum_{t=1}^{T} \eta_t \\
&\leq
2 n G R T  + \frac{n G^2}{\alpha} (1+\log T )
\label{chap3-thm-LTC-10}
\end{aligned}
\end{equation}
where $h([\bm{\lambda}]_s) = \left( \sum_{t=1}^{T} \sum_{i=1}^{n}  [g_s(\bfx_i(t))]_+ \right) [\bm{\lambda}]_s  - \left( \frac{n}{2} \sum_{t=1}^{T}  \beta_t \right) [\bm{\lambda}]_s^2$ and the last inequality follows from the fact that the loss functions are Lipschitz and the decision space is bounded. Since (\ref{chap3-thm-LTC-10}) holds for any $\bm{\lambda} \in \reals^d_{+}$, we can replace the left-hand side by its maximum value,
\begin{equation}
\begin{aligned}
\max_{\bm{\lambda} \in \reals^d_{+}} \sum_{s=1}^{p}  h([\bm{\lambda}]_s)  
&=
\frac{\sum_{s=1}^{p}  \left( \sum_{t=1}^{T} \sum_{i=1}^{n}  [g_s(\bfx_i(t))]_+ \right)^2}{2 n \sum_{t=1}^{T}  \beta_t } \\
&\geq
\frac{ \left( \texttt{CACV}(T) \right)^2}{2 p n \sum_{t=1}^{T}  \beta_t }.
\label{chap3-thm-LTC-11}
\end{aligned}
\end{equation}
This together with  (\ref{chap3-thm-LTC-10}) gives the cumulative absolute constraint violation estimate. We proceed to derive an upper bound of the regret. To this end, we put the results in (\ref{chap3-thm-LTC-10}) and (\ref{chap3-thm-LTC-11}) together to get
\begin{equation*}
\begin{aligned}
n G^2 \sum_{t=1}^{T} \eta_t - \frac{ \left( \texttt{CACV}(T) \right)^2}{2 p n \sum_{t=1}^{T}  \beta_t }
&\geq
\sum_{t=1}^{T} \sum_{i=1}^{n} \left( \ell_{i,t} (\bfx_i(t))  - \ell_{i,t} (\bfx^{\star})\right) \\
&\geq
\Nreg(j,T) - G \sum_{t=1}^{T} \sum_{i=1}^{n} \| \bfx_{i}(t) - \bfx_{j}(t) \|_2.
\end{aligned}
\end{equation*}
This together with (\ref{chap3-thm-LTC-6a0}) further gives
\begin{equation*}
\begin{aligned}
\Nreg(j,T)
&\leq
b_3 \sum_{t=1}^{T} \eta_t - \frac{ \left( \texttt{CACV}(T) \right)^2}{2 p n \sum_{t=1}^{T}  \beta_t } +
b_2 \sum_{t=1}^{T-1} \sum_{i=1}^{n} \sum_{s=1}^{p} [g_s(\bfx_i(t)]_+ \frac{\eta_t}{\beta_{t-1}} 
\end{aligned}
\end{equation*}
where $b_3 = n G^2 +  4 n^2 G^2 \left( \frac{\sqrt{n}}{1-\sigma_2(\mathbf{W})} + 1\right) $ and $b_2$ is given in (\ref{chap3-thm-LTC-6a}). Thus, by choosing $\eta_t = \frac{1}{\alpha t}$ and $\beta_t = \frac{2 p G^2}{\alpha t}$, it follows that for any $T\geq 3$
\begin{equation*}
\begin{aligned}
\Nreg(j,T)
&\leq
\frac{2b_3}{\alpha} (\log T) - \frac{ \left( \texttt{CACV}(T) \right)^2}{2 p n \sum_{t=1}^{T}  \beta_t } +
\frac{b_2}{2 p G^2} \texttt{CACV}(T)  \\
&\leq
\frac{2b_3}{\alpha} (\log T) + \frac{\left(\frac{b_2}{2 p G^2}\right)^2}{4 \frac{1}{2 p n \sum_{t=1}^{T}  \beta_t}} \\
&\leq
\left( \frac{2b_3}{\alpha} + \frac{n b_2^2}{2 \alpha G^2} \right) \log T
\end{aligned}
\end{equation*}
where the second inequality follows from the same reasoning as that of (\ref{chap3-thm-LTC-6b}). Thus we have proved the theorem.   \hfill$\square$

\section{Bandit Feedback   Under Long-term Constraints}
With bandit feedback,  we investigate the averaged version of the regret and the cumulative absolute constraint violation:
\begin{equation}
\begin{aligned}
\texttt{E-NReg}(j,T)
&:= \sum_{t=1}^{T} \sum_{x=1}^{n} \expect[ \ell_{i,t}(\mathbf{x}_j(t)) ] - \sum_{t=1}^{T}  \sum_{i=1}^{n} \ell_{i,t}(\mathbf{x}^\star)
\label{exp-dis-regret-dfn}
\end{aligned}
\end{equation}
and
\begin{equation}
\begin{aligned}
\texttt{E-CACV}(T):= \sum_{t=1}^{T}\sum_{i=1}^{n} \sum_{s=1}^{p} \expect\left[ [g_s(\bfx_{i}(t))]_{+} \right].
\label{cacv-dfn}
\end{aligned}
\end{equation}

The design and convergence analysis of the algorithm here rely on the \emph{smoothed} version $\widetilde{\sfL}_{i,t}(\bfx,\bm{\lambda})$ of the online regularized Lagrangian function (\ref{doo-ltc-ada-Lag}, \ie, $\widetilde{\sfL}_{i,t}(\bfx,\bm{\lambda})$): for $t\ge 1$,
\begin{equation}
\begin{aligned}
\widetilde{\sfL}_{i,t}(\bfx,\bm{\lambda}) := \widetilde{\ell}_{i,t}(\bfx;\varepsilon) + \sum_{s=1}^{p} [\bm{\lambda}]_s [g_s(\bfx)]_+ - \frac{\beta_t}{2} \| \bm{\lambda} \|^2
\label{doo-ltc-ada-Lag-smoothed}
\end{aligned}
\end{equation}
where $\widetilde{\ell}_{i,t}(\bfx;\varepsilon) = \expect_{\bfv} \left[  \ell_{i,t}(\bfx + \varepsilon \bfv) \right] $ is the smoothed loss function, and $\bfv$ is a vector uniformly distributed over the unit sphere. Based on (\ref{doo-ltc-ada-Lag-smoothed}), we propose the following algorithm, adapted to accommodate for the one-point bandit feedback.

\medskip
\begin{mybox}{Distributed Online Bandit Primal-Dual Gradient (\cite{yuan-2021-TAC})}

{\bf Initialize}
$\bfx_{i}(1) = \mathbf{0}\in\reals^d, \bm{\lambda}_{i}(1) = \mathbf{0}\in\reals^p$, $\eta_1,\ldots,\eta_T > 0$, $\beta_1,\ldots,\beta_T > 0$, $\varepsilon_1,\ldots,\varepsilon_T > 0$, $\pi > 0$.

\medskip

For $t=1,\dots,T$ and $i\in\calV$, DO
\begin{itemize}
\item Select $\bfx_i(t) + \varepsilon_t \bfu_i(t)$ with $\bfu_i(t)$ being randomly and uniformly generated from the unit sphere ($\| \bfu_i(t) \|_2 = 1$);
\item Observe the loss $\ell_{i,t} (\bfx_i(t) + \varepsilon_t \bfu_i(t))$ ;
\item Construct the following \textit{one-point} gradient estimator:
\begin{equation*}
\begin{aligned}
\widetilde{\nabla} \ell_{i,t} (\bfx_i(t))
&=
\frac{d}{\varepsilon_t} \ell_{i,t} ( \bfx_i(t) + \varepsilon_t \bfu_i(t) ) \bfu_i(t)
\end{aligned}
\end{equation*}
and update:
\begin{equation*}
\begin{aligned}[b]
&\bfy_i(t) 
=
\bfx_i(t)-\eta_t \left( \widetilde{\nabla} \ell_{i,t} (\bfx_i(t))
+ \sum_{s=1}^{p} [\bm{\lambda}_{i}(t)]_s \partial [ g_s(\bfx_{i}(t)) ]_{+} \right) \\
&\bfx_{i}(t+1) 
=
\proj_{(1-\pi)\mathbb{B}_R} \left(  \sum\limits_{j=1}^{n}  \mathbf{W}_{ij}  \bfy_j(t) \right) \\
&\bm{\lambda}_{i}(t+1) = \mathop{\arg\max}_{\bm{\lambda}\in\reals^d_{+}}  \sfL_{i,t}((\bfx_{i}(t+1),\bm{\lambda}).
\end{aligned}
\end{equation*}
\end{itemize}
\tcblower
\end{mybox}
\medskip

For the one-point gradient estimator, one has
\begin{equation*}
\begin{array}{lll}
\expect \left[ \widetilde{\nabla} \ell_{i,t} (\mathbf{x}_i(t))  \right]
&=  \mathbb{E} \left[ \frac{d}{\varepsilon_t} \ell_{i,t} \left( \mathbf{x}_i(t) + \varepsilon_t \mathbf{u}_i(t) \right) \mathbf{u}_i(t) \right]   \\
&= \mathbb{E} \Big[ \frac{d}{2 \varepsilon_t} \big[  \ell_{i,t}  (\mathbf{x}_i(t) + \varepsilon_t \mathbf{u}_i(t)) \\
&\qquad\ \ - \ell_{i,t}  (\mathbf{x}_i(t) - \varepsilon_t \mathbf{u}_i(t)) \big] \mathbf{u}_i(t) \Big]
\end{array}
\end{equation*}
which yields a good approximation of the true gradient $\nabla \ell_{i,t} (\mathbf{x}_i(t))$, when $\varepsilon_t$ is sufficiently small and $\ell_{i,t}$ is differentiable at $\mathbf{x}_i(t)$. As in the case of full information feedback,  the dual update $\bm{\lambda}_{i}(t+1)$ can be calculated explicitly according to (\ref{dual-update-full}). The shrinkage parameter $\pi$ is introduced to ensure that the random query point $\bfx_{i}(t) + \varepsilon_t \bfu_{i}(t)$ belongs to the set $\mathbb{B}_R$. Indeed, we have:
\begin{equation*}
\begin{aligned}
\|  \bfx_{i}(t) + \varepsilon_t \bfu_{i}(t) \|_2
&\leq 
\| \bfx_{i}(t) \|_2 + \varepsilon_t \| \bfu_{i}(t) \|_2 \\
&\leq 
(1-\pi) R + \varepsilon_t \\
&\leq
R
\end{aligned}
\end{equation*}
where the second inequality follows from the fact that $\bfx_{i}(t)\in(1-\pi)\mathbb{B}_R$ and $\| \bfu_{i}(t) \|_2 = 1$ and the last inequality holds when $\varepsilon_t \leq \pi R$.

To establish upper bounds on the regret and cumulative constraint violation of our algorithm, we make the following standard assumption on the loss functions $\ell_{i,t}$ (\cite{flaxman-2004-one-point}).
\begin{assumption}\label{chap5-amp-one-point}
The loss functions $\ell_{i,t}$ are uniformly bounded over $\mathbb{B}_R$:
\begin{equation*}
\begin{aligned}
&\max_{i=1,\ldots,n} \max_{t=1,\ldots,T} | \ell_{i,t}(\bfx) | \leq C, \quad \forall \bfx\in\mathbb{B}_R.
\end{aligned}
\end{equation*}
\end{assumption}

\subsection{Regret bounds}
\begin{theorem}\label{chap3-thm-LTC-bandit}(\textit{Convex losses})
Suppose the Assumptions \ref{chapter5-1} and \ref{chap5-amp-one-point} hold. Set
\begin{equation*}
\begin{aligned}
\beta_t = \frac{1}{T^{\theta}}, \quad \eta_t = \frac{a}{p G^2 T^{\theta}},\quad \varepsilon_t = \frac{1}{T^{\gamma}},\quad \pi = \frac{1}{R T^{\gamma} }
\end{aligned}
\end{equation*}
for all $t\ge 1$, where $a,\theta\in(0,1)$ and $\gamma={\theta}/{3}$ . Then the regret and cumulative constraint violation along the Distributed Online Bandit Primal-Dual Gradient algorithm
satisfy for all $T\ge 1$
\begin{equation*}
\begin{aligned}
\texttt{E-NReg}(j,T)
&\leq \tilde{c}_{\texttt{ltc}} T^{\max\{1-\theta/3,\theta \}}, \\
\texttt{E-CACV}(T) 
&\leq  \tilde{c}^{\prime}_{\texttt{ltc}} T^{1-\theta/2},
\end{aligned}
\end{equation*}
where $\tilde{c}_{\texttt{ltc}} = \max\left\{ \frac{4 a^2 n^3}{(1-a) p}  c_{\texttt{net}}^2 + \frac{4 a n^2 C d  }{p G}   c_{\texttt{net}} + \frac{a n C^2 d^2}{p G^2} + 3 n G, \frac{n p G^2 R^2}{2 a} \right\}$ with $c_{\texttt{net}} =  \frac{ \sqrt{n}}{1-\sigma_2(\mathbf{W})} + 1$ and $\tilde{c}^{\prime}_{\texttt{ltc}} = \sqrt{\frac{1}{2 a (1-a)}} n p G R + n \sqrt{\frac{2 p G R}{1-a}} + \sqrt{\frac{a}{1-a}} \frac{n C d}{G}$.
\end{theorem}

\begin{theorem}\label{chap3-thm-LTC-bandit-SC}(\textit{Strongly Convex losses})
Suppose the Assumptions \ref{chapter5-1} and \ref{chap5-amp-one-point} hold. Set
\begin{equation*}
\begin{aligned}
\eta_t = \frac{1}{\alpha t}, \quad \beta_t = \frac{2 p G^2}{\alpha t},\quad \varepsilon_t = \frac{1}{T^{\gamma}},\quad \pi = \frac{1}{R T^{\gamma} }
\end{aligned}
\end{equation*}
for all $t\ge 1$, where $\gamma = 1/3$. Then the regret and cumulative constraint violation along the Distributed Online Bandit Primal-Dual Gradient algorithm satisfy for all $T\ge 3$
\begin{equation*}
\begin{aligned}
\texttt{E-NReg}(j,T) 
&\leq \hat{c}_{\texttt{ltc}} T^{2/3} \log T, \\
\texttt{E-CACV}(T)
&\leq \hat{c}_{\texttt{ltc}}^{\prime} T^{1/3} \log T + \hat{c}_{\texttt{ltc}}^{\prime\prime} \sqrt{ T\log T },
\end{aligned}
\end{equation*}
where $\hat{c}_{\texttt{ltc}}  = 3 n G + \frac{1}{\alpha} \left(8 n^3 G^2  c_{\texttt{net}}^2 +  8 n^2 G C d  c_{\texttt{net}} + 2 n C^2 d^2   \right)$, $\hat{c}_{\texttt{ltc}}^{\prime} = \frac{2 \sqrt{2} p n G C d}{\alpha}$, and $\hat{c}_{\texttt{ltc}}^{\prime\prime} = 2 \sqrt{2} p n G \sqrt{\frac{ G R}{\alpha}}$. 
\end{theorem}

\subsection{Proofs}
The proof relies on the properties of the one-point gradient estimator $\widetilde{\grad} \ell_{i,t} (\bfx_{i}(t))$, which can be viewed as a distributed version of the one in \cite{flaxman-2004-one-point}. In particular, we have the following lemma that characterizes the properties of the one-point gradient estimator and the relation between $\ell_{i,t}(\bfx)$ and its smoothed version $\widetilde{\ell}_{i,t}(\bfx;\varepsilon)$ (cf. (\ref{doo-ltc-ada-Lag-smoothed})).
\begin{lemma}\label{chap5-lem-one-point}
For any $i\in\calV$, the following statements hold. 
\begin{itemize}
\item[(i)]
$\widetilde{\ell}_{i,t}$ is $G$-Lipschitz continuous over $\mathbb{B}_R$;
\item[(ii)]
$\left| \widetilde{\ell}_{i,t} (\bfx;\varepsilon) - \ell_{i,t} (\bfx)   \right| \leq  G \varepsilon, \forall \bfx\in\mathbb{B}_R$;
\item[(iii)]
$\expect \left[  \widetilde{\grad} \ell_{i,t} (\bfx_{i}(t))  \right]  =  \grad \widetilde{\ell}_{i,t} (\bfx_{i}(t);\varepsilon_t)$;
\item[(iv)] Let Assumption \ref{chap5-amp-one-point} hold, then
$\left\| \widetilde{\grad} \ell_{i,t} (\bfx_{i}(t)) \right\|   \leq  \frac{C d}{\varepsilon_t} .$
\end{itemize}
\end{lemma}

\medskip
\noindent {\em Proof of Theorem \ref{chap3-thm-LTC-bandit}}. 
Define
\begin{equation}
\begin{aligned}
\widetilde{\grad}_{i} (t)
&=
\widetilde{\grad} \ell_{i,t} (\bfx_{i}(t)) + \sum_{s=1}^{p} [\bm{\lambda}_{i}(t)]_s \partial [ g_s(\bfx_{i}(t)) ]_{+}.
\label{chap5-thm-LTC-B-1}
\end{aligned}
\end{equation}
It immediately follows from Lemma \ref{chap5-lem-one-point} (iii) that
\begin{equation}
\begin{aligned}
\expect \left[ \widetilde{\grad}_{i} (t) \right]
&=
\expect \left[ \widetilde{\grad} \ell_{i,t} (\bfx_{i}(t)) \right] + \sum_{s=1}^{p} [\bm{\lambda}_{i}(t)]_s \partial [ g_s(\bfx_{i}(t)) ]_{+} \\
&=
\grad \widetilde{\ell}_{i,t} (\bfx_{i}(t);\varepsilon_t)  + \sum_{s=1}^{p} [\bm{\lambda}_{i}(t)]_s \partial [ g_s(\bfx_{i}(t)) ]_{+}.
\label{chap5-thm-LTC-B-2}
\end{aligned}
\end{equation}
Following similar arguments as those used in the proof of Theorem \ref{chap5-thm-LTC}, we have
\begin{equation}
\begin{aligned}
\sum_{i=1}^{n} \| \bfx_{i}(t+1) - \bfx^{\star}_\pi \|_2^2 
&= \sum_{i=1}^{n} \|  \bfx_{i}(t)  - \bfx^{\star}_\pi  \|^2 + \eta_t^2 \sum_{i=1}^{n} \big\| \widetilde{\grad}_i(t)  \big\|_2^2 \\
&\quad- 2 \eta_t \sum_{i=1}^{n}  \widetilde{\grad}_i(t)^{\ts} (\bfx_{i}(t)  - \bfx^{\star}_{\pi} )
\label{chap5-thm-LTC-B-3}
\end{aligned}
\end{equation}
where $\bfx^{\star}_\pi = (1-\pi)\bfx^{\star} \in (1-\pi) \calX \subseteq (1-\pi) \mathbb{B}_R$. Taking the expectation on both sides of (\ref{chap5-thm-LTC-B-3}) and using (\ref{chap5-thm-LTC-B-2}), yields
\begin{equation}
\begin{aligned}
&\sum_{i=1}^{n}  \expect \left[ \widetilde{\sfL}_{i,t}(\bfx_i(t),\bm{\lambda}_{i}(t)) - \widetilde{\sfL}_{i,t}(\bfx^{\star}_{\pi},\bm{\lambda}_{i}(t)) \right]  \\
&\leq 
\frac{\overline{\Delta}_t(\bfx^{\star}_\pi) - \overline{\Delta}_{t+1}(\bfx^{\star}_\pi) ] }{2 \eta_t} + \frac{\eta_t}{2} \sum_{i=1}^{n} \expect\left[ \big\| \tilde{\grad}_i(t)  \big\|_2^2\right]
\label{chap5-thm-LTC-B-4}
\end{aligned}
\end{equation}
where we denote $\overline{\Delta}_t(\bfx^{\star}_\pi) = \sum_{i=1}^{n} \expect [ \| \bfx_{i}(t) - \bfx^{\star}_{\pi} \|^2 ]$. Using the definition (\ref{doo-ltc-ada-Lag-smoothed}), the left-hand side on (\ref{chap5-thm-LTC-B-4}) becomes
\begin{equation}
\begin{aligned}
&\sum_{i=1}^{n}  \expect  \left[ \widetilde{\ell}_{i,t}(\bfx_i(t);\varepsilon_t) + \sum_{s=1}^{p} [\bm{\lambda}_{i}(t)]_s [g_s(\bfx_i(t))]_+ - \frac{\beta_t}{2}  \| \bm{\lambda}_{i}(t) \|_2^2   \right.  \\
&\left. \qquad- \left( \tilde{\ell}_{i,t}(\bfx^{\star}_{\pi};\varepsilon_t) + \sum_{s=1}^{p} [\bm{\lambda}_{i}(t)]_s [g_s(\bfx^{\star}_{\pi})]_+ - \frac{\beta_t}{2}  \| \bm{\lambda}_{i}(t) \|_2^2 \right) \right] \\
&= \sum_{i=1}^{n}  \expect \left[ \widetilde{\ell}_{i,t}(\bfx_i(t);\varepsilon_t) -  \widetilde{\ell}_{i,t}(\bfx^{\star}_{\pi};\varepsilon_t) \right] + \sum_{i=1}^{n} \sum_{s=1}^{p} \frac{ \expect \big[ [g_s(\bfx_i(t))]_+^2 \big] }{\beta_{t-1}}
\label{chap5-thm-LTC-B-5}
\end{aligned}
\end{equation}
where the equality follows from $[g_s(\bfx^{\star}_{\pi})]_+ = 0$, because $\bfx^{\star}_{\pi} \in (1-\pi)\calX$ and $\calX$ contains the origin. In addition, it follows from (\ref{chap5-thm-LTC-B-1}) and Lemma \ref{chap5-lem-one-point}(iv) that
\begin{equation}
\begin{aligned}[b]
\expect\left[ \big\| \widetilde{\grad}_i(t)  \big\|_2^2\right]
&= 
\expect\left[ \Big\|  \widetilde{\grad } \ell_{i,t} (\bfx_{i}(t)) + \sum_{s=1}^{p} [\bm{\lambda}_{i}(t)]_s \partial [ g_s(\bfx_{i}(t)) ]_{+}  \Big\|_2^2 \right]  \\
&\leq 2 \expect \left[ \|\widetilde{\grad} \ell_{i,t} (\bfx_{i}(t))\|_2^2 \right] + 2 p G^2 \sum_{s=1}^{p} \expect\left[ [\bm{\lambda}_{i}(t)]_s^2 \right] \\
&\leq 2 C^2 d^2 \frac{1}{\varepsilon_t^2}  + 2 p G^2 \sum_{s=1}^{p} \frac{\expect\big[ [g_s(\bfx_{i}(t))]_+^2 \big]}{\beta_{t-1}^2}.
\label{chap5-thm-LTC-B-6}
\end{aligned}
\end{equation}
This, combined together (\ref{chap5-thm-LTC-B-4}) and (\ref{chap5-thm-LTC-B-5}), gives
\begin{equation}
\begin{aligned}
&\sum_{i=1}^{n}  \expect \left[ \widetilde{\ell}_{i,t}(\bfx_i(t);\varepsilon_t) -  \widetilde{\ell}_{i,t}(\bfx^{\star}_{\pi};\varepsilon_t) \right]  \\
&\leq n  C^2 d^2 \frac{\eta_t}{\varepsilon_t^2} + \frac{\overline{\Delta}_t(\bfx^{\star}_\pi) - \overline{\Delta}_{t+1}(\bfx^{\star}_\pi)  }{2 \eta_t}  \\
&\quad- \sum_{i=1}^{n} \sum_{s=1}^{p} \expect\left[ [g_s(\bfx_{i}(t))]_+^2 \right] \left( \frac{1}{\beta_{t-1}} - p G^2 \frac{\eta_t}{\beta_{t-1}^2}  \right).
\label{chap5-thm-LTC-B-7}
\end{aligned}
\end{equation}
We proceed to bound the left-hand side on (\ref{chap5-thm-LTC-B-7}),
\begin{equation}
\begin{aligned}
&\widetilde{\ell}_{i,t}(\bfx_i(t);\varepsilon_t) -  \widetilde{\ell}_{i,t}(\bfx^{\star}_{\pi};\varepsilon_t)  \\
&\geq \ell_{i,t}(\bfx_i(t)) -  \ell_{i,t}(\bfx^{\star}_{\pi})  - 2 G \varepsilon_t \\
&\geq \ell_{i,t}(\bfx_i(t)) -  \ell_{i,t}(\bfx^{\star})  - G R \pi - 2 G \varepsilon_t
\label{chap5-thm-LTC-B-8}
\end{aligned}
\end{equation}
where the first inequality follows from Lemma \ref{chap5-lem-one-point}(ii) and the last inequality follows from the fact that $\ell_{i,t}$ is $G$-Lipschitz and $\| \bfx^{\star} \|_2 \leq R$. Summing the inequalities in (\ref{chap5-thm-LTC-B-7}) over $t=1,\ldots,T$ and using (\ref{chap5-thm-LTC-B-8}), we get
\begin{equation}
\begin{aligned}
&\sum_{t=1}^{T} \sum_{i=1}^{n}  \expect \left[ \ell_{i,t}(\bfx_i(t)) -  \ell_{i,t}(\bfx^{\star}) \right]  \\
&\leq   n G R \pi T +  2 n G \sum_{t=1}^{T} \varepsilon_t    +  n  C^2 d^2 \sum_{t=1}^{T} \frac{\eta_t}{\varepsilon_t^2} \\
&\quad+ \sum_{t=1}^{T} \frac{\overline{\Delta}_t(\bfx^{\star}_\pi) - \overline{\Delta}_{t+1}(\bfx^{\star}_\pi)  }{2 \eta_t}  \\
&\quad- \sum_{t=1}^{T} \sum_{i=1}^{n} \sum_{s=1}^{p} \expect\left[ [g_s(\bfx_{i}(t))]_+^2 \right] \left( \frac{1}{\beta_{t-1}} - p G^2 \frac{\eta_t}{\beta_{t-1}^2}  \right).
\label{chap5-thm-LTC-B-9}
\end{aligned}
\end{equation}
The left-hand side can be related to the regret via the Lipschitz continuity of the loss function,
\begin{equation}
\begin{aligned}
&\sum_{t=1}^{T} \sum_{i=1}^{n}  \expect \left[ \ell_{i,t}(\bfx_i(t)) -  \ell_{i,t}(\bfx^{\star}) \right]  \\
&\geq
\texttt{E-NReg}(j,T) - G \sum_{t=1}^{T} \sum_{i=1}^{n}  \expect \left[ \| \bfx_i(t) -  \bfx_j(t)\|_2  \right]
\label{chap5-thm-LTC-B-10}
\end{aligned}
\end{equation}
and the disagreement can be upper bounded similar to that of (\ref{chap3-thm-LTC-6a0}),
\begin{equation}
\begin{aligned}
&\sum_{t=1}^{T} \sum_{i=1}^{n} \expect \left[ \| \bfx_{i}(t)  - \bfx_{j}(t) \|_2 \right] \\
&\leq
4 n \left( \frac{\sqrt{n}}{1-\sigma_2(\mathbf{W})} + 1\right) \sum_{t=1}^{T-1}  \eta_t \sum_{i=1}^{n} \expect \big[  \| \widetilde{\grad}_i(t) \|_2  \big]\\
&\leq
4 n^2 C d  \left( \frac{ \sqrt{n}}{1-\sigma_2(\mathbf{W})} + 1\right) \sum_{t=1}^{T-1} \frac{\eta_t}{\varepsilon_t} \\
&\quad
+ 4 n G \left( \frac{ \sqrt{n}}{1-\sigma_2(\mathbf{W})} + 1\right) \sum_{t=1}^{T-1} \sum_{i=1}^{n} \sum_{s=1}^{p} \expect \left[ [g_s(\bfx_i(t)]_+ \right] \frac{\eta_t}{\beta_{t-1}} 
\label{chap5-thm-LTC-B-11}
\end{aligned}
\end{equation}
where the second inequality follows from the same reasoning as that of (\ref{chap5-thm-LTC-B-6}). Combining the inequalities in (\ref{chap5-thm-LTC-B-9}), (\ref{chap5-thm-LTC-B-10}), and (\ref{chap5-thm-LTC-B-11}), we get
\begin{equation}
\begin{aligned}
&\texttt{E-NReg}(j,T) \\
&\leq   n G R \pi T +  2 n G \sum_{t=1}^{T} \varepsilon_t   +
b_4 \sum_{t=1}^{T-1} \frac{\eta_t}{\varepsilon_t}  \\
&\quad+  
n  C^2 d^2 \sum_{t=1}^{T} \frac{\eta_t}{\varepsilon_t^2}+ \sum_{t=1}^{T} \frac{\overline{\Delta}_t(\bfx^{\star}_\pi) - \overline{\Delta}_{t+1}(\bfx^{\star}_\pi)  }{2 \eta_t}  \\
&\quad+
b_2 \sum_{t=1}^{T-1} \sum_{i=1}^{n} \sum_{s=1}^{p} \expect \left[ [g_s(\bfx_i(t)]_+ \right] \frac{\eta_t}{\beta_{t-1}}  \\
&\quad- \sum_{t=1}^{T} \sum_{i=1}^{n} \sum_{s=1}^{p} \expect\left[ [g_s(\bfx_{i}(t))]_+^2 \right] \left( \frac{1}{\beta_{t-1}} - p G^2 \frac{\eta_t}{\beta_{t-1}^2}  \right)
\label{chap5-thm-LTC-B-12}
\end{aligned}
\end{equation}
where $b_4 = 4 n^2 G C d  \left( \frac{ \sqrt{n}}{1-\sigma_2(\mathbf{W})} + 1\right)$ and $b_2$ is given in (\ref{chap3-thm-LTC-6a}). Substituting $\beta_t = \frac{1}{T^{\theta}}$, $\eta_t = \frac{a}{p G^2 T^{\theta}}$, $\varepsilon_t = \frac{1}{T^{\gamma}}$ and $\pi = \frac{1}{R T^{\gamma}}$ into the previous inequality and following an argument similar to that of the proof of Theorem \ref{chap5-thm-LTC}, we arrive at
\begin{equation}
\begin{aligned}
&\texttt{E-NReg}(j,T) \\
&\leq   3 n G T^{1-\gamma} + \frac{a b_4}{p G^2} T^{1-\theta+\gamma} + \frac{a n C^2 d^2}{p G^2} T^{1-\theta+2\gamma}  \\
&\quad+ 
\frac{n p G^2 R^2}{2 a} T^{\theta} +  \frac{a b_2}{p G^2} \texttt{E-CACV}(T) - \frac{1-a}{p n T^{1-\theta}} (\texttt{E-CACV}(T))^2 \\
&\leq   3 n G T^{1-\gamma} + \frac{a b_4}{p G^2} T^{1-\theta+\gamma} + \frac{a n C^2 d^2}{p G^2} T^{1-\theta+2\gamma}  \\
&\quad+ 
\frac{n p G^2 R^2}{2 a} T^{\theta} +  \frac{a^2 n b_2^2}{4 (1-a) p G^4}  T^{1-\theta}
\label{chap5-thm-LTC-B-13}
\end{aligned}
\end{equation}
where in the first inequality we used $( \sum_{t=1}^{T-1} \sum_{i=1}^{n} \sum_{s=1}^{p} \expect \left[ [g_s(\bfx_i(t)]_+ \right])^2 \leq p n T \sum_{t=1}^{T} \sum_{i=1}^{n} \sum_{s=1}^{p} \expect\left[ [g_s(\bfx_{i}(t))]_+^2 \right]$, due to Jensen's inequality, and in the last inequality we recalled (\ref{chap3-thm-LTC-6b}). By examining the regret upper bound we find that the optimal choice of $\theta$ and $\gamma$ must satisfy  $\gamma = \frac{\theta}{3}$. This gives the desired regret bound.  We are ready to bound the $\texttt{E-CACV}$. It follows from (\ref{chap5-thm-LTC-B-7}) that
\begin{equation}
\begin{aligned}
&\sum_{t=1}^{T} \sum_{i=1}^{n} \sum_{s=1}^{p} \expect\left[ [g_s(\bfx_{i}(t))]_+^2 \right] \left( \frac{1}{\beta_{t-1}} - p G^2 \frac{\eta_t}{\beta_{t-1}^2}  \right) \\
&\leq
\sum_{t=1}^{T} \sum_{i=1}^{n}  \expect \left[ \widetilde{\ell}_{i,t}(\bfx^{\star}_{\pi};\varepsilon_t) - \widetilde{\ell}_{i,t}(\bfx_i(t);\varepsilon_t) \right]  \\
&\quad+
n  C^2 d^2 \sum_{t=1}^{T} \frac{\eta_t}{\varepsilon_t^2} + \sum_{t=1}^{T} \frac{\overline{\Delta}_t(\bfx^{\star}_\pi) - \overline{\Delta}_{t+1}(\bfx^{\star}_\pi)  }{2 \eta_t}  \\
&\leq 
2 n G R T + n  C^2 d^2 \frac{\eta_t}{\varepsilon_t^2} + \sum_{t=1}^{T} \frac{\overline{\Delta}_t(\bfx^{\star}_\pi) - \overline{\Delta}_{t+1}(\bfx^{\star}_\pi)  }{2 \eta_t}
\label{chap5-thm-LTC-B-14}
\end{aligned}
\end{equation}
where the last inequality follows from Lemma \ref{chap5-lem-one-point}(i). Dividing both sides by $\left( \frac{1}{\beta_{t-1}} - p G^2 \frac{\eta_t}{\beta_{t-1}^2}  \right)$ and using $\beta_t = \frac{1}{T^{\theta}}$, $\eta_t = \frac{a}{p G^2 T^{\theta}}$, and $\varepsilon_t = \frac{1}{T^{\gamma}}$, we get 
\begin{equation*}
\begin{aligned}
&\sum_{t=1}^{T} \sum_{i=1}^{n} \sum_{s=1}^{p} \expect\left[ [g_s(\bfx_{i}(t))]_+^2 \right]  \\
&\leq
\frac{n p G^2 R^2}{2 a (1-a)} + \frac{2 n G R}{1-a} T^{1-\theta} + \frac{a n C^2 d^2}{(1-a) p G^2} T^{1-2\theta+2\gamma}.
\end{aligned}
\end{equation*}
Thus, the stated $\texttt{E-CACV}$ bound can be obtained by applying the following inequality to the previous one,  
\[
\left( \sum_{t=1}^{T-1} \sum_{i=1}^{n} \sum_{s=1}^{p} \expect \left[ [g_s(\bfx_i(t)]_+ \right] \right)^2 \leq p n T \sum_{t=1}^{T} \sum_{i=1}^{n} \sum_{s=1}^{p} \expect\left[ [g_s(\bfx_{i}(t))]_+^2 \right].
\]

\medskip

\noindent {\em Proof of Theorem \ref{chap3-thm-LTC-bandit-SC}}. 
When the loss functions are strongly convex, we first claim that this strong convexity implies the strong convexity of their smoothed variants $\widetilde{\ell}_{i,t}$ with the same constant $\alpha$. This fact leads us to the following bound that is analogous to the proof of Theorem \ref{chap5-thm-LTC-SC}:
\begin{equation}
\begin{aligned}
&\sum_{t=1}^{T} \sum_{i=1}^{n}  \expect \left[ \widetilde{\sfL}_{i,t}(\bfx_i(t),\bm{\lambda}_{i}(t)) - \widetilde{\sfL}_{i,t}(\bfx^{\star},\bm{\lambda}_{i}(t)) \right] \\
&\leq 
\sum_{t=1}^{T}  \frac{\eta_t}{2} \sum_{i=1}^{n} \expect\left[ \big\| \widetilde{\grad}_i(t)  \big\|_2^2  \right].
\label{chap5-thm-LTC-B-15}
\end{aligned}
\end{equation}
In the same way, we can replace the left-hand side on (\ref{chap5-thm-LTC-B-15}) by the following, because $\bm{\lambda}_{i}(t)$ is the maximizer of $\widetilde{\sfL}_{i,t}((\bfx_{i}(t),\bm{\lambda})$ over $\bm{\lambda} \in\reals^p_{+}$:
\begin{equation}
\begin{aligned}
&\sum_{t=1}^{T} \sum_{i=1}^{n}  \expect \left[ \widetilde{\sfL}_{i,t}(\bfx_i(t),\bm{\lambda}) - \tilde{\sfL}_{i,t}(\bfx^{\star}_\pi,\bm{\lambda}_{i}(t)) \right]  \\
&=
\sum_{t=1}^{T} \sum_{i=1}^{n}  \expect \Bigg[ \widetilde{\ell}_{i,t}(\bfx_i(t)) + \sum_{s=1}^{p} [\bm{\lambda}]_s [c_s(\bfx_i(t))]_+ - \frac{\beta_t}{2}  \| \bm{\lambda}\|_2^2 \\
&\quad-
\left( \widetilde{\ell}_{i,t}(\bfx^{\star}_\pi) + \sum_{s=1}^{p} [\bm{\lambda}_{i}(t)]_s [c_s(\bfx^{\star}_\pi)]_+ - \frac{\beta_t}{2}  \| \bm{\lambda}_{i}(t) \|_2^2 \right) \Bigg] \\
&=
\sum_{t=1}^{T} \sum_{i=1}^{n}  \expect \left[ \widetilde{\ell}_{i,t}(\bfx_i(t)) - \widetilde{\ell}_{i,t}(\bfx^{\star}_\pi) \right] + \expect\left[ \sum_{s=1}^{p}  h([\bm{\lambda}]_s)  \right] \\
&\quad+
\frac{1}{2} \sum_{t=1}^{T} \sum_{i=1}^{n} \beta_t \expect\left[ \| \bm{\lambda}_{i}(t)\|_2^2 \right]
\label{chap5-thm-LTC-B-16}
\end{aligned}
\end{equation}
where $h([\bm{\lambda}]_s)$ is given in (\ref{chap3-thm-LTC-10}). In addition, it follows from (\ref{chap5-thm-LTC-B-6}) that
\begin{equation}
\begin{aligned}
\expect\left[ \big\| \widetilde{\grad}_i(t)  \big\|_2^2\right]
&\leq 2 C^2 d^2 \frac{1}{\varepsilon_t^2} + 2 p G^2  \expect\left[ \| \bm{\lambda}_{i}(t)\|_2^2 \right] .
\label{chap5-thm-LTC-B-17}
\end{aligned}
\end{equation}
Combining the inequalities in (\ref{chap5-thm-LTC-B-15}),  (\ref{chap5-thm-LTC-B-16}), (\ref{chap5-thm-LTC-B-17}) and using the expressions of $\beta_t = \frac{2 p G^2}{\alpha t}$, $\eta_t = \frac{1}{\alpha t}$, and $\varepsilon_t = \frac{1}{T^{\gamma}}$, we find that for all $\bm{\lambda} \in\reals^p_{+}$ and $T\geq 3$,
\begin{equation}
\begin{aligned}[b]
\expect\left[ \sum_{s=1}^{p}  h([\bm{\lambda}]_s)  \right]
&\leq 
\sum_{t=1}^{T} \sum_{i=1}^{n}  \expect \left[ \widetilde{\ell}_{i,t}(\bfx^{\star}_\pi) - \widetilde{\ell}_{i,t}(\bfx_i(t)) \right] + n C^2 d^2 \sum_{t=1}^{T} \frac{\eta_t}{\varepsilon_t^2}  \\
&\leq 2 n G R T + \frac{n C^2 d^2}{\alpha} T^{2\gamma} \sum_{t=1}^{T} \frac{1}{t} \\
&\leq 2 n G R T +  \frac{2 n C^2 d^2}{\alpha} T^{2\gamma} \log T
\label{chap5-thm-LTC-B-18}
\end{aligned}
\end{equation}
where the second inequality follows from Lemma \ref{chap5-lem-one-point}(i) and the last inequality from $\sum_{t=1}^{T} \frac{1}{t} \leq 1 + \log T \leq 2 \log T$ for any $T\geq 3$. Substituting $\bm{\lambda} = \bm{\lambda}^\star$, the maximizer of $\sum_{s=1}^{p}  h([\bm{\lambda}]_s) $ over $\bm{\lambda} \in\reals^p_{+}$, into (\ref{chap5-thm-LTC-B-18}), the left-hand side on (\ref{chap5-thm-LTC-B-18}) becomes
\begin{equation}
\begin{aligned}
\expect \left[ \sum_{s=1}^{p}  h([\bm{\lambda}^\star]_s) \right]
&= \sum_{s=1}^{p}  \frac{\expect\left[ \left( \sum_{t=1}^{T} \sum_{i=1}^{n}  [g_s(\bfx_i(t))]_+ \right)^2 \right]}{ 2 n \sum_{t=1}^{T} \beta_t }  \\
&\geq \frac{ \left( \sum_{t=1}^{T} \sum_{i=1}^{n} \sum_{s=1}^{p}  \expect\left[  [g_s(\bfx_i(t))]_+ \right]  \right)^2}{ 2 p n \sum_{t=1}^{T} \beta_t }
\label{chap5-thm-LTC-B-19}
\end{aligned}
\end{equation}
where we used Jensen's inequality. This together with (\ref{chap5-thm-LTC-B-18}) yields
\begin{equation*}
\begin{aligned}
\sum_{t=1}^{T} \sum_{i=1}^{n} \sum_{s=1}^{p}  \expect\left[  [g_s(\bfx_i(t))]_+ \right]
&\leq 
2 \sqrt{2} p n G \sqrt{\frac{ G R}{\alpha}} \sqrt{T \log(T)}  \\
&\quad+ 
\frac{2 \sqrt{2} p n G C d}{\alpha} T^{1/3} \log(T)
\end{aligned}
\end{equation*}
where we used $\gamma = 1/3$.  We now turn our attention to the regret bound. It follows from (\ref{chap5-thm-LTC-B-18}) and (\ref{chap5-thm-LTC-B-19}) that
\begin{equation*}
\begin{aligned}
\sum_{t=1}^{T}\sum_{i=1}^{N}\expect \left[ \widetilde{\ell}_{i,t}(\bfx_i(t)) - \widetilde{\ell}_{i,t}(\bfx^{\star}_\pi)  \right] 
&\leq  
n C^2 d^2 \sum_{t=1}^{T} \frac{\eta_t}{\varepsilon_t^2} - \frac{  \left( \texttt{E-CACV}(T)  \right)^2 }{ 2 p n \sum_{t=1}^{T} \beta_t }.
\end{aligned}
\end{equation*}
This, combined with (\ref{chap5-thm-LTC-B-8}), further leads to
\begin{equation}
\begin{aligned}[b]
& \sum_{t=1}^{T}\sum_{i=1}^{n}\expect \left[ \ell_{i,t}(\bfx_i(t)) - \ell_{i,t}(\bfx^{\star})  \right]  \\
&\leq
n G R \pi T +  2 n G \sum_{t=1}^{T} \varepsilon_t + n C^2 d^2 \sum_{t=1}^{T} \frac{\eta_t}{\varepsilon_t^2}  - \frac{  \left( \texttt{E-CACV}(T)  \right)^2 }{ 2 p n \sum_{t=1}^{T} \eta_t }.
\label{THM-main-bandit-sc-6}
\end{aligned}
\end{equation}
Then, following similar arguments as those used in the proof of Theorem \ref{chap5-thm-LTC-SC} and referring to (\ref{chap5-thm-LTC-B-11}) for the disagreement estimate, we find that
\begin{equation*}
\begin{aligned}
&\texttt{E-NReg}(j,T) \\
&\leq  
n G R \pi T +  2 n G \sum_{t=1}^{T} \varepsilon_t + b_4 \sum_{t=1}^{T} \frac{\eta_t}{\varepsilon_t} \\
&\quad+
n C^2 d^2 \sum_{t=1}^{T} \frac{\beta_t}{\varepsilon_t^2} + \frac{b_2}{2 p G^2} \texttt{E-CACV}(T) - \frac{  \left( \texttt{E-CACV}(T)  \right)^2 }{ 2 p n \sum_{t=1}^{T} \eta_t } \\
&\leq 
n G R \pi T +  2 n G \sum_{t=1}^{T} \varepsilon_t + b_4 \sum_{t=1}^{T} \frac{\eta_t}{\varepsilon_t} +
n C^2 d^2 \sum_{t=1}^{T} \frac{\beta_t}{\varepsilon_t^2} 
+ \frac{n b_2^2}{8 p G^4}   \sum_{t=1}^{T}  \beta_t.
\end{aligned}
\end{equation*}
This, together with the expressions of the parameters, gives
\begin{equation*}
\begin{aligned}
&\texttt{E-NReg}(j,T) \\
&\leq  
3 n G T^{1-\gamma} + \frac{2 b_4}{\alpha} T^{\gamma} \log T + \frac{2 n C^2 d^2}{\alpha} T^{2\gamma} \log T + \frac{n b_2^2}{2 \alpha G^2} \log T.
\end{aligned}
\end{equation*}
Ignoring the logarithmic term, the choice of $\gamma$ with the best scaling in $T$ is $\gamma = 1/3$. The theorem is proved.\hfill$\square$

\section{Bibliographic Remarks}
The results presented in this chapter are collected from \cite{yuan-2021-TAC}. The study of online convex optimization with long-term constraints was proposed in the seminal work of \cite{mahdavi-2012-JMLR}, where an efficient online convex-concave optimization algorithm that achieves $\mathcal{O}(\sqrt{T})$ regret bound and $\mathcal{O}(T^{3/4})$ bound on the violation of constraints was proposed. \cite{jenatton-2016-ICML} proposed an adaptive online algorithm where the step sizes are different for the primal/dual variables and depend on the round $t$, and established $\mathcal{O}(T^{\max\{ \beta,1-\beta \}})$ and $\mathcal{O}(T^{1-\beta/2})$ ($\beta\in(0,1)$ is some user-defined trade-off parameter) bound on the regret and constraint violations, respectively. \cite{yuan-2018-NIPS} further developed an online primal-dual optimization algorithm based on the so-called adaptive regularized Lagrangian and provided a refined bound on the constraint violation in absolute form. The aforementioned works  \cite{mahdavi-2012-JMLR}, \cite{jenatton-2016-ICML} and \cite{yuan-2018-NIPS} are centralized algorithms. 
Distributed or centralized online convex optimization with long-term constraints remains an interesting and active area of research, see \cite{chen2018bandit,liakopoulos2019cautious,bernstein2019online,paternain2019constrained,castiglioni2022unifying} for recent developments. On a broad scale, the study of long-term constraints is also related to coupled inequality constraints (see, \eg, \cite{li2020distributed,yi2020distributed-tsp,yi2020distributed-tac,li2023survey}).

\chapter{Multi-agent Online Linear Regressions}
In this chapter, we move to a special class of online optimization problems, online linear regressions, for multi-agent systems. Over the communication graph $\mathcal{G}=(\mathcal{V},\mathcal{E})$, each node $i\in \mathcal{V}$ is associated with a sequence of covariate vectors and corresponding outcomes
$$\{ (\bmh_{i}(1),y_{i}(1)),\ldots ,(\bmh_{i}(T),y_i(T))\}\subseteq (\mathbb{R}^d\times\mathbb{R})^T.$$
In each round, node $i$ first proposes a linear predictor parametrized by $\bmx_i(t)$ within the decision set ${\cal K}$, a convex subset of $\mathbb{R}^d$, and experiences a quadratic loss $$\sum_{j=1}^n{1\over 2}\Big(\bmh_j(t)^\tp \bmx_i(t)-y_j(t)\Big)^2.
$$
Node $i$ can then update its predictor depending on the local feedback and on the information received from neighboring nodes, i.e., from nodes in $\mathcal{N}_i=\big\{j:(j,i)\in\mathcal{E}\big\}$.

The objective is to design distributed regression algorithms so that each node holds a predictor accurately fitting the {\it network-wide} data. The performance of such an algorithm is assessed, at node $j$, through its regret, defined by:
\begin{equation}
\begin{aligned}[b]
\Nreg_{\mathrm{LS}}(j,T)  := \sum_{t=1}^{T}  \sum_{i=1}^{n} \ell_{i,t}(\bmx_{j}(t)) - \sum_{t=1}^{T}  \sum_{i=1}^{n} \ell_{i,t}(\bmx^\star_{\mathrm{LS}}),
\label{regret-LS}
\end{aligned}
\end{equation}
where $\bmx^\star_{\mathrm{LS}}$ denotes the   offline {\it network-wide} optimal linear predictor:
$$
\bmx^\star_{\mathrm{LS}} \triangleq \arg\min_{\bmx\in{\cal K}} \sum_{t=1}^{T}  \sum_{i=1}^{n}{1\over 2} (\bmh_i(t)^\tp \bmx - y_i(t))^2.
$$

The following standing assumption is adopted throughout the chapter. 

\begin{assumption}\label{chapter6-1}      (i) The digraph $\mathcal{G}$ is strongly connected, and it admits a doubly stochastic weight matrix $\mathbf{W}$ with the second largest singular value $\sigma_2 (\mathbf{W})<1$; (ii) There hold 
\begin{itemize}
\item[(a)] $\mathrm{rank(\bmH(t))} = d$ for at least one $t\in\{ 1,\ldots,T\}$, where $\bmH(t)$ denotes the $(n\times d)$ matrix whose $i$-th row is $\bmh_i(t)^\tp$; 
\item[(b)] $\left\| \bmh_{i}(t) \right\|^2 \leq \alpha_{\bmh}$ for all $i\in\mathcal{V}$ and $t=1,\ldots,T$ with $\alpha_{\bmh} > 0$;
\item[(c)] $\left|  \bmh_{i}(t)^\tp \bmx_{\mathrm{LS}}^{\star}  - y_{i}(t) \right| \leq \ell^{\star}$   for all $i\in\mathcal{V}$ and $t=1,\ldots,T$ with $\ell^{\star} > 0$.
\end{itemize}
\end{assumption}

The motivation for studying multi-agent online linear regressions is twofold. First, linear regressions are arguably the most fundamental class of optimization problems with proven applications in many fields. Therefore, a careful analysis of the achievable regret as a function of the data in covariate vectors and outcomes will be extremely useful. Second, the rich geometric structure of linear regressions may allow us to bypass the commonly adopted assumptions to establish more general regret bounds or develop specific algorithms that provide improved performance than an algorithm for generic online convex optimization, which will be shown to be indeed possible.


\section{Full Information Feedback}
We first present the following Distributed Online Linear Regression algorithm under full information feedback, where node $i$ has access to both $\bmh_i(t)$ and $y_i(t)$ before committing to its decision at time $t$.

\begin{mybox}{Distributed Online Linear Regression (\cite{9216151})}

{\bf Initialize} Initial $\mathcal{K}=\mathbb{R}^d$; local estimates $\bmx_{i}(1) \in \reals^{d}$ for all $i\in\mathcal{V}$

For $t=1,\dots,T$ and $i\in\mathcal{V}$  DO
\begin{itemize}
 \item   Compute $\mathbf{h}_{i}(t) =  \bmx_{i}(t) - \frac{1}{\alpha_{\bmh} T^\beta} \cdot \bmh_{i}(t) \left(  \bmh_{i}(t)^\tp \bmx_{i}(t) - y_{i}(t)  \right)$;
\item Receive $\mathbf{h}_{j}(t)$ from $j\in\mathcal{N}_{i}$;
\item Update the estimated parameter vector as:
\begin{equation*}
\begin{aligned}
\bmx_{i}(t+1) =   \sum_{j=1}^n \bfW_{ij}  \cdot \mathbf{h}_{j}(t). 
\end{aligned}
\end{equation*}
\end{itemize}
\end{mybox}

This algorithm is the Distributed Online Gradient Descent algorithm applied to the loss function $\ell_{i,t}(\bmx)  =  \frac{1}{2} (\bmh_{i}(t)^{\tp} \bmx- y_{i}(t) )^2$ with step size $\frac{1}{\alpha_{\bmh} T^\beta}$. However, with quadratic cost functions, we no longer need to impose the Lipschitz continuity or boundedness of the gradient of loss function $\ell_{i,t}(\bmx)$ (because we impose no constraints on the magnitude of $\bmx$) that is required for general convex losses, e.g., Assumption \ref{chapter3-2}.  A new and main challenge in the regret analysis of Distributed Online Linear Regression is hence to control the gradients accumulated over time.

\subsection{Regret bounds vs Communication complexity}

The achievable regret bound for the Distributed Online Linear Regression algorithm is summarized in the following result. It is worth highlighting again that the decision set $\mathcal{K}$ is the entire $\mathbb{R}^d$. 
\begin{theorem}\label{theorem-ls-regret}
Let Assumption \ref{chapter6-1} hold. Let $\beta = \frac{3}{4}$. There holds along the Distributed Online Linear Regression algorithm that for all $j\in\mathcal{V}$ and $T\ge 2$:
\begin{equation*}
\begin{aligned}
\Nreg_{\mathrm{LS}}(j,T)  \leq  C_{\mathcal{G}}(\bmx(1),\bmx^\star_{\mathrm{LS}})  T^{3/4},
\end{aligned}
\end{equation*}
where
$
C_{\mathcal{G}}(\bmx(1),\bmx^\star_{\mathrm{LS}}) = \mathcal{O}\left( \left( \frac{\sigma_2(\bfW)}{1-\sigma_{2}(\bfW)}  \right)^2 \left( n^4  + n^3 \| \bmx(1) - \ones_{n} \otimes  \bmx^\star_{\mathrm{LS}} \|^2 \right)    \right).
$
with $\bmx(1) = [\bmx_1(1)^{\ts},\ldots,\bmx_n(1)^{\ts}]^{\ts}$.
\end{theorem}
The regret upper bound derived in Theorem \ref{theorem-ls-regret} depends on the network through $C_{\mathcal{G}}(\bmx(1),\bmx^\star_{\mathrm{LS}})$, whose leading term scales as  $$
\left( \frac{\sigma_2(\bfW)}{1-\sigma_2(\bfW)}  \right)^2n^4.
$$
On the other hand, the number of vectors transmitted per round in the network, i.e., the communication complexity of the algorithm, is simply equal to the number of edges in $\mathcal{G}$. By investigating the sensitivity of $C_{\mathcal{G}}(\bmx(1),\bmx^\star_{\mathrm{LS}})$ w.r.t. $\mathcal{G}$, we can establish the following insights into the communication complexity vs. regret trade-off explicitly.

To this aim, we assume here that the weight matrix $\bfW$ is chosen as the \emph{maximum-degree weights}:
\begin{eqnarray}
\bfW_{ij}
&=&
\left\{
\begin{array}{ll}
\frac{1}{1 + d_{\max}},           &\qquad (j,i)\in\mathcal{E}  \\
1 - \frac{d_i}{1 + d_{\max}} ,    &\qquad i=j \\
0,                                &\qquad (j,i)\notin\mathcal{E}
\end{array}
\right.
\label{weight-max}
\end{eqnarray}
where $d_{\max} = \max_{i\in\mathcal{V}} \{d_i\}$ is the maximum degree of $\mathcal{G}$ ($d_i$ denotes the degree of node $i$). The estimates of $\sigma_2 (\bfW)$ for particular graphs $\mathcal{G}$ can be derived from the standard results in \cite{chung1997spectral,gray2006toeplitz,boyd2006,duchi2012tac}, which in turn translate to explicit regret upper bounds for these graphs.

\begin{itemize}
\item
\emph{Complete graph:} In this case we have $\bfW = \frac{\ones_n \ones_n^{\tp}}{n}$ and $\sigma_2(\bfW) = 0$, which implies that the leading term in $C_{\mathcal{G}}(\bmx(1),\bmx^\star_{\mathrm{LS}})$ vanishes. Analyzing $C_{\mathcal{G}}(\bmx(1),\bmx^\star_{\mathrm{LS}})$, we may actually improve the regret upper bound of Theorem \ref{theorem-ls-regret} so that it scales as $$
\left( \| \bmx(1) - \ones_{n} \otimes  \bmx^\star_{\mathrm{LS}} \|^2  + n \right)T^{3/4}.
$$
However, this requires maximum communication among the nodes in the network, i.e., $n(n-1)$ vectors are transmitted per round.
\item
\emph{Path graph:} In this case we have $\sigma_2(\bfW) = 1- \Theta \left( \frac{1}{n^2} \right)$ and the regret upper bound scales as $n^8 T^{3/4}$ for a number of vectors transmitted per round equal to $2n$.
\item
\emph{Random geometric graph:} Nodes are generated independently and uniformly in a unit square and any two nodes are connected if the distance between them satisfies $r = \Omega \left( \sqrt{ \frac{ \log^{1+\epsilon} (n)}{n} } \right)$ for some $\epsilon > 0$. Then, with high probability $\sigma_2(\bfW) = 1 - \Omega\left(  \frac{ \log (n)}{n} \right)$ (see \cite{boyd2006}), which implies that the regret upper bound scales as  $\frac{n^6}{\log^2 (n)}T^{3/4}$. The maximum degree is here bounded by $\log^{1+\epsilon} (n) + \sqrt{2} c \log (n)$ with probability at least $1-2/n^c$ (for any $c>0$). Hence at most approximately  $2\log^{1+\epsilon}(n)n$ vectors are transmitted every round.
\item
\emph{$k$-regular expander graph:} In this case $\sigma_2(\bfW)$ is a constant function independent of $n$, and our regret upper bound scales as $n^4 T^{3/4}$. The communication complexity is $2kn$ vectors transmitted per round.
\end{itemize}

\subsection{Proof of Theorem \ref{theorem-ls-regret}}
First, the following  lemma provides a bound on the term $$
\sum_{t=1}^{T} \sum_{i=1}^{n} \left\| \bmh_{i}(t) \left(  \bmh_{i}(t)^\tp \bmx_{i}(t) - y_{i}(t)  \right)  \right\|^2
$$
which turns out to be crucial in establishing the regret. Moreover, a bound on the accumulative disagreement among all the nodes in the network over the total number of $T$ rounds is established as well. Denote $\bmx_{\mathrm{avg}}(t) :=  \frac{1}{n} \sum_{i=1}^{n}  \bmx_{i}(t)$. 
\begin{lemma}\label{lemma-ls-grad}
Let Assumption \ref{chapter6-1} hold. Introduce \begin{equation*}
\begin{aligned}
C_1 &= \frac{2^\beta  }{2^\beta - 1} \alpha_{\bmh}^2     \sum_{i=1}^{n} \| \bmx_{i}(1) - \bmx^\star_{\mathrm{LS}} \|^2  \nn\\
C_2  &= \frac{2^{\beta} }{2^{\beta} - 1} \alpha_{\bmh}  n (\ell^{\star})^2  \\
C_3 &=   \sum_{i=1}^{n}\!  \left\| \bmx_{i}(1) - \bmx_{\mathrm{avg}}(1) \right\| \!+\!    \sqrt{n}  \frac{\sigma_2(\bfW)}{1 - \sigma_2(\bfW)}  \! \left( \sum_{i=1}^{n}\!  \| \bmx_{i}(1)  \| \right)  \\
C_4 &=  n  \frac{  \sigma_2(\bfW)}{\alpha_{\bmh} ( 1 - \sigma_2(\bfW) ) }   \sqrt{C_1}   \\
C_5 &= n  \frac{  \sigma_2(\bfW)}{\alpha_{\bmh} ( 1 - \sigma_2(\bfW) ) }   \sqrt{C_2}.
\end{aligned}
\end{equation*} If $0 < \beta \leq 1$, then along the Distributed Online Linear Regression algorithm the following statements hold. 
\begin{itemize}
\item[(i)] The accumulated norm of gradients satisfies
$$
\sum_{t=1}^{T} \sum_{i=1}^{n} \left\| \bmh_{i}(t) \left(  \bmh_{i}(t)^\tp \bmx_{i}(t) - y_{i}(t)  \right)  \right\|^2
\leq C_1 \cdot T^{\beta} + C_2  \cdot T; 
$$
\item[(ii)] The accumulated disagreement satisfies
$$
\sum_{t=1}^{T} \sum_{i=1}^{n} \big\| \bmx_{i}(t) - \bmx_{\mathrm{avg}}(t)  \big\|
\leq  C_3 + C_4 \cdot T^{\frac{1-\beta}{2}} + C_5 \cdot  T^{1-\beta}. 
$$
\end{itemize}
\end{lemma}

\noindent{\em Proof.}
(i) Denote $\eta = \frac{1}{\alpha_{\bmh} T^\beta}$. We establish the bound by deriving the general evolution of $\sum_{i=1}^{n} \| \bmx_{i}(t+1) - \bmx^\star_{\mathrm{LS}} \|^2$,
\begin{equation}
\begin{aligned}[b]
\sum_{i=1}^{n} \| \bmx_{i}(t+1) - \bmx^\star_{\mathrm{LS}} \|^2
&= \sum_{i=1}^{n} \Bigg\| \sum_{j=1}^{n} \bfW_{ij} \mathbf{h}_{j}(t) - \bmx^\star_{\mathrm{LS}} \Bigg\|^2 \\
&\leq  \sum_{i=1}^{n} \sum_{j=1}^{n} \bfW_{ij} \big\|  \mathbf{h}_{j}(t) - \bmx^\star_{\mathrm{LS}} \big\|^2  \\
&= \sum_{j=1}^{n} \left( \sum_{i=1}^{n} \bfW_{ij} \right)  \big\|  \mathbf{h}_{j}(t) - \bmx^\star_{\mathrm{LS}} \big\|^2 \\
&= \sum_{j=1}^{n} \big\| \mathbf{h}_{j}(t) - \bmx^\star_{\mathrm{LS}} \big\|^2
\label{lemma-ls-grad-3}
\end{aligned}
\end{equation}
where the first inequality follows from the convexity of norm square function and doubly stochasticity of $\bfW$, \ie, $\sum_{j=1}^{n} \bfW_{ij} = 1$ and the last equality from $\sum_{i=1}^{n} \bfW_{ij} = 1$. From the algorithm update we have
\begin{equation}
\begin{aligned}[b]
&\sum_{i=1}^{n} \| \bmx_{i}(t+1) - \bmx^\star_{\mathrm{LS}} \|^2   \\
&\leq \sum_{i=1}^{n} \big\| \bmx_{i}(t) - \eta \cdot \bmh_{i}(t) \left(  \bmh_{i}(t)^\tp \bmx_{i}(t) - y_{i}(t)  \right) - \bmx^\star_{\mathrm{LS}} \big\|^2  \\
&= \sum_{i=1}^{n} \| \bmx_{i}(t) - \bmx^\star_{\mathrm{LS}} \|^2 + \sum_{i=1}^{n}  \left\| \eta \cdot \bmh_{i}(t) \left(  \bmh_{i}(t)^\tp \bmx_{i}(t) - y_{i}(t)  \right) \right\|^2  \\
&\quad - 2 \eta \sum_{i=1}^{n} \left( \bmx_{i}(t) - \bmx^\star_{\mathrm{LS}} \right)^\tp \bmh_{i}(t) \left(  \bmh_{i}(t)^\tp \bmx_{i}(t) - y_{i}(t)  \right)  \\
&\leq \sum_{i=1}^{n} \| \bmx_{i}(t) - \bmx^\star_{\mathrm{LS}} \|^2 + \eta^2  \sum_{i=1}^{n}  \left\|  \bmh_{i}(t) \left(  \bmh_{i}(t)^\tp \bmx_{i}(t) - y_{i}(t)  \right) \right\|^2  \\
&\quad - 2 \eta \sum_{i=1}^{n} \left[ \ell_{i,t} \left( \bmx_{i}(t) \right) - \ell_{i,t} \left( \bmx^\star_{\mathrm{LS}} \right) \right]
\label{lemma-ls-grad-4}
\end{aligned}
\end{equation}
where the last inequality is based on the convexity of function $\ell_{i,t}(\cdot)$ (since $\nabla^2 \ell_{i,t}(\cdot) = \bmh_{i}(t) \bmh_{i}(t)^\tp$ is positive semi-definite) and the fact that
\begin{equation*}
\begin{aligned}[b]
\bmh_{i}(t) \left(  \bmh_{i}(t)^\tp \bmx_{i}(t) - y_{i}(t)  \right) =  \nabla \ell_{i,t}(\bmx_{i}(t)).
\end{aligned}
\end{equation*}
Rearranging the terms and dividing both sides by $(2 \eta)$, gives
\begin{equation}
\begin{aligned}[b]
&\sum_{i=1}^{n} \left[ \ell_{i,t} \left( \bmx_{i}(t) \right) - \ell_{i,t} \left( \bmx^\star_{\mathrm{LS}} \right)  \right]  \\
&\leq \frac{1}{2 \eta} \left( \sum_{i=1}^{n} \| \bmx_{i}(t) - \bmx^\star_{\mathrm{LS}} \|^2 - \sum_{i=1}^{n} \| \bmx_{i}(t+1) - \bmx^\star_{\mathrm{LS}} \|^2 \right)  \\
&\quad   +  \frac{\eta}{2 } \sum_{i=1}^{n}  \left\|  \bmh_{i}(t) \left(  \bmh_{i}(t)^\tp \bmx_{i}(t) - y_{i}(t)  \right) \right\|^2
\label{lemma-ls-grad-5}
\end{aligned}
\end{equation}
summing the inequalities in (\ref{lemma-ls-grad-5}) over $t=1$ to $t=T$, we obtain
\begin{equation}
\begin{aligned}[b]
&\sum_{t=1}^{T} \sum_{i=1}^{n} \ell_{i,t} \left( \bmx_{i}(t) \right) - \sum_{t=1}^{T} \sum_{i=1}^{n} \ell_{i,t} \left( \bmx^\star_{\mathrm{LS}} \right)  \\
&\leq \frac{1}{2 \eta}  \sum_{t=1}^{T} \left( \sum_{i=1}^{n} \| \bmx_{i}(t) - \bmx^\star_{\mathrm{LS}} \|^2 - \sum_{i=1}^{n} \| \bmx_{i}(t+1) - \bmx^\star_{\mathrm{LS}} \|^2 \right)
 \\
& \quad + \frac{\eta}{2 } \sum_{t=1}^{T} \sum_{i=1}^{n}  \left\|  \bmh_{i}(t) \left(  \bmh_{i}(t)^\tp \bmx_{i}(t) - y_{i}(t)  \right) \right\|^2  \\
&\leq \frac{1}{2 \eta}    \sum_{i=1}^{n} \| \bmx_{i}(1) - \bmx^\star_{\mathrm{LS}} \|^2  +  \frac{\eta}{2 } \sum_{t=1}^{T} \sum_{i=1}^{n}  \left\|  \bmh_{i}(t) \left(  \bmh_{i}(t)^\tp \bmx_{i}(t) - y_{i}(t)  \right) \right\|^2.
\label{lemma-ls-grad-5a}
\end{aligned}
\end{equation}
We now use the self-boundedness property of function $\ell_{i,t}(\cdot)$, that is,
\begin{equation}
\begin{aligned}[b]
\left\| \bmh_{i}(t) \left(  \bmh_{i}(t)^\tp \bmx - y_{i}(t)  \right) \right\|^2
&\leq  2 \left\| \bmh_{i}(t) \right\|^2 \cdot  \ell_{i,t}(\bmx)   \\
&\leq 2 \alpha_{\bmh} \ell_{i,t}(\bmx) , \quad \forall \bmx\in\reals^d.
\label{lemma-ls-grad-5b-self-bound}
\end{aligned}
\end{equation}
This further leads to
\begin{equation}
\begin{aligned}[b]
&\sum_{t=1}^{T} \sum_{i=1}^{n}  \left\|  \bmh_{i}(t) \left(  \bmh_{i}(t)^\tp \bmx_{i}(t) - y_{i}(t)  \right) \right\|^2 \\
&\leq  \frac{1}{\eta \left(  \alpha_{\bmh}^{-1}  - \eta \right)}    \sum_{i=1}^{n} \| \bmx_{i}(1) - \bmx^\star_{\mathrm{LS}} \|^2   + \frac{2}{  \alpha_{\bmh}^{-1}  - \eta } \sum_{t=1}^{T} \sum_{i=1}^{n} \ell_{i,t} \left( \bmx^\star_{\mathrm{LS}} \right)
\label{lemma-ls-grad-6}
\end{aligned}
\end{equation}
substituting $\eta = \frac{1}{\alpha_{\bmh} T^\beta}$ into (\ref{lemma-ls-grad-6}), we have that for all $T\geq 2$,
\begin{equation}
\begin{aligned}[b]
&\sum_{t=1}^{T} \sum_{i=1}^{n}  \left\|  \bmh_{i}(t) \left(  \bmh_{i}(t)^\tp \bmx_{i}(t) - y_{i}(t)  \right) \right\|^2 \\
&\leq  \frac{2^\beta}{2^\beta - 1}   \alpha_{\bmh}^2  \sum_{i=1}^{n} \| \bmx_{i}(1) - \bmx^\star_{\mathrm{LS}} \|^2 \cdot T^{\beta}    + \frac{2^{\beta} }{2^{\beta} - 1}  n (\ell^{\star})^2 \alpha_{\bmh}  \cdot T
\label{lemma-ls-grad-6a}
\end{aligned}
\end{equation}
where we used the assumption of $\left|  \bmh_{i}(t)^\tp \bmx_{\mathrm{LS}}^{\star}  - y_{i}(t) \right| \leq \ell^{\star}$ and the inequality $\frac{T^\beta}{T^\beta - 1}  \leq  \frac{2^\beta}{2^\beta - 1}$ for $T\geq 2$. This further implies that for all $T\geq 2$,
\begin{equation}
\begin{aligned}[b]
 \sum_{t=1}^{T} \sum_{i=1}^{n}  \left\|  \bmh_{i}(t) \left(  \bmh_{i}(t)^\tp \bmx_{i}(t) - y_{i}(t)  \right) \right\| &\leq  \sqrt{ n T \left( C_1 \cdot T^\beta + C_2 \cdot T \right) }  \\
& \leq  \sqrt{n C_1} \cdot T^{\frac{1 + \beta}{2}} + \sqrt{n C_2} \cdot T
\label{lemma-ls-grad-7}
\end{aligned}
\end{equation}
where we used the inequality that $\sqrt{a+b} \leq \sqrt{a} + \sqrt{b} $ for any two non-negative scalars $a$ and $b$.

(ii)
We first derive the general evolution of the average state $\bmx_{\mathrm{avg}}(t+1)$ ($t\geq 1$):
\begin{equation}
\begin{aligned}[b]
\bmx_{\mathrm{avg}}(t+1) = \frac{1}{n} \sum_{i=1}^{n} \sum_{j=1}^{n} \bfW_{ij} \mathbf{h}_{j}(t) 
= \frac{1}{n} \sum_{j=1}^{n} \Big( \sum_{i=1}^{n} \bfW_{ij} \Big) \mathbf{h}_{j}(t)  = \frac{1}{n} \sum_{i=1}^{n} \mathbf{h}_{i}(t)
\label{lemma-ls-grad-8}
\end{aligned}
\end{equation}
where the second-to-last equality follows from $\sum_{i=1}^{n} \bfW_{ij} = 1$. Substituting the expression for $\mathbf{h}_{i,t}$ into (\ref{lemma-ls-grad-8}), we have
\begin{equation}
\begin{aligned}[b]
\bmx_{\mathrm{avg}}(t+1)  
&= \frac{1}{n} \sum_{i=1}^{n} \Big( \bmx_{i}(t) - \eta\cdot\underbrace{\bmh_{i}(t) \Big(  \bmh_{i}(t)^\tp \bmx_{i}(t) - y_{i}(t)  \Big)}_{ \triangleq \mathbf{s}_{i}(t)}  \Big)  \\
&= \bmx_{\mathrm{avg}}(t)  -  \eta \cdot \frac{1}{n} \sum_{i=1}^{n} \mathbf{s}_{i}(t)  \\
&= \bmx_{\mathrm{avg}}(1)  - \eta \sum_{\ell=1}^{t}  \frac{1}{n} \sum_{i=1}^{n} \mathbf{s}_{i}(\ell).
\label{lemma-ls-grad-9}
\end{aligned}
\end{equation}
On the other hand, we can write the general evolution of $ \bmx_{i}(t+1)$ as
\begin{equation}
\begin{aligned}[b]
\bmx_{i}(t+1)
&=  \sum_{j=1}^{n} \bfW_{ij} \left(  \bmx_{j}(t) -  \eta\cdot\mathbf{s}_{j}(t) \right) \\
&= \sum_{j=1}^{n} [\bfW^t]_{ij} \bmx_{j}(1)  - \eta \sum_{\ell = 1}^{t}  \sum_{j=1}^{n} [\bfW^{t+1-\ell}]_{ij} \mathbf{s}_{j}(\ell).
\label{lemma-ls-grad-10}
\end{aligned}
\end{equation}
Combining equations (\ref{lemma-ls-grad-9}) and (\ref{lemma-ls-grad-10}), we obtain
\begin{equation}
\begin{aligned}[b]
&\sum_{i=1}^{n} \big\| \bmx_{i}(t+1) - \bmx_{\mathrm{avg}}(t+1)  \big\|   \leq  \sum_{i=1}^{n} \sum_{j=1}^{n} \left|    [\bfW^t]_{ij}  - \frac{1}{n}  \right|  \cdot \|   \bmx_{j}(1)  \|   \\
&\quad + \eta \sum_{i=1}^{n} \sum_{\ell = 1}^{t}  \sum_{j=1}^{n} \left|    [\bfW^{t+1-\ell}]_{ij}  - \frac{1}{n}  \right|  \times \left\| \bmh_{j}(\ell) \left(  \bmh_{j}(\ell)^\tp \bmx_{j}(\ell) - y_{j}(\ell)  \right)  \right\| \\
&= \sum_{j=1}^{n} \left( \sum_{i=1}^{n} \left|    [\bfW^t]_{ij}  - \frac{1}{n}  \right|  \right) \|   \bmx_{j}(1)  \|   \\
&\quad
+ \eta \sum_{j=1}^{n} \sum_{\ell = 1}^{t}  \left( \sum_{i=1}^{n} \left|    [\bfW^{t+1-\ell}]_{ij}  - \frac{1}{n}  \right|  \right)  \times \left\| \bmh_{j}(\ell) \left(  \bmh_{j}(\ell)^\tp \bmx_{j}(\ell) - y_{j}(\ell)  \right)  \right\|
\label{lemma-ls-grad-11}
\end{aligned}
\end{equation}
which, combined with the following inequality,
\begin{equation}
\begin{aligned}[b]
\sum_{i=1}^{n} \left|    [\bfW^t]_{ij}  - \frac{1}{n}  \right|
 \leq \left\|    \bfW^t  - \frac{\ones_n \ones_n^{\tp}}{n}  \right\|_1  \leq  \sqrt{n}  \left\|    \bfW^t  - \frac{\ones_n \ones_n^{\tp}}{n}  \right\| 
 \leq  \sqrt{n}    \sigma_2(\bfW)^t
\label{lemma-ls-grad-12}
\end{aligned}
\end{equation}
gives that the following inequality holds for all $t\geq 2$,
\begin{equation}
\begin{aligned}[b]
&\sum_{i=1}^{n} \big\| \bmx_{i}(t) - \bmx_{\mathrm{avg}}(t)  \big\| \\
&\leq  \sqrt{n}    \left( \sum_{i=1}^{n}  \| \bmx_{i}(1)  \| \right) \sigma_2(\bfW)^{t-1} \\
&\quad+  \sqrt{n} \eta  \sum_{\ell = 1}^{t-1}  \sigma_2(\bfW)^{t-\ell}    \sum_{i=1}^{n} \left\| \bmh_{i}(\ell) \left(  \bmh_{i}(\ell)^\tp \bmx_{i}(\ell) - y_{i}(\ell)  \right)  \right\|.
\label{lemma-ls-grad-13}
\end{aligned}
\end{equation}
Summing the inequalities in (\ref{lemma-ls-grad-13}) over $t=1$ to $t=T$, gives
\begin{equation}
\begin{aligned}[b]
&\sum_{t=1}^{T} \sum_{i=1}^{n} \big\| \bmx_{i}(t) - \bmx_{\mathrm{avg}}(t)  \big\|  \\
&= \sum_{i=1}^{n} \big\| \bmx_{i}(1) - \bmx_{\mathrm{avg}}(1)  \big\| + \sum_{t=2}^{T} \sum_{i=1}^{n} \big\| \bmx_{i}(t) - \bmx_{\mathrm{avg}}(t)  \big\|  \\
&\leq  \sum_{i=1}^{n} \big\| \bmx_{i}(1) - \bmx_{\mathrm{avg}}(1)  \big\|  +  \sqrt{n}    \left( \sum_{i=1}^{n}  \| \bmx_{i}(1)  \| \right)  \sum_{t=2}^{T}  \sigma_2(\bfW)^{t-1} \\
&\quad+  \sqrt{n} \eta  \sum_{t=2}^{T} \sum_{\ell = 1}^{t-1}  \sigma_2(\bfW)^{t-\ell}   \times \sum_{i=1}^{n} \left\| \bmh_{i}(\ell) \left(  \bmh_{i}(\ell)^\tp \bmx_{i}(\ell) - y_{i}(\ell)  \right)  \right\| .
\label{lemma-ls-grad-14}
\end{aligned}
\end{equation}
The second term on the right-hand side of (\ref{lemma-ls-grad-14}) can be bounded as follows:
\begin{align}
 \sqrt{n}    \left( \sum_{i=1}^{n}  \| \bmx_{i}(1)  \| \right)  \sum_{t=2}^{T}  \sigma_2(\bfW)^{t-1} \leq \sqrt{n}  \frac{\sigma_2(\bfW)}{1 - \sigma_2(\bfW)}  \left( \sum_{i=1}^{n}  \| \bmx_{i}(1)  \| \right)
\label{lemma-ls-grad-15}
\end{align}
where the last inequality follows from $\sigma_2(\bfW)  < 1$. On the other hand, the last term can be bounded in the following way,
\begin{equation}
\begin{aligned}
&\sum_{t=2}^{T} \sum_{\ell = 1}^{t-1}  \sigma_2(\bfW)^{t-\ell}    \sum_{i=1}^{n} \left\| \bmh_{i}(\ell) \left(  \bmh_{i}(\ell)^\tp \bmx_{i}(\ell) - y_{i}(\ell)  \right) \right\|    \\
&\leq \sum_{t=1}^{T-1} \left(  \sum_{\ell = 1}^{T-1}  \sigma_2(\bfW)^{\ell} \right)    \sum_{i=1}^{n} \left\| \bmh_{i}(t) \left(  \bmh_{i}(t)^\tp \bmx_{i}(t) - y_{i}(t)  \right) \right\|  \\
&\leq \frac{\sigma_2(\bfW)}{1 - \sigma_2(\bfW)}  \sum_{t=1}^{T-1} \sum_{i=1}^{n} \left\| \bmh_{i}(t) \left(  \bmh_{i}(t)^\tp \bmx_{i}(t) - y_{i}(t)  \right) \right\|   \\
&\leq  \frac{  \sigma_2(\bfW)}{1 - \sigma_2(\bfW)}  \left( \sqrt{n C_1} \cdot T^{\frac{1 + \beta}{2}} + \sqrt{n C_2} \cdot T  \right)
\label{lemma-ls-grad-16}
\end{aligned}
\end{equation}
where the last inequality is based on (\ref{lemma-ls-grad-7}). Hence, the desired estimate follows by combining the results in (\ref{lemma-ls-grad-14}), (\ref{lemma-ls-grad-15}) and (\ref{lemma-ls-grad-16}), and using $\eta = \frac{1}{\alpha_{\bmh}  T^\beta }$. The proof is complete.
\hfill$\square$

The accumulated disagreement over $T$ rounds grows as $\mathcal{O} (T^{1-\beta})$, which is a sublinear function of $T$. This means that when $\beta > 0 $, one has
\begin{equation*}
\begin{aligned}
\lim_{T\rightarrow\infty} \frac{1}{T} \sum_{t=1}^{T} \sum_{i=1}^{n} \big\| \bmx_{i}(t) - \bmx_{\mathrm{avg}}(t)  \big\|
=  \lim_{T\rightarrow\infty}    \mathcal{O} \left( T^{-\beta} \right) = 0.
\end{aligned}
\end{equation*}
We are now in a place to complete the proof of the theorem.

\medskip

\noindent{\em Proof of the Theorem}. 
From (\ref{lemma-ls-grad-5a}), we have
\begin{equation}
\begin{aligned}[b]
&\sum_{t=1}^{T} \sum_{j=1}^{n} \ell_{j,t} \left( \bmx_{j}(t) \right) - \sum_{t=1}^{T} \sum_{j=1}^{n} \ell_{j,t} \left( \bmx^\star_{\mathrm{LS}} \right)   \\
&\leq \frac{1}{2 \eta}    \sum_{j=1}^{n} \| \bmx_{j}(1) - \bmx^\star_{\mathrm{LS}} \|^2  +  \frac{\eta}{2 } \sum_{t=1}^{T} \sum_{j=1}^{n}  \left\|  \bmh_{j}(t) \left(  \bmh_{j}(t)^\tp \bmx_{j}(t) - z_{j}(t)  \right) \right\|^2  \\
&\leq  \frac{\alpha_{\bmh}}{2 }   \sum_{j=1}^{n} \| \bmx_{j}(1) - \bmx^\star_{\mathrm{LS}} \|^2 \cdot T^\beta
+  \frac{1}{2 \alpha_{\bmh}} C_1  + \frac{1}{2 \alpha_{\bmh}} C_2 \cdot T^{1 - \beta}
\label{theorem-ls-regret-1}
\end{aligned}
\end{equation}
where the last inequality is based on Lemma \ref{lemma-ls-grad} and $\eta = \frac{1}{\alpha_{\bmh}  T^{\beta}}$. We turn our attention to bounding the first term on the left-hand side, \ie, $\sum_{t=1}^{T} \sum_{j=1}^{n} \ell_{j,t} \left( \bmx_{j}(t) \right)$, by
\begin{equation}
\begin{aligned}[b]
&\sum_{t=1}^{T} \sum_{j=1}^{n} \ell_{j,t} \left( \bmx_{j}(t) \right) \\
&= \sum_{t=1}^{T} \sum_{j=1}^{n}  \frac{1}{2}  \Big|  \bmh_{j}(t)^\tp \bmx_{j}(t)  - y_{j}(t) \Big|^2 \\
&= \sum_{t=1}^{T} \sum_{j=1}^{n}  \frac{1}{2}  \Big|  \bmh_{j}(t)^\tp \left( \bmx_{i}(t) + \bmx_{j}(t) - \bmx_{i}(t) \right) - y_{j}(t) \Big|^2  \\
&= \sum_{t=1}^{T} \sum_{j=1}^{n}  \frac{1}{2}  \Big|  \bmh_{j}(t)^\tp  \bmx_{i}(t)  - y_{j}(t) +  \bmh_{j}(t)^\tp \left( \bmx_{j}(t) - \bmx_{i}(t) \right)  \Big|^2
\label{theorem-ls-regret-2}
\end{aligned}
\end{equation}

Now, by applying the following elementary  inequality to (\ref{theorem-ls-regret-2}),
\begin{equation}
\begin{aligned}
(a + b)^2 \geq \frac{1}{1+A} a^2 - \frac{1}{A} b^2, \qquad\qquad \forall A > 0 \ \mathrm{and}\ a,b\in\reals
\label{theorem-ls-regret-3}
\end{aligned}
\end{equation}
we further obtain (by setting $A = T^{-\gamma}$ with $\gamma > 0$)
\begin{equation}
\begin{aligned}[b]
&\sum_{t=1}^{T} \sum_{j=1}^{n} \ell_{j,t} \left( \bmx_{j}(t) \right) \\
&\geq \frac{1}{1 + T^{-\gamma}}  \sum_{t=1}^{T} \sum_{j=1}^{n}  \frac{1}{2}  \Big|  \bmh_{j}(t)^\tp \bmx_{i}(t)  - y_{j}(t) \Big|^2 \\
&\quad   
-   T^{\gamma }  \sum_{t=1}^{T} \sum_{j=1}^{n}  \frac{1}{2}  \Big|  \bmh_{j}(t)^\tp \left( \bmx_{j}(t) - \bmx_{i}(t) \right)  \Big|^2  \\
&=  \frac{1}{1 + T^{-\gamma}} \sum_{t=1}^{T} \sum_{j=1}^{n}  \theta_{j,t} \left( \bmx_{i}(t) \right)-   T^{\gamma }   \underbrace{\sum_{t=1}^{T} \sum_{j=1}^{n}  \frac{1}{2}  \Big|  \bmh_{j}(t)^\tp \left( \bmx_{j}(t) - \bmx_{i}(t) \right)  \Big|^2}_{\triangleq \mathcal{R}(T)}.
\label{theorem-ls-regret-4}
\end{aligned}
\end{equation}
We are left to bound term $\mathcal{R}(T)$:
\begin{equation}
\begin{aligned}[b]
\mathcal{R}(T) &\leq \sum_{t=1}^{T} \sum_{j=1}^{n}  \frac{1}{2} \big\| \bmh_{j}(t) \big\|^2 \cdot \big\| \bmx_{j}(t) - \bmx_{i}(t) \big\|^2  \\
&\leq   \alpha_{\bmh} \sum_{t=1}^{T} \sum_{j=1}^{n}  \big\| \bmx_{j}(t) - \bmx_{\mathrm{avg}}(t) \big\|^2 +  \alpha_{\bmh} \sum_{t=1}^{T} \sum_{j=1}^{n}  \big\| \bmx_{i}(t) - \bmx_{\mathrm{avg}}(t) \big\|^2           \\
&\leq  \alpha_{\bmh} (1+n) \sum_{t=1}^{T} \sum_{j=1}^{n}  \big\| \bmx_{j}(t) - \bmx_{\mathrm{avg}}(t) \big\|^2   \\
&\leq 2  \alpha_{\bmh} n \left(  \sum_{t=1}^{T} \sum_{i=1}^{n}  \big\| \bmx_{i}(t) - \bmx_{\mathrm{avg}}(t) \big\| \right)^2 \\
&\leq  6 \alpha_{\bmh} n \left(  C_3^2 +  C_4^2 \cdot T^{1-\beta} +   C_5^2 \cdot T^{2(1-\beta)}  \right)
\label{theorem-ls-regret-5}
\end{aligned}
\end{equation}
where the first inequality follows from the Cauchy-Schwarz inequality $\mathbf{a}^\tp \mathbf{b} \leq \| \mathbf{a} \| \cdot \| \mathbf{b} \|$ for any $\mathbf{a},\mathbf{b} \in \reals^d$, the third inequality from $\| \bmx_{\mathrm{avg}}(t) - \bmx_{i}(t) \|^2 \leq \sum_{j=1}^{n} \| \bmx_{j}(t) - \bmx_{\mathrm{avg}}(t) \|^2$, and the last inequality from Lemma \ref{lemma-ls-grad}(ii) and the inequality that $(\sum_{i=1}^{n} a_i) ^2  \leq  n \sum_{i=1}^{n} a_i^2  $ for any $a_i \in \reals$, $i=1,\ldots,n$. Combining the inequalities (\ref{theorem-ls-regret-1}), (\ref{theorem-ls-regret-4}) and (\ref{theorem-ls-regret-5}), we find that
\begin{equation}
\begin{aligned}[b]
&\left( 1-   \frac{1}{1 + T^{\gamma}}  \right)  \sum_{t=1}^{T} \sum_{j=1}^{n}  \ell_{j,t} \left( \bmx_{i}(t) \right)
- \sum_{t=1}^{T} \sum_{j=1}^{n} \ell_{j,t} \left( \bmx^\star_{\mathrm{LS}} \right) \\
&\leq \frac{1}{2 \alpha_{\bmh}} C_1  + \frac{\alpha_{\bmh}}{2 }   \sum_{j=1}^{n} \| \bmx_{j}(1) - \bmx^\star_{\mathrm{LS}} \|^2 \cdot T^\beta & \\
&+   \frac{1}{2 \alpha_{\bmh}} C_2 \cdot T^{1 - \beta}
+ 6 \alpha_{\bmh} n C_3^2 \cdot T^{\gamma} + 6 \alpha_{\bmh} n C_4^2 \cdot T^{1-\beta+\gamma}   6 \alpha_{\bmh} n C_5^2 \cdot T^{2(1-\beta)+\gamma}. &
\label{theorem-ls-regret-7}
\end{aligned}
\end{equation}
We need to balance between the twin goals of making $\gamma$ large and minimizing the overall bound as far as possible. It is easy to see that the bound in (\ref{theorem-ls-regret-7}) is dominated by the terms $T^\beta$ and $T^{2(1-\beta)+\gamma}$ (from $T^{2(1-\beta)+\gamma}$ one must have $\beta > \frac{1}{2}$ to get a sublinear function of $T$); hence, by setting $\beta = 2(1-\beta)+\gamma$ leads to the optimal choice of $\gamma = 3 \beta - 2$. We also have the condition on $\beta$: $\frac{2}{3} < \beta <1$, because $\gamma > 0$ ($\beta < 1$ is needed to guarantee that the bound is a sublinear function of $T$). Therefore, we conclude that by setting $\gamma = 3 \beta - 2$, the right-hand side on (\ref{theorem-ls-regret-7}) achieves the optimal bound, that is,
\begin{equation}
\begin{aligned}[b]
&\left( 1-   \frac{1}{1 + T^{3 \beta - 2}}  \right)  \sum_{t=1}^{T} \sum_{j=1}^{n}  \ell_{j,t} \left( \bmx_{i}(t) \right) - \sum_{t=1}^{T} \sum_{j=1}^{n} \ell_{j,t} \left( \bmx^\star_{\mathrm{LS}} \right)\leq  C_6 \cdot T^\beta
\label{theorem-ls-regret-8}
\end{aligned}
\end{equation}
where $C_6 =  \frac{\alpha_{\bmh}}{2 }   \sum_{i=1}^{n} \| \bmx_{i}(1) - \bmx^\star_{\mathrm{LS}} \|^2  + \frac{1}{2 \alpha_{\bmh}} ( C_1 +    C_2 )  + 6 \alpha_{\bmh} n \left(  C_3^2  +  C_4^2  +  C_5^2 \right)$. We further have the following inequality by doing some simple algebra,
\begin{equation}
\begin{aligned}[b]
&\sum_{t=1}^{T} \sum_{j=1}^{n}  \ell_{j,t} \left( \bmx_{i}(t) \right)
- \sum_{t=1}^{T} \sum_{j=1}^{n} \ell_{j,t} \left( \bmx^\star_{\mathrm{LS}} \right)   \\
&\leq  \frac{1}{ 1-   \frac{1}{1 + T^{3 \beta - 2}} }  C_6 \cdot T^\beta  + \frac{\frac{1}{1 + T^{3 \beta - 2}}}{ 1-   \frac{1}{1 + T^{3 \beta - 2}} }  \sum_{t=1}^{T} \sum_{j=1}^{n} \ell_{j,t} \left( \bmx^\star_{\mathrm{LS}} \right)  \\
&\leq  C_6  \left( 1 + T^{2-3\beta} \right)  \cdot  T^\beta + T^{2-3\beta} \cdot \sum_{t=1}^{T} \sum_{j=1}^{n} \ell_{j,t} \left( \bmx^\star_{\mathrm{LS}} \right)    \\
&\leq C_6 \cdot T^\beta  + C_6 \cdot T^{2(1-\beta)} + \frac{1}{2} n (\ell^{\star})^2 \cdot T^{3(1-\beta)}
\label{theorem-ls-regret-9}
\end{aligned}
\end{equation}
where in the last inequality we used the assumption of $$
\left|  \bmh_{j}(t)^\tp \bmx_{\mathrm{LS}}^{\star}  - y_{j}(t) \right| \leq \ell^{\star}.
$$
It is easy to see that the optimal regret bound is achieved when $\beta  =  3(1-\beta)$, which gives the optimal choice of $\beta = \frac{3}{4}$. The left-hand side on (\ref{theorem-ls-regret-9}) is just $\reg_{\mathrm{LS}}(i,T)$. Hence we arrive at the conclusion that
\begin{equation*}
\begin{aligned}
\Nreg_{\mathrm{LS}}(j,T)  &\leq  \left(  \frac{1}{2} n (\ell^{\star})^2 +  2 C_6  \right) \cdot T^{3/4} ,
\qquad\qquad j\in\mathcal{V}, T\geq 2.
\end{aligned}
\end{equation*}
This completes the proof of Theorem \ref{theorem-ls-regret}.
\hfill$\square$

\section{Bandit Feedback}
With bandit feedback,   at the end of each round $t$  node $i$ has access to the bandit information of the local regression cost $\ell_{i,t}(\bmx_i(t))$.  More precisely, we assume node $i$ can get the values of the function $\ell_{i,t}$ at two points around $\bmx_{i}(t)$. We propose the following Distributed Online Expected Linear Regression algorithm. To account for the randomness, we slightly modify the definition of regret by
\begin{equation}
\begin{aligned}
\Nreg_{\mathrm{LS}}(j,T)   := \sum_{t=1}^{T}  \sum_{i=1}^{n} \expect\left[ \ell_{i,t}(\bmx_{j}(t)) \right]
- \sum_{t=1}^{T}  \sum_{i=1}^{n}  \ell_{i,t}(\bmx^\star_{\mathrm{LS}}) .
\label{regret-LS-bandit}
\end{aligned}
\end{equation}

\begin{mybox}{Distributed Online Expected  Linear Regression (\cite{9216151})}

{\bf Initialize} Initial local estimates $\bmx_{i}(1) \in \reals^{d}$ for all $i\in\mathcal{V}$

For all $t=1,\dots,T$ and $i\in\mathcal{V}$, DO

\begin{itemize}
\item Query $\ell_{i,t} ( \bmx_{i}(t)  +  \epsilon \bmu_{i}(t) )$ and $\ell_{i,t} ( \bmx_{i}(t)  -  \epsilon \bmu_{i}(t) )$ with $\bmu_{i}(t) \in \reals^d$ be a unit vector generated uniformly at random (\ie, $\| \bmu_{i}(t) \| = 1$);
\item Compute
\begin{equation*}
\begin{aligned}
\mathbf{g}_{i,t} ( \bmx_{i}(t) ) &=  \frac{d}{2 \epsilon} \big( \ell_{i,t} ( \bmx_{i}(t)  +  \epsilon \bmu_{i}(t) )  \\
&\qquad\qquad-   \ell_{i,t} ( \bmx_{i}(t)  -  \epsilon \bmu_{i}(t) ) \big) \cdot \bmu_{i}(t);
\end{aligned}
\end{equation*}
\item  Compute $\mathbf{h}_{i}(t) =  \bmx_{i}(t) - \frac{1}{\kappa T^\beta} \cdot \mathbf{g}_{i,t} ( \bmx_{i}(t) )$;

\item Receive $\mathbf{h}_{j}(t)$ from $j\in\mathcal{N}_{i}$; and Update the estimated parameter vector by
\begin{equation*}
\begin{aligned}
\bmx_{i}(t+1) =   \sum_{j=1}^n \bfW_{ij}  \cdot \mathbf{h}_{j}(t)
\end{aligned}
\end{equation*}
\end{itemize}
\end{mybox}

\begin{theorem}\label{theorem-ls-bandit}
Let Assumption \ref{chapter6-1} holds and $\alpha_{\bmh} < n$. Let $\beta = \frac{3}{4}$, $\epsilon  =  \frac{1}{\sqrt{T}}$, and $\kappa >  \frac{2 n m^2 \alpha_{\bmh}}{n - \alpha_{\bmh}}$.   There holds along the Distributed Online Expected Linear Regression   for all $j\in\mathcal{V}$ and $T\ge 2$ that
\begin{align}
\Nreg_{\mathrm{LS}}(j,T)  \leq B_{\mathcal{G}}(\bmx(1),\bmx^\star_{\mathrm{LS}},d)  T^{3/4},
\end{align}
where $ B_{\mathcal{G}}(\bmx(1),\bmx^\star_{\mathrm{LS}},d) = \mathcal{O}\bigg( \Big( \frac{\sigma_2(\bfW)}{1-\sigma_2(\bfW)} \Big)^2 \!\! \big(  n^5 d^2 + n^4 d^4 + n^3 d^2 \| \bmx(1) - \ones_{n} \otimes  \bmx^\star_{\mathrm{LS}} \|^2 \big) \bigg) $.
\end{theorem}

{\it Proof}.  To facilitate our analysis, we define the following  smooth function  
\begin{equation}
\begin{aligned}
\hat{\ell}_{i,t}(\bmx)   := \expect_{\mathbf{v}\in\mathbb{B}_1} \big[ \ell_{i,t}(\bmx  +  \epsilon  \mathbf{v}) \big]
\label{smoothed-func}
\end{aligned}
\end{equation}
where $\mathbf{v}\in\reals^d$ is a vector selected uniformly at random from the unit ball $\mathbb{B}_1$. The next lemma establishes some nice connections between the functions $\ell_{i,t}(\bmx) $ and $\hat{\ell}_{i,t}(\bmx)$, as well as the connections between $\nabla \hat{\ell}_{i,t}(\bmx_{i}(t))$ and $\mathbf{g}_{i,t} ( \bmx_{i}(t) )$. This lemma is of critical importance in our regret analysis.
\begin{lemma}\label{lemma-bandit-grad-est}
Let $\mathcal{F}_t$ be the $\sigma$-field generated by the entire history of the random variables to time $t$. Then for all $i\in\mathcal{V}$ and $t=1,\ldots,T$, we have the following.
\BIT
\item[(i)]
The gradient estimator $\mathbf{g}_{i,t}$ satisfies:
\begin{equation*}
\begin{aligned}
&\expect \left[    \mathbf{g}_{i,t} ( \bmx_{i}(t) ) \mid \mathcal{F}_t \right]
=   \nabla  \hat{\ell}_{i,t}( \bmx_{i}(t) )  \\
&\left\| \mathbf{g}_{i,t} ( \bmx )  \right\|
\leq   d \left\| \bmh_{i}(t) \left(  \bmh_{i}(t)^\tp \bmx - y_{i}(t)  \right) \right\| + d \| \bmh_{i}(t) \|^2 \epsilon,   \quad  \forall\bmx\in\reals^d.
\end{aligned}
\end{equation*}
\item[(ii)]
The smoothed function $\hat{\ell}_{i,t} $ satisfies for all $\forall\bmx\in\reals^d$ that
\begin{equation*}
\begin{aligned}
\big| \hat{\ell}_{i,t} ( \bmx) -  \ell_{i,t} ( \bmx ) \big|
&\leq   \left\| \bmh_{i}(t) \left(  \bmh_{i}(t)^\tp \bmx - y_{i}(t)  \right) \right\|  \epsilon + \| \bmh_{i}(t) \|^2  \epsilon^2. 
\end{aligned}
\end{equation*}
\EIT
\end{lemma}

The proof of Lemma \ref{lemma-bandit-grad-est} frequently utilizes the following lemma that can be easily obtained for any convex function.
\begin{lemma}\label{lemma-bandit-a-simple-lemma}
For a convex function $f: \reals^d \rightarrow  \reals$, we have for all $\bmx,\bmu\in\reals^d$ that
\begin{equation*}
\begin{aligned}
\left| f(\bmx)  - f(\bmu)  \right|
&\leq   \max\{ \| \nabla f(\bmx) \| , \| \nabla f(\bmu) \| \}  \cdot \| \bmx  - \bmu\|, 
\end{aligned}
\end{equation*}
\end{lemma}
\noindent{\em Proof.}
From the convexity of $f$, we have
\begin{equation*}
\begin{aligned}
f(\bmx)  - f(\bmu)   &\geq  \nabla f(\bmu)^\tp ( \bmx - \bmu ) \\
&\geq - \max\{ \| \nabla f(\bmx) \| , \| \nabla f(\bmu) \| \}  \cdot \| \bmx  - \bmu\|
\end{aligned}
\end{equation*}
and similarly,
\begin{equation*}
\begin{aligned}
f(\bmx)  - f(\bmu)   &\leq  \nabla f(\bmx)^\tp ( \bmx - \bmu ) \\
&\leq \max\{ \| \nabla f(\bmx) \| , \| \nabla f(\bmu) \| \}  \cdot \| \bmx  - \bmu\|
\end{aligned}
\end{equation*}
hence the desired inequality follows by combining the preceding two inequalities.
\hfill$\square$

\noindent{\em Proof of Lemma \ref{lemma-bandit-grad-est}.}
(i) Using the expression for $\mathbf{g}_{i,t} ( \bmx )$, we have
\begin{equation*}
\begin{aligned}
&\left\| \mathbf{g}_{i,t} ( \bmx )  \right\|  \\
&=  \frac{d}{2 \epsilon} \left\|    \big( \ell_{i,t} ( \bmx  +  \epsilon \bmu_{i}(t) )  -   \ell_{i,t} ( \bmx  -  \epsilon \bmu_{i}(t) ) \big) \cdot \bmu_{i}(t)   \right\|    \\
&\leq  \frac{d}{2 \epsilon}  \left\|   \ell_{i,t} ( \bmx  +  \epsilon \bmu_{i}(t) )  -   \ell_{i,t} ( \bmx  -  \epsilon \bmu_{i}(t) )  \right\|  \cdot \|  \bmu_{i}(t)  \|  \\
&\leq  \frac{d}{2 \epsilon}  \max\{ \| \nabla \ell_{i,t} ( \bmx  +  \epsilon \bmu_{i}(t) ) \| , \| \nabla \ell_{i,t} ( \bmx  -  \epsilon \bmu_{i}(t) ) \| \} \times 2 \epsilon \|  \bmu_{i}(t) \|^2  \\
&= d\cdot \max\{ \| \nabla \ell_{i,t} ( \bmx  +  \epsilon \bmu_{i}(t) ) \| , \| \nabla \ell_{i,t} ( \bmx  -  \epsilon \bmu_{i}(t) ) \| \}
\end{aligned}
\end{equation*}
where the second inequality follows from Lemma \ref{lemma-bandit-a-simple-lemma} and the last equality from $\|   \bmu_{i}(t)  \| = 1$. We provide a bound on $\| \nabla \ell_{i,t} ( \bmx  \pm  \epsilon \bmu_{i}(t) ) \|$ as follows:
\begin{equation}
\begin{aligned}[b]
& \left\| \nabla \ell_{i,t} ( \bmx \pm \epsilon \bmu_{i}(t) ) -  \nabla \ell_{i,t} ( \bmx) \right\|   \\
&= \big\| \bmh_{i}(t) \left(  \bmh_{i}(t)^\tp \left(  \bmx  \pm  \epsilon \bmu_{i}(t) \right) - y_{i}(t)  \right) -  \bmh_{i}(t) \left(  \bmh_{i}(t)^\tp \bmx - y_{i}(t)  \right) \big\|  \\
&= \epsilon \left\| \bmh_{i}(t) \bmh_{i}(t)^\tp \bmu_{i}(t)  \right\|\\
&\leq \epsilon \left\| \bmh_{i}(t) \bmh_{i}(t)^\tp \right\|   \cdot  \left\| \bmu_{i}(t)  \right\|   \\
&=   \sigma_{\max}\left(\bmh_{i}(t) \bmh_{i}(t)^\tp\right) \epsilon   \\
&= \| \bmh_{i}(t) \|^2  \epsilon
\label{lemma-bandit-grad-est-1}
\end{aligned}
\end{equation}
where $\sigma_{\max}(\cdot)$ denotes the largest singular value of a matrix, and the last equality follows from the fact that the largest singular value of $\frac{\bmh_{i}(t)\bmh_{i}(t)^\tp}{\| \bmh_{i}(t) \|^2} $ is one. Hence, the proof is complete by noting
\begin{equation*}
\begin{aligned}
&\left\| \nabla \ell_{i,t} ( \bmx  \pm  \epsilon \bmu_{i}(t) ) -  \nabla \ell_{i,t} ( \bmx ) \right\|  \geq \left\| \nabla \ell_{i,t} ( \bmx  \pm  \epsilon \bmu_{i}(t) ) \right\| -  \left\| \nabla \ell_{i,t} ( \bmx ) \right\|
\end{aligned}
\end{equation*}
and $\nabla \ell_{i,t} ( \bmx )  =  \bmh_{i}(t) \left(  \bmh_{i}(t)^\tp \bmx - y_{i}(t)  \right)$.

(ii) Using the definition (\ref{smoothed-func}), we have
\begin{equation*}
\begin{aligned}
&\big| \hat{\ell}_{i,t} ( \bmx) -  \ell_{i,t} ( \bmx ) \big|  \\
&= \left| \expect_{\mathbf{v}\in\mathbb{B}_1} \big[ \ell_{i,t}(\bmx  +  \epsilon  \mathbf{v}) \big] -  \ell_{i,t} ( \bmx ) \right|\\
&\leq \expect_{\mathbf{v}\in\mathbb{B}_1}  \left[ \left| \ell_{i,t}(\bmx  +  \epsilon  \mathbf{v})  -  \ell_{i,t} ( \bmx ) \right| \right] \\
&\leq   \expect_{\mathbf{v}\in\mathbb{B}_1}  \left[ \max\{ \| \nabla \ell_{i,t} ( \bmx  +  \epsilon \mathbf{v} ) \| , \| \nabla \ell_{i,t} ( \bmx   ) \| \} \cdot \epsilon \| \mathbf{v} \| \right]
\end{aligned}
\end{equation*}
where in the first inequality we used Jensen's inequality and in the last inequality we recalled Lemma \ref{lemma-bandit-a-simple-lemma}. Then following an argument similar to that of part (i) and using $\|  \mathbf{v}  \| \leq 1$, we get the desired estimate.
\hfill$\square$

As in the full information feedback setting, the analyses of accumulated disagreement and regret rely on the boundedness of $$
\sum_{t=1}^{T} \sum_{i=1}^{n} \left\| \bmh_{i}(t) \left(  \bmh_{i}(t)^\tp \bmx_{i}(t) - y_{i}(t)  \right)  \right\|^2 
$$
in expectation.
This turns out to be true, provided that the step size $\eta = \frac{1}{\kappa T^\beta}$ and the parameter $\epsilon$ are chosen appropriately.
\begin{lemma}\label{lemma-ls-grad-bandit}
Let Assumptions \ref{chapter6-1} hold. Suppose $\alpha_{\bmh} < n$. Let $\kappa >  \frac{2 n d^2 \alpha_{\bmh}}{n - \alpha_{\bmh}}$, $0 < \beta \leq 1$, and $\epsilon  =  \frac{1}{\sqrt{T}}$ for all $t=1,\ldots,T$. Introduce 
\begin{equation*}
\begin{aligned}
B_1 &= \left(   \frac{1}{\kappa} n  d^2 \alpha_{\bmh}^2  +  2 n \alpha_{\bmh} + \frac{1}{2} n^2  \right) \hat{\kappa}    \\
B_2 &= \left(  \frac{1}{2} \kappa  \sum_{i=1}^{n} \expect  \left[ \| \bmx_{i}(1) \!-\! \bmx^\star_{\mathrm{LS}} \|^2 \right]  \!+\!  n \ell^{\star} \sqrt{\alpha_{\bmh}}    \!+\!  \frac{1}{2}  n (\ell^{\star})^2   \right)  \hat{\kappa}    \\
B_3 &=  \sum_{i=1}^{n} \expect \big[ \big\| \bmx_{i}(1) - \bmx_{\mathrm{avg}}(1)  \big\|  \big] +  \sqrt{n}   \frac{\sigma_2(\bfW)}{1 - \sigma_2(\bfW)}  \left( \sum_{i=1}^{n} \expect [ \| \bmx_{i}(1) \| ] \right)  \\
B_4 &=  n d   \frac{ \sigma_2(\bfW)}{\kappa (1 - \sigma_2(\bfW)) }  \sqrt{2 \left( B_1  +  n \alpha_{\bmh}^2 \right)}  \\
B_5 &=  n  d  \frac{ \sigma_2(\bfW)}{\kappa (1 - \sigma_2(\bfW)) }  \sqrt{2 B_2}
\end{aligned}
\end{equation*}
with $\hat{\kappa} =   \frac{2 n \alpha_{\bmh}\kappa}{(n - \alpha_{\bmh})\kappa - 2 n d^2 \alpha_{\bmh}}$. Then along the Distributed Online Expected Linear Regression algorithm, there holds
\BIT
\item[(i)]
$
\sum_{t=1}^{T} \sum_{i=1}^{n} \expect  \left[ \left\| \bmh_{i}(t) \left(  \bmh_{i}(t)^\tp \bmx_{i}(t) - y_{i}(t)  \right)  \right\|^2 \right]  \leq  B_1  + B_2 \cdot T; 
$
\item[(ii)]
$
\sum_{t=1}^{T} \sum_{i=1}^{n} \expect \big[  \big\| \bmx_{i}(t) - \bmx_{\mathrm{avg}}(t)  \big\|  \big]
\leq B_3 + B_4 \cdot T^{\frac{1}{2} - \beta}  + B_5  \cdot  T^{1-\beta}. 
$

\EIT

\end{lemma}

\noindent{\em Proof.}
(i) By an argument similar to that of (\ref{lemma-ls-grad-4}), it follows that
\begin{equation}
\begin{aligned}[b]
&\sum_{i=1}^{n} \| \bmx_{i}(t+1) - \bmx^\star_{\mathrm{LS}} \|^2 \\
&\leq \sum_{i=1}^{n} \big\| \bmx_{i}(t) - \eta \cdot \mathbf{g}_{i,t} ( \bmx_{i}(t) ) - \bmx^\star_{\mathrm{LS}} \big\|^2  \\
&= \sum_{i=1}^{n} \| \bmx_{i}(t) - \bmx^\star_{\mathrm{LS}} \|^2 + \eta^2 \sum_{i=1}^{n}  \left\|  \mathbf{g}_{i,t} ( \bmx_{i}(t) ) \right\|^2 \\
&\quad- 2 \eta \sum_{i=1}^{n} \left( \bmx_{i}(t) - \bmx^\star_{\mathrm{LS}} \right)^\tp  \mathbf{g}_{i,t} ( \bmx_{i}(t) )
\label{lemma-ls-grad-bandit-1}
\end{aligned}
\end{equation}
taking the conditional expectation on $\mathcal{F}_t$ and using Lemma \ref{lemma-bandit-grad-est}(i), yields
\begin{equation}
\begin{aligned}[b]
&\sum_{i=1}^{n} \expect  \left[   \| \bmx_{i}(t+1) - \bmx^\star_{\mathrm{LS}} \|^2 \mid \mathcal{F}_t \right] \\
&=  \sum_{i=1}^{n} \| \bmx_{i}(t) - \bmx^\star_{\mathrm{LS}} \|^2 + \eta^2 \sum_{i=1}^{n}  \expect  \big[ \left\| \mathbf{g}_{i,t} ( \bmx_{i}(t) ) \right\|^2  \mid \mathcal{F}_t \big] \\
&\quad- 2 \eta \sum_{i=1}^{n}  \left( \bmx_{i}(t) - \bmx^\star_{\mathrm{LS}} \right)^\tp \nabla  \hat{\ell}_{i,t}( \bmx_{i}(t) )   \\
&\geq \sum_{i=1}^{n} \| \bmx_{i}(t) - \bmx^\star_{\mathrm{LS}} \|^2 + \eta^2 \sum_{i=1}^{n}  \expect  \big[ \left\| \mathbf{g}_{i,t} ( \bmx_{i}(t) ) \right\|^2  \mid \mathcal{F}_t \big] \\
&\quad- 2 \eta \sum_{i=1}^{n}  \big[  \hat{\ell}_{i,t}( \bmx_{i}(t) )   -   \hat{\ell}_{i,t}( \bmx^\star_{\mathrm{LS}} )  \big]
\label{lemma-ls-grad-bandit-2}
\end{aligned}
\end{equation}
where in the inequality we used the convexity of function $\hat{\ell}_{i,t}(\cdot)$. Rearranging the terms, we have
\begin{equation}
\begin{aligned}[b]
&\sum_{i=1}^{n}  \hat{\ell}_{i,t}( \bmx_{i}(t) )   -  \sum_{i=1}^{n} \hat{\ell}_{i,t}( \bmx^\star_{\mathrm{LS}} ) \\
&\leq  \frac{1}{2 \eta} \Bigg(  \sum_{i=1}^{n} \| \bmx_{i}(t) - \bmx^\star_{\mathrm{LS}} \|^2    -  \sum_{i=1}^{n} \expect  \left[   \| \bmx_{i}(t+1) - \bmx^\star_{\mathrm{LS}} \|^2 \mid \mathcal{F}_t \right]   \Bigg)  \\
&\quad +  \frac{\eta}{2}   \sum_{i=1}^{n}  \expect  \big[ \left\| \mathbf{g}_{i,t} ( \bmx_{i}(t) ) \right\|^2  \mid \mathcal{F}_t \big] .
\label{lemma-ls-grad-bandit-3}
\end{aligned}
\end{equation}
We provide a lower bound on the left-hand side of (\ref{lemma-ls-grad-bandit-3}) in terms of function $\ell_{i,t}$, by Lemma \ref{lemma-bandit-grad-est}(ii),
\begin{equation}
\begin{aligned}[b]
&\sum_{i=1}^{n}  \hat{\ell}_{i,t}( \bmx_{i}(t) )   -  \sum_{i=1}^{n} \hat{\ell}_{i,t}( \bmx^\star_{\mathrm{LS}} ) \\
&\geq  \sum_{i=1}^{n}  \left(    \ell_{i,t}( \bmx_{i}(t) )  - \left\| \bmh_{i}(t) \left(  \bmh_{i}(t)^\tp \bmx_{i}(t) - y_{i}(t)  \right) \right\|   \epsilon  - \alpha_{\bmh}  \epsilon^2  \right)   \\
&\quad -  \sum_{i=1}^{n}  \left(    \ell_{i,t}( \bmx^\star_{\mathrm{LS}} )  + \left\| \bmh_{i}(t) \left(  \bmh_{i}(t)^\tp \bmx^\star_{\mathrm{LS}} - y_{i}(t)  \right) \right\|  \epsilon  + \alpha_{\bmh}  \epsilon^2  \right)  \\
&\geq  \sum_{i=1}^{n} \ell_{i,t}( \bmx_{i}(t) )  -  \sum_{i=1}^{n} \ell_{i,t}( \bmx^\star_{\mathrm{LS}} )  -  2 n \alpha_{\bmh}  \epsilon^2 \\
&\quad- \epsilon  \sum_{i=1}^{n}  \left\| \bmh_{i}(t) \left(  \bmh_{i}(t)^\tp \bmx^\star_{\mathrm{LS}} - y_{i}(t)  \right) \right\| -   \epsilon \sum_{i=1}^{n}  \left\| \bmh_{i}(t) \left(  \bmh_{i}(t)^\tp \bmx_{i}(t) - y_{i}(t)  \right)  \right\|
\label{lemma-ls-grad-bandit-4}
\end{aligned}
\end{equation}
the last two terms can be respectively bounded as follows:
\begin{equation}
\begin{aligned}[b]
&\epsilon  \sum_{i=1}^{n}   \left\|   \bmh_{i}(t) \left(  \bmh_{i}(t)^\tp \bmx^\star_{\mathrm{LS}} - y_{i}(t)  \right) \right\| \\
&\leq  \epsilon  \sum_{i=1}^{n}  \big| \bmh_{i}(t)^\tp \bmx^\star_{\mathrm{LS}} - z_{i}(t)  \big|   \cdot  \big\| \bmh_{i}(t) \big\|
\leq  n \ell^{\star} \sqrt{\alpha_{\bmh}}   \epsilon
\label{lemma-ls-grad-bandit-5}
\end{aligned}
\end{equation}
because of $\left\| \bmh_{i}(t) \right\|^2 \leq \alpha_{\bmh} $ for all $i\in\mathcal{V}$ and $t=1,\ldots,T$ and the assumption that $\big| \bmh_{i}(t)^\tp \bmx^\star_{\mathrm{LS}} - y_{i}(t)  \big|  \leq \ell^{\star}$. On the other hand, we have
\begin{equation}
\begin{aligned}[b]
&\epsilon \sum_{i=1}^{n}  \left\| \bmh_{i}(t) \left(  \bmh_{i}(t)^\tp \bmx_{i}(t) - y_{i}(t)  \right)  \right\| \\
&=  n \epsilon  \cdot  \frac{1}{n} \sum_{i=1}^{n}   \left\| \bmh_{i}(t) \left(  \bmh_{i}(t)^\tp \bmx_{i}(t) - y_{i}(t)  \right)  \right\|  \\
&\leq  \frac{1}{2}  \left( n \epsilon \right)^2  +  \frac{1}{2}  \left( \frac{1}{n} \sum_{i=1}^{n}  \left\| \bmh_{i}(t) \left(  \bmh_{i}(t)^\tp \bmx_{i}(t) - y_{i}(t)  \right)  \right\|  \right)^2  \\
&\leq  \frac{1}{2}   n^2 \epsilon^2  +  \frac{1}{2 n}  \sum_{i=1}^{n}  \left\| \bmh_{i}(t) \left(  \bmh_{i}(t)^\tp \bmx_{i}(t) - y_{i}(t)  \right)  \right\|^2
\label{lemma-ls-grad-bandit-6}
\end{aligned}
\end{equation}
because of the convexity of the norm square function. Combining the inequalities (\ref{lemma-ls-grad-bandit-4}), (\ref{lemma-ls-grad-bandit-5}) and (\ref{lemma-ls-grad-bandit-6}), we get
\begin{equation}
\begin{aligned}[b]
& \sum_{i=1}^{n}  \hat{\ell}_{i,t}( \bmx_{i}(t) )   -  \sum_{i=1}^{n} \hat{\ell}_{i,t}( \bmx^\star_{\mathrm{LS}} ) \\
&\geq  \sum_{i=1}^{n} \ell_{i,t}( \bmx_{i}(t) )  -  \sum_{i=1}^{n} \ell_{i,t}( \bmx^\star_{\mathrm{LS}} )  - \frac{1}{2 n}  \sum_{i=1}^{n}  \left\| \bmh_{i}(t) \left(  \bmh_{i}(t)^\tp \bmx_{i}(t) - y_{i}(t)  \right)  \right\|^2 \\
&\quad-   n \ell^{\star} \sqrt{\alpha_{\bmh}}   \epsilon  - \left(  2 n \alpha_{\bmh} + \frac{1}{2} n^2  \right)  \epsilon^2.
\label{lemma-ls-grad-bandit-7}
\end{aligned}
\end{equation}
Substituting the preceding inequality into (\ref{lemma-ls-grad-bandit-3}) and using Lemma \ref{lemma-bandit-grad-est}(i), \ie,
\begin{equation}
\begin{aligned}[b]
&\sum_{i=1}^{n}  \expect  \big[ \left\| \mathbf{g}_{i,t} ( \bmx_{i}(t) ) \right\|^2  \mid \mathcal{F}_t \big]\\
&\leq  \sum_{i=1}^{n} d^2  \left(   \left\| \bmh_{i}(t) \left(  \bmh_{i}(t)^\tp \bmx_{i}(t) - y_{i}(t)  \right)  \right\| +  \| \bmh_{i}(t) \|^2 \epsilon  \right)^2   \\
&\leq  2 d^2   \sum_{i=1}^{n} \left\| \bmh_{i}(t) \left(  \bmh_{i}(t)^\tp \bmx_{i}(t) - y_{i}(t)  \right)  \right\|^2 +  2 n  d^2 \alpha_{\bmh}^2 \epsilon^2
\label{lemma-ls-grad-bandit-8}
\end{aligned}
\end{equation}
we find the following estimate by taking the total expectation,
\begin{equation}
\begin{aligned}[b]
&\sum_{i=1}^{n}  \expect [  \ell_{i,t}( \bmx_{i}(t) ) ]  -  \sum_{i=1}^{n} \expect [ \ell_{i,t}( \bmx^\star_{\mathrm{LS}} )  ]\\
&\leq  \frac{1}{2 \eta}\! \Bigg(\!\!  \sum_{i=1}^{n}\! \expect\!  \left[ \| \bmx_{i}(t) \!-\! \bmx^\star_{\mathrm{LS}} \|^2 \right] \!-\!  \sum_{i=1}^{n}\! \expect\!  \left[ \| \bmx_{i}(t+1) \!-\! \bmx^\star_{\mathrm{LS}} \|^2 \right]   \!\!\Bigg)  \\
&\quad  + \left( d^2 \eta + \frac{1}{2 n} \right)  \sum_{i=1}^{n} \expect  \left[ \left\| \bmh_{i}(t) \left(  \bmh_{i}(t)^\tp \bmx_{i}(t) - y_{i}(t)  \right)  \right\|^2 \right] \\
&\quad  + n \ell^{\star} \sqrt{\alpha_{\bmh}}   \epsilon +  \left( n  d^2 \alpha_{\bmh}^2 \eta + 2 n \alpha_{\bmh} + \frac{1}{2} n^2  \right)  \epsilon^2.
\label{lemma-ls-grad-bandit-9}
\end{aligned}
\end{equation}
Using the self-boundedness property of function $\ell_{i,t}(\cdot)$ (cf. (\ref{lemma-ls-grad-5b-self-bound})) and following similar lines as that of Lemma \ref{lemma-ls-grad}, we have
\begin{equation}
\begin{aligned}[b]
& \left( \frac{1}{2 \alpha_{\bmh}} \!-\! \frac{1}{2 n} \!-\!  d^2 \eta  \right) \sum_{t=1}^{T}\! \sum_{i=1}^{n}\! \expect\!  \left[ \left\| \bmh_{i}(t) \left(  \bmh_{i}(t)^\tp \bmx_{i}(t) \!-\! y_{i}(t)  \right)  \right\|^2 \right]   \\
&\leq  \frac{1}{2 \eta}  \sum_{i=1}^{n} \expect  \left[ \| \bmx_{i}(1) - \bmx^\star_{\mathrm{LS}} \|^2 \right]
+ \frac{1}{2}  n (\ell^{\star})^2 \cdot T  \\
&\quad+  n  d^2 \alpha_{\bmh}^2  \cdot  \eta \epsilon^2 T
+  n \ell^{\star} \sqrt{\alpha_{\bmh}}  \cdot \epsilon T
+  \Big(  2 n \alpha_{\bmh} + \frac{1}{2} n^2  \Big)  \cdot   \epsilon^2 T
\label{lemma-ls-grad-bandit-10}
\end{aligned}
\end{equation}
dividing both side by the positive term $\left( \frac{1}{2 \alpha_{\bmh}} - \frac{1}{2 n} -  d^2 \eta  \right)$ (due to $\kappa >  \frac{2 n d^2 \alpha_{\bmh}}{n - \alpha_{\bmh}}$ and $\alpha_{\bmh} < n$), yields
\begin{equation}
\begin{aligned}[b]
&\sum_{t=1}^{T} \sum_{i=1}^{n} \expect  \left[ \left\| \bmh_{i}(t) \left(  \bmh_{i}(t)^\tp \bmx_{i}(t) - y_{i}(t)  \right)  \right\|^2 \right]  \\
& \leq  \frac{\hat{\kappa}}{2 \eta}  \sum_{i=1}^{n} \expect  \left[ \| \bmx_{i}(1) - \bmx^\star_{\mathrm{LS}} \|^2 \right] + \frac{1}{2}  n (\ell^{\star})^2 \hat{\kappa} \cdot T \\
&\quad+   n  d^2 \alpha_{\bmh}^2 \hat{\kappa} \cdot  \eta \epsilon^2  T +  n \ell^{\star} \sqrt{\alpha_{\bmh}} \hat{\kappa} \cdot \epsilon T+    \left(\!  2 n \alpha_{\bmh} + \frac{1}{2} n^2  \!\right) \hat{\kappa} \cdot   \epsilon^2 T  \\
& \leq \left(   \frac{1}{\kappa} n  d^2 \alpha_{\bmh}^2  +  2 n \alpha_{\bmh} + \frac{1}{2} n^2  \right) \hat{\kappa} \\
&\quad+ \left(  \frac{1}{2} \kappa  \sum_{i=1}^{n} \expect  \left[ \| \bmx_{i}(1) - \bmx^\star_{\mathrm{LS}} \|^2 \right]  +  n \ell^{\star} \sqrt{\alpha_{\bmh}}    +  \frac{1}{2}  n (\ell^{\star})^2   \right) \times\hat{\kappa} \cdot T  \\
& =  B_1  +  B_2 \cdot T
\label{lemma-ls-grad-bandit-11}
\end{aligned}
\end{equation}
where in the last inequality we used $\eta = \frac{1}{\kappa T^\beta}$ and $\epsilon  = \frac{1}{\sqrt{T}}$ for all $t=1,\ldots,T$.

(ii) The analysis of the accumulated disagreement is similar to that of Lemma \ref{lemma-ls-grad}(ii), and it is easy to get
\begin{equation}
\begin{aligned}[b]
&\sum_{t=1}^{T} \sum_{i=1}^{n}  \big\| \bmx_{i}(t) - \bmx_{\mathrm{avg}}(t)  \big\| \\
&\leq \sum_{i=1}^{n}  \big\| \bmx_{i}(1) - \bmx_{\mathrm{avg}}(1)  \big\|
+  n^{3/2}   \frac{\sigma_2(\bfW)}{1 - \sigma_2(\bfW)}  \max_{i\in \mathcal{V}}  \{   \| \bmx_{i}(1) \|  \}  \\
&\quad + n^{3/2}    \frac{ \sigma_2(\bfW)}{1 - \sigma_2(\bfW)}  \eta  \sum_{t=1}^{T-1} \sum_{i=1}^{n}  \left\| \mathbf{g}_{i,t} ( \bmx_{i}(t) ) \right\|.
\label{lemma-ls-disagree-12}
\end{aligned}
\end{equation}
We are left to bound the last term on the right-hand side of (\ref{lemma-ls-disagree-12}). Summing the inequalities in (\ref{lemma-ls-grad-bandit-8}) over $t=1$ to $t=T$, taking the total expectation on both sides and then combining with inequality (\ref{lemma-ls-grad-bandit-11}), we find that
\begin{equation}
\begin{aligned}[b]
&\sum_{t=1}^{T} \sum_{i=1}^{n}  \expect  \big[ \left\| \mathbf{g}_{i,t} ( \bmx_{i}(t) ) \right\|^2  \big]  \\
&\leq  2 d^2  \sum_{t=1}^{T} \sum_{i=1}^{n} \expect  \left[ \left\| \bmh_{i}(t) \left(  \bmh_{i}(t)^\tp \bmx_{i}(t) - y_{i}(t)  \right)  \right\|^2 \right] +  2 n  d^2 \alpha_{\bmh}^2 \cdot \epsilon^2  T \\
&\leq  2 d^2  \left( B_1  +  n \alpha_{\bmh}^2 \right) + 2 d^2  B_2  \cdot T  .
\label{lemma-ls-grad-bandit-12}
\end{aligned}
\end{equation}
Using Jensen's inequality, we further have
\begin{equation}
\begin{aligned}[b]
&\sum_{t=1}^{T} \sum_{i=1}^{n}  \expect  \big[ \left\| \mathbf{g}_{i,t} ( \bmx_{i}(t) ) \right\|  \big]\\
&\leq  \sqrt{   n T    \sum_{t=1}^{T} \sum_{i=1}^{n}  \expect  \big[ \left\| \mathbf{g}_{i,t} ( \bmx_{i}(t) ) \right\|^2  \big] }\\
&\leq d\sqrt{ 2 n   \left( B_1  +  n \alpha_{\bmh}^2 \right) } \cdot \sqrt{T}  +  d \sqrt{ 2 n  B_2 } \cdot T.
\end{aligned}
\end{equation}
taking the total expectation on both sides of (\ref{lemma-ls-disagree-12}) and then using the preceding inequality and $\eta = \frac{1}{\kappa  T^{\beta}}$, we derive the desired bound.
\hfill$\square$

\medskip

\noindent{\it Proof of the theorem.}
Combining the inequalities (\ref{lemma-ls-grad-bandit-3}), (\ref{lemma-ls-grad-bandit-4}), (\ref{lemma-ls-grad-bandit-5}) and (\ref{lemma-ls-grad-bandit-8}), and taking the total expectation, we obtain
\begin{equation}
\begin{aligned}[b]
&\sum_{i=1}^{n}  \expect [  \ell_{i,t}( \bmx_{i}(t) ) ]  -  \sum_{i=1}^{n} \expect [ \ell_{i,t}( \bmx^\star_{\mathrm{LS}} )  ] \\
&\leq  \frac{1}{2 \eta} \left(  \sum_{i=1}^{n} \expect\!  \left[ \| \bmx_{i}(t) \!-\! \bmx^\star_{\mathrm{LS}} \|^2 \right]   \!-\!  \sum_{i=1}^{n} \expect  \left[ \| \bmx_{i}(t+1) \!-\! \bmx^\star_{\mathrm{LS}} \|^2 \right]   \right)\\
&\quad + d^2 \eta   \sum_{i=1}^{n} \expect  \left[ \left\| \bmh_{i}(t) \left(  \bmh_{i}(t)^\tp \bmx_{i}(t) - y_{i}(t)  \right) \right\|^2 \right] \\
&\quad + \epsilon \sum_{i=1}^{n} \expect  \left[ \left\| \bmh_{i}(t) \left(  \bmh_{i}(t)^\tp \bmx_{i}(t) - y_{i}(t)  \right) \right\|  \right]
+ n \ell^{\star} \sqrt{\alpha_{\bmh}}   \epsilon   \\
&\quad+  2 n \alpha_{\bmh} \epsilon^2   +   n  d^2 \alpha_{\bmh}^2 \eta  \epsilon^2
\label{theorem-ls-bandit-1}
\end{aligned}
\end{equation}
in fact, this inequality is just (\ref{lemma-ls-grad-bandit-9}) by substituting (\ref{lemma-ls-grad-bandit-6}) into the preceding inequality. Then, summing the inequalities in (\ref{theorem-ls-bandit-1}) over $t=1$ to $t=T$, we have
\begin{equation}
\begin{aligned}[b]
&  \sum_{t=1}^{T} \sum_{i=1}^{n}  \expect [  \ell_{i,t}( \bmx_{i}(t) ) ]  -  \sum_{i=1}^{n} \expect [ \ell_{i,t}( \bmx^\star_{\mathrm{LS}} )  ]   \\
&\leq  \frac{1}{2 \eta} \!\sum_{t=1}^{T}\! \left(  \sum_{i=1}^{n}\! \expect\!  \left[ \| \bmx_{i}(t) \!- \! \bmx^\star_{\mathrm{LS}} \|^2 \right]  \! - \! \sum_{i=1}^{n}\! \expect\!  \left[ \| \bmx_{i}(t+1) \!-\! \bmx^\star_{\mathrm{LS}} \|^2 \right]   \right) \\
&\quad + d^2 \eta  \sum_{t=1}^{T} \sum_{i=1}^{n} \expect  \left[ \left\| \bmh_{i}(t) \left(  \bmh_{i}(t)^\tp \bmx_{i}(t) - y_{i}(t)  \right) \right\|^2  \right] \\
&\quad + \sum_{t=1}^{T} \epsilon \sum_{i=1}^{n} \expect  \left[ \left\| \bmh_{i}(t) \left(  \bmh_{i}(t)^\tp \bmx_{i}(t) - y_{i}(t)  \right) \right\|  \right] \\
&\quad+ n \ell^{\star} \sqrt{\alpha_{\bmh}} \cdot  \epsilon T   +  2 n \alpha_{\bmh} \cdot \epsilon^2 T  + n  d^2 \alpha_{\bmh}^2   \cdot \eta \epsilon^2 T
\label{theorem-ls-bandit-2}
\end{aligned}
\end{equation}
combining this with (\ref{lemma-ls-grad-bandit-11}), using Jensen's inequality, and the fact that $\epsilon  =  \frac{1}{\sqrt{T}}$ for all $t=1,\ldots,T$, yields
\begin{equation}
\begin{aligned}[b]
&\sum_{t=1}^{T} \sum_{i=1}^{n}  \expect [  \ell_{i,t}( \bmx_{i}(t) ) ]  -  \sum_{i=1}^{n} \expect [ \ell_{i,t}( \bmx^\star_{\mathrm{LS}} )  ]  \\
&\leq  B_6 +  B_7 \cdot  T^{1-\beta}  + B_8 \cdot \sqrt{T} + B_9  \cdot  T^\beta
\label{theorem-ls-bandit-2a}
\end{aligned}
\end{equation}
where
\begin{equation*}
\begin{aligned}
B_6  &=   \frac{m^2}{\kappa} B_1 +   \sqrt{n  B_1}   +  \frac{n  m^2 \alpha_{\bmh}^2}{\kappa}  +  2 n \alpha_{\bmh}   \\
B_7   &=  \frac{m^2}{\kappa} B_2    \\
B_8  &= \sqrt{n  B_2}  + n \ell^{\star} \sqrt{\alpha_{\bmh}}  \\
B_9  &= \frac{\kappa}{2} \sum_{i=1}^{n} \expect  \left[ \| \bmx_{i}(1) - \bmx^\star_{\mathrm{LS}} \|^2 \right].
\end{aligned}
\end{equation*}
From (\ref{theorem-ls-regret-4}) we know that
\begin{equation}
\begin{aligned}[b]
\sum_{t=1}^{T} \sum_{j=1}^{n} \ell_{j,t} \left( \bmx_{j}(t) \right)
&\geq   \frac{1}{1 + T^{-\gamma}} \sum_{t=1}^{T} \sum_{j=1}^{n}  \ell_{j,t} \left( \bmx_{i}(t) \right) -   T^{\gamma } \cdot  \mathcal{R}(T)
\label{theorem-ls-bandit-3}
\end{aligned}
\end{equation}
where $\gamma > 0$ and as in (\ref{theorem-ls-regret-5}), $\mathcal{R}(T)$ can be bounded as follows:
\begin{equation}
\begin{aligned}[b]
\mathcal{R}(T)
&\leq  2 \alpha_{\bmh} n \left(  \sum_{t=1}^{T} \sum_{i=1}^{n}  \big\| \bmx_{i}(t) - \bmx_{\mathrm{avg}}(t) \big\|  \right)^2\\
&\leq  6 \alpha_{\bmh} n B_3^2 + 6 \alpha_{\bmh} n B_4^2 \cdot T^{1- 2 \beta} +  6 \alpha_{\bmh} n B_5^2 \cdot T^{2(1-\beta)}  \\
&\leq  B_{10} \cdot T^{2(1-\beta)}
\label{theorem-ls-bandit-4}
\end{aligned}
\end{equation}
where $B_{10} = 6 \alpha_{\bmh} n \left(  B_3^2 +  B_4^2  +   B_5^2 \right) $ and the second inequality is based on Lemma \ref{lemma-ls-grad-bandit}(ii). Combining the results in (\ref{theorem-ls-bandit-2a}), (\ref{theorem-ls-bandit-3}) and (\ref{theorem-ls-bandit-4}), we find that
\begin{equation}
\begin{aligned}[b]
& \sum_{t=1}^{T}\Big( \sum_{j=1}^{n}  \expect [  \ell_{j,t}( \bmx_{i}(t) ) ]  -  \sum_{j=1}^{n} \expect [ \ell_{j,t}( \bmx^\star_{\mathrm{LS}} )  ] \Big)   \\
&\leq \frac{1 + T^\gamma}{T^\gamma}  \Big(   B_6 +  B_7 \cdot  T^{1-\beta}  + B_8 \cdot \sqrt{T} + B_9  \cdot  T^\beta \\
&\qquad\qquad\qquad+ B_{10} \cdot T^{2(1-\beta) + \gamma} \Big) + T^{-\gamma} \sum_{j=1}^{n} \expect [ \ell_{j,t}( \bmx^\star_{\mathrm{LS}} )  ]    \\
&\leq  \left(1 +  T^{-\gamma}\right) \Big(   B_6 +  B_7 \cdot  T^{1-\beta}  + B_8 \cdot \sqrt{T} + B_9  \cdot  T^\beta \\
&\qquad\qquad\qquad\quad+ B_{10} \cdot T^{2(1-\beta) + \gamma} \Big) + \frac{1}{2} n (\ell^{\star})^2 \cdot  T^{1-\gamma}  \\
&\leq  2 \Big(   B_6 +  B_7 \cdot  T^{1-\beta}  + B_8 \cdot \sqrt{T} + B_9  \cdot  T^\beta \\
&\qquad\qquad+ B_{10} \cdot T^{2(1-\beta) + \gamma} \Big) + \frac{1}{2} n (\ell^{\star})^2 \cdot  T^{1-\gamma}
\label{theorem-ls-bandit-5}
\end{aligned}
\end{equation}
due to the assumption of $\left|  \bmh_{j}(t)^\tp \bmx_{\mathrm{LS}}^{\star}  - y_{j}(t) \right| \leq \ell^{\star}$. It can be derived from the term $T^{2(1-\beta) + \gamma}$ that $\beta >  \frac{1}{2}$ must hold. Based on this fact, we can see that there exist three dominant terms on the right-hand side of (\ref{theorem-ls-bandit-5}): $T^\beta $, $T^{2(1-\beta) + \gamma}$ and $T^{1- \gamma}$. Suppose that $\beta = \frac{1}{2} + \pi$ with $\pi \in(0,\frac{1}{2}) $, then the last two dominant terms become $T^{ 1 - 2 \pi + \gamma}$ and $T^{1- \gamma}$, which yields the optimal choice of $\gamma = \pi$ by setting $1 - 2 \pi + \gamma = 1- \gamma$. We now are left to balance between $T^{\frac{1}{2} + \pi}$ and $T^{1- \pi}$, by setting $\frac{1}{2} + \pi = 1 - \pi$ we get the optimal choice of $\pi = \frac{1}{4}$. Hence, we have the final regret bound
\begin{align*}
\Nreg_{\mathrm{LS}}(i,T)  \leq  B \cdot T^{3/4},\qquad\qquad    T\geq 2
\end{align*}
where
\begin{align*}
B   &=  \frac{1}{2} n (\ell^{\star})^2  +  \kappa \sum_{i=1}^{n} \expect  \left[ \| \bmx_{i}(1) - \bmx^\star_{\mathrm{LS}} \|^2 \right]  + 12 \alpha_{\bmh} n \left(  B_3^2 +  B_4^2  +   B_5^2 \right)   \\
&\quad +  2 \bigg( \sqrt{n  B_1}   + \sqrt{n  B_2} + \frac{m^2}{\kappa} \left( B_1 +  B_2 + n \alpha_{\bmh}^2\right)      n \ell^{\star} \sqrt{\alpha_{\bmh}} + 2 n \alpha_{\bmh}   \bigg).
\end{align*}
This completes the proof of the desired theorem.
\hfill$\square$

\section{Adaptive Adversaries}

In this subsection, we consider the case where the data is generated by an {\it adaptive} adversary, where for each node $i$ and in any round $t$, the covariate vector and its outcome $(\bmh_i(t),y_i(t))$ may depend on the predictions made so far by node $i$. We assume that $(\bmh_i(t),y_i(t)) \in \mathcal{K}_{\mathbf{Ad}}$ where
\begin{equation}
\begin{aligned}
\mathcal{K}_{\mathbf{Ad}} =
\{ (\bmh,y ) \,:\,  \| \bmh \|^2 \leq \alpha_{\bmh},\ | y  | \leq \alpha_y  \}.
\label{space-k-ad}
\end{aligned}
\end{equation}

In addition, we consider scenarios where the decision space ${\cal K}$ is compact, and w.l.o.g. that $\mathbf{0}_m$ lies in the interior of ${\cal K}$.
\begin{assumption}\label{chapter5-2}
The decision space of all the nodes, denoted $\mathcal{K}$, satisfies that
$\mathbb{B}_{r}  \subseteq \mathcal{K} \subseteq \mathbb{B}_{R}$ for some  $0 < r \leq R$.
\end{assumption}

The following Distributed Online Expected SP Linear Regression algorithm is suitable for the adaptive adversary setting by adding a shrinking projection onto $(1-\xi) \mathcal{K}$ in the average step of the Distributed Online Expected Linear Regression algorithm. 

\begin{mybox}{Distributed Online Expected SP Linear Regression (\cite{9216151})}

{\bf Initialize} Initial local estimates $\bmx_{i}(1) \in \reals^d$ for all $i\in\mathcal{V}$
For all $t=1,\dots,T$ and $i\in\mathcal{V}$, DO

\begin{itemize}
\item Query $\ell_{i,t} ( \bmx_{i}(t)  +  \epsilon \bmu_{i}(t) )$ and $\ell_{i,t} ( \bmx_{i}(t)  -  \epsilon \bmu_{i}(t) )$ with $\bmu_{i}(t) \in \reals^d$ be a unit vector generated uniformly at random (\ie, $\| \bmu_{i}(t) \| = 1$);
\item Compute
\begin{equation*}
\begin{aligned}
\mathbf{g}_{i,t} ( \bmx_{i}(t) ) &=  \frac{m}{2 \epsilon} \big( \ell_{i,t} ( \bmx_{i}(t)  +  \epsilon \bmu_{i}(t) )  \\
&\qquad\qquad-   \ell_{i,t} ( \bmx_{i}(t)  -  \epsilon \bmu_{i}(t) ) \big) \cdot \bmu_{i}(t);
\end{aligned}
\end{equation*}
\item  Compute  $\mathbf{h}_{i}(t) =  \bmx_{i}(t) - \frac{1}{\kappa T^\beta} \cdot \mathbf{g}_{i,t} ( \bmx_{i}(t) )$;

\item Receive $\mathbf{h}_{j}(t)$ from $j\in\mathcal{N}_{i}$; and Update the estimated parameter vector as:
\begin{equation*}
\begin{aligned}
\bmx_{i}(t+1) &=  \mathpzc{P}_{(1-\xi) \mathcal{K}} \Big(   \sum_{j=1}^n \bfW_{ij} \cdot \mathbf{h}_{j}(t)  \Big).
\end{aligned}
\end{equation*}
\end{itemize}
\end{mybox}

When $\xi = \epsilon/r$, the projection onto $(1-\xi) \mathcal{K}$ ensures that $\bmx_i(t+1)$ remains in ${\cal K}$.  Since the adversaries may adapt to the previously randomly selected predictors, the covariate vectors and their outcomes may be random as well. To account for this additional randomness and the restriction on the decision set, we modify the definition of regret once more:
\begin{equation*}
\begin{aligned}
\Nreg_{\mathrm{LS}}(j,T) &\triangleq \sum_{t=1}^{T}  \sum_{i=1}^{n} \expect \left[ \ell_{i,t}(\bmx_{j}(t)) \right] - \min_{\bmx\in\mathcal{K}}\sum_{t=1}^{T}  \sum_{i=1}^{n} \expect \left[ \ell_{i,t}(\bmx) \right].
\end{aligned}
\end{equation*}

The following theorem provides an upper bound of the regret for the Distributed Online Expected SP Linear Regression algorithm.  The scaling in $\sqrt{T}$ of this upper bound results from the compactness of the decision set ${\cal K}$ and that of the adversary strategy set ${\cal K}_{\mathbf{Ad}}$.

\begin{theorem}\label{theorem-ls-bandit-adversary}
Assume that $\mathrm{rank(\bmH(t))} = d$ for at least one $t\in\{ 1,\ldots,T\}$ and that Assumptions \ref{chapter6-1}(i) and \ref{chapter5-2} hold. The regret of Distributed Online Expected SP Linear Regression algorithm with parameters $\beta=1/2$, $\epsilon  =  \frac{1}{\sqrt{T}}$, $\kappa=1$, and $\xi=\epsilon/r$, satisfies for all $i\in\mathcal{V}$ and $T\ge \left\lceil  1/r^2 \right\rceil$:
\begin{equation*}
\begin{aligned}
\Nreg_{\mathrm{LS}}(i,T)  &\leq  \tilde{B}_{\mathcal{G}}(d,L)  \sqrt{T},
\end{aligned}
\end{equation*}
where $ \tilde{B}_{\mathcal{G}}(d,L) = \mathcal{O}\left( \frac{\sigma_2(\bfW)}{1-\sigma_2(\bfW)}   n^{3/2} d^2 L^3 \right) $ and $L = \alpha_{\bmh} R + \sqrt{\alpha_{\bmh}} \alpha_y$.
\end{theorem}
\noindent{\it Proof.} We first provide a bound on the gradient of loss function $\ell_{i,t}(\bmx)$ for any $\bmx\in\mathcal{K}$,
\begin{equation}
\begin{aligned}[b]
\left\|  \bmh_{i}(t) \left(  \bmh_{i}(t)^\tp \bmx - y_{i}(t)  \right) \right\|
&\leq \| \bmh_{i}(t) \| \left( \| \bmh_{i}(t) \| \cdot \| \bmx \|  + y_{i}(t) \right) \\
&\leq \alpha_{\bmh} R + \sqrt{\alpha_{\bmh}} \alpha_y
= L.
\label{theorem-ls-bandit-adversary-0}
\end{aligned}
\end{equation}
It follows  that for any $\bmx \in (1-\xi)\mathcal{K}$,
\begin{equation}
\begin{aligned}[b]
 \sum_{i=1}^{n} \| \bmx_{i}(t+1) - \bmx \|^2 
&= \sum_{i=1}^{n} \bigg\| \mathpzc{P}_{(1-\xi) \mathcal{K}} \Big( \sum_{j=1}^{n}  \bfW_{ij} \cdot \mathbf{h}_{j}(t) \Big) - \bmx \bigg\|^2\\
&\leq \sum_{i=1}^{n} \bigg\| \sum_{j=1}^{n} \bfW_{ij} \cdot \mathbf{h}_{j}(t) - \bmx \bigg\|^2
\label{theorem-ls-bandit-adversary-1}
\end{aligned}
\end{equation}
where we used the non-expansiveness of the Euclidean projection, \ie, $\|  \mathpzc{P}_{(1-\xi) \mathcal{K}} (\bmx) -  \mathpzc{P}_{(1-\xi) \mathcal{K}} (\bmu) \|  \leq  \|  \bmx  -  \bmu \|$ for any $\bmx,\bmu\in\reals^d$. Then, following an argument similar to that of (\ref{lemma-ls-grad-bandit-1})--(\ref{lemma-ls-grad-bandit-3}), we have that, for any $\bmx \in (1-\xi)\mathcal{K}$,
\begin{equation}
\begin{aligned}[b]
&\sum_{i=1}^{n}  \hat{\ell}_{i,t}( \bmx_{i}(t) )   -  \sum_{i=1}^{n} \hat{\ell}_{i,t}( \bmx ) \\
&\leq  \frac{1}{2 \eta} \left(  \sum_{i=1}^{n} \| \bmx_{i}(t) - \bmx \|^2    -  \sum_{i=1}^{n} \expect  \left[   \| \bmx_{i}(t+1) - \bmx \|^2 \mid \mathcal{F}_t \right]   \right) \\
&\quad+  \frac{\eta}{2}   \sum_{i=1}^{n}  \expect  \big[ \left\| \mathbf{g}_{i,t} ( \bmx_{i}(t) ) \right\|^2  \mid \mathcal{F}_t \big] .
\label{theorem-ls-bandit-adversary-2}
\end{aligned}
\end{equation}
Now we have a new bound on the gradient estimator, by using Lemma \ref{lemma-bandit-grad-est} and (\ref{theorem-ls-bandit-adversary-0}),
\begin{equation}
\begin{aligned}[b]
\expect  \big[ \left\| \mathbf{g}_{i,t} ( \bmx_{i}(t) ) \right\|^2  \mid \mathcal{F}_t \big]
&\leq d^2 \Big(  \left\| \bmh_{i}(t) \left(  \bmh_{i}(t)^\tp \bmx - y_{i}(t)  \right) \right\|  + d \| \bmh_{i}(t) \|^2 \epsilon \Big)^2\\ &
\leq 2 d^2 L^2 + 2 d^2 \alpha_{\bmh}^2 \epsilon^2.
\label{theorem-ls-bandit-adversary-3}
\end{aligned}
\end{equation}
On the other hand, the left-hand side of (\ref{theorem-ls-bandit-adversary-2}) can be lower bounded as follows:
\begin{equation*}
\begin{aligned}
&\sum_{i=1}^{n}  \hat{\ell}_{i,t}( \bmx_{i}(t) )   -  \sum_{i=1}^{n} \hat{\ell}_{i,t}( \bmx )  \\
&\geq  \sum_{i=1}^{n}  \left(    \ell_{i,t}( \bmx_{i}(t) )  - \left\| \bmh_{i}(t) \left(  \bmh_{i}(t)^\tp \bmx_{i}(t) - y_{i}(t)  \right) \right\|   \epsilon  - \alpha_{\bmh}  \epsilon^2  \right)   \\
&\quad -  \sum_{i=1}^{n}  \left(    \ell_{i,t}( \bmx )  + \left\| \bmh_{i}(t) \left(  \bmh_{i}(t)^\tp \bmx - y_{i}(t)  \right) \right\|  \epsilon  + \alpha_{\bmh}  \epsilon^2  \right)  \\
&\geq  \sum_{i=1}^{n} \ell_{i,t}( \bmx_{i}(t) )  -  \sum_{i=1}^{n} \ell_{i,t}( \bmx )  - 2 n L \epsilon - 2 n \alpha_{\bmh}  \epsilon^2
\end{aligned}
\end{equation*}
this, combined with (\ref{theorem-ls-bandit-adversary-2}) and (\ref{theorem-ls-bandit-adversary-3}), gives that for any $\bmx\in\mathcal{K}$,
\begin{equation}
\begin{aligned}[b]
&\sum_{t=1}^{T} \sum_{j=1}^{n} \expect\left[ \ell_{j,t}( \bmx_{i}(t) ) \right]  -  \sum_{t=1}^{T} \sum_{j=1}^{n} \expect\left[ \ell_{j,t}\left( (1-\xi)\bmx \right) \right] \\
& \leq  \frac{1}{2 \eta}  \sum_{j=1}^{n} \expect\left[ \| \bmx_{j}(1) - \bmx \|^2  \right]
+ 2 n L \cdot \epsilon T + 2 n \alpha_{\bmh}  \cdot \epsilon^2 T  \\
&\quad+  n d^2 L^2 \cdot \eta T + n d^2 \alpha_{\bmh}^2 \cdot \eta \epsilon^2 T
\label{theorem-ls-bandit-adversary-4}
\end{aligned}
\end{equation}
where we denote $\eta = \frac{1}{\sqrt{T}}$ and used Lemma \ref{lemma-bandit-grad-est}. Using Assumption \ref{chapter5-2}, we have that, for any $\bmx\in\mathcal{K}$,
\begin{equation}
\begin{aligned}[b]
&\ell_{j,t}\left( (1-\xi)\bmx \right) - \ell_{j,t}\left( \bmx \right) \\
&\leq \nabla \ell_{j,t}\left( (1-\xi)\bmx \right)^\tp \left( (1-\xi)\bmx - \bmx  \right)\\&
\leq \bmh_{j}(t) \left(  \bmh_{j}(t)^\tp (1-\xi)\bmx - y_{j}(t)  \right) ^\tp \left( \xi\bmx \right) \\
&\leq \left\| \bmh_{j}(t) \left(  \bmh_{j}(t)^\tp (1-\xi)\bmx - y_{j}(t)  \right) \right\| \cdot \| \xi\bmx \|
\leq  L R \xi
\label{theorem-ls-bandit-adversary-5}
\end{aligned}
\end{equation}
and
\begin{equation}
\begin{aligned}
\ell_{j,t}\left( \bmx_{j}(t) \right) - \ell_{j,t}\left( \bmx_{i}(t) \right)
&\geq L \| \bmx_{j}(t) - \bmx_{i}(t) \|.
\label{theorem-ls-bandit-adversary-6}
\end{aligned}
\end{equation}
On the other hand, following the disagreement analysis of Lemma \ref{lemma-ls-grad-bandit} and using the new bound in (\ref{theorem-ls-bandit-adversary-0}), we have
\begin{equation}
\begin{aligned}[b]
&\sum_{t=1}^{T} \sum_{i=1}^{n} \expect \big[  \big\| \bmx_{i}(t) - \bmx_{\mathrm{avg}}(t)  \big\|  \big]\\
&\leq B_3 + 2 n^{3/2} d^2 \frac{\sigma_2(\bfW)}{1-\sigma_2(\bfW)} L^2 \cdot \eta T  + 2 n^{3/2} d^2 \frac{\sigma_2(\bfW)}{1-\sigma_2(\bfW)} \alpha_{\bmh}^2 \cdot \eta \epsilon^2 T.
\label{theorem-ls-bandit-adversary-7}
\end{aligned}
\end{equation}
Combining the results in (\ref{theorem-ls-bandit-adversary-4})--(\ref{theorem-ls-bandit-adversary-7}), we find that
\begin{equation*}
\begin{aligned}
& \sum_{t=1}^{T} \sum_{j=1}^{n} \expect\left[ \ell_{j,t}( \bmx_{i}(t) ) \right]  -  \sum_{t=1}^{T} \sum_{j=1}^{n} \expect\left[ \ell_{j,t}\left( \bmx \right) \right]  \\
&\leq 2 L B_3 +  \frac{1}{2 \eta}  \sum_{j=1}^{n} \expect\left[ \| \bmx_{j}(1) - \bmx \|^2  \right]
+ n L R \cdot \xi T \\
&\quad+ 2 n L \cdot \epsilon T + 2 n \alpha_{\bmh}  \cdot \epsilon^2 T  \\
&\quad +  \left( n d^2 L^2 + 4 n^{3/2} d^2 \frac{\sigma_2(\bfW)}{1-\sigma_2(\bfW)} L^3 \right)\cdot \eta T\\&
\quad+ \left( n d^2 \alpha_{\bmh}^2 + 4 n^{3/2} d^2 \frac{\sigma_2(\bfW)}{1-\sigma_2(\bfW)} L \alpha_{\bmh}^2 \right) \cdot \eta \epsilon^2 T
\end{aligned}
\end{equation*}
substituting $\eta = \frac{1}{\sqrt{T}}$, $\epsilon = \frac{1}{\sqrt{T}}$ and $\xi = \frac{\epsilon}{r}$ into the preceding inequality, we obtain
\begin{equation}
\begin{aligned}
&\sum_{t=1}^{T} \sum_{j=1}^{n} \expect\left[ \ell_{j,t}( \bmx_{i}(t) ) \right]  -  \sum_{t=1}^{T} \sum_{j=1}^{n} \expect\left[ \ell_{j,t}\left( \bmx \right) \right] \\
&\leq   \frac{1}{2}  \sum_{j=1}^{n} \expect\left[ \| \bmx_{j}(1) - \bmx \|^2  \right] \cdot \sqrt{T} + \mathcal{O}(\sqrt{T})
\label{theorem-ls-bandit-adversary-8}
\end{aligned}
\end{equation}
then, maximizing both sides of (\ref{theorem-ls-bandit-adversary-8}) with respect to $\bmx\in\mathcal{K}$, we finally have
\begin{equation*}
\begin{aligned}
&\sum_{t=1}^{T} \sum_{j=1}^{n} \expect\left[ \ell_{j,t}( \bmx_{i}(t) ) \right]  -  \min_{\bmx\in\mathcal{K}} \sum_{t=1}^{T} \sum_{j=1}^{n} \expect\left[ \ell_{j,t}\left( \bmx \right) \right]\\
&\leq   \frac{1}{2}  \max_{\bmx\in\mathcal{K}} \left\{ \sum_{j=1}^{n} \expect\left[ \| \bmx_{j}(1) - \bmx \|^2  \right] \right\} \cdot \sqrt{T} + \mathcal{O}(\sqrt{T})  \\
&\leq \frac{1}{2} n R^2 \cdot \sqrt{T} + \mathcal{O}(\sqrt{T})
= \mathcal{O}(\sqrt{T}).
\end{aligned}
\end{equation*}
The proof is complete.
\hfill$\square$

\section{Exact Regressions}

An interesting scenario from a theoretical point of view arises when the network-wide online linear regression has exact solutions, i.e., $\sum_{t=1}^{T}  \sum_{i=1}^{n} \ell_{i,t}(\bmx^\star)=0$. In other words, we impose the following assumption.

\begin{assumption}\label{assumption-LE-solution}
The network-wide exact linear regression solution set $\mathcal{S}^{\star}(T) = \{ \bmx \,:\, \bmh_i(t)^\tp \bmx^\star = y_i(t) , i\in \mathcal{V}, t=1,\ldots, T \}$ is non-empty.
\end{assumption}

\subsection{$\ell_2$-Regret}

  The existence of a linear model exactly matching the data allows us to improve the regret upper bound of the regret 
\begin{equation*}
\begin{aligned}
\Nreg_{\ell_2}(j,T)   = \sum_{t=1}^{T}  \sum_{i=1}^{n}    \frac{1}{2} (\bmh_{i}(t)^{\tp} \bmx_{j}(t) - y_{i}(t) )^2.
\end{aligned}
\end{equation*}

The Distributed Online Linear Regression algorithm can be applied here and now provides a regret upper bound scaling as $\sqrt{T}$ (instead of $T^{3/4}$ in the absence of an exact linear model). Denote $\bmx_{\mathrm{avg}}(1) = \frac{1}{n} \sum_{i=1}^{n} \bmx_i(1)$.

\begin{theorem}\label{theorem-convergence-v2}
Assume that $\left\| \bmh_{i}(t) \right\|^2 \leq \alpha_{\bmh}$ holds for all $i\in\mathcal{V}$ and $t=1,\ldots,T$ for some $\alpha_{\bmh} > 0$, and that Assumptions \ref{chapter6-1}(i) and \ref{assumption-LE-solution} hold. The  Distributed Online Linear Regression algorithm  with $ \beta  = \frac{1}{2}$ guarantees  for all $i\in\mathcal{V}$ and $T\ge 2$ that
\begin{align*}
\Nreg_{\ell_2}(i,T) \leq  R_{\mathcal{G}}(\bmx(1))\sqrt{T} 
\end{align*}
where
\begin{equation*}
\begin{aligned}
R_{\mathcal{G}}(\bmx(1)) = \mathcal{O}\bigg( \Big(  \frac{\sigma_2(\bfW)}{1-\sigma_2(\bfW)}  \Big)^2 n^3  \sum_{i=1}^{n} \mathrm{dist}^2\left(\bmx_{i}(1), \mathpzc{P}_{\mathcal{S}^{\star}(T)} ( \bmx_{\mathrm{avg}}(1) ) \right) \bigg).
\end{aligned}
\end{equation*}
\end{theorem}
{\it Proof.} From Lemma \ref{lemma-ls-grad}, we immediately have that, for any $\bmx^{\star} \in \mathcal{S}^{\star}(T)$,
\begin{equation*}
\begin{aligned}
\sum_{t=1}^{T} \sum_{i=1}^{n} \left\| \bmh_{i}(t) \left(  \bmh_{i}(t)^\tp \bmx_{i}(t) - y_{i}(t)  \right)  \right\|^2
&\leq \bar{C}_1 \cdot T^{\beta}  \\
\sum_{t=1}^{T} \sum_{i=1}^{n} \big\| \bmx_{i}(t) - \bmx_{\mathrm{avg}}(t)  \big\|
&\leq  C_3 + C_4 \cdot T^{\frac{1-\beta}{2}}
\label{theorem-convergence-v2-1}
\end{aligned}
\end{equation*}
with $ \bar{C}_1 = \frac{2^\beta  }{2^\beta - 1} \alpha_{\bmh}^2     \sum_{i=1}^{n} \left\| \bmx_{i}(1) -  \mathpzc{P}_{\mathcal{S}^{\star}(T)} \left( \bmx_{\mathrm{avg}}(1) \right) \right\|^2 $, which is obtained by taking the minimization over $\bmx^{\star} \in \mathcal{S}^{\star}(T)$ in both sides of (\ref{lemma-ls-grad-6a}). Following similar lines as that of the proof of Theorem \ref{theorem-ls-regret}, we find that ($\gamma \in \reals$)
\begin{equation}
\begin{aligned}[b]
&\left( 1-   \frac{1}{1 + T^{\gamma}}  \right)  \sum_{t=1}^{T} \sum_{j=1}^{n}  \ell_{j,t} \left( \bmx_{i}(t) \right)
- \sum_{t=1}^{T} \sum_{j=1}^{n} \ell_{j,t} \left( \bmx^\star \right) \\
&\leq \frac{1}{2 \alpha_{\bmh}} \bar{C}_1  + \frac{\alpha_{\bmh}}{2 }   \sum_{i=1}^{n} \left\| \bmx_{i}(1) -  \mathpzc{P}_{\mathcal{S}^{\star}(T)} \left( \bmx_{\mathrm{avg}}(1) \right) \right\|^2 \cdot T^\beta \\
&\quad+ 4 \alpha_{\bmh} n C_3^2 \cdot T^{\gamma} + 4 \alpha_{\bmh} n C_4^2 \cdot T^{1-\beta+\gamma}
\label{theorem-convergence-v2-2}
\end{aligned}
\end{equation}
which implies
\begin{equation}
\begin{aligned}[b]
&\sum_{t=1}^{T} \sum_{j=1}^{n}  \ell_{j,t} \left( \bmx_{i}(t) \right) \\
&\leq (1+T^{-\gamma})  \times\bigg(  \frac{1}{2 \alpha_{\bmh}} \bar{C}_1  + \frac{\alpha_{\bmh}}{2 }   \sum_{i=1}^{n} \left\| \bmx_{i}(1) -  \mathpzc{P}_{\mathcal{S}^{\star}(T)} \left( \bmx_{\mathrm{avg}}(1) \right) \right\|^2 \cdot T^\beta \\
&\qquad\qquad\qquad+ 4 \alpha_{\bmh} n C_3^2 \cdot T^{\gamma} + 4 \alpha_{\bmh} n C_4^2 \cdot T^{1-\beta+\gamma} \bigg)
\label{theorem-convergence-v2-3}
\end{aligned}
\end{equation}
where used the fact that $\ell_{j,t}(\bmx^\star) =  0$ for all $j\in\mathcal{V}$ and $t=1,\ldots,T$. We now distinguish three cases: $\gamma > 0 $, $\gamma < 0$ and $\gamma = 0$. When $\gamma > 0 $, the dominant terms on the right-hand side of (\ref{theorem-convergence-v2-3}) are $T^\beta$ and $T^{1-\beta+\gamma}$, under which case the optimal bound is $\mathcal{O} \left(T^{\frac{1}{2}+\gamma}\right)$. Similarly, the optimal bound is $\mathcal{O} \left(T^{\frac{1}{2}-\gamma}\right)$ when $\gamma < 0 $. Therefore, it is easy to see that the optimal bound is achieved when $\gamma = 0$ and $\beta = \frac{1}{2}$.
\hfill$\square$
\subsection{$\ell_1$-Regret}
It further makes it possible to devise an algorithm and achieve sub-linear $\ell_1$-regret defined at node $j\in\mathcal{V}$ as
\begin{equation}
\begin{aligned}
\Nreg_{\ell_1}(j,T)   :=  \sum_{t=1}^{T}  \sum_{i=1}^{n} \frac{1}{\| \bmh_{i}(t) \|} \left| \bmh_{i}(t)^\tp \bmx_{j}(t) - y_{i}(t)  \right|.
\label{regret}
\end{aligned}
\end{equation}

\begin{mybox}{Distributed Online Exact $\ell_1$-Linear Regression (\cite{9216151})}

{\bf Initialize} Initial local estimates $\bmx_{i}(1) \in \reals^d$ for all $i\in\mathcal{V}$

For all {$t=1$ to $T$} and all $i\in\mathcal{V}$ DO
\begin{itemize}
\item computes $\mathbf{h}_{i}(t) =  \bmx_{i}(t) -  \frac{1}{\| \bmh_{i}(t)  \|^2} \cdot \bmh_{i}(t) \left(  \bmh_{i}(t)^\tp \bmx_{i}(t) - y_{i}(t)  \right) $;
\item $i$ receives $\mathbf{h}_{j}(t)$ from $j\in\mathcal{N}_{i}$;
\item updates its estimate as
\begin{equation*}
\begin{aligned}
\bmx_{i}(t+1) &=   \sum_{j=1}^n \bfW_{ij} \cdot \mathbf{h}_{j}(t).
\end{aligned}
\end{equation*}
\end{itemize}
\end{mybox}

\begin{theorem}\label{theorem-convergence}
Under Assumption \ref{assumption-LE-solution}, set $\bmx_{i}(1) = \bmx_1 \in \reals^d$ for all $i\in\mathcal{V}$. The Distributed Online Exact $\ell_1$-Linear Regression algorithm guarantees for all $j\in\mathcal{V}$ and $T\ge 2$ that
\begin{align*}
\Nreg_{\ell_1}(j,T) \leq  P_{\mathcal{G}}(\bmx(1)) \sqrt{T},
\end{align*}
where
\begin{equation*}
\begin{aligned}
&P_{\mathcal{G}}(\bmx(1))  = \mathcal{O}\left( \frac{\sigma_2(\bfW)}{1-\sigma_2(\bfW)} n^{2} \sqrt{\sum_{i=1}^{n} \mathrm{dist}^2(\bmx_{i}(1), \mathpzc{P}_{\mathcal{S}^{\star}(T)} \left( \bmx_{\mathrm{avg}}(1) \right) )} \right) .
\end{aligned}
\end{equation*}
\end{theorem}
{\it Proof.} We first establish the following lemma. 
\begin{lemma}\label{theorem-disagree}
Let Assumptions \ref{chapter6-1}(i) and \ref{assumption-LE-solution} hold.
Then along the Distributed Online Exact $\ell_1$-Linear Regression algorithm, there holds
\begin{equation*}
\begin{aligned}
\sum_{t=1}^{T}  \sum_{i=1}^{n}  \big\| \bmx_{i}(t) - \bmx_{\mathrm{avg}}(t) \big\|
&\leq   P_1  +  P_2  \cdot \sqrt{T}  ,\qquad\qquad T\geq 1
\end{aligned}
\end{equation*}
where
$
P_1 = C_3
$
and
$
P_2 = n \frac{  \sigma_2(\bfW)}{ 1 - \sigma_2(\bfW) }     \sqrt{\sum_{i=1}^{n} \left\| \bmx_{i}(1) -  \mathpzc{P}_{\mathcal{S}^{\star}(T)} \left( \bmx_{\mathrm{avg}}(1) \right) \right\|^2}.
$
\end{lemma}

\noindent{\em Proof.}
First, by an argument similar to that of Lemma \ref{lemma-ls-grad}(ii) it follows that
\begin{equation*}
\begin{aligned}
& \sum_{i=1}^{n} \big\| \bmx_{i}(t) - \bmx_{\mathrm{avg}}(t)  \big\|  
\leq \sqrt{n}  \left( \sum_{i=1}^{n} \| \bmx_{i}(1)  \|  \right)   \sigma_2(\bfW)^{t-1}
\\
&\quad +  \sqrt{n}   \sum_{\ell = 1}^{t-1}  \sigma_2(\bfW)^{t-\ell}  \times\sum_{i=1}^{n} \frac{1}{\| \bmh_{i}(\ell) \|^2} \left\| \bmh_{i}(\ell) \left(  \bmh_{i}(\ell)^\tp \bmx_{i}(\ell) - y_{i}(\ell)  \right) \right\|   .
\end{aligned}
\end{equation*}
Summing the preceding inequalities over $t=1$ to $t=T$, we have
\begin{equation}
\begin{aligned}[b]
&\sum_{t=1}^{T} \sum_{i=1}^{n} \big\| \bmx_{i}(t) - \bmx_{\mathrm{avg}}(t)  \big\|\\
&=  \sum_{i=1}^{n} \big\| \bmx_{i}(1) - \bmx_{\mathrm{avg}}(1)  \big\|  +  \sum_{t=2}^{T} \sum_{i=1}^{n} \big\| \bmx_{i}(t) - \bmx_{\mathrm{avg}}(t)  \big\| \\
&\leq  \sum_{i=1}^{n} \big\| \bmx_{i}(1) - \bmx_{\mathrm{avg}}(1)  \big\|  +  \sqrt{n}  \left( \sum_{i=1}^{n} \| \bmx_{i}(1)  \|  \right)    \sum_{t=2}^{T} \sigma_2(\bfW)^{t-1} \\
&\quad +  \sqrt{n}   \sum_{t=2}^{T} \sum_{\ell = 1}^{t-1}  \sigma_2(\bfW)^{t-\ell}   \times\sum_{i=1}^{n} \frac{1}{\| \bmh_{i}(\ell) \|^2} \left\| \bmh_{i}(\ell) \left(  \bmh_{i}(\ell)^\tp \bmx_{i}(\ell) - y_{i}(\ell)  \right) \right\|  .
\label{theorem-disagree-1}
\end{aligned}
\end{equation}
We are left to bound the term $$
\sum_{\ell=1}^{t} \sum_{i=1}^{n} \frac{1}{\| \bmh_{i}(\ell) \|^2} \left\|  \bmh_{i}(\ell) \left(  \bmh_{i}(\ell)^\tp \bmx_{i}(\ell) - y_{i}(\ell)  \right)  \right\|.
$$
First, note that $\mathbf{h}_{i}(t)$ is the Euclidean projection of $\bmx_{i}(t)$ on the hyperplane $\mathcal{A}_{i}(t) = \{ \bmx : \bmh_{i}(t)^\tp \bmx = y_{i}(t) \}$, we have that, for any $\bmx^{\star} \in \mathcal{S}^{\star}(T)$,
\begin{equation}
\begin{aligned}[b]
&\sum_{i=1}^{n} \big\| \bmx_{i}(t+1) - \bmx^\star  \big\|^2  \\
&=  \sum_{i=1}^{n} \Bigg\|   \sum_{j=1}^{n} \bfW_{ij} \mathpzc{P}_{\mathcal{A}_{j}(t) } \left( \bmx_{j}(t) \right)  - \bmx^\star  \Bigg\|^2\\&
\leq \sum_{i=1}^{n} \Bigg\|   \mathpzc{P}_{\mathcal{A}_{i}(t) } \left( \bmx_{i}(t) \right)  - \bmx^\star  \Bigg\|^2  \\
&\leq \sum_{i=1}^{n} \big\| \bmx_{i}(t) - \bmx^\star  \big\|^2
- \sum_{i=1}^{n} \big\| \bmx_{i}(t) - \mathpzc{P}_{\mathcal{A}_{i}(t)} \left( \bmx_{i}(t) \right)  \big\|^2
\label{lemma-disagree-pB2}
\end{aligned}
\end{equation}
where the last inequality is based on the fact that $\bmx^\star \in \mathcal{A}_{i}(t) $ and the following inequality,
\begin{equation}
\begin{aligned}[b]
\|  \mathpzc{P}_{\mathcal{X}} (\bmx)  -  \bmu \|^2
\leq  \|  \bmx  -  \bmu \|^2  - \|  \mathpzc{P}_{\mathcal{X}} (\bmx)  -  \bmx \|^2, 
\forall \bmu\in\mathcal{X}, \bmx \in\reals^d  .
\label{lemma-disagree-pB3}
\end{aligned}
\end{equation}
Applying inequality (\ref{lemma-disagree-pB2}) recursively and using
\begin{equation*}
\begin{aligned}[b]
&\bmx_{i}(t) - \mathpzc{P}_{\mathcal{A}_{i}(t)} \left( \bmx_{i}(t) \right) = \frac{1}{\| \bmh_{i}(t) \|^2} \cdot \bmh_{i}(t) \left(  \bmh_{i}(t)^\tp \bmx_{i}(t) - y_{i}(t)  \right)
\end{aligned}
\end{equation*}
we find that
\begin{equation}
\begin{aligned}[b]
&\sum_{i=1}^{n} \big\| \bmx_{i}(t+1) - \bmx^\star  \big\|^2
\leq \sum_{i=1}^{n} \big\| \bmx_{i}(1) - \bmx^\star  \big\|^2\\&\quad
- \sum_{\ell=1}^{t} \sum_{i=1}^{n} \frac{1}{\| \bmh_{i}(\ell) \|^4} \left\| \bmh_{i}(\ell) \left(  \bmh_{i}(\ell)^\tp \bmx_{i}(\ell) - y_{i}(\ell)  \right)  \right\|^2
\label{lemma-disagree-pB4}
\end{aligned}
\end{equation}
which implies that for all $t\geq 1$,
\begin{equation}
\begin{aligned}[b]
&\sum_{\ell=1}^{t} \sum_{i=1}^{n} \frac{1}{\| \bmh_{i}(\ell) \|^4} \left\| \bmh_{i}(\ell) \left(  \bmh_{i}(\ell)^\tp \bmx_{i}(\ell) - y_{i}(\ell)  \right)  \right\|^2 \leq  \sum_{i=1}^{n} \big\| \bmx_{i}(1) - \bmx^\star  \big\|^2 .
\label{lemma-disagree-pB5}
\end{aligned}
\end{equation}
Taking the minimization over $\bmx^{\star} \in \mathcal{S}^{\star}(T)$ in both sides of the preceding relation, we further have
\begin{equation}
\begin{aligned}[b]
&\sum_{\ell=1}^{t} \sum_{i=1}^{n} \frac{1}{\| \bmh_{i}(\ell) \|^4} \left\| \bmh_{i}(\ell) \left(  \bmh_{i}(\ell)^\tp \bmx_{i}(\ell) - y_{i}(\ell)  \right)  \right\|^2 \\
&\leq  \min_{\bmx^{\star} \in \mathcal{S}^{\star}(T)} \sum_{i=1}^{n}  \big\| \bmx_{i}(1) - \bmx^\star  \big\|^2  \\
&= \sum_{i=1}^{n} \left\| \bmx_{i}(1) -  \mathpzc{P}_{\mathcal{S}^{\star}(T)} \left( \bmx_{\mathrm{avg}}(1) \right) \right\|^2 .
\label{lemma-disagree-pB6}
\end{aligned}
\end{equation}
This further leads to
\begin{equation*}
\begin{aligned}
&\sum_{\ell=1}^{T} \sum_{i=1}^{n} \frac{1}{\| \bmh_{i}(\ell) \|^2}  \left\| \bmh_{i}(\ell) \left(  \bmh_{i}(\ell)^\tp \bmx_{i}(\ell) - y_{i}(\ell)  \right)  \right\|  \\
&\leq  \sqrt{T n  \sum_{\ell=1}^{T} \sum_{i=1}^{n} \frac{1}{\| \bmh_{i}(\ell) \|^4}  \left\| \bmh_{i}(\ell) \left(  \bmh_{i}(\ell)^\tp \bmx_{i}(\ell) - y_{i}(\ell)  \right)  \right\|^2  }  \\
&\leq \sqrt{n}  \sqrt{\sum_{i=1}^{n} \left\| \bmx_{i}(1) -  \mathpzc{P}_{\mathcal{S}^{\star}(T)} \left( \bmx_{\mathrm{avg}}(1) \right) \right\|^2} \cdot \sqrt{T}
\end{aligned}
\end{equation*}
then, combining this with (\ref{theorem-disagree-1}) and following similar lines as that of Lemma \ref{lemma-ls-grad}(ii), we arrive at the desired conclusion.
\hfill$\square$


\medskip

\noindent{\em Proof of the theorem}. The update of the algorithm leads to that for any $\bmx^{\star} \in \mathcal{S}^{\star}(T)$, there holds
\begin{equation}
\begin{aligned}[b]
&\sum_{i=1}^{n} \big\| \bmx_{i}(t+1) - \bmx^\star  \big\|^2 \\
&\leq \sum_{i=1}^{n} \Bigg\| \sum_{j=1}^{n} \bfW_{ij} \mathbf{h}_{j}(t) - \bmx^\star  \Bigg\|^2
\leq \sum_{i=1}^{n} \big\| \mathbf{h}_{i}(t) - \bmx^\star  \big\|^2   \\
&= \sum_{i=1}^{n} \Big\| \bmx_{i}(t) \!-\! \frac{1}{\|\bmh_{i}(t)\|^2} \cdot \bmh_{i}(t) \left(  \bmh_{i}(t)^\tp \bmx_{i}(t) \!-\! y_{i}(t)  \right) - \bmx^\star  \Big\|^2  \\
&=  \sum_{i=1}^{n} \big\| \bmx_{i}(t) - \bmx^\star  \big\|^2  + \sum_{i=1}^{n} \frac{1}{\|\bmh_{i}(t)\|^4}  \left\| \bmh_{i}(t) \left(  \bmh_{i}(t)^\tp \bmx_{i}(t) - y_{i}(t)  \right)  \right\|^2     \\
&\quad - 2 \underbrace{\sum_{i=1}^{n} \frac{1}{\|\bmh_{i}(t)\|^2 } \left( \bmx_{i}(t) \!-\! \bmx^\star \right)^\tp  \bmh_{i}(t) \left(  \bmh_{i}(t)^\tp \bmx_{i}(t) \!-\! y_{i}(t)  \right) }_{\triangleq  \mathcal{P}(t)  }
\label{theorem-convergence-1}
\end{aligned}
\end{equation}
where the first inequality follows from the same argument as that of (\ref{lemma-ls-grad-3}). We now provide a lower bound on $\sum_{t=1}^{T} \mathcal{P}(t)$,
\begin{equation}
\begin{aligned}[b]
\sum_{t=1}^{T} \mathcal{P}(t)
&= \sum_{t=1}^{T} \sum_{j=1}^{n} \frac{1}{\|\bmh_{j}(t)\|^2}  \left| \bmh_{j}(t)^\tp \bmx_{j}(t) - y_{j}(t)  \right|^2 \\
&= \sum_{t=1}^{T} \sum_{j=1}^{n}  \frac{1}{\|\bmh_{j}(t)\|^2} \left| \bmh_{j}(t)^\tp \left(  \bmx_{j}(t) - \bmx^\star \right)  \right|^2  \\
&\geq \frac{1}{n T}  \left( \sum_{t=1}^{T} \sum_{j=1}^{n} \frac{1}{\| \bmh_{j}(t) \| } \left| \bmh_{j}(t)^\tp \left(  \bmx_{j}(t) - \bmx^\star \right)  \right| \right)^2
\label{theorem-convergence-2}
\end{aligned}
\end{equation}
where in the second equality we used $y_{i}(t) = \bmh_{i}(t)^\tp \bmx^\star $ and in the inequality we used the relation $(\sum_{i=1}^{n} a_i) ^2  \leq  n \sum_{i=1}^{n} a_i^2  $ for any $a_i \in \reals$, $i=1,\ldots,n$. By adding and subtracting $\bmx_{i}(t)$, we further have
\begin{equation}
\begin{aligned}[b]
&\sqrt{ n T \sum_{t=1}^{T} \mathcal{P}(t) } \\
&\geq  \sum_{t=1}^{T} \sum_{j=1}^{n} \frac{1}{\| \bmh_{j}(t) \|} \left| \bmh_{j}(t)^\tp \left(  \bmx_{i}(t) - \bmx^\star + \bmx_{j}(t) - \bmx_{i}(t) \right)  \right|    \\
&\geq  \sum_{t=1}^{T} \sum_{j=1}^{n} \frac{1}{\| \bmh_{j}(t) \|} \left| \bmh_{j}(t)^\tp \left(  \bmx_{i}(t) - \bmx^\star \right) \right| \\
&\quad-  \sum_{t=1}^{T} \sum_{j=1}^{n} \frac{1}{\| \bmh_{j}(t) \|} \left|  \bmh_{j}(t)^\tp \left( \bmx_{j}(t) - \bmx_{i}(t) \right) \right|   \\
&\geq  \Nreg_{\ell_1}(i,T)  -  \sum_{t=1}^{T} \sum_{j=1}^{n} \frac{1}{\| \bmh_{j}(t) \|} \left| \bmh_{j}(t)^\tp \left( \bmx_{j}(t) - \bmx_{i}(t) \right)  \right|
\label{theorem-convergence-3}
\end{aligned}
\end{equation}
where in the second inequality we used the relation $|  a - b | \geq | a | - | b |$ for any $a,b\in\reals$. Now we turn our attention to the last term on the right-hand side of (\ref{theorem-convergence-3}),
\begin{equation}
\begin{aligned}[b]
&  \sum_{t=1}^{T} \sum_{j=1}^{n} \frac{1}{\| \bmh_{j}(t) \|}  \left| \bmh_{j}(t)^\tp \left( \bmx_{j}(t) - \bmx_{i}(t) \right)  \right| \\
&\leq  \sum_{t=1}^{T} \sum_{j=1}^{n}  \big\| \bmx_{j}(t) - \bmx_{i}(t) \big\|  \\
&\leq  \sum_{t=1}^{T} \sum_{j=1}^{n}   \big\| \bmx_{j}(t) - \bmx_{\mathrm{avg}}(t) \big\|  +   \sum_{t=1}^{T} \sum_{j=1}^{n} \big\| \bmx_{\mathrm{avg}}(t) - \bmx_{i}(t) \big\| \\
&\leq 2 n  \sum_{t=1}^{T} \sum_{j=1}^{n}   \big\| \bmx_{j}(t) - \bmx_{\mathrm{avg}}(t) \big\|
\leq 2 n P_1 + 2 n P_2 \sqrt{T}
\label{theorem-convergence-4}
\end{aligned}
\end{equation}
where the second-to-last inequality follows from $\| \bmx_{\mathrm{avg}}(t) - \bmx_{i}(t) \| \leq \sum_{j=1}^{n} \| \bmx_{j}(t) - \bmx_{\mathrm{avg}}(t) \|$. On the other hand, summing the inequalities in (\ref{theorem-convergence-1}) over $t=1$ to $t=T$ and using the results in (\ref{theorem-convergence-3}) and (\ref{theorem-convergence-4}), we obtain
\begin{equation}
\begin{aligned}[b]
 \sum_{t=1}^{T} \mathcal{P}(t)  &\leq \frac{1}{2} \sum_{t=1}^{T} \left( \sum_{i=1}^{n} \big\| \bmx_{i}(t) - \bmx^\star  \big\|^2 - \sum_{i=1}^{n} \big\| \bmx_{i}(t+1) - \bmx^\star  \big\|^2 \right)  \\
&\quad + \frac{1}{2} \sum_{t=1}^{T} \sum_{i=1}^{n} \frac{1}{\|\bmh_{i}(t)\|^4 } \left\| \bmh_{i}(t) \left(  \bmh_{i}(t)^\tp \bmx_{i}(t) - y_{i}(t)  \right)  \right\|^2   \\
&\leq \frac{1}{2}  \sum_{i=1}^{n} \big\| \bmx_{i}(1)  -  \bmx^\star \big\|^2 - \sum_{i=1}^{n} \big\| \bmx_{i}(T+1)  - \bmx^\star \big\|^2 \\
&\quad + \frac{1}{2}  \sum_{i=1}^{n} \big\| \bmx_{i}(1)  -  \bmx^\star \big\|^2\\
&\leq  \sum_{i=1}^{n} \big\| \bmx_{i}(1) - \bmx^\star  \big\|^2
\label{theorem-convergence-5}
\end{aligned}
\end{equation}
where the second inequality is based on (\ref{lemma-disagree-pB5}). Following an argument similar to that of (\ref{lemma-disagree-pB6}), one has $$
\sum_{t=1}^{T} \mathcal{P}(t) \leq \sum_{i=1}^{n} \left\| \bmx_{i}(1) -  \mathpzc{P}_{\mathcal{S}^{\star}(T)} \left( \bmx_{\mathrm{avg}}(1) \right) \right\|^2.
$$
This, combined with the inequalities (\ref{theorem-convergence-3}), (\ref{theorem-convergence-4}), and (\ref{theorem-convergence-5}), yields
\begin{equation}
\begin{aligned}[b]
&\Nreg_{\ell_1}(i,T)\\
&\leq 2 n P_1 + \left( 2 n P_2 \!+\! \sqrt{n} \right)  \sqrt{\sum_{i=1}^{n} \left\| \bmx_{i}(1) \!-\!  \mathpzc{P}_{\mathcal{S}^{\star}(T)} \left( \bmx_{\mathrm{avg}}(1) \right) \right\|^2} \!\cdot\! \sqrt{T}.
\label{theorem-convergence-6}
\end{aligned}
\end{equation}
The proof is complete.
\hfill$\square$
\section{Bibliographic Remarks}
The results presented in this chapter are collected from \cite{9216151}. Various centralized online or offline linear regression problems with full information feedback have been studied since the 1990's. \cite{foster91} considered online regression with binary labels. Later, \cite{bianchi} investigated the centralized version of our problem, and provided an ${\cal O}(\sqrt{T})$ regret upper bound for particular gradient descent algorithms. Regret upper bounds with a similar scaling were also shown for exponentiated gradient descent algorithms \cite{kivinen97}. \cite{vovk98} developed the so-called Aggregating Algorithm   and established an ${\cal O}(\log T)$ regret upper bound. Online or offline linear regression remains an interesting and active area of research, see \cite{Bartlett15,Bartlett18,raskutti2011minimax,yin2018learning,pananjady2017linear} for recent developments. The adaptive adversary setting for online bandit optimization was first studied in \cite{flaxman-2004-one-point}. For solving the exact solutions to a system of linear equations over a graph, where each node holds one of the equations, several distributed linear-equation solving algorithms appeared in \cite{shaoshuai,lujie,tac2017}. 

\chapter{Decisions over Compressed Communications}
The scalability provided by distributed multi-agent optimization, where independently computed decisions across large numbers of agents ensure certain global optimality, is obtained at the cost of a significant amount of node-to-node communications. At any given time, each node sends its decision, a real vector in $\R^d$, to all its neighbors. For applications with a high dimension for the decision space\footnote{E.g., the collaborative training example presented in Chapter 1 for training a neural network over decentralized data.}, the resulting communication complexity may become a bottleneck in its implementations. 

This chapter presents results for multi-agent online optimization with compressed communication. Throughout the chapter,  we assume the underlying communication graph is a digraph $\mathcal{G}=(\mathcal{V}, \mathcal{E})$ with  Assumption \ref{chapter3-1} satisfied. The performance of an algorithm is still evaluated by at a fixed but arbitrary node $j\in\calV$
\begin{equation}
\begin{aligned}
\Nreg(j,T)
&:= \sum_{t=1}^{T} \sum_{i=1}^{n} \ell_{i,t}(\mathbf{x}_j(t)) - \sum_{t=1}^{T}  \sum_{i=1}^{n} \ell_{i,t}(\mathbf{x}^\star)
\label{dis-regret-dfn}
\end{aligned}
\end{equation}
where $\mathbf{x}^\star = \arg\min_{\mathbf{x}\in\mathcal{X}} \sum_{t=1}^{T}  \sum_{i=1}^{n} \ell_{i,t}(\mathbf{x})$.

\section{Data Compressor}

A compressor $Q(\cdot):\R^d\to\R^d$ is a mapping whose output can be usually encoded with fewer bits than its input. Formally we introduce the following definition. 

\begin{definition}\label{compr}
	An $\omega$-contracted compressor is a mapping $Q(\cdot):\R^d\to\R^d$ where for some $\omega\in(0,1]$, $Q$ satisfies 
	\begin{equation}\label{compreequ}
		\E_Q\|Q(\bfx)-\bfx\|^2\leq (1-\omega)\|\bfx\|^2,\quad \forall \bfx\in\R^d,
	\end{equation}
	where $\E_Q$ denotes the expectation over the internal randomness of $Q$.
\end{definition}
 
Many biased or unbiased compressors in the literature satisfy this definition of $\omega$-contraction, including sparsification ($\operatorname{Rand}_k$ and $\operatorname{Top}_k$) \cite{stich2018sparsified}, random quantization ($\operatorname{QSGD}_s$) \cite{alistarh2017qsgd}, random gossip ($\operatorname{RGossip}_p$) \cite{koloskova2019decentralized}, etc. 

\section{Full Information Feedback}

\subsection{The Algorithm}
Integrating the data compressor presented in \cite{koloskova2019decentralized} into the Distributed Online Gradient Descent algorithm, we obtain the following algorithm.

\begin{mybox}{Distributed Online Compressed Gradient Descent (\cite{ZhipengNIPS})}

{\bf Initialize} $\bmx_i(1)={\bf 0},\hat{\bmx}_i(1)={\bf 0},\mathbf{s}_i(1)={\bf 0}$, for each node $i\in\mathcal{V}$.  

For all $t=1,\dots,T$ and $i\in\mathcal{V}$, DO

\begin{itemize}
\item Compress the difference vector $\mathbf{q}_i(t)=Q(\bmx_i(t)-\hat{\bmx}_i(t))$ and update the replica $\hat{\bmx}_i({t+1})=\hat{\bmx}_i({t})+\mathbf{q}_i(t)$; 
\item Send $\mathbf{q}_i(t)$ to its neighbors and receive $\mathbf{q}_j(t)$ from all its neighbors $j\in\mathcal{N}_i$;
\item Update the estimate of the consensus decision by $\mathbf{s}_i({t+1})=\mathbf{s}_i(t)+\sum_{j=1}^n \mathbf{W}_{ij}\mathbf{q}_j(t)$;
\item Receive the full information feedback and calculate $\nabla \ell_{i,t}(\bfx_i(t))$;
\item Update its decision variable by
		\begin{equation}\label{OGDupdate}
			\bmx_i(t+1) = \proj_{\mathcal{X}}\bigg(\bfx_i(t)+\gamma(\mathbf{s}_i(t+1)-\hat{\bmx}_i(t+1))-\eta_t \nabla \ell_{i,t}(x_i(t)) \bigg).
		\end{equation}
\end{itemize}
\end{mybox}
The key insight here is to compress the difference between the agent decision and the auxiliary variable $\hat{\bmx}_i(t)$ acting as a replica of $\bmx_i(t)$, and then the compressed difference is used for communication. If node $i$ transmits the directly compressed information $Q(\bmx_i(t))$ to its neighbors, the compression error $Q(\bmx_i(t))-\bmx_i(t)$ will not vanish for large $t$.  

\subsection{Regret bounds}

\begin{assumption}\label{chapter8-1}
	(i) The convex set $\mathcal{X}$ is bounded with diameter $D$, i.e., 
	$\|\bfx-\bfy\|\leq D,\,\forall \bfx,\bfy\in\mathcal{X}$; (ii) For each $i\in\V$ and $t=1,2,...,T$, the loss functions $\ell_{i,t}$ are convex with uniformly bounded gradient over $\mathcal{X}$, i.e., 
	$\max_{i\in\calV}\max_{t\in[T]}\max_{\bfx\in\calX} \|\nabla \ell_{i,t}(\bfx)\|\leq G.$
\end{assumption}

\begin{assumption}\label{chapter8-2}
	For each $i\in\V$ and $t=1,2,...,T$, the loss function $\ell_{i,t}$ is $\alpha$-strongly convex over $\mathcal{X}$ with the parameter $\alpha>0$, i.e., 
	$\ell_{i,t}(\bfx)\geq\ell_{i,t}(\bfy) \nabla \ell_{i,t}(\bfy)^\top (\bfx-\bfy) +\frac{\alpha}{2}\|\bfx-\bfy\|^2,\,\forall \bfx,\bfy\in\mathcal{X}.$
\end{assumption}

Denote  $\delta=\sigma_2 (\mathbf{W})<1$ as the second largest singular value of $\mathbf{W}$ and the spectral radius of the Laplacian matrix $\beta=\|\mathbf{I}_n-\mathbf{A}\|\in[0,2]$ ($\mathbf{A} = \mathbf{A}(\mathcal{G})$ is the adjacency matrix), and
\begin{align*}
A_\ast&=48(\delta^2+18\delta\beta^2+36\beta^2)\beta^2(\omega+2)(1-\omega) \\
B_\ast&=4\delta^2(\beta^2+\beta)(\omega+2)(1-\omega)\omega\\
C_\ast&=6\delta^3\omega.  
\end{align*}
\begin{theorem} {\em (Convex Losses)} \label{fulltheorem}
Let Assumptions  \ref{chapter3-1} and \ref{chapter8-1} hold.  Take
	\begin{equation}\label{gamma}
		\gamma=\frac{3\delta^3\omega^2(\omega+1)}{A_\ast+B_\ast+C_\ast}. 
	\end{equation}
Take the gradient descent step size $\eta_t=\frac{D}{G\sqrt{t+c}}$ for a constant $c\geq \frac{8}{3\gamma\delta}$.  The Distributed Online Compressed Gradient Descent  for each $j\in\V$ and $T\geq 1$ guarantees that 
	\begin{align}\label{fullceq}
		&\E_Q\left[\Nreg(j,T)\right]\leq nGD\sqrt{T+c} \nonumber\\
  &\quad \times \left(\frac{1}{2}+8\sqrt{3}\left(\sqrt{n}+{2\sqrt{3}}{\gamma^{-1}\delta^{-1}}+1\right)\left(1+{\gamma^{-1}\delta^{-1}}+{\omega^{-1}}\right)\right).
	\end{align}
\end{theorem}

\begin{theorem}{\em (Strongly Convex Losses)}\label{fulltheorem-sc}
Let Assumptions \ref{chapter3-1}, \ref{chapter8-1}, and \ref{chapter8-2} hold.  Take the gradient descent step size $\eta_t=\frac{1}{\mu(t+c)}$ for a constant $c\geq \frac{16}{3\gamma\delta}$.  Then for each $j\in\V$ and $T\geq 1$, the Distributed Online Compressed Gradient Descent ensures
	\begin{align}\label{fullsceq}
		&\E_Q\left[\Nreg(j,T)\right]\leq \mu cD^2+4\sqrt{3}\left(\sqrt{n}+{2\sqrt{3}}{\gamma^{-1}\delta^{-1}}+1\right) \nonumber\\
  &\qquad\times \left(1+{\gamma^{-1}\delta^{-1}}+{\omega}^{-1}\right){n G^2}{\mu^{-1}}\ln(T+c).
	\end{align}
\end{theorem}

\subsection{Proof of statements}
Denote
\begin{align}
	\tilde{\bfx}_i(t+1)
 &= \bfx_i(t)+\gamma\sum_{j\in\mathcal{N}_i}\mathbf{W}_{ij}(\hat{\bfx}_j(t+1)-\hat{\bfx}_i(t+1)) \notag\\
 &\quad-\eta_t \nabla \ell_{i,t}(\bfx_i(t)) \label{tildex}\\
	\mathbf{r}_i(t+1)&= \proj_{\calX}\left(\tilde{\bfx}_i(t+1)\right)-\tilde{\bfx}_i(t+1) \label{r}\\
	\bar{\bfx}(t+1)&= \frac{1}{n}\sum_{i=1}^{n}\bfx_i(t+1),\label{barx}
\end{align}
and then
\begin{equation}
	\bfx_i(t+1)=\proj_{\calX}\left(\tilde{\bfx}_i(t+1))\right)=\tilde{\bfx}_i(t+1)+\mathbf{r}_i(t+1).
\end{equation}
For notational simplicity, define matrices
\begin{align}
&\mathbf{X}(t):=\operatorname{col}\{\bfx_1(t),\cdots,\bfx_n(t)\},
\qquad \tilde{\mathbf{X}}(t):=\operatorname{col}\{\tilde{\bfx}_1(t),\cdots, \tilde{\bfx}_n(t)\} \nonumber\\
&\bar{\mathbf{X}}(t):=\operatorname{col}\{\bar{\bfx}(t),\cdots,\bar{\bfx}(t)\},
\qquad \mathbf{R}(t):=\operatorname{col}\{\mathbf{r}_i(t),\cdots,\mathbf{r}_n(t)\}  \nonumber \\
&\nabla L_t(\mathbf{X}(t)):=\operatorname{col}\{\nabla \ell_{1,t}(\bfx_1(t)),\cdots,\nabla \ell_{n,t}(\bfx_n(t))\}.\nonumber
\end{align}
Denote $\mathbf{M} = (\mathbf{1}_n\mathbf{1}_n^\top/n)\otimes \mathbf{I}_d$. Then $\bar{\mathbf{X}}(t)=\mathbf{M}\mathbf{X}(t)$. Denote  $\mathbf{L}^{\prime} = \mathbf{L} \otimes \mathbf{I}_d$,  where $\mathbf{L} = \mathbf{L}(\mathcal{G}) = \mathbf{I}_n-\mathbf{A}$ is the Laplacian matrix and denote $\mathbf{I}^{\prime} = \mathbf{1}_n\otimes \mathbf{1}_d$, where $\otimes$ is the Kronecker product. Denote by $\mathbf{L}^{\prime}_i$ the $i$-th row of $\mathbf{L}^{\prime}$. Then, the Distributed Online Compressed Gradient Descent algorithm can be written in the matrix form as
\begin{align}
	\hat{\mathbf{X}}(t+1)&=\hat{\mathbf{X}}(t)+Q(\mathbf{X}(t)-\hat{\mathbf{X}}(t))\label{hatxmatrix},\\
	\mathbf{X}(t+1)&=\proj_{\calX}\left(\mathbf{X}(t)-\gamma\mathbf{L}^{\prime}\hat{\mathbf{X}}(t+1)-\eta_t\nabla L_t(\mathbf{X}(t))\right)\label{xmatrix}\\
	&=\tilde{\mathbf{X}}(t+1)+\mathbf{R}(t+1)\label{xmatrix2}.
\end{align}
To begin with, we consider general regret bounds.
\newpage
\begin{lemma}
	Consider the Distributed Online Compressed Gradient Descent algorithm with non-increasing step size sequence $\{\eta_t\}_{t=1}^{T}$.
	
	(i) {\em (Convex Losses)} Suppose Assumptions \ref{chapter3-1} and \ref{chapter8-1} hold. Then for each $j\in\V$:
	\begin{equation}\label{convexregretraw}
		\begin{aligned}
			\Nreg(j,T)&\leq\frac{n D^2}{2\eta_T}+nG^2\sum_{t=1}^{T}\eta_t+(2\sqrt{n}+n)G\sum_{t=1}^{T}\|\mathbf{X}(t)-\bar{\mathbf{X}}(t)\|\\
			&\quad+\sum_{t=1}^{T}\frac{1}{2\eta_t}\left(\left\|\bar{\mathbf{X}}(t)-\tilde{\mathbf{X}}(t+1)\right\|^2+3\left\|\mathbf{R}(t+1)\right\|^2\right).
		\end{aligned}
	\end{equation}	
	
	(ii) {\em (Strongly Convex Losses)} Suppose Assumptions  \ref{chapter3-1}, \ref{chapter8-1} and \ref{chapter8-2} hold and $\eta_t=\frac{1}{\alpha(t+c)}$ for a constant $c\geq0$. Then for each $j\in\V$:
	\begin{equation}
		\begin{aligned}\label{sconvexregretraw}
			\Nreg(j,T)&\leq \alpha cD^2+nG^2\sum_{t=1}^{T}\eta_t+(2\sqrt{n}+n)G\sum_{t=1}^{T}\|\mathbf{X}(t)-\bar{\mathbf{X}}(t)\|\\
			&\quad+\sum_{t=1}^{T}\frac{1}{2\eta_t}\left(\left\|\bar{\mathbf{X}}^{t}-\tilde{\mathbf{X}}(t+1)\right\|^2+3\left\|\mathbf{R}(t+1)\right\|^2\right).
		\end{aligned}
	\end{equation}
	
\end{lemma}

\begin{proof}
	Because $\sum_{i=1}^{n}\sum_{j\in\mathcal{N}_i}\mathbf{W}_{ij}(\hat{\bfx}_j(t+1)-\hat{\bfx}_i(t+1))=0$ under Assumption \ref{chapter3-1}, with the introduction of the projection error $\mathbf{r}_i(t+1)$, we can write
\begin{equation}\nonumber
\begin{aligned}
\bar{\bfx}(t+1)
&=
\frac{1}{n}\sum_{i=1}^{n}\left(\tilde{\bfx}_i(t+1)+\mathbf{r}_i(t+1)\right)\\
&=
\bar{\bfx}(t)-\frac{\eta_t}{n}\sum_{i=1}^{n}\nabla \ell_{i,t}(\bfx_i(t))+\frac{1}{n}\sum_{i=1}^{n}\mathbf{r}_i(t+1).
\end{aligned}
\end{equation}
Thus, we have
\begin{equation}
\begin{aligned}\label{first}
&\|\bar{\bfx}(t+1)-\bfx^{\star}\|^2 \\
&=\|\bar{\bfx}(t)-\bfx^{\star}\|^2+\frac{1}{n^2}\left\|\sum_{i=1}^{n}\mathbf{r}_i(t+1)-\eta_t\sum_{i=1}^{n}\nabla \ell_{i,t}(\bfx_i(t+1))\right\|^2\\
&+\frac{2}{n}\sum_{i=1}^{n} (\bar{\bfx}(t)-\bfx^{\star})^\top \mathbf{r}_i(t+1) -\frac{2\eta_t}{n}\sum_{i=1}^{n}  \nabla \ell_{i,t}(\bfx_i(t))^{\ts} (\bar{\bfx}(t)-\bfx^{\star})  .
\end{aligned}
\end{equation}
Under Assumption \ref{chapter8-1}, we estimate the second term
\begin{equation}
\begin{aligned}\label{second}
&\frac{1}{n^2}\left\|\sum_{i=1}^{n}\mathbf{r}_i(t+1)-\eta_t\sum_{i=1}^{n}\nabla \ell_{i,t}(\bfx_i(t))\right\|^2 \\
&=\frac{1}{n^2}\left(2\left\|\sum_{i=1}^{n}\mathbf{r}_i(t+1)\right\|^2+2\eta_t^2\left\|\sum_{i=1}^{n}\nabla \ell_{i,t}(\bfx_i(t))\right\|^2\right)  \\
&\leq\frac{1}{n^2}\left(2n\sum_{i=1}^{n}\left\|\mathbf{r}_i(t+1)\right\|^2+2\eta_t^2 n^2 G^2\right)=\frac{2}{n}\left\|\mathbf{R}(t+1)\right\|^2+2\eta_t^2G^2.
\end{aligned}
\end{equation}
Then we come to the third term. Noting that $\bfx^{\star}\in\calX$, by using the definition of $\mathbf{r}_i(t+1)$, we have
\begin{equation}
\begin{aligned}\label{third}
&\sum_{i=1}^{n}(\bar{\bfx}(t)-\bfx^{\star})^\top\mathbf{r}_i(t+1) \\
&=\sum_{i=1}^{n} (\bar{\bfx}(t)-\tilde{\bfx}_i(t+1))^\top \mathbf{r}_i(t+1)  \\
&\quad+\sum_{i=1}^{n} (\proj_{\calX}\left(\tilde{\bfx}_i(t+1)\right)-\tilde{\bfx}_i(t+1))^\top(\tilde{\bfx}_i(t+1)-\bfx^{\star}) \\
&\leq\sum_{i=1}^{n}(\bar{\bfx}(t)-\tilde{\bfx}_i(t+1))^\top \mathbf{r}_i(t+1)\\
&\leq\sum_{i=1}^{n}\frac{1}{2}(\left\|\mathbf{r}_i(t+1)\right\|^2+\left\|\bar{\bfx}(t)-\tilde{\bfx}_i(t+1)\right\|^2) \\
&=\frac{1}{2}(\left\|\mathbf{R}(t+1)\right\|^2+\left\|\bar{\mathbf{X}}(t)-\tilde{\mathbf{X}}(t+1)\right\|^2)
\end{aligned}
\end{equation}
where the first inequality follows from the fact that $ (\proj_{\calX}(\bfx)-\bfx)^{\ts}(\bfx-\bfy) \leq-\|\proj_{\calX}(\bfx)-\bfx\|^2\leq 0,\forall \bfx\in\reals^d, \bfy\in\calX$. Next, we turn to the fourth term. Under Assumption \ref{chapter8-1},
\begin{equation*}
\begin{aligned}
\ell_{i,t}(\bfx_i(t))
&\geq \ell_{i,t}(\bfx_j(t))+  (\bfx_i(t)-\bfx_j(t) )^\top \nabla \ell_{i,t}(\bfx_j(t)) \\
&\geq \ell_{i,t}(\bfx_j(t))-G \|\bfx_i(t)-\bfx_j(t)\|
\end{aligned}
\end{equation*}
and hence,
\begin{equation}
\begin{aligned}
&-(\bar{\bfx}^{t}-\bfx^{\star})^\top \nabla \ell_{i,t}(\bfx_i(t))  \\
&=(\bfx^{\star}-\bfx_i(t))^\top \nabla \ell_{i,t}(\bfx_i(t)) +(\bfx_i(t)-\bar{\bfx}(t))^\top \nabla \ell_{i,t}(\bfx_i(t)) 
 \nonumber\\
&\leq \ell_{i,t}(\bfx^{\star})-\ell_{i,t}(\bfx_i(t))-\frac{\alpha}{2}\|\bfx^{\star}-\bfx_i(t)\|^2+G\|\bfx_i(t)-\bar{\bfx}(t)\|\nonumber\\
&\leq \ell_{i,t}(\bfx^{\star})-\ell_{i,t}(\bfx_j(t))+G \|\bfx_i(t)-\bfx_j(t)\|\\
&\quad-\frac{\alpha}{2}\|\bfx^{\star}-\bfx_i(t)\|^2+G\|\bfx_i(t)-\bar{\bfx}(t)\|
\label{innerpro}
\end{aligned}
\end{equation}
where $\alpha>0$ for the strongly convex case and $\alpha\equiv0$ for the convex case. Summing up the preceding inequality over $i=1,\cdots,n$ with the fact that
\begin{equation*}
\begin{aligned}
&\sum_{i=1}^{n}\|\bfx_i(t)-\bfx_j(t)\|\leq\sum_{i=1}^{n}\|\bfx_i(t)-\bar{\bfx}(t)\|+n\|\bar{\bfx}(t)-\bfx_j(t)\|\\
&\leq\sqrt{n}\|\mathbf{X}(t)-\bar{\mathbf{X}}(t)\|+n\|\mathbf{X}(t)-\bar{\mathbf{X}}(t)\|,\nonumber\\
&\sum_{i=1}^{n}\|\bfx^{\star}-\bfx_i(t)\|^2\geq\frac{1}{n}\left\|\sum_{i=1}^{n}(\bfx^{\star}-\bfx_i(t))\right\|^2\geq\frac{1}{n}\left\|n\bfx^{\star}-n\bar{\bfx}(t)\right\|^2\\
&=n\left\|\bfx^{\star}-\bar{\bfx}(t)\right\|^2
\end{aligned}
\end{equation*}
we have
\begin{equation}
\begin{aligned}
&-\sum_{i=1}^{n} (\bar{\bfx}^{t}-\bfx^{\star})^\top \nabla \ell_{i,t}(\bfx_i(t)) \\
&\leq\sum_{i=1}^{n}\left(\ell_{i,t}(\bfx^{\star})-\ell_{i,t}(\bfx_j(t))\right)+(2\sqrt{n}+n)G\|\mathbf{X}(t)-\bar{\mathbf{X}}(t)\|-\frac{n\alpha}{2}\left\|\bfx^{\star}-\bar{\bfx}(t)\right\|^2.
\label{fourth}
\end{aligned}
\end{equation}
By substituting (\ref{second}), (\ref{third}), and (\ref{fourth}) into (\ref{first}), we derive
\begin{equation}\nonumber
\begin{aligned}
\|\bar{\bfx}(t+1)-\bfx^{\star}\|^2
&\leq\|\bar{\bfx}(t)-\bfx^{\star}\|^2+\frac{2}{n}\left\|\mathbf{R}(t+1)\right\|^2+2\eta_t^2G^2\\
&\quad+\frac{1}{n}\left(\left\|\mathbf{R}(t+1)\right\|^2+\left\|\bar{\mathbf{X}}(t)-\tilde{\mathbf{X}}(t+1)\right\|^2\right)\\
&\quad+\frac{2\eta_t}{n}\Bigg(\sum_{i=1}^{n}\left(\ell_{i,t}(\bfx^{\star})-\ell_{i,t}(\bfx_j(t))\right) \\
&\quad+(2\sqrt{n}+n)G\|\mathbf{X}(t)-\bar{\mathbf{X}}(t)\|-\frac{n\alpha}{2}\left\|\bfx^{\star}-\bar{\bfx}(t)\right\|^2\Bigg).
\end{aligned}
\end{equation}
By rearranging the terms and then summing up the above inequality over $t=1,\cdots,T$ gives
\begin{equation}
\begin{aligned}
&\sum_{t=1}^{T}\sum_{i=1}^{n}\left(\ell_{i,t}(\bfx_j(t))-\ell_{i,t}(\bfx^{\star})\right) \\
&\leq\frac{n}{2}\sum_{t=1}^{T}\left(\frac{1}{\eta_t}-\frac{1}{\eta_{t-1}}-\mu\right)\|\bar{\bfx}(t)-\bfx^{\star}\|^2+	nG^2\sum_{t=1}^{T}\eta_t\\
&\quad+(2\sqrt{n}+n)G\sum_{t=1}^{T}\|\mathbf{X}(t)-\bar{\mathbf{X}}(t)\|\\
&\quad+\sum_{t=1}^{T}\frac{1}{2\eta_t}\left(\left\|\bar{\mathbf{X}}(t)-\tilde{\mathbf{X}}(t+1)\right\|^2+3\left\|\mathbf{R}(t+1)\right\|^2\right),\, \frac{1}{\eta_0}:= 0.
\label{regretraw}
\end{aligned}
\end{equation}
(i) In the convex case, $\alpha\equiv0$. Using Assumption \ref{chapter8-1} with the non-increasing of $\{\eta_t\}_{t=1}^{T}$, we have
	\begin{equation}\label{firsttermconvex}
		\sum_{t=1}^{T}\left(\frac{1}{\eta_t}-\frac{1}{\eta_{t-1}}\right)\|\bar{\bfx}(t)-\bfx^{\star}\|^2
		\leq\sum_{t=1}^{T}\left(\frac{1}{\eta_t}-\frac{1}{\eta_{t-1}}\right)D^2
		\leq\frac{D^2}{\eta_T}.
	\end{equation}
By substituting (\ref{firsttermconvex}) into (\ref{regretraw}), we derive (\ref{convexregretraw}).
	
(ii) Under Assumption \ref{chapter8-2}, $\alpha>0$, and thus, $\eta_t=\frac{1}{\alpha(t+c)}$ implies $\frac{1}{\eta_t}-\frac{1}{\eta_{t-1}}-\alpha=0, \forall t\geq2$. Then
	\begin{equation}\label{firsttermsconvex}
		\sum_{t=1}^{T}\left(\frac{1}{\eta_t}-\frac{1}{\eta_{t-1}}-\alpha\right) \|\bar{\bfx}(t)-\bfx^{\star}\|^2
		=\left(\frac{1}{\eta_1}-\alpha\right)\|\bar{\bfx}(1)-\bfx^{\star}\|^2
		\leq \alpha cD^2.
	\end{equation}
 By substituting (\ref{firsttermsconvex}) into (\ref{regretraw}), we derive (\ref{sconvexregretraw}).	
\end{proof}

The following key lemma analyzes the relationship between the projection error, the consensus error, and the compressor error, and makes it possible to control these errors by the consensus step size $\gamma$ and the gradient descent step size $\eta_t$.
\begin{lemma}\label{threeineq}
	Suppose Assumptions \ref{chapter3-1} and \ref{chapter8-1} hold. Consider the Distributed Online Compressed Gradient Descent algorithm with the consensus step size $\gamma\in(0,1]$ and arbitrary gradient descent step size sequence $\{\eta_t\}_{t=1}^{^T}$. For the compressor $Q(\cdot)$ that satisfies Definition \ref{compr}, we have the following. 
	\begin{align}
		&\operatorname{(i)}\,\E_Q\left\|\mathbf{R}(t+1)\right\|^2\leq2(1-\omega)\beta^2\gamma^2\left\|\mathbf{X}(t)-\hat{\mathbf{X}}(t)\right\|^2+2NG^2\eta_t^2.\label{ER}\\
		&\begin{aligned}\label{EXbarX}
			\operatorname{(ii)}\,&\E_Q\left\|\mathbf{X}(t+1)-\bar{X}(t+1)\right\|^2 \\
   &\leq(1-\gamma\delta)\E_Q\left\|\mathbf{X}(t)-\bar{\mathbf{X}}(t)\right\|^2+9\left(1+\frac{2}{\gamma\delta}\right)nG^2\eta_t^2\\
			&\quad+9\left(1+\frac{2}{\delta}\right)(1-\omega)\beta^2\gamma\left\|\mathbf{X}(t)-\hat{\mathbf{X}}(t)\right\|^2.
		\end{aligned}\\
		&\begin{aligned}\label{EXhatX}
			\operatorname{(iii)}\,&\E_Q\left\|\mathbf{X}(t+1)-\hat{\mathbf{X}}(t+1)\right\|^2 \\
   &\leq 3\left(1+\frac{2}{\omega}\right)\gamma\beta^2\E_Q\left\|\mathbf{X}(t)-\bar{\mathbf{X}}(t)\right\|^2
			+9\left(1+\frac{2}{\omega}\right) n G^2\eta_t^2\\
			&\quad+\Bigg(\left(1+\frac{\omega}{2}\right)(1-\omega)(1+(\beta^2+2\beta)\gamma)\\
   &\hspace{3em} +6\left(1+\frac{2}{\omega}\right)(1-\omega)\beta^2\gamma\Bigg) \left\|\mathbf{X}(t)-\hat{\mathbf{X}}(t)\right\|^2.
		\end{aligned}
	\end{align}
\end{lemma}
\begin{proof}
	First of all, by Definition \ref{compr} and the update rule of $\hat{\mathbf{X}}(t+1)$,
	\begin{equation}\label{comper}
		\begin{aligned}
		\E_Q\left\|\mathbf{X}(t)-\hat{\mathbf{X}}(t+1)\right\|^2
        &=\E_Q\left\|\mathbf{X}(t)-\hat{\mathbf{X}}(t)-Q(\mathbf{X}(t)-\hat{\mathbf{X}}(t))\right\|^2\\
        &\leq(1-\omega)\left\|\mathbf{X}(t)-\hat{\mathbf{X}}(t)\right\|^2.
		\end{aligned}
	\end{equation}
 where we used (\ref{hatxmatrix}).
 
(i) By Assumption \ref{chapter3-1}, $\sum_{j\in\mathcal{N}_i} \mathbf{W}_{ij}=1$. Since $\calX$ is a convex set and $\bfx_j(t)\in\calX$, we have $\sum_{j\in\mathcal{N}_i} \mathbf{W}_{ij} \bfx_j(t)\in\calX$ and $(1-\gamma)\bfx_i(t)+\gamma\sum_{j\in\mathcal{N}_i} \mathbf{W}_{ij} \bfx_j(t)\in\calX$ for $\gamma\in(0,1]$. By the property of the Euclidean projection it follows that,
	\begin{equation*}
		\begin{aligned}
		&\left\|\mathbf{r}_i(t+1)\right\|\\
        &=\left\|\proj_\calX\left(\tilde{\bfx}_i(t+1)\right)-\tilde{\bfx}_i(t+1)\right\|\nonumber\\
		&\leq\left\|(1-\gamma)\bfx_i(t)+\gamma\sum_{j\in\mathcal{N}_i} \mathbf{W}_{ij} \bfx_j(t)-\tilde{\bfx}_i(t+1)\right\|\nonumber\\
		&=\Bigg\|\bfx_i(t)+\gamma\sum_{j\in\mathcal{N}_i} \mathbf{W}_{ij} (\bfx_j(t)-\bfx_i(t)) \\
        &\qquad- \Bigg(\bfx_i(t)+\gamma\sum_{j\in\mathcal{N}_i}\mathbf{W}_{ij}(\hat{\bfx}_j(t+1)-\hat{\bfx}_i(t+1))-\eta_t \nabla \ell_{i,t}(\bfx_i(t))\Bigg)\Bigg\|\nonumber\\
		&=\left\|-\gamma\mathbf{L}_{i}^\prime\left(\mathbf{X}(t)-\hat{\mathbf{X}}(t)\right)+\eta_t \nabla \ell_{i,t}(\bfx_i(t))\right\|.\nonumber
	\end{aligned}
	\end{equation*}
Then, we can estimate the total projection error as
	\begin{equation}
		\begin{aligned}
		\left\|\mathbf{R}(t+1)\right\|^2
        &=\sum_{i=1}^n\left\|\mathbf{r}_i(t+1)\right\|^2 \\
		&\leq\sum_{i=1}^n\left(2\left\|\gamma\mathbf{L}^\prime_{i}\left(\mathbf{X}(t)-\hat{\mathbf{X}}(t+1)\right)\right\|^2+
		2\left\|\eta_t \nabla \ell_{i,t}(\bfx_i(t))\right\|^2\right)\nonumber\\
		&\leq2\left\|\gamma\mathbf{L}^\prime\left(\mathbf{X}(t)-\hat{\mathbf{X}}(t+1)\right)\right\|^2+2nG^2\eta_t^2\\
        &=2\gamma^2\beta^2\left\|\mathbf{X}^t-\hat{\mathbf{X}}(t+1)\right\|^2+2nG^2\eta_t^2
        \label{projerror}
	\end{aligned}
	\end{equation}
	which is controlled by $\gamma$ and $\eta_t$.
	By taking expectation over the internal randomness of the compressor $Q$ with respect to the above inequality and using (\ref{comper}), we derive (\ref{ER}).
	
	(ii) Under Assumption \ref{chapter3-1}, $\mathbf{M}\mathbf{L}^\prime=\mathbf{L}^\prime\mathbf{M}=\mathbf{0}$ and 
        $\mathbf{L}^\prime\bar{\mathbf{X}}(t)=\mathbf{L}^\prime\mathbf{M}\mathbf{X}(t)=\mathbf{0}$.
	By the update rule of $\mathbf{X}(t+1)$,
	\begin{equation}
		\begin{aligned}
		&\left\|\mathbf{X}(t+1)-\bar{\mathbf{X}}(t+1)\right\|^2\\
		&=\left\|\mathbf{X}(t)-\gamma\mathbf{L}^\prime\hat{\mathbf{X}}(t+1)-\eta_t\nabla L_t(\mathbf{X}(t))+\mathbf{R}(t+1) \right.\\
        &\left.\hspace{2em}-\mathbf{M}\left(\mathbf{X}(t)-\gamma\mathbf{L}^\prime\hat{\mathbf{X}}(t+1)-\eta_t\nabla L_t(\mathbf{X}(t))+\mathbf{R}(t+1)\right)\right\|^2 \\
		&=\left\|\mathbf{X}(t)-\bar{\mathbf{X}}(t)-\gamma\mathbf{L}^\prime\hat{\mathbf{X}}(t+1) \right.\\
        &\left.\hspace{2em}-\eta_t\left(\mathbf{I}^\prime-\mathbf{M}\right)\nabla F^t(\mathbf{X}(t))+\left(\mathbf{I}^\prime-\mathbf{M}\right)\mathbf{R}(t+1)\right\|^2 \\
		&=\left\|\left(\mathbf{I}^\prime-\gamma \mathbf{L}^\prime\right)\left(\mathbf{X}^{t}-\bar{\mathbf{X}}(t)\right)-\gamma\mathbf{L}^\prime\left(\hat{\mathbf{X}}(t+1)-\mathbf{X}(t)\right) \right.\\
        &\left.\hspace{2em}-\eta_t(\mathbf{I}^\prime-\mathbf{M})\nabla L_t(\mathbf{X}(t))+(\mathbf{I}^\prime-\mathbf{M})\mathbf{R}(t+1)\right\|^2 \\	
		&\leq\left(1+\frac{\gamma\delta}{2}\right)\left\|\left(\mathbf{I}^\prime-\gamma \mathbf{L}^\prime\right)\left(\mathbf{X}(t)-\bar{\mathbf{X}}(t)\right)\right\|^2\\
		&\quad+\left(1+\frac{2}{\gamma\delta}\right)\left\|-\gamma\mathbf{L}^\prime\left(\hat{\mathbf{X}}(t+1)-\mathbf{X}(t)\right) \right.\\
        &\left.\hspace{6em}-\eta_t\left(\mathbf{I}^\prime-\mathbf{M}\right)\nabla L_t(\mathbf{X}(t))+\left(\mathbf{I}^\prime-\mathbf{M}\right)\mathbf{R}(t+1)\right\|^2
        \label{er1}
	\end{aligned}
	\end{equation}
        where the first equality follows from (\ref{xmatrix2}) and the last inequality follows from $\|\bfx+\bfy\|^2\leq(1+a)\|\bfx\|^2+(1+a^{-1})\|\bfy\|^2, \forall a >0$. The first term can be estimated by
	\begin{equation}
		\begin{aligned}
		&\left\|\left(\mathbf{I}^\prime-\gamma \mathbf{L}^\prime\right)\left(\mathbf{X}(t)-\bar{\mathbf{X}}(t)\right)\right\| \\
		&=\left\| \left((1-\gamma)\mathbf{I}^\prime+\gamma \mathbf{A}\right)\left(\mathbf{X}(t)-\bar{\mathbf{X}}(t)\right) \right\|\\
		&=(1-\gamma)\left\|\mathbf{X}(t)^{t}-\bar{\mathbf{X}}(t)\right\|+\gamma\left\|\left(\mathbf{A}-\mathbf{M}\right) \left(\mathbf{X}(t)-\bar{\mathbf{X}}(t)\right)\right\|\\
		&\leq(1-\gamma)\left\|\mathbf{X}(t)-\bar{\mathbf{X}}(t)\right\|
		+\gamma(1-\delta)\left\|\mathbf{X}(t)-\bar{\mathbf{X}}(t)\right\|\\
		&=(1-\gamma\delta)\left\|\mathbf{X}(t)-\bar{\mathbf{X}}(t)\right\|
        \label{firstt}
	\end{aligned}
	\end{equation}
	because $\mathbf{M}(\mathbf{X}(t)-\bar{\mathbf{X}}(t)))=\bar{\mathbf{X}}(t)-\bar{\mathbf{X}}(t)=\mathbf{0}$ 
        and $\|\mathbf{A}-\mathbf{M}\|_2=1-\delta$. The expectation of the second term can be estimated by
	\begin{equation}
		\begin{aligned}
		&\E_Q\left\|-\gamma\mathbf{L}^\prime\left(\hat{\mathbf{X}}(t+1)-\mathbf{X}(t)\right) \right.\\
        &\left.\hspace{3em}-\eta_t\left(\mathbf{I}^\prime-\mathbf{M}\right)\nabla L_t(\mathbf{X}(t))+\left(\mathbf{I}^\prime-\mathbf{M}\right)\mathbf{R}(t+1)\right\|^2 \\
		&\leq \E_Q\left(3\left\|\gamma\mathbf{L}^\prime\left(\hat{\mathbf{X}}(t+1)-\mathbf{X}(t)\right)\right\|^2 +3\left\|\eta_t\left(\mathbf{I}^\prime-\mathbf{M}\right)\nabla L_t(\mathbf{X}(t)\right\|^2\right.\\
        &\left.\hspace{3em}+3\left\|\left(\mathbf{I}^\prime-\mathbf{M}\right)\mathbf{R}(t+1)\right\|^2
		\right)\\
		&\leq 3\left(\gamma^2\beta^2(1-\omega)\left\|\hat{\mathbf{X}}(t)-\mathbf{X}(t)\right\|^2
		+n G^2\eta_t^2 \right.\\
        &\left.\hspace{3em}+2(1-\omega)\beta^2\gamma^2\left\|\hat{\mathbf{X}}(t)-\mathbf{X}(t)\right\|^2+2 n G^2\eta_t^2
		\right) \\
		&=9\left((1-\omega)\beta^2\gamma^2\left\|\hat{\mathbf{X}}(t)-\mathbf{X}(t)\right\|^2+nG^2\eta_t^2\right)
        \label{secondt}
	\end{aligned}
	\end{equation}
        where in the last inequality we recalled (\ref{ER}). By taking expectation over $Q$ w.r.t the inequality (\ref{er1}), together with (\ref{firstt}) and (\ref{secondt}), we obtain
	\begin{equation*}
		\begin{aligned}
		&\E_Q\left\|\mathbf{X}(t+1)-\bar{\mathbf{X}}(t)\right\|^2\\
        &\leq\left(1+\frac{\gamma\delta}{2}\right)(1-\gamma\delta)^2\E_Q\left\|\mathbf{X}(t)-\bar{\mathbf{X}}(t)\right\|^2+9\left(1+\frac{2}{\gamma\delta}\right)nG^2\eta_t^2 \\
		&\quad+9\left(1+\frac{2}{\gamma\delta}\right)(1-\omega)\beta^2\gamma^2\left\|\mathbf{X}(t)-\hat{\mathbf{X}}(t)\right\|^2\\
		&\leq(1-\gamma\delta)\E_Q\left\|\mathbf{X}(t)-\bar{\mathbf{X}}(t)\right\|^2+9\left(1+\frac{2}{\gamma\delta}\right)nG^2\eta_t^2 \\
		&\quad+9\left(1+\frac{2}{\delta}\right)(1-\omega)\beta^2\gamma\left\|\mathbf{X}(t)-\hat{\mathbf{X}}(t)\right\|^2
	\end{aligned}
	\end{equation*}
	since $\left(1+\frac{\gamma\delta}{2}\right)\left(1-\gamma\delta\right)^2\leq \left(1-\frac{\gamma\delta}{2}\right)\left(1-\gamma\delta\right)\leq1-\gamma\delta$ and $\gamma\leq 1$.
	
	(iii) Similarly to the procedure of (ii), we have
	\begin{equation}
		\begin{aligned}
		&\left\|\mathbf{X}(t+1)-\hat{\mathbf{X}}(t+1)\right\|^2 \\
		&=\left\|\mathbf{X}(t)-\gamma\mathbf{L}^\prime\hat{\mathbf{X}}(t+1)-\eta_t\nabla L_t(\mathbf{X}(t+1))+\mathbf{R}(t+1)-\hat{\mathbf{X}}(t+1)\right\|^2\\
		&=\left\|\left(\mathbf{I}^\prime+\gamma \mathbf{L}^\prime\right)\left(\mathbf{X}(t)-\hat{\mathbf{X}}(t+1)\right)
		-\gamma\mathbf{L}^\prime\left(\mathbf{X}(t)-\bar{\mathbf{X}}(t)\right) \right.\\
        &\left.\hspace{3em}-\eta_t\nabla L_t(\mathbf{X}(t))+\mathbf{R}(t+1)\right\|^2 \\
		&\leq\left(1+\frac{\omega}{2}\right)\left\|\left(\mathbf{I}^\prime+\gamma \mathbf{L}^\prime\right)\left(\mathbf{X}(t)-\hat{\mathbf{X}}(t+1)\right)\right\|^2 \\
		&\quad+\left(1+\frac{2}{\omega}\right)\left\|-\gamma\mathbf{L}^\prime\left(\mathbf{X}(t)-\bar{\mathbf{X}}(t)\right)
		-\eta_t\nabla L_t(\mathbf{X}(t))+\mathbf{R}(t+1)\right\|^2
        \label{er2}
	\end{aligned}
	\end{equation}
 where we used (\ref{xmatrix2}). The expectation of the first term can be estimated by
	\begin{equation}
		\begin{aligned}
		&\E_Q\left\|\left(\mathbf{I}^\prime+\gamma\mathbf{L}^\prime\right)\left(\mathbf{X}(t)-\hat{\mathbf{X}}(t+1)\right)\right\|^2\\
		&\leq(1+\gamma\beta)^2\E_Q\left\|\mathbf{X}(t)-\hat{\mathbf{X}}(t+1)\right\|^2\\
		&\leq(1+\gamma\beta)^2(1-\omega)\left\|\mathbf{X}(t)-\hat{\mathbf{X}}(t)\right\|^2
        \label{firstt2}
	\end{aligned}
	\end{equation}
	due to (\ref{comper}) and $\|\mathbf{I}^\prime+\gamma\mathbf{L}^\prime\|_2=1+\gamma\|\mathbf{L}\|_2=1+\gamma\beta$, since the eigenvalues of $\gamma \mathbf{L}$ are positive. The expectation of the second term can be estimated by
	\begin{equation}
		\begin{aligned}
		&\E_Q\left\|-\gamma\mathbf{L}^\prime\left(\mathbf{X}(t)-\bar{\mathbf{X}}(t)\right)
		-\eta_t\nabla L_t(\mathbf{X}(t))+\mathbf{R}(t+1)\right\|^2 \\
		&\leq\E_Q\left(3\left\|\gamma\mathbf{L}^\prime\left(\mathbf{X}(t)-\bar{\mathbf{X}}(t)\right)\right\|^2
		+3\left\|\eta_t\nabla L_t(\mathbf{X}(t))\right\|^2
		+3\left\|\mathbf{R}(t+1)\right\|^2
		\right) \\
		&\leq 3\gamma^2\beta^2\E_Q\left\|\mathbf{X}(t)-\bar{\mathbf{X}}(t)\right\|^2
		+6(1-\omega)\beta^2\gamma^2\left\|\mathbf{X}(t)-\hat{\mathbf{X}}(t)\right\|^2+9nG^2\eta_t^2
        \label{secondt2}
	\end{aligned}
	\end{equation}
 where the last inequality follows from (\ref{ER}). By taking expectation over $Q$ w.r.t the inequality (\ref{er2}), together with (\ref{firstt2}) and (\ref{secondt2}), we obtain the desired estimate.
\end{proof}

\begin{lemma} \label{lemmaet}
Suppose Assumptions \ref{chapter3-1} and \ref{chapter8-1} hold. Consider the Distributed Online Compressed Gradient Descent algorithm with the consensus step size $\gamma$ chosen as (\ref{gamma}) and arbitrary gradient descent step size sequence $\{\eta_t\}_{t=1}^{T}$. For the compressor $Q(\cdot)$ that satisfies Definition \ref{compr}, we have the following. 
	Define $$e_t := \left\|
	\begin{bmatrix}
		\E_Q\|\mathbf{X}(t+1)-\bar{\mathbf{X}}^(t+1)\|\\
		\E_Q\|\mathbf{X}(t+1)-\hat{\mathbf{X}}(t+1)\|
	\end{bmatrix}\right\|.$$ Then for $t=1,\cdots,T$,
	\begin{equation}
		e_{t+1}\leq \left(1-\frac{3}{4}\delta\gamma\right)e_t+18\left(1+\frac{1}{\gamma\delta}+\frac{1}{\omega}\right)nG^2\eta_t^2.
	\end{equation}
\end{lemma}
\begin{proof}
	By Lemma \ref{threeineq}, we have
	\begin{equation}
        \begin{aligned}
		&\begin{bmatrix}
			\E_Q\|\mathbf{X}(t+1)-\bar{\mathbf{X}}^(t+1)\|\\
			\E_Q\|\mathbf{X}(t+1)-\hat{\mathbf{X}}(t+1)\|
		\end{bmatrix}\\
		&\leq U(\gamma)
		\begin{bmatrix}
			\E_Q\|\mathbf{X}(t)-\bar{\mathbf{X}}^(t)\|\\
			\E_Q\|\mathbf{X}(t)-\hat{\mathbf{X}}(t)\|
		\end{bmatrix}
		+9nG^2\eta_t^2
		\begin{bmatrix}
			1+\frac{2}{\gamma\delta}\\
			1+\frac{2}{\omega}
		\end{bmatrix}
        \end{aligned}
	\end{equation}
	where
	$$U(\gamma)=\begin{bmatrix}
		1-\delta\gamma & u_1\gamma\\
		u_2\gamma & 1-\frac{\omega}{2}-\frac{\omega^2}{2}+u_3\gamma
	\end{bmatrix}$$
 with $u_1=9\left(1+\frac{2}{\delta}\right)(1-\omega)\beta^2, u_2=3\left(1+\frac{2}{\omega}\right)\beta^2, u_3=\left(1+\frac{\omega}{2}\right)(1-\omega)(\beta^2+2\beta)+6\left(1+\frac{2}{\omega}\right)(1-\omega)\beta^2$. By the definition of $e_t$, we obtain
	\begin{align}\label{rela1}
		e_{t+1}&\leq \left\|U(\gamma)\right\|_2e_{t}+9nG^2\eta_t^2
		\left\|
		\begin{bmatrix}
			1+\frac{2}{\gamma\delta}\\
			1+\frac{2}{\omega}
		\end{bmatrix}\right\|\nonumber\\
	&\leq \rho(U(\gamma))e_{t}+9nG^2\eta_t^2\left(1+\frac{2}{\gamma\delta}+1+\frac{2}{\omega}\right).
	\end{align}
	Next, we focus on the spectrum radius of the matrix $U(\gamma)$. The characteristic polynomial of $U(\gamma)$ is
	\begin{equation}\nonumber
		\begin{aligned}
			h(\tau)&=\det\left(\tau I-U(\gamma)\right)\\
			&=\tau^2-\left(1-\delta\gamma+1-\frac{\omega}{2}-\frac{\omega^2}{2}+u_3\gamma\right)\tau\\
         &\quad+(1-\delta\gamma)\cdot \left(1-\frac{\omega}{2}-\frac{\omega^2}{2}+u_3\gamma\right)-u_1u_2\gamma^2.
		\end{aligned}
	\end{equation}
	Since
	\begin{equation}
		\begin{aligned}
			\Delta&=\left(1-\delta\gamma+1-\frac{\omega}{2}-\frac{\omega^2}{2}+u_3\gamma\right)^2\\
   &\quad-4\left((1-\delta\gamma)\cdot \left(1-\frac{\omega}{2}-\frac{\omega^2}{2}+u_3\gamma\right)-u_1u_2\gamma^2\right)\\
			&=\left(1-\delta\gamma-\left(1-\frac{\omega}{2}-\frac{\omega^2}{2}+u_3\gamma\right)\right)^2+4u_1u_2\gamma^2\geq0
		\end{aligned}
	\end{equation}
	the equation $h(\tau)=0$ has two roots $\tau_1$ and $\tau_2$.
	Since $1-\delta\gamma+1-\frac{\omega}{2}-\frac{\omega^2}{2}+u_3\gamma\geq0$,
	\begin{equation}
 \begin{aligned}
		\rho(U(\gamma))&=\max\{\tau_1,\tau_2\}\\
  &=\frac{1}{2}\left(1-\delta\gamma+1-\frac{\omega}{2}-\frac{\omega^2}{2}+u_3\gamma+\sqrt{\Delta}\right).
  \end{aligned}
	\end{equation}
	When
	\begin{equation}\label{rreq1}
		\gamma\leq \frac{2\delta(\omega^2+\omega)}{16u_1u_2+4u_3\delta+3\delta^2}
	\end{equation}
	it can be verified that
	\begin{equation}
		\Delta\leq\left(1-\frac{\gamma\delta}{2}-\left(1-\frac{\omega}{2}-\frac{\omega^2}{2}+u_3\gamma\right)\right)^2
	\end{equation}
	and then,
	\begin{equation}
		\begin{aligned}
			\rho(U(\gamma))&\leq\frac{1}{2}\left(\left(1-\gamma\delta+\left(1-\frac{\omega}{2}-\frac{\omega^2}{2}+u_3\gamma\right)\right)\right.\\
   &\left.\hspace{3em}+\left(1-\frac{\gamma\delta}{2}-\left(1-\frac{\omega}{2}-\frac{\omega^2}{2}+u_3\gamma\right)\right)\right)\\
			&=1-\frac{3}{4}\gamma\delta.
		\end{aligned}
	\end{equation}
	We take
	\begin{align*}
		\gamma&=\gamma(\omega):=\frac{3\delta}{4}\frac{2\delta(\omega^2+\omega)}{16u_1u_2+4u_3\delta+3\delta^2}=\frac{3\delta^3\omega^2(\omega+1)}{A_\ast + B_\ast + C_\ast}
	\end{align*}
	which satisfies (\ref{rreq1}) since $\frac{3\delta}{4}\leq1$. Notice that $\gamma(\omega)$ increases monotonically with $\omega$, and  $\gamma(0)=0,\gamma(1)=1$. Thus, $\gamma(\omega)\in(0,1]$ for $\omega\in(0,1]$, which meets the algorithm design requirement. Then, the lemma is proved.
\end{proof}

\begin{lemma}\label{etbound}
	Let $\{e_t\}_{t\geq1}$ denotes a sequence of real values satisfying $e_1=0$ and
	\begin{equation}
		e_{t+1}\leq(1-p)e_t+q\eta_t^2,
	\end{equation}
	for parameters $p\in(0,1)$, $q>0$, and the stepsize sequence $\{\eta_t\}_{t\geq1}$ satisfying either of the following conditions
	
	(i) $\eta_t=\frac{b}{\sqrt{t+c}}$ for constants
	$c\geq \frac{2}{p}, b\geq0$;
	
	(ii) $\eta_t=\frac{b}{t+c}$ for constants
	$c\geq \frac{4}{p}, b\geq0$.
	
	Then for any $t\geq1$,
	\begin{equation}
		e_t\leq\frac{2q}{p}\eta_t^2.
	\end{equation}
\end{lemma}
\begin{proof}
	We proceed the proof by induction. For $t=1$, the statement holds since $e_1=0$. Suppose that the statement holds for $t$. Then for $t+1$,
	\begin{equation}
		e_{t+1}\leq (1-p)e_t+q\eta_t^2\leq (1-p)\frac{2q}{p}\eta_t^2+q\eta_t^2.
	\end{equation}
	It remains to prove
	\begin{equation}
		(1-p)\frac{2q}{p}\eta_{t}^2+q\eta_{t}^2\leq\frac{2q}{p}\eta_{t+1}^2.\quad
		\left(\Longleftrightarrow \quad 1-\frac{p}{2}\leq\frac{\eta_{t+1}^2}{\eta_{t}^2}\right)
	\end{equation}
	As for the condition (i),
	\begin{equation}
		\frac{\eta_{t+1}^2}{\eta_{t}^2}=\frac{t+c}{t+c+1}=1-\frac{1}{t+c+1}>1-\frac{p}{2},\quad \forall t\geq 1.
	\end{equation}
	As for the condition (ii),
	\begin{equation}
		\begin{aligned}
			\frac{\eta_{t+1}^2}{\eta_{t}^2}&=\left(\frac{t+c}{t+c+1}\right)^2> 1-\frac{2}{t+c+1}>1-\frac{p}{2},\quad \forall t\geq 1.
		\end{aligned}
	\end{equation}
	Thus, the conclusion follows.
\end{proof}

\medskip

\noindent {\em Proof of Theorems \ref{fulltheorem} and \ref{fulltheorem-sc}.}
By Lemma \ref{lemmaet} and Lemma \ref{etbound}, we have
\begin{equation}\label{etbound2}
	e_t\leq\frac{48}{\gamma\delta}\left(1+\frac{1}{\gamma\delta}+\frac{1}{\omega}\right)nG^2\eta_t^2.
\end{equation}
According to the Jensen's inequality, it holds
\begin{equation}
\begin{aligned}
	\E_Q\|\mathbf{X}(t)-\bar{\mathbf{X}}(t)\|&\leq
 \sqrt{\E_Q\|\mathbf{X}(t)-\bar{\mathbf{X}}(t)\|^2}\\
 &\leq\sqrt{\frac{48}{\gamma\delta}\left(1+\frac{1}{\gamma\delta}+\frac{1}{\omega}\right)nG^2\eta_t^2}\\
	&\leq 4\sqrt{3}\left(1+\frac{1}{\gamma\delta}+\frac{1}{\omega}\right)\sqrt{n}G\eta_t.
 \label{XwidetildeXR}
\end{aligned}
\end{equation}
Similarly to the procedure of (\ref{er1}), we estimate
\begin{equation*}
\begin{aligned}
	&\left\|\bar{\mathbf{X}}(t)-\tilde{\mathbf{X}}(t+1)\right\|^2\\
 &=\left\|\mathbf{X}(t)-\gamma\mathbf{L}^\prime\hat{\mathbf{X}}(t+1)-\eta_t\nabla L_t(\mathbf{X}(t))-\bar{\mathbf{X}}(t)\right\|^2 \\
	&=\left\|\left(\mathbf{I}^\prime-\gamma \mathbf{L}^\prime\right)\left(\mathbf{X}(t)-\bar{\mathbf{X}}(t)\right)-\gamma\mathbf{L}^\prime\left(\hat{\mathbf{X}}(t+1)-\mathbf{X}(t)\right)-\eta_t\nabla L_t(\mathbf{X}(t))\right\|^2  \\	
	&\leq\left(1+\frac{\gamma\delta}{2}\right)\left\|\left(\mathbf{I}^\prime-\gamma \mathbf{L}^\prime\right)\left(\mathbf{X}(t)-\bar{\mathbf{X}}(t)\right)\right\|^2\\
	&\quad+\left(1+\frac{2}{\gamma\delta}\right)
	\left(3\left\|\gamma\mathbf{L}^\prime\left(\hat{\mathbf{X}}(t+1)-\mathbf{X}(t)\right)\right\|^2
	+\frac{3}{2}\left\|\eta_t\nabla L_t(\mathbf{X}(t))\right\|^2\right).
\end{aligned}
\end{equation*}
Together with the estimate of $\E_Q\|\mathbf{R}(t+1)\|^2$ and the choice of $\gamma$ in (\ref{gamma}), we have
\begin{equation}
\begin{aligned}
	&\E_Q\left(\left\|\bar{\mathbf{X}}(t)-\tilde{\mathbf{X}}(t+1)\right\|^2+3\|\mathbf{R}(t+1)\|^2\right)\\
	&\leq\left(1+\frac{\gamma\delta}{2}\right)(1-\gamma\delta)^2\E_Q\left\|\mathbf{X}(t)-\bar{\mathbf{X}}(t)\right\|^2\\
 &\quad+3\left(1+\frac{2}{\gamma\delta}\right)(1-\omega)\beta^2\gamma^2\left\|\mathbf{X}(t)-\hat{\mathbf{X}}(t)\right\|^2\\
	&\quad+\frac{3}{2}\left(1+\frac{2}{\gamma\delta}\right)nG^2\eta_t^2+3\left(2(1-\omega)\beta^2\gamma^2\left\|\mathbf{X}(t)-\hat{\mathbf{X}}(t)\right\|^2+2nG^2\eta_t^2\right)\\
	&\leq(1-\gamma\delta)\E_Q\left\|\mathbf{X}(t)-\bar{\mathbf{X}}(t)\right\|^2+9\left(1+\frac{2}{\delta}\right)(1-\omega)\beta^2\gamma\left\|\mathbf{X}(t)-\hat{\mathbf{X}}(t)\right\|^2\\
 &\quad+\left(\frac{15}{2}+\frac{3}{\gamma\delta}\right)nG^2\eta_t^2\\
	&=\left[1\quad 0\right]
	U(\gamma)\begin{bmatrix}
		\E_Q\|\mathbf{X}(t)-\bar{\mathbf{X}}(t)\|\\
		\E_Q\|\mathbf{X}(t)-\hat{\mathbf{X}}(t)\|
	\end{bmatrix}
	+\left(\frac{15}{2}+\frac{3}{\gamma\delta}\right)nG^2\eta_t^2\nonumber\\
	&\leq\rho(U(\gamma))e_t+\left(\frac{15}{2}+\frac{3}{\gamma\delta}\right)nG^2\eta_t^2\nonumber\\
	&\leq\left(1-\frac{3}{4}\gamma\delta\right)\frac{48}{\gamma\delta}\left(1+\frac{1}{\gamma\delta}+\frac{1}{\omega}\right)nG^2\eta_t^2+\left(\frac{15}{2}+\frac{3}{\gamma\delta}\right)nG^2\eta_t^2\nonumber\\
	&=\left(\left(\frac{48}{\gamma\delta}-36\right)\left(1+\frac{1}{\gamma\delta}+\frac{1}{\omega}\right)+\frac{15}{2}+\frac{3}{\gamma\delta}\right)NG^2\eta_t^2
 \label{XwidetildeX}
\end{aligned}
\end{equation}
where $U(\gamma)$ is defined in Lemma \ref{lemmaet} and the last inequality follows from (\ref{etbound2}).

For the strongly convex case (ii), we substitute (\ref{XwidetildeXR}) and (\ref{XwidetildeX}) into (\ref{sconvexregretraw}), and derive
\begin{equation}
\begin{aligned}
	&\E_Q[\Nreg(j,T)]\\
	&\leq\alpha cD^2+nG^2\sum_{t=1}^{T}\eta_t+(2\sqrt{n}+n)G\sum_{t=1}^{T}4\sqrt{3}\left(1+\frac{1}{\gamma\delta}+\frac{1}{\omega}\right)\sqrt{n}G\eta_t \\
	&\quad+\sum_{t=1}^{T}\frac{1}{2\eta_t}\left(\left(\frac{48}{\gamma\delta}-36\right)\left(1+\frac{1}{\gamma\delta}+\frac{1}{\omega}\right)+\frac{15}{2}+\frac{3}{\gamma\delta}\right)nG^2\eta_t^2 \\
	&\leq\alpha cD^2+4\sqrt{3}\left(\sqrt{n}+\frac{2\sqrt{3}}{\gamma\delta}+1\right)\left(1+\frac{1}{\gamma\delta}+\frac{1}{\omega}\right)nG^2\sum_{t=1}^{T}\eta_t
 \label{strongRegret1}
\end{aligned}
\end{equation}
where the last inequality holds since $\left(4\sqrt{3}+\frac{3}{2}-18\right)/\gamma\delta<0$ and $1+(4\sqrt{3}-18)(1+\frac{1}{\omega})+\frac{15}{4}<0$ for $\omega\in(0,1]$. Consider the step size $\eta_t=\frac{1}{\alpha(t+c)}$ for $c\geq \frac{16}{3\gamma\delta}>1$, and then,
\begin{equation}
\begin{aligned}
	\sum_{t=1}^T \eta_t=\sum_{t=1}^T\frac{1}{\alpha(t+c)}\leq\frac{1}{\alpha}\int_{0}^{T}\frac{1}{s+c}ds&=\frac{1}{\alpha}\ln(s+c)|_0^T \leq\frac{1}{\alpha}\ln(T+c).
 \label{Setasum}
\end{aligned}
\end{equation}
Combining (\ref{strongRegret1}) with (\ref{Setasum}), we obtain (\ref{fullsceq}).

For the convex case (i), the step size $\eta_t=\frac{D}{G\sqrt{t+c}}$, and then,
\begin{equation}
\begin{aligned}
	\sum_{t=1}^T \eta_t=\sum_{t=1}^T\frac{D}{G\sqrt{t+c}}\leq\frac{D}{G}\int_{0}^{T}\frac{1}{\sqrt{s+c}}ds
 =\frac{D}{G}2\sqrt{s+c}|_0^T \leq\frac{2D}{G}\sqrt{T+c}.
 \label{Cetasum}
\end{aligned}
\end{equation}
By substituting (\ref{XwidetildeXR}), (\ref{XwidetildeX}), and (\ref{Cetasum}) into (\ref{convexregretraw}), we obtain the theorem statement.
\hfill $\Box$

\section{Bandit Feedback}

\subsection{The algorithm}

We present the following algorithm based on one-point bandit feedback, where each agent $i$ chooses a unit-norm vector $\bmu_i(t)\in\R^d$ uniformly at random, queries the value of $\ell_{i,t}(\cdot)$ at the point $\bfy_{i}(t)=\bmx_i(t)+\varepsilon \bmu_i(t)$, and calculates $\widetilde{\nabla} \ell_{i,t}(\bfx_i(t))=\frac{d}{\varepsilon}\ell_{i,t}(\bfy_{i}(t))\bmu_i(t)$.

\begin{mybox}{Distributed Online Compressed Bandit Gradient Descent (\cite{ZhipengNIPS})}

{\bf Initialize}  $\bmx_i(1)={\bf 0},\hat{\bmx}_i(1)={\bf 0},\mathbf{s}_i(1)={\bf 0}$ for each node $i\in\mathcal{V}$, the exploration and shrinkage parameters $\varepsilon>0 $ and $ \pi  \in (0,1)$. 

For $t=1,\dots,T$ and $i\in\mathcal{V}$, DO

\begin{itemize}
\item Compress the difference vector $\mathbf{q}_i(t)=Q(\bmx_i(t)-\hat{\bmx}_i(t))$ and update the replica $\hat{\bmx}_i({t+1})=\hat{\bmx}_i({t})+\mathbf{q}_i(t)$; 
\item Send $\mathbf{q}_i(t)$ to its neighbors and receive $\mathbf{q}_j(t)$ from all its neighbors $j\in\mathcal{N}_i$;
\item Update the estimate of the consensus decision by $\mathbf{s}_i({t+1})=\mathbf{s}_i(t)+\sum_{j=1}^n \mathbf{W}_{ij}\mathbf{q}_j(t)$;
\item Receive one-point bandit feedback and calculate $\widetilde{\nabla} \ell_{i,t}(\bfx_i(t))=\frac{d}{\varepsilon}\ell_{i,t}(\bmx_i(t)+\varepsilon \bmu_i(t))\bmu_i(t)$;
\item Update its decision variable by
		\begin{equation*} 
			\bmx_i(t+1) = \proj_{(1-\pi)\mathcal{X}}\bigg(\bmx_i^{t}+\gamma(\mathbf{s}_i(t+1)-\hat{\bmx}_i(t+1))-\eta_t \widetilde{\nabla} \ell_{i,t}(\bfx_i(t))\bigg). 
		\end{equation*}
\end{itemize}
\end{mybox}

\subsection{Regret bounds}

\begin{assumption}\label{chapter8-3}
The convex set $\mathcal{X}$ contains the ball of radius $r$ centered at the origin, and is contained in the ball of radius $R$, i.e., $\mathbb{B}_r \subseteq\mathcal{X}\subseteq \mathbb{B}_R$.
\end{assumption}

With Assumptions \ref{chapter8-1} and \ref{chapter8-3},  there exists a constant $C>0$ such that
\begin{align*}
\max_{i\in \mathcal{V}} \max_{t\in\{1,\cdots, T\}} \max_{\mathbf{x}\in  \calX  }|\ell_{i,t}(\mathbf{x})| \leq C.
\end{align*}

\begin{theorem}\label{OBcTh}
	{\em (Convex Losses)}.  Let Assumptions  \ref{chapter3-1}, \ref{chapter8-1}, and \ref{chapter8-3} hold. Let $\gamma$ be chosen in (\ref{gamma}) and the gradient descent step size be chosen as $\eta_t=\frac{2R\epsilon}{dC\sqrt{t+c}}$ for a constant $c\geq \frac{8}{3\gamma\delta}$. 
	Set $$
 \varepsilon=\left(\frac{(1+4H)dCR}{2\left(G+\frac{C}{r}\right)}\right)^{\frac{1}{2}}\frac{(T+c)^{\frac{1}{4}}}{T^{\frac{1}{2}}}
 $$ and $\pi=\frac{\varepsilon}{r}$. Then the Distributed Online Compressed Bandit Gradient Descent ensures for each $j\in\V$ and $T\geq 1$,
	\begin{equation}
		\E\left[\Nreg(j,T)\right]\leq 2nT^{\frac{1}{2}}(T+c)^{\frac{1}{4}}\sqrt{2(1+4H)\left(G+\nicefrac{C}{r}\right)dCR}
	\end{equation}
	where 
 \begin{equation}\label{H}
		H=4\sqrt{3}\left(\sqrt{n}+2\sqrt{3}{\gamma^{-1}\delta^{-1}}\right)\left(1+{\gamma^{-1}\delta^{-1}}+{\omega}^{-1}\right).
	\end{equation}
\end{theorem}

\begin{theorem}\label{OBScTh}
	{\em (Strongly Convex Losses)}.  Let Assumptions  \ref{chapter3-1}, \ref{chapter8-1}, \ref{chapter8-2}, and \ref{chapter8-3} hold.  Let $\gamma$ be chosen in (\ref{gamma}) and the gradient descent step size be chose as $\eta_t=\frac{1}{\alpha(t+c)}$ for a constant $c\geq \frac{16}{3\gamma\delta}$. Set $$
 \epsilon=\left(\frac{Hd^2C^2\ln(T+c)}{(G+\frac{C}{r})\alpha T}\right)^{\frac{1}{3}}$$ and $\pi=\frac{\varepsilon}{r}.
 $
 Then the Distributed Online Compressed Bandit Gradient Descent ensures for each $j\in\V$ and $T\geq 1$ that
	\begin{equation}
		\E\left[\Nreg(j,T)\right]\leq 3n\left({Hd^2C^2}/{\alpha}\right)^{\frac{1}{3}}\left(G+\nicefrac{C}{r}\right)^{\frac{2}{3}}T^{\frac{2}{3}}\log^{\frac{1}{3}}(T+c).
	\end{equation}
	where 
	$H$ is defined in (\ref{H}).
\end{theorem}

\subsection{Proof of statements}
The Distributed Online Compressed Bandit Gradient Descent performs the gradient descent scheme on the function $\widetilde{\ell}_{i,t}(\bfx;\varepsilon) = \expect_{\bfv} \left[  \ell_{i,t}(\bfx + \varepsilon \bfv) \right]$ restricted to the convex set $(1-\pi)\calX$. By Assumptions \ref{chapter8-1} and \ref{chapter8-3}, as well as the construction of $\widetilde{\nabla} \ell_{i,t}(\bfx_i(t))$, it follows from Lemma \ref{chap5-lem-one-point} that for all $i\in\V,t=1,\cdots,T$,
\begin{align*}
	&\left\| \nabla \widetilde{\ell}_{i,t}(\bfx_i(t);\varepsilon)\right\|
 = \left\|\E\left[\widetilde{\nabla} \ell_{i,t}(\bfx_i(t))\right]\right\|
 \leq\E\left[\|\widetilde{\nabla} \ell_{i,t}(\bfx_i(t))\|\right]\leq\frac{dC}{\epsilon}:= G\\
	&\left\|\bfx-\bfy\right\|\leq2R:= D,\quad \forall \bfx,\bfy\in(1-\pi)\calX.
\end{align*}
The remaining gaps include (a) the difference between the case of the loss function $\ell_{i,t}$ and that of $\widetilde{\ell}_{i,t}$; (b) the difference between the case of the feasible set $(1-\pi)\calX$ and that of $\calX$. As for (a), it can be bounded by recalling Lemma \ref{chap5-lem-one-point} (ii); while for (b), we have the following lemma from \cite{flaxman-2004-one-point}.
\begin{lemma}\label{obser}
	 The optimum in $(1-\pi)\calX$ is near the optimum in $\calX$.
	\begin{equation}\label{onelemma}
		\min\limits_{\bfx\in(1-\pi)\calX}\sum_{t=1}^{T}\sum_{i=1}^{n} \ell_{i,t}(\bfx)\leq 2\pi nCT+
		\min\limits_{\bfx\in\calX}\sum_{t=1}^{T}\sum_{i=1}^{n}\ell_{i,t}(\bfx).
	\end{equation}
\end{lemma}

By Lemma \ref{obser}, we can obtain the regret bounds in the one-point bandit setting upon the obtained results in the full information setting.
\begin{equation}
\begin{aligned}
	&\E\left[\Nreg(j,T)\right]\\
 &=\E\left[\sum_{t=1}^T\sum_{i=1}^n \ell_{i,t}(\bfx_j(t))\right]-\min\limits_{x\in\calX}\sum_{t=1}^T\sum_{i=1}^n \ell_{i,t}(\bfx) \\
&\leq \E\left[\sum_{t=1}^T\sum_{i=1}^n \ell_{i,t}(\bfx_j(t))\right] -\min\limits_{x\in(1-\pi)\calX}\sum_{t=1}^{T}\sum_{i=1}^{n}\ell_{i,t}(\bfx)+2\pi n C T\\
	&\leq \E\left[\sum_{t=1}^T\sum_{i=1}^n \left(\widetilde{\ell}_{i,t}(\bfx_j(t);\varepsilon)+G\varepsilon\right) \right]\\
 &\quad- \min\limits_{\bfx\in(1-\pi)\calX}\sum_{t=1}^T\sum_{i=1}^n \left(\widetilde{\ell}_{i,t}(\bfx;\varepsilon)-G\varepsilon\right)+2\pi n C T\\
	&=\E\left[\sum_{t=1}^T\sum_{i=1}^n\widetilde{\ell}_{i,t}(\bfx_j(t);\varepsilon)\right]-\min\limits_{\bfx\in(1-\pi)\calX}\sum_{t=1}^T\sum_{i=1}^n \widetilde{\ell}_{i,t}(\bfx;\varepsilon) \\
 &\quad+2G\varepsilon nT+2\pi n C T.
\label{onereg1}
\end{aligned}
\end{equation}

\medskip

\noindent {\em Proof of Theorem \ref{OBcTh}}. From Theorem \ref{fulltheorem}, we have
\begin{equation}
	\begin{aligned}
		&\E\left[\sum_{t=1}^T\sum_{i=1}^n\widetilde{\ell}_{i,t}(\bfx_j(t);\varepsilon)\right]-\min\limits_{\bfx\in(1-\pi)\calX}\sum_{t=1}^T\sum_{i=1}^n \widetilde{\ell}_{i,t}(\bfx;\varepsilon) \\
  &\leq \left(\frac{1}{2}+2H\right)n\frac{dC}{\epsilon}2R\sqrt{T+c}
	\end{aligned}
\end{equation}
where $H$ is defined in (\ref{H}). Then by (\ref{onereg1}) with $\pi=\frac{\varepsilon}{r}$,
\begin{equation}
	\begin{aligned}
		\E\left[\Nreg(j,T)\right]\leq \left(1+4H\right)n\frac{dCR}{\varepsilon}\sqrt{T+c}+2l\epsilon nT+2\frac{\varepsilon}{r} n C T.
	\end{aligned}
\end{equation}
We choose $\varepsilon=\left(\frac{(1+4H)dCR}{2\left(G+\frac{C}{r}\right)}\right)^{\frac{1}{2}}\frac{(T+c)^{\frac{1}{4}}}{T^{\frac{1}{2}}}$  to minimize the right hand of the above inequality and then obtain the conclusion.

\noindent{\em Proof of Theorem \ref{OBScTh}.} From Theorem \ref{fulltheorem-sc}, we have
\begin{equation}
	\begin{aligned}
		&\E\left[\sum_{t=1}^T\sum_{i=1}^n\widetilde{\ell}_{i,t}(\bfx_j(t);\varepsilon)\right]-\min\limits_{\bfx\in(1-\pi)\calX}\sum_{t=1}^T\sum_{i=1}^n \widetilde{\ell}_{i,t}(\bfx;\varepsilon) \\
  &\leq 4\alpha cR^2+H\frac{n d^2 C^2}{\mu\epsilon^2}\ln(T+c),
	\end{aligned}
\end{equation}
where $H$ is defined in (\ref{H}). Then by (\ref{onereg1}) with $\pi=\frac{\varepsilon}{r}$,
\begin{equation}
	\E\left[\operatorname{R}(j,T)\right]\leq 4\mu cR^2+ H\frac{Nd^2B^2}{\mu\epsilon^2}\ln(T+c)+2l\epsilon NT+2\frac{\epsilon}{r} BNT.
\end{equation}
We choose $\epsilon=\left(\frac{\frac{Hd^2 C^2}{\mu}\ln(T+c)}{\left(G+\frac{C}{r}\right)T}\right)^{\frac{1}{3}}$  to minimize the right hand of the above inequality and then obtain the conclusion.
\hfill $\Box$

\section{Bibliographic Remarks}
The results presented in this chapter are collected from \cite{ZhipengNIPS}. In recent years, combining distributed optimization algorithms with compressors has seen a dramatic rise in interest. Traditional compressors include the quantization (see, \eg, \cite{seide20141, bernstein2018signsgd, alistarh2017qsgd}), sparsification (see, \eg, \cite{aji2017sparse,stich2018sparsified,dutta2020discrepancy}), and hybrid combining of them (see, \eg, \cite{jiang2018sketchml,lim20193lc,basu2019qsparse}). Compressors are applied in distributed optimization algorithms via   compression schemes, and the two main schemes are extrapolation compression and difference compression. Extrapolation compression allows agents to compress the extrapolation between the last two local states.  Extrapolation compression was proved to ensure   sublinear convergence for distributed optimization that matches the rate of its uncompressed case. Difference compression, which is also called CHOCO in \cite{koloskova2019decentralized} or innovation compression in \cite{zhang2021innovation}, allows agents to add replicas of neighboring states and compress the state-difference. There have been extensive successful designs combining distribute optimization algorithms with difference compression, to name a few,   \cite{tang2018communication},  \cite{koloskova2019decentralized}, \cite{singh2022sparq},  \cite{liao2021compressed}, and   \cite{zhang2021innovation}, etc.

\chapter{Decisions over Dynamic Networks }
So far we have focused on a fixed and strongly connected digraph for the underlying communication graph, equipped with an irreducible and aperiodic, doubly stochastic weight matrix. In this chapter, we extend our discussions to systems with complex communication networks where node-to-node communications may be deterministically or randomly time-varying. 

\section{Averaging over Time-Dependent Networks} 
 Suppose at time step $t=1,\dots,T$, the node-to-node communications are captured by an undirected graph $\mathcal{G}_t=(\mathcal{V},\mathcal{E}_t)$. For each $\mathcal{G}_t$, it may not be connected. Instead, we adopt the following assumption. 
\begin{assumption}\label{chapter7-1}
Let $q\geq 1$ be an integer and assume for convenience $T=q\hat{T}$ where $\hat{T}$ is also an integer. The union graph $\mathcal{G}_{[sq+1,(s+1)q]}$ defined by 
$$
\mathcal{G}_{[sq+1,(s+1)q]}:=\bigcup_{\tau=sq+1}^{(s+1)q}\big(\mathcal{V},\mathcal{E}_\tau\big)
$$
is connected for all $s=0,\dots,\hat{T}-1$.
\end{assumption}
The idea of Assumption \ref{chapter7-1} is to have joint connectivity for the combination of communication links over each time interval  $[sq+1,(s+1)q]$. We still need a weight $\bfW_{ij}(t)$ for each $\{i,j\}\in \mathcal{G}_t$, now satisfying the following rule. 

\begin{mybox}{Weights Rule for Time-varying Networks} Let $\mathcal{G}_t,t=1,\dots,T$ be  a sequence of undirected graphs. There exist $a,c>0$ such that the following conditions hold for all $\bfW(t)=[\bfW_{ij}(t)],t=1,\dots,T$: 
\begin{itemize}
\item[(i)] (Topology compliance)$\mathbf{W}_{ij}(t)=\mathbf{W}_{ji}(t)\geq a$ if $\{i,j\}\in \mathcal{E}_t$, and  $\mathbf{W}_{ij}(t)=0$ if $\{i,j\}\notin \mathcal{E}_t$;
\item[(ii)] (Diagonal positivity) $\mathbf{W}_{ii}(t)\geq c$ for all $i\in\mathcal{V}$;
\item[(iii)] (Stochasticity) $\sum_{j=1}^n \mathbf{W}_{ij}(t)=1$ for all $i\in\mathcal{V}$. 
\end{itemize}
\end{mybox}

\begin{remark}
This new Weights Rule can be easily satisfied in a distributed manner if each agent $i$ simply chooses $\mathbf{W}_{ij}(t)=\eta$ for $\{i,j\}\in \mathcal{E}_t$, $\mathbf{W}_{ij}(t)=0$ for $\{i,j\}\notin \mathcal{E}_t$, and $\mathbf{W}_{ii}(t)=1-\sum_{j=1,j\neq i}^{n} \mathbf{W}_{ij}(t) $, for some constant $\eta<1/n$. 
\end{remark}

We define the following transition matrix $\bm{\Phi}(t,s)$ for any $t\geq s\geq 1$ as follows:
\begin{equation*}
\begin{aligned}
\bm{\Phi}(t,s)
&=&
\left\{
\begin{array}{ll}
\mathbf{W}(t) \mathbf{W}(t-1)  \cdots \mathbf{W}(s+1) \mathbf{W}(s),     &\quad t\geq s\geq1  \\
\mathbf{W}(t),       &\quad t = s.
\end{array}
\right.
\end{aligned}
\end{equation*}
The following lemma establishes the key insights behind the averaging process over a time-varying network, through the lens of the evolution of the transition matrix $\bm{\Phi}(t,s)$ (\cite{nedic2008distributed}). 
\begin{lemma}\label{chap8-lem-mixing}
Suppose Assumption \ref{chapter7-1}  and the Weights Rule for Time-varying Networks hold. Then
\begin{equation*}
\begin{aligned}
\left| [\bm{\Phi}(t,s)]_{ij} - \frac{1}{n} \right|
&\leq
\mu \xi^{t-s+1}
\end{aligned}
\end{equation*}
where $\mu = \left(  1 - \frac{\min\{a, c\}}{4 n^2}  \right)^{-2}$ and $\xi = \left(  1 - \frac{\min\{a, c\}}{4 n^2}  \right)^{\frac{1}{q}}$.
\end{lemma}

\section{Online Optimization over  Dynamic Networks }
In this section, we consider distributed online optimization problems over dynamic graphs. We only establish the convergence for distributed online gradient descent algorithm for the case of convex losses and full information setting, and the applications to other settings (such as strongly convex losses, bandit setting, etc.) can be derived straightforwardly without imposing additional requirements.

\medskip
\begin{mybox}{Distributed Online Dynamic-Graph Gradient Descent}

{\bf Initialize} convex set $\calX\subseteq\reals^d$, $\bfx_i(1) \in \calX$, $\eta_1,\ldots,\eta_T > 0$.

\medskip

For $t=1,\dots,T$ and $i\in\calV$, DO
\begin{itemize}
\item Select $\bfx_i(t)$;
\item Receive  $\ell_{i,t}$ and suffer loss $\ell_{i,t} (\bfx_i(t))$;
\item Compute $\nabla \ell_{i,t}(\bfx_i(t))$ and update:
\begin{equation*}
\begin{aligned}
\bfx_{i}(t+1) &= \proj_{\calX} \left[\sum_{j=1}^{n} \mathbf{W}_{ij}(t) \bfx_j(t) - \eta_t \nabla \ell_{i,t} (\bfx_i(t))\right].
\end{aligned}
\end{equation*}
\end{itemize}
\tcblower
\end{mybox}
\medskip 

The Distributed Online Dynamic-Graph Gradient Descent algorithm utilizes the time-varying weight matrix $\mathbf{W}(t) = [\mathbf{W}_{ij}(t)]$ to capture the evolution of dynamic graphs, as opposed to the fixed weight matrix $\mathbf{W}=[\mathbf{W}_{ij}]$ in the Distributed Online Gradient Descent algorithm.

Denoting
\begin{align*}
&c_{\texttt{dodggd}}(\mathbf{x}_i(1)) = 4 n G \sum_{i=1}^{n}\left\| \mathbf{x}_i(1) - {\bfx}_{\rm ave}(1) \right\|_2 + \frac{4 \mu n^2  G}{1-\xi} \sum_{i=1}^{n} \| \bfx_i(1) \|_2 \\
&c_{\texttt{dodggd}}(n,G,\xi) =  \frac{n G^2}{2} + 8 n^2 G^2 + \frac{4 \mu  n^3  G^2}{1-\xi}
\end{align*}
the following result holds.

\begin{theorem}\label{chap8-thm-dogd-dynamic}
Let   Assumptions \ref{chapter8-1} and \ref{chapter7-1} and the Weights Rule for Time-varying Networks hold. The Distributed Online Dynamic-Graph Gradient Descent with step size $ \eta_t = \frac{D}{2\sqrt{c_{\texttt{dodggd}}(n,G,\xi t} )}$ guarantees the following regret bound for all $T\geq 1$:
\begin{equation*}
\begin{aligned}
\Nreg(j,T)
&\leq c_{\texttt{dodggd}}(\mathbf{x}_i(1)) + 2 D \sqrt{c_{\texttt{dodggd}}(n,G,\xi}) \sqrt{T}. 
\end{aligned}
\end{equation*}
\end{theorem}
\begin{proof}
To simplify the presentation, we introduce
\begin{equation*}
\begin{aligned}
\widehat{\bfe}_i(t) &= \proj_{\calX} \left[  \bfy_{i}(t) - \eta_t \nabla \ell_{i,t}(\bfx_{i}(t)) \right] -  \bfy_{i}(t)
\end{aligned}
\end{equation*}
with $\bfy_{i}(t) = \sum_{j=1}^{n} \mathbf{W}_{ij}(t) \bfx_j(t)$. It immediately follows that
\begin{equation*}
\begin{aligned}
\bfx_{i}(t+1)
&=
\bfy_{i}(t) + \widehat{\bfe}_i(t) 
= \sum_{j=1}^{n} \mathbf{W}_{ij}(t) \bfx_j(t) + \widehat{\bfe}_i(t). 
\end{aligned}
\end{equation*}
Substituting $\bfx_j(t) = \bfy_{j}(t-1) + \widehat{\bfe}_j(t-1) $ into the above, yields
\begin{equation*}
\begin{aligned}
\bfx_{i}(t+1)
&= 
\sum_{j=1}^{n} \mathbf{W}_{ij}(t) \left( \bfy_{j}(t-1) + \widehat{\bfe}_j(t-1) \right) + \widehat{\bfe}_i(t)\\
&=
\sum_{j=1}^{n} \mathbf{W}_{ij}(t)  \sum_{h=1}^{n} \mathbf{W}_{jh}(t) \bfx_h(t-1) +  \sum_{j=1}^{n} \mathbf{W}_{ij}(t) \widehat{\bfe}_j(t-1) + \widehat{\bfe}_i(t) \\
&=
\sum_{j=1}^{n} [\bm{\Phi}(t,t-1)]_{ij}  \bfx_j(t-1) +  \sum_{j=1}^{n} \mathbf{W}_{ij}(t) \widehat{\bfe}_j(t-1) + \widehat{\bfe}_i(t)
\end{aligned}
\end{equation*}
where the last inequality follows from the definition of the transition matrix. Applying this inequality recursively, we get
\begin{equation}
\begin{aligned}
&\bfx_{i}(t+1)\\
&= 
\sum_{j=1}^{n} [\bm{\Phi}(t,1)]_{ij} + \sum_{s=1}^{t-1} \sum_{j=1}^{n} [\bm{\Phi}(t,s+1)]_{ij} \widehat{\bfe}_j(s) + \widehat{\bfe}_i(t).
\label{chap8-thm-dogd-dynamic-1}
\end{aligned}
\end{equation}
While, for average decision ${\bfx}_{\rm ave}(t+1)$, we have
\begin{equation}
\begin{aligned}
{\bfx}_{\rm ave}(t+1)
=
\frac{1}{n} \sum_{i=1}^{n} \bfx_{i}(t+1)
&= 
\frac{1}{n} \sum_{i=1}^{n} \left( \bfy_{i}(t) + \widehat{\bfe}_i(t) \right)\\
&=
\frac{1}{n} \sum_{i=1}^{n} \left( \sum_{j=1}^{n} \mathbf{W}_{ij}(t) \bfx_j(t) + \widehat{\bfe}_i(t) \right) \\
&=
{\bfx}_{\rm ave}(t) + \frac{1}{n} \sum_{i=1}^{n} \widehat{\bfe}_i(t) \\
&=
{\bfx}_{\rm ave}(1) + \sum_{s=1}^{t} \frac{1}{n} \sum_{i=1}^{n} \widehat{\bfe}_i(s)
\label{chap8-thm-dogd-dynamic-2}
\end{aligned}
\end{equation}
where the second-to-last equality follows from the double stochasticity of $\mathbf{W}(t)$. Combining the results in (\ref{chap8-thm-dogd-dynamic-1}) and (\ref{chap8-thm-dogd-dynamic-2}), we have
\begin{equation}
\begin{aligned}
&
\sum_{i=1}^{n}  \| \bfx_{i}(t+1) - {\bfx}_{\rm ave}(t+1) \|_2 \\
&\leq 
\sum_{i=1}^{n} \sum_{j=1}^{n} \left|  [\bm{\Phi}(t,1)]_{ij} - \frac{1}{n} \right| \| \bfx_{j}(1) \|_2 \\
&\quad+
\sum_{i=1}^{n} \sum_{j=1}^{n} \sum_{s=1}^{t-1} \left|  [\bm{\Phi}(t,s+1)]_{ij} - \frac{1}{n} \right| \| \widehat{\bfe}_j(s) \|_2 \\
&\quad+
\sum_{i=1}^{n} \| \widehat{\bfe}_t(t) \|_2 + \sum_{i=1}^{n}  \left\|  \frac{1}{n} \sum_{i=1}^{n} \widehat{\bfe}_i(t) \right\|_2
\label{chap8-thm-dogd-dynamic-3}
\end{aligned}
\end{equation}
this, together with Lemma \ref{chap8-lem-mixing}, yields
\begin{equation}
\begin{aligned}
\sum_{i=1}^{n}  \| \bfx_{i}(t+1) - {\bfx}_{\rm ave}(t+1) \|_2 
&\leq 
\mu n  \left( \sum_{i=1}^{n} \| \bfx_i(1) \|_2 \right) \xi^{t}  \\
&\quad+
\mu n  \sum_{s=1}^{t-1} \left( \sum_{i=1}^{n} \| \widehat{\bfe}_i(s) \|_2 \right) \xi^{t-s} \\
&\quad+
2 \sum_{i=1}^{n} \| \widehat{\bfe}_i(t) \|_2
\label{chap8-thm-dogd-dynamic-4}
\end{aligned}
\end{equation}
where $ \| \widehat{\bfe}_i(t) \|_2$ can be as $\| \widehat{\bfe}_i(t) \|_2 = \| \proj_{\calX} \left[  \bfy_{i}(t) - \eta_t \nabla \ell_{i,t}(\bfx_{i}(t)) \right] -  \bfy_{i}(t) \|_2 \leq \eta_t \| \nabla \ell_{i,t}(\bfx_{i}(t)) \|_2 \leq G \eta_t$. The remaining proof follows arguments similar to those proving Theorem \ref{chap3-thm-dogd}.
\end{proof}

The network topology influences the regret upper bound through the term $\frac{\mu}{1-\xi}$, and hence can be used as a measure for comparing different dynamic topologies.  Among them, $q = 1$ corresponds to a network that is strongly connected at every time, which gives the smallest value of $\frac{\mu}{1-\xi}$ for fixed $c$ and $a$ in the weight rules.

\section{Online Optimization over Random  Networks}
\subsection{Erd\H{o}s-R\'{e}nyi random graph processes}
The communication networks of a multi-agent system can also be randomly changing over time. 

Let $\mathcal{G}=(\mathcal{V},\mathcal{E})$ be a fixed, connected undirected graph.  Then we can define a random graph $\mathsf{G}=(\mathcal{V},\mathsf{E})$ by randomly sampling the edges in $\mathcal{E}$ with an equal probability $p$.

\begin{definition} The random graph $\mathsf{G}=(\mathcal{V},\mathsf{E})$ satisfies that independently with $i\neq j\in \mathcal{V}$, there holds
$$
\mathbb{P}\Big(\{i,j\}\in \mathsf{E} \Big) =p. 
$$
\end{definition}
Note that $\mathsf{E}$ is a well-defined discrete random variable, which takes values in the power set of $\mathcal{E}$. When $\mathcal{G}$ is the complete graph 
the  graph $\mathsf{G}$ is the classical Erd\H{o}s-R\'{e}nyi random graph. 

\begin{assumption}
(i) The communication network of the multi-agent system at time $t$ is described by a random graph $\mathrm{G}_t=(\mathcal{V},\mathrm{E}_t)$; (ii) The $\mathrm{G}_t,t=1\dots,T$ are independent and identically distributed as the random graph $\mathsf{G}$.
\end{assumption}

We still need to assign the weight matrix $\mathbf{W}(t)$, now a random matrix, for each $\mathrm{G}_t$. We will take $\mathbf{W}_{ij}(t)=a$ for $\{i,j\}\in \mathrm{E}_t$, $\mathbf{W}_{ij}(t)=0$ for $\{i,j\}\notin \mathcal{E}_t$, and $\mathbf{W}_{ii}(t)=1-\sum_{j=1,j\neq i}^{n} \mathbf{W}_{ij}(t) $, for some constant $a<1/n$. 

\subsection{Spectral properties of random Laplacians}
 Let $\mathbf{I}_n$  denote  the $n\times n$ identity matrix.    Denote by $\mathbf{ L}(t)$ the  Laplacian  matrix of the graph $\mathrm{G}_t$,  where  $[\mathbf{ L}(t)]_{ij}=-1$  if $\{i,j\}\in \mathrm{E}_t$,  $[\mathbf{ L}(t)]_{ii}=|\mathcal{N}_{i}(t)|$, and $[\mathbf{ L}(t)]_{ij}=0,$   otherwise. Then we have $\mathbb{E}[\mathbf{ L}(t)]=p\mathbf{L}$ and $\mathbf{W}(t) := \mathbf{I}_n-a \mathbf{L}(t)$.
  For any $t\geq 1$ we further have
\begin{align*} & \mathbb{E} [\mathbf{W}(t)] =\mathbf{I}_n-ap \mathbf{L}:=\bar{\mathbf{W}},
\\& \mathbb{E} [\mathbf{W}(t)^2]= \mathbf{I}_n-2ap \mathbf{L}+a^2 \mathbb{E}[\mathbf{ L}(t)^2].\end{align*}

\begin{lemma}
(i) The second largest singular value  of $\mathbb{E} [\mathbf{W}(t)]$, denoted $\sigma_2(\mathbb{E} [\mathbf{W}(t)])$, satisfies $0<\sigma_2(\mathbb{E} [\mathbf{W}(t)])<1$.

(ii) The second largest singular value  of $\mathbb{E} [\mathbf{W}^2_t]$, denoted $\sigma_2(\mathbb{E} [\mathbf{W}(t)^2])$, satisfies $0<\sigma_2(\mathbb{E} [\mathbf{W}(t)^2])<1$.
\end{lemma}
\noindent{\em Proof.} (i) Noting $\mathcal{G}$ is a connected graph and $\mathbb{E} [\mathbf{W}(t)]$ is a weight matrix satisfying the condition of Lemma \ref{prop1}, the conclusion follows from Lemma \ref{prop1}. 

(ii) Each realization of $\mathbf{W}(t)$ is a symmetric and stochastic matrix. Therefore, each realization of $\mathbf{W}(t)^2$ is also a symmetric and stochastic matrix. So  $ \mathbb{E}[\mathbf{W}(t)^2]$ is a symmetric, stochastic matrix. 

For each  pair $\{i,j\} \in \mathcal{E} $, there holds
 \begin{align*} 
 \mathbb{E}[\mathbf{W}(t)^2]_{ij}&\geq \mathbb{E}[\mathbf{W}_{ii}(t) \mathbf{W}_{ij}(t)+\mathbf{W}_{ij}(t) \mathbf{W}_{jj}(t)]\\
 &=ap\left(2-ap|\mathcal{N}_i|-ap|\mathcal{N}_j|\right)\\
 &>0.
 \end{align*}
 because $0<a<1/n$. This is to say, $ \mathbb{E}[\mathbf{W}(t)^2]$ is a symmetric, stochastic matrix corresponding to an undirected graph whose edge set covers the entire $\mathcal{E}$. The condition of Lemma \ref{prop1} is again satisfied and the conclusion follows immediately. \hfill$\square$

Let us now denote $ \rho_0=\sigma_2(\mathbb{E} [\mathbf{W}(t)])$ and $\rho=\sqrt{\sigma_2(\mathbb{E} [\mathbf{W}(t)^2])}$.     Denote
$\bm{\Phi}(t,t+1):= \mathbf{I}_n $,  and $\bm{\Phi}(t,s):= \mathbf{W}_t\cdots \mathbf{W}_s $ for any $t\geq s\geq 1$.

\begin{lemma}\label{lem2}
 Define  $\mathbf{J}:={\mathbf{1}_n\mathbf{1}_n^\top \over n}$ and $\mathcal{F}_s:= \sigma\{\mathbf{e}_1, \mathbf{W}_1,\cdots, \mathbf{W}_{s-1 }\}$ for any $s\geq 1$.  Consider $$
 \mathbf{e}_{t+1}= \big(\mathbf{\Phi}(t,s)-\mathbf{J}\big)\mathbf{e}_s 
 $$ 
where $\mathbf{e}_s\in \mathbb{R}^n$ is a vector adapted to
$\mathcal{F}_s$.   Then the following holds:
\begin{align}\label{bd-phik}
  \rho_0^{t-s+1}  \leq \max_{\mathbf{e}_s\in \mathbb{R}^n} { \mathbb{E}\big[\|\mathbf{e}_{t+1}\||\mathcal{F}_s \big] \over \|  \mathbf{e}_s\|  } \leq \rho^{t-s+1 }.
\end{align}
\end{lemma}
\noindent{\em Proof.} Since  $\mathbf{W}(t) \mathbf{J} = \mathbf{J}$,  by the definition
of $\bm{\Phi}(t,s)$, we obtain that
$$\big(\mathbf{W}(t)-\mathbf{\mathbf{J}}\big)\cdots \big(\mathbf{W}(s)-\mathbf{J}\big)=\mathbf{\Phi}(t,s)-\mathbf{J},\quad \forall t\geq s\geq 1.$$
Note that
$\mathbf{W}(t)$ is independent of $\mathcal{F}_{t} = \sigma\{\mathbf{e}_1, \mathbf{W}(1),\cdots, \mathbf{W}(t-1)\}$.
Hence for any $t\geq s\geq 1:$
\begin{align*}
& \mathbb{E}\big[\mathbf{\Phi}(t,s) | \mathcal{F}_s\big]=\mathbb{E}\Big[ \mathbb{E}\big[\mathbf{\Phi}(t,s)  \big|\mathcal{F}_{t}  \big] \Big| \mathcal{F}_s\Big]
\\& =\mathbb{E}\Big[ \mathbb{E}\big[\big(\mathbf{W}(t)-\mathbf{\mathbf{J}}\big)\mathbf{\Phi}(t-1,s)\big|\mathcal{F}_{t}  \big] \Big| \mathcal{F}_s\Big]
= (\mathbf{\bar{W}}-\mathbf{\mathbf{J}} ) \mathbb{E}\big[\mathbf{\Phi}(t-1,s) | \mathcal{F}_s\big]  ,
\end{align*}
where the first equality holds by [\cite[Chapter 7, Eqn. (14v)]{chow2003probability}] because $\mathcal{F}_s\subset \mathcal{F}_t$.
Then  based on the above recursion and  $\mathbf{\bar{W}} \mathbf{\mathbf{J}} = \mathbf{\mathbf{J}} $, we obtain that $ \mathbb{E}\big[\mathbf{\Phi}(t,s) | \mathcal{F}_s\big]=\mathbf{\bar{W}}^{t-s+1}-\mathbf{\mathbf{J}} $. Then by the fact that $ \mathbf{e}_{s} $ is adapted to $ \mathcal{F}_s$, the following holds for any $t\geq s\geq 1:$
\begin{align*} & \mathbb{E}\big[\mathbf{e}_{t+1} | \mathcal{F}_s\big]
= \mathbb{E}\big[\big(\mathbf{\Phi}(t,s)-\mathbf{\mathbf{J}}\big)\mathbf{e}_s   | \mathcal{F}_s\big] =(\mathbf{\bar{W}}^{t-s+1}-\mathbf{\mathbf{J}} )  \mathbf{e}_{s}  . \notag
\end{align*}
Then by  the Jensen's inequality for conditional expectations,  the following holds
\begin{align} & \mathbb{E} \big [ \|\mathbf{e}_{t+1}\|  \big | \mathcal{F}_s\big] \geq \big \|\mathbb{E}[\mathbf{e}_{t+1} | \mathcal{F}_s] \big\| = \big \| (\mathbf{\bar{W}}^{t-s+1}-\mathbf{\mathbf{J}} )  \mathbf{e}_{s}  \big \|, \quad \forall t\geq s\geq 1.\label{lower-bd}
\end{align}

Note that  $ \mathbf{W}(t) \mathbf{\mathbf{J}} =\mathbf{W}(t)^\top \mathbf{\mathbf{J}}=\mathbf{\mathbf{J}} $
and $\mathbf{W}(t)^\top \mathbf{W}(t)=\mathbf{W}(t)^2$. Then for any $t\geq s\geq 1:$
\begin{align*}
& \mathbb{E}\big[\mathbf{e}_{t+1}^\top \mathbf{e}_{t+1} | \mathcal{F}_s\big]=\mathbb{E}\Big[ \mathbb{E}\big[\mathbf{e}_{t+1}^\top \mathbf{e}_{t+1} \big|\mathcal{F}_t  \big] \Big| \mathcal{F}_s\Big]
\\& = \mathbb{E}\Big[ \mathbb{E}\big[\mathbf{e}_t^\top  (\mathbf{W}(t)-\mathbf{\mathbf{J}} )^\top (\mathbf{W}(t)-\mathbf{\mathbf{J}})\mathbf{e}_t \big|\mathcal{F}_t  \big] \Big| \mathcal{F}_s\Big]
 = \mathbb{E}\Big[     \mathbf{e}_t^\top \mathbb{E}[\mathbf{W}(t) ^2-\mathbf{\mathbf{J}}] \mathbf{e}_t   \Big| \mathcal{F}_s\Big]
\\& \leq \mathbb{E}\big[\mathbf{e}_{t }^\top \mathbf{e}_{t } | \mathcal{F}_s\big]
\big\|  \mathbb{E}[\mathbf{W}(1) ^2]-\mathbf{\mathbf{W}}  \big\| \leq \ldots
\leq  \mathbf{e}_s^\top  \mathbf{e}_s  \big\|  \mathbb{E}[\mathbf{W}(1)^2]-\mathbf{\mathbf{W}}  \big\|^{t-s+1}
\end{align*}
where the third equality holds because $ \mathbf{e}_{t} $ is adapted to $ \mathcal{F}_t$ and  $ \mathbf{W}(t) $ is  independent of $ \mathcal{F}_t$. Then by the Jensen's inequality for conditional expectations, we obtain that
\begin{align}\label{upper-bd}
\mathbb{E}\big[\|\mathbf{e}_{t+1}\| | \mathcal{F}_s\big]\leq \sqrt{ \mathbb{E}\big[\mathbf{e}_{t+1}^\top \mathbf{e}_{t+1}| \mathcal{F}_s\big]}
\leq \sqrt{ \mathbf{e}_s^\top \mathbf{e}_s} \big\|  \mathbb{E}[\mathbf{W}(1) ^2]-\mathbf{\mathbf{W}}  \big\|^{(t-s+1)/2} .
\end{align}

Therefore, by combining \eqref{lower-bd} with \eqref{upper-bd}, we obtain that for any $t\geq s\geq 1:$
$$ \left\|  (\mathbf{\bar{W}}^{t-s+1}-\mathbf{\mathbf{W}}  ){\mathbf{e}_s \over \|\mathbf{e}_s \| } \right \|
\leq  { \mathbb{E}\big[\|\mathbf{e}_{t+1}\| | \mathcal{F}_s\big]  \over \|\mathbf{e}_s\| }
 \leq  \big\|  \mathbb{E}[\mathbf{W}(1)^2]-\mathbf{\mathbf{W}}  \big\|^{(t-s+1)/2}.$$
Thus, by maximizing the above equation with respect to  $\mathbf{e}_s$,  and recalling the definition of the   matrix two-norm $\|\mathbf{W}\|=\max\limits_{\mathbf{x}~ s.t.~\|\mathbf{x}\|=1}\|\mathbf{W}\mathbf{x}\|$, we proves \eqref{bd-phik}.
\hfill$\Box$

\subsection{Full Information Feedback}
We present the following Distributed Online Random-Graph Gradient Descent algorithm. 
\begin{mybox}{Distributed Online Random-Graph Gradient Descent (\cite{jinlong})}

{\bf Initialize} convex set $\calX\subseteq\reals^d$, $\eta_1,\ldots,\eta_T > 0$.

{\bf Set} $\bfx_1(1)=\dots=\bfx_n(1)=\mathbf{0}$ 

\medskip

For $t=1,\dots,T$ and $i\in\calV$, DO
\begin{itemize}
\item Select $\bfx_i(t)$; 
\item Receive $\ell_{i,t}$ and suffers loss $\ell_{i,t} (\bfx_i(t))$; Computes
$$
\mathbf{y}_i(t)=\bfx_i(t) - \eta_t \nabla \ell_{i,t} (\bfx_i(t))
$$
\item Communicate $\mathbf{y}_i(t)$ over the random graph $\mathrm{G}_t$ and update
\begin{equation*}
\begin{aligned}
\bfx_{i}(t+1) &= \proj_{\calX} \Big[\sum_{j=1}^{n} \mathbf{W}_{ij}(t) \mathbf{y}_j(t) \Big].
\end{aligned}
\end{equation*}
\end{itemize}
\tcblower
\end{mybox}

\begin{theorem}{\em(Convex Losses)} \label{chap8-thm-random-c}
Let Assumption \ref{chapter8-1} hold.   Suppose further that $\mathbf{0}\in\calX$.  Let $\eta_t={D\over  G \sqrt{t}}$. Then for each $j\in \mathcal{V},$ the Distributed Online Random-Graph Gradient Descent guarantees 
\begin{align}\label{thm-regret0}
\mathbb{E} \big[ \Nreg (j,T) \big ] \leq 3 n D G \left(  0.5     +{ 2\rho (1+\sqrt{n})   \over 1-\rho} \right) \sqrt{T}.
\end{align}
\end{theorem}

\begin{theorem}{\em(Strongly  Convex Losses)}  \label{chap8-thm-random-sc}
Let Assumptions   \ref{chapter8-1} and  \ref{chapter8-2}   hold. Suppose further that $\mathbf{0}\in\calX$. Let $\eta_t={1\over \alpha t}$.    Then for each $j\in \mathcal{V},$ the Distributed Online Random-Graph Gradient Descent guarantees 
\begin{align}\label{thm-regret0}
\mathbb{E} \big[\Nreg(j,T) \big ] \leq  {n G^2 \over  2 \alpha}  \left( 1   +  {6\rho (1+\sqrt{n}) \over 1-\rho}   \right)(1+\log T).
\end{align}
\end{theorem}

Before presenting the proofs of the theorems, we present two preliminary lemmas that will be used in the subsequent for proving the regret bounds. Without loss of generality,  suppose that for each $i\in \mathcal{V}$ and $t=1,\dots, T$, $\ell_{i,t}$ is $\alpha_t $-strongly convex with $\alpha_t\geq0,$  where $\alpha_t\equiv 0$ in  the   convex case. We start with a general lemma concerning the regret bound.
\begin{lemma}\label{lem1} Let Assumption  \ref{chapter8-1} hold.  Consider Algorithm Distributed Online Random-Graph Gradient Descent, where $\{\eta_t\}_{t=1}^{T}$  is a  non-increasing  sequence.\\
\noindent (i) If $\alpha_t\equiv0$, then for each $j\in \mathcal{V}:$
\begin{align}\label{bd-regret0}
\Nreg(j,T)  
\leq 
{ nD^2 \over  2\eta_T } +{ nG^2\over 2}\sum_{t=1}^T  \eta_t +G \sum_{t=1}^T\sum_{i=1}^n \| \mathbf{x}_{i}(t)-\mathbf{x}_{j}(t) \|.
\end{align}

\noindent (ii) If $\alpha_t>0$, by setting   $\eta_t={1\over \sum_{\tau=1}^t \alpha_{\tau}}$
we obtain that for each $j\in \mathcal{V}:$
\begin{equation}\label{bd-regret-sc}
\begin{split}
& \Nreg(j,T) 
\leq {n G^2 \over 2} \sum_{t=1}^T \eta_t  +G \sum_{t=1}^T  \sum_{i=1}^n \| \mathbf{x}_{i}(t)-\mathbf{x}_{j}(t) \|.
\end{split}
\end{equation}
\end{lemma}
\begin{proof}
By using the algorithm update, $\mathbf{x}^\star\in \calX,$ and the non-expansive property of the projection operator,  we have that
\begin{equation}\label{bd-xsqaure0}
\begin{split}
\sum_{i=1}^n\|\mathbf{x}_{i}(t+1)-\mathbf{x}^\star\|^2
&=
\sum_{i=1}^n \left\| \sum_{j=1}^n  \mathbf{W}_{ij}(t)  \mathbf{y}_{j}(t)-\mathbf{x}^\star \right\|^2 \\
&\leq
\sum_{j=1}^n\left\|\mathbf{y}_{j}(t)-\mathbf{x}^\star\right\|^2  \\
&=
\sum_{i=1}^n\|\mathbf{x}_{i}(t)-\mathbf{x}^\star-\eta_t \nabla \ell_{i,t}(\mathbf{x}_{i}(t)) \|^2 \\
&= 
\sum_{i=1}^n\|\mathbf{x}_{i}(t)-\mathbf{x}^\star\|^2 +\eta_t^2\sum_{i=1}^n \|\nabla \ell_{i,t}(\mathbf{x}_{i}(t)) \|^2 \\
&\quad-
2 \eta_t \sum_{i=1}^n \big( \mathbf{x}_{i}(t)-\mathbf{x}^\star \big)^\top \nabla \ell_{i,t}(\mathbf{x}_{i}(t))
\end{split}
\end{equation}
where the first inequality follows from the double stochasticity of $\mathbf{W}(t)$ and the second from the Jensen's inequality. It is noticed from the $G$-Lipschitz continuity of $\ell_{i,t}$ that
\begin{align*}
\ell_{i,t}(\mathbf{x}_{i}(t))
&=
\ell_{i,t}(\mathbf{x}_{j}(t))+\ell_{i,t}(\mathbf{x}_{i}(t))-\ell_{i,t}(\mathbf{x}_{j}(t))\\
&\geq
\ell_{i,t}(\mathbf{x}_{j}(t))+ (  \mathbf{x}_{i}(t) - \mathbf{x}_{j}(t))^\top \nabla \ell_{i,t}(\mathbf{x}_{j}(t)) \\
&\geq \ell_{i,t}(\mathbf{x}_{j}(t))-G\|  \mathbf{x}_{i}(t) - \mathbf{x}_{i}(t)\|
\end{align*}
\begin{equation}
\begin{aligned}
&\sum_{i=1}^n \big(  \ell_{i,t}(\mathbf{x}_{i}(t))- \ell_{i,t}(\mathbf{x}^\star)\big) \\
&\geq 
\sum_{i=1}^n \big(  \ell_{i,t}(\mathbf{x}_{j}(t))- \ell_{i,t}(\mathbf{x}^\star)\big)- G\sum_{i=1}^n\|  \mathbf{x}_{i}(t) - \mathbf{x}_{j}(t)\|.
\label{bd-f1} 
\end{aligned}
\end{equation}
Applying the definition of $\alpha_t$-strong convexity of $\ell_{i,t}$ to the pair of   $\mathbf{x}_i(t),\mathbf{x}^\star$, we obtain  that
\begin{align*}
 &  \big( \mathbf{x}_{i}(t)-\mathbf{x}^\star \big)^\top \nabla \ell_{i,t}(\mathbf{x}_{i}(t))
 \geq   \big(  \ell_{i,t}(\mathbf{x}_{i}(t))- \ell_{i,t}(\mathbf{x}^\star)\big)+{\alpha_t\over 2} \|\mathbf{x}_{i}(t)-\mathbf{x}^\star\|^2 .
 \end{align*}
It combined with \eqref{bd-f1} produces
\begin{equation}
\begin{aligned}
&  \sum_{i=1}^n \big( \mathbf{x}_{i}(t)-\mathbf{x}^\star \big)^\top \nabla \ell_{i,t}(\mathbf{x}_{i}(t)) \\
& \geq   \sum_{i=1}^n \big(  \ell_{i,t}(\mathbf{x}_{j}(t))- \ell_{i,t}(\mathbf{x}^\star)\big)-  G\sum_{i=1}^n\|  \mathbf{x}_{i}(t) - \mathbf{x}_{j}(t)\| \\
&\quad+
{\alpha_t\over 2} \sum_{i=1}^n\|\mathbf{x}_{i}(t)-\mathbf{x}^\star\|^2.
\label{bd-fit}
\end{aligned}
\end{equation}
By substituting \eqref{bd-fit} into \eqref{bd-xsqaure0} and rearranging the terms, there holds
\begin{equation}
\begin{aligned}
&\sum_{i=1}^n \big(  \ell_{i,t}(\mathbf{x}_{j}(t))- \ell_{i,t}(\mathbf{x}^\star)\big) \\
& \leq {(1-\alpha_t \eta_t)\sum_{i=1}^n \| \mathbf{x}_{i}(t)-\mathbf{x}^\star\|^2 -\sum_{i=1}^n \| \mathbf{x}_{i}(t+1)-\mathbf{x}^\star \|^2\over 2\eta_t}\\
& +n G^2  \eta_t /2+G \sum_{i=1}^n \| \mathbf{x}_{i}(t)-\mathbf{x}_{j}(t) \|.
\end{aligned}
\end{equation}
By summing up the above inequality from $t=1$ to $T$, we obtain that
\begin{equation}
\begin{aligned}
&\sum_{t=1}^T   \sum_{i=1}^n \big(  \ell_{i,t}(\mathbf{x}_{j}(t))- \ell_{i,t}(\mathbf{x}^\star)\big) \\
& \leq
{1\over 2} \sum_{t=1}^T  \sum_{i=1}^n \| \mathbf{x}_{i}(t)-\mathbf{x}^\star \|^2 \left({1 \over \eta_t}-{1 \over \eta_{t-1}}-\alpha_t\right) \\
&\quad+
{n G^2 \over 2} \sum_{t=1}^T \eta_t  +G \sum_{t=1}^T  \sum_{i=1}^n \| \mathbf{x}_{i}(t)-\mathbf{x}_{i}(t) \|, ~{1\over \eta_0} := 0.
\label{bd-re}
\end{aligned}
\end{equation}
\noindent (i) By using Assumption \ref{chapter8-1}  and the non-increasing of $\{\eta_t\}_{t=1}^{T}$, we obtained  that
$$  
\sum_{t=1}^T  \sum_{i=1}^n \| \mathbf{x}_{i}(t)-\mathbf{x}^\star \|^2 \left({1 \over \eta_t}-{1 \over \eta_{t-1}}\right)
\leq 
\sum_{t=1}^T  \sum_{i=1}^n  D^2 \left({1 \over \eta_t}-{1 \over \eta_{t-1}}\right)={ n D^2\over \eta_T}. 
$$
This combined with \eqref{bd-re}  and  $\alpha_t\equiv 0$ proves the bound \eqref{bd-regret0}.

\noindent  (ii) From  $\eta_t={1\over \sum_{\tau=1}^t \alpha_{\tau}}$ it follows that ${1 \over \eta_t}-{1 \over \eta_{t-1}}-\alpha_t=0.$
 Hence by \eqref{bd-re}, we obtain    \eqref{bd-regret-sc}.
\end{proof}

The following lemma establishes the bound on consensus error, based on  Lemma  \ref{lem2}. 
\begin{lemma}\label{lem3}  
Let Assumption \ref{chapter8-1} hold. Let the local estimates $\{\mathbf{x}_{i,t}\}_{t=1}^T$ for each node $i\in \mathcal{V} $   be generated by  algorithm Distributed Online Random-Graph Gradient Descent. Then the following hold  with ${\bfx}_{\rm ave}(t)={1\over n} \sum_{i=1}^n \mathbf{x}_{i}(t)$:
\begin{equation}\label{bd-consensus}
\begin{split}
&\sum_{i=1}^n  \mathbb{E} \big[ \left\|\mathbf{x}_{i}(t) - {\bfx}_{\rm ave}(t)\right\| \big]
  \leq    3  n G \sum_{s=1}^{t-1} \eta_s \rho^{t-s },  {\rm~and~}\\
& \max_{j\in \mathcal{V}} \mathbb{E} \big[ \left\|\mathbf{x}_{j}(t) - {\bfx}_{\rm ave}(t)\right\| \big] \leq    3\sqrt{n}  G \sum_{s=1}^{t-1} \eta_s \rho^{t-s }.
 \end{split}
 \end{equation}
\end{lemma}
\noindent{\em Proof.}  
Note that $\mathbf{x}_{i}(t+1)=\proj_{\calX}\left(\sum_{j=1}^n   \mathbf{W}_{ij}(t) \mathbf{y}_{j}(t) \right).$ Define 
\begin{equation}
\begin{aligned}
\mathbf{r}_{i}(t+1)
&=
\mathbf{x}_{i}(t+1)-\sum_{j=1}^n  \mathbf{W}_{ij}(t) \mathbf{y}_{i}(t) \\
&=
\proj_{\calX}\left(\sum_{j=1}^n   \mathbf{W}_{ij}(t) \mathbf{y}_{j}(t) \right) -\sum_{j=1}^n   \mathbf{W}_{ij}(t) \mathbf{y}_{j}(t).
\label{pro-err}
\end{aligned}
\end{equation}
Then, it follows from the non-expansiveness of the Euclidean projection that
\begin{align}
\| \mathbf{r}_{i}(t+1)\|
&\leq
2\eta_t \sum_{j=1}^n \mathbf{W}_{ij}(t)  \| \nabla \ell_{j,t}(\mathbf{x}_{j}(t))  \|
\leq  2\eta_t G.
\label{bd-pro-err}
\end{align}
By combining \eqref{pro-err} with the algorithm update and following arguments similar to those of (\ref{chap8-thm-dogd-dynamic-1}) and (\ref{chap8-thm-dogd-dynamic-2}),  there holds
\begin{align*} 
\mathbf{x}_{i} (t+1)
&=
\sum_{j=1}^n[\bm{\Phi}(t,1)]_{ij} \mathbf{x}_{j}(1)-\sum_{s=1}^{t} \sum_{j=1}^n [\bm{\Phi}(t,s)]_{ij}  \eta_s \nabla \ell_{j,s}(\mathbf{x}_{j} (s)) \\
&\quad+
\sum_{s=1}^{t } \sum_{j=1}^n [\bm{\Phi}(t,s+1)]_{ij}\mathbf{r}_{j} (s+1) .
\end{align*}
and
\begin{align*}
{\bfx}_{\rm ave}(t+1)
&=
{\bfx}_{\rm ave}(1)-  \sum_{s=1}^t \eta_s{ 1\over n} \sum_{j=1}^n \nabla \ell_{j,s}(\mathbf{x}_{j}(s)) +  \sum_{s=1}^t{1\over n} \sum_{j=1}^n\mathbf{r}_{j}(s+1).
\end{align*}
By recalling that $\mathbf{x}_{i}(1)=\mathbf{0} $ for each $i\in \mathcal{V},$ we have
\begin{align*}
\mathbf{x}_{i} (t+1) - {\bfx}_{\rm ave}(t+1) 
&=  -\sum_{s=1}^{t}  \sum_{j=1}^n \left( [\bm{\Phi}(t,s)]_{ij}-{1\over n} \right) \eta_s \nabla \ell_{j,s}(\mathbf{x}_{j}(s)) \\
&\quad+\sum_{s=1}^{t }  \sum_{j=1}^n \left( [\bm{\Phi}(t,s)]_{ij}-{1\over n} \right)\mathbf{r}_{j}(s+1) .
\end{align*}
Then by stacking the above equation for each $i\in \mathcal{V}$, there holds
\begin{align*}
\widetilde{\mathbf{x}}(t+1)
&:=  \left(
     \begin{array}{c}
        \mathbf{x}_{1} (t+1) - {\bfx}_{\rm ave}(t+1) \\
       \vdots \\
        \mathbf{x}_{n} (t+1) - {\bfx}_{\rm ave}(t+1) \\
     \end{array}
   \right) \\
& =
-\sum_{s=1}^{t}    \eta_s     (\mathbf{\Phi}(t,s)-\mathbf{J} ) \otimes \mathbf{I}_d   \left(
     \begin{array}{c}
     \nabla \ell_{1,s}(\mathbf{x}_{1}(s)) \\
       \vdots \\
 \nabla \ell_{N,s}(\mathbf{x}_{n}(s)) \\
     \end{array} \right)
     \\
&\quad+
\sum_{s=1}^{t }   (\mathbf{\Phi}(t,s)-\mathbf{J})  \otimes \mathbf{I}_d \left(
     \begin{array}{c}
  \mathbf{r}_{1}(s+1) \\
       \vdots \\
\mathbf{r}_{n}(s+1) \\
     \end{array} \right)   .
\end{align*}
Thus, from   \eqref{bd-phik} it follows that
\begin{align*}
&\mathbb{E} \big[ \left\| \widetilde{\mathbf{x}}(t+1) \right\| \big |\mathcal{F}_s \big] \\
&\leq
   \sum_{s=1}^{t} \rho^{t-s+1}  \left( \eta_s \left\| \left(
     \begin{array}{c}
     \nabla \ell_{1,s}(\mathbf{x}_{1}(s)) \\
       \vdots \\
 \nabla \ell_{n,s}(\mathbf{x}_{n}(s)) \\
     \end{array} \right) \right\| +\left\| \left(
     \begin{array}{c}
  \mathbf{r}_{1}(s+1) \\  \vdots \\
\mathbf{r}_{n}(s) \\ \end{array} \right) \right\| \right)\\
&\leq   
3\sqrt{n}  G \sum_{s=1}^{t} \eta_s \rho^{t-s+1}  
\end{align*}
where we recalled \eqref{bd-pro-err}. By taking the total expectation with  respect to the above equation, there holds
\begin{align}\label{mean-error1}
\mathbb{E} \big[ \left\| \widetilde{\mathbf{x}}(t+1) \right\|  \big]
&\leq
3\sqrt{n}  G \sum_{s=1}^{t} \eta_s \rho^{t-s+1}  .
\end{align}
Thus, $\mathbb{E} \left[ \| \mathbf{x}_{j}(t)-{\bfx}_{\rm ave}(t)\| \right]\leq    3\sqrt{n}  G \sum_{s=1}^{t-1} \eta_s \rho^{t-s}$ for each $j\in \mathcal{V}.$ By the Jensen's inequality, $\left({  1\over n  }\sum_{i=1}^n x_i\right)^2\leq  {1 \over n} \sum_{i=1}^n x_i^2$. This implies that $\sum_{i=1}^n x_i \leq \sqrt{n\sum_{i=1}^n x_i^2}$, which incorporating with   \eqref{mean-error1} produces the bounds in (\ref{bd-consensus}). Thus, the lemma is proved. \hfill $\Box$

Equipped with the above two lemmas, we are ready to present the proofs of the main theorems.

\medskip
\noindent{\em Proof of Theorem \ref{chap8-thm-random-c}.}
Note that 
$$\sum_{i=1}^n \| \mathbf{x}_{i}(t)-\mathbf{x}_{j}(t) \| 
\leq \sum_{i=1}^n \| \mathbf{x}_{i}(t)-   {\bfx}_{\rm ave}(t) \| +n \| \mathbf{x}_{j}(t)-   {\bfx}_{\rm ave}(t)\|. 
$$
Then from  \eqref{bd-consensus} it follows that
\begin{equation}
\begin{aligned}
\mathbb{E} \left[  \sum_{i=1}^n \| \mathbf{x}_{i}(t)-\mathbf{x}_{j}(t) \| \right]
&\leq   
\sum_{i=1}^n  \mathbb{E} \left[ \| \mathbf{x}_{i}(t)-   {\bfx}_{\rm ave}(t) \|  \right] +n  \mathbb{E} \left[ \| \mathbf{x}_{j}(t)-   {\bfx}_{\rm ave}(t) \|  \right]  \\ 
&\leq    (3n+3n^{3/2})  G \sum_{s=1}^{t-1} \eta_s \rho^{t-s } .
 \label{bd-consensus2}
\end{aligned}
\end{equation}
It is noticed that
\begin{align*} 
&\sum_{t=1}^T \sum_{s=1}^{t-1} \eta_s \rho^{t-s }
= 
\sum_{t=1}^{T-1}  \sum_{s=t+1}^{T } \eta_{t-s} \rho^t =\sum_{t=1}^{T-1 } \rho^t  \sum_{s=t+1}^{T } \eta_{t-s}
\leq 
{ \rho\over 1- \rho}\sum_{t=1}^{T } \eta_{t}   .
\end{align*}
 This combined with  \eqref{bd-consensus2} produces
\begin{align}\label{bd-consensus3}
\sum_{t=1}^T \mathbb{E} \left[  \sum_{i=1}^n \| \mathbf{x}_{i}(t)-\mathbf{x}_{j}(t) \| \right]
&\leq 
{ \rho(3n+3n^{3/2})   G\over 1- \rho}\sum_{s=1}^{T } \eta_{s}  .
 \end{align}
Note that $\sum_{t=1}^T {1\over \sqrt{t}} \leq 2\sqrt{T}.$
Then by recalling that  $\eta_t={D\over  G\sqrt{t}}$, taking the unconditional expectation on  both sides of \eqref{bd-regret0} and using \eqref{bd-consensus3},  we obtain that
\begin{align*}
\mathbb{E} \big[ \Nreg(j,T) \big ] \leq  { n D G \sqrt{T} \over  2  } + n D G  \sqrt{T}  +{ 6\rho n(1+\sqrt{n})  D G  \sqrt{T}\over 1-\rho}.
\end{align*}
Then the theorem is proved.
\hfill $\Box$

\medskip
\noindent{\em Proof of Theorem \ref{chap8-thm-random-sc}.}
By taking the unconditional expectation on  both sides of  \eqref{bd-regret-sc}
and using \eqref{bd-consensus3},  we obtain
\begin{equation}\label{bd-regj}
\mathbb{E} \big[ \Nreg(j,T) \big ]
\leq {n G^2 \over  2  } \left(1+{6\rho (1+\sqrt{n}) \over 1-\rho} \right)\sum_{t=1}^{T } \eta_t .
\end{equation}
Note from  $\eta_t={1\over \alpha t}$ that
 $\sum_{t=1}^T  \eta_t={1\over \alpha}+{1\over \alpha}\sum_{t=2}^T {1\over t} \leq {1\over \alpha}+ {1\over \alpha}  \int_{1}^T {1\over x} dx  ={1\over \alpha}(1+\log T).$
This incorporating with \eqref{bd-regj} proves the theorem.
\hfill $\Box$

\subsection{Bandit Feedback}
With one-point feedback, we have the following algorithm. 

\begin{mybox}{Distributed Online Random-Graph Bandit Gradient Descent (\cite{jinlong})}

{\bf Initialize}  convex set $\calX\subseteq\reals^d$, $\eta_1,\ldots,\eta_T > 0$, the exploration and shrinkage parameters $\varepsilon>0 $ and $ \pi  \in (0,1)$.

{\bf Set} $\bfx_1(1)=\dots=\bfx_n(1)=\mathbf{0}$ 

\medskip

For $t=1,\dots,T$ and $i\in\calV$, DO
\begin{itemize}
\item Commit to $\bfx_i(t)$; 
\item Pick a unit-norm vector $\bmu_i(t) \in \mathbb{R}^d$ uniformly at random; 
\item Observe   loss $\ell_{i,t} (\bfx_i(t)+\delta\bmu_i(t) )$; 
\item Compute
$
\widetilde{\nabla} \ell_{i,t}(\mathbf{x}_i(t))
=\frac{d}{\varepsilon} \ell_{i,t} (\bfx_i(t)+\varepsilon \bmu_i(t) )\bmu_i(t)
$ and 
$
\mathbf{y}_i(t)=\bfx_i(t) - \eta_t  \widetilde{\nabla} \ell_{i,t}(\mathbf{x}_i(t));
$
\item Communicate $\mathbf{y}_i(t)$ over the random graph $\mathrm{G}_t$ and update
\begin{equation*}
\begin{aligned}
\bfx_{i}(t+1) &= \proj_{(1-\pi)\mathcal{X}} \left[\sum_{j=1}^{n} \mathbf{W}_{ij}(t) \mathbf{y}_j(t) \right].
\end{aligned}
\end{equation*}
\end{itemize}
\tcblower
\end{mybox}

With Assumptions \ref{chapter8-1} and \ref{chapter8-3},  there exists a constant $C>0$ such that
\begin{align}\label{bd-fit0}
\max_{i\in \mathcal{V}} \max_{t\in\{1,\cdots, T\}} \max_{\mathbf{x}\in  \calX  }|\ell_{i,t}(\mathbf{x})| \leq C.
\end{align}

\begin{theorem}{\em (Convex Losses)} \label{chap8-thm-random-c-B}
 Let  Assumptions \ref{chapter8-1} and \ref{chapter8-3} hold.
Take $\eta_t={2\varepsilon R\over  d C \sqrt{t}}$, $  \delta =(c_1/c_2)^{0.5}T^{-0.25}$, and $\pi={\varepsilon \over r}$ with 
\begin{align*}
c_1&=   3 d R C  \left( 1+{ 4\rho  (1+\sqrt{n})   \over 1-\rho} \right)\\
c_2&=2  (G   +    C    /r).
\end{align*}
Then the Distributed Online Random-Graph Bandit Gradient Descent guarantees for all $j\in \mathcal{V}$ that
\[\mathbb{E} \big[ \Nreg (j,T) \big ] \leq 2 n \sqrt{6 d R C  \left(  1   +{ 4\rho  (1+\sqrt{n})   \over 1-\rho}\right)(G   +  C /r)} T^{3/4}.\]
\end{theorem}
\begin{proof}
It follows from Lemma \ref{chap5-lem-one-point}(iv) that
\begin{align}\label{bd-git}
\| \widetilde{\nabla} \ell_{i,t}(\mathbf{x}_i(t)) \| 
\leq {d C \over \varepsilon} ,\qquad \forall t\in[T],i\in \calV.
\end{align}
According the definition of smoothed losses in (\ref{chap4-smoothed-loss}) and Lemma \ref{chap5-lem-one-point}(iii), we have 
\begin{equation*}
\begin{aligned}
& \nabla \widetilde{\ell}_{i,t}(\mathbf{x}_{i}(t);\varepsilon)=\mathbb{E}[\widetilde{\nabla} \ell_{i,t}(\mathbf{x}_i(t))]
\end{aligned}
\end{equation*}
thus, $\|\nabla \widetilde{\ell}_{i,t}(\mathbf{x}_{i}(t);\varepsilon)\|   \leq {d C\over \delta } := G $  holds for each $i\in \mathcal{V}$ and any $t\in[T]$.  Note by Assumption \ref{chapter8-1} that $  \|\mathbf{x}-\mathbf{y}\|\leq 2 R := D $ for any $  \mathbf{x},\mathbf{y}\in (1-\pi)\calX.$ Therefore, the Distributed Online Random-Graph Bandit Gradient Descent algorithm can be viewed as performing the full-information variant to the smoothed loss functions. By recalling the definition of regret, similarly to Theorem \ref{chap8-thm-random-c}, we can show that for each $j\in \mathcal{V}:$
\begin{equation}
\begin{aligned}
&\mathbb{E} \left[ \sum_{t=1}^T \sum_{i=1}^n \widetilde{\ell}_{i,t}(\mathbf{x}_{j}(t);\varepsilon) \right] -\min_{\mathbf{x} \in (1-\xi)\calX}\sum_{t=1}^T \sum_{i=1}^n \widetilde{\ell}_{i,t}(\mathbf{x};\varepsilon ) \\
&\leq
{3 d n R C\over \varepsilon } \left( 1    +{ 4\rho (1+\sqrt{n})   \over 1-\rho} \right) \sqrt{T}.
\label{bco-bd1}
\end{aligned}
\end{equation}
This, together with Lemma \ref{chap5-lem-one-point}(ii), produces
\begin{align*}
&\mathbb{E} \left[ \sum_{t=1}^T \sum_{i=1}^n   \ell_{i,t}(\mathbf{x}_{j}(t))- \varepsilon  G  \right ] -\min_{\mathbf{x} \in (1-\pi)\calX}\sum_{t=1}^T \sum_{i=1}^n\big( \ell_{i,t}(\mathbf{x})+\varepsilon G\big)
\\ &\leq {3 d n R C\over \varepsilon } \left(  1    +{ 4\rho (1+\sqrt{n})   \over 1-\rho} \right) \sqrt{T}.
\end{align*}
By rearranging the terms and noticing the following estimate, 
\begin{align}\label{bd-regret-err}
 \min_{\mathbf{x} \in (1-\pi)\calX}\sum_{t=1}^T \sum_{i=1}^n \ell_{i,t}(\mathbf{x}) \leq 2\pi n C T +\min_{\mathbf{x} \in \calX}\sum_{t=1}^T \sum_{i=1}^n \ell_{i,t}(\mathbf{x}).
\end{align}
and combining with the choices of the parameters, we prove the theorem statement.
\end{proof}

\begin{theorem} {\em (Strongly Convex Losses)}\label{chap8-thm-random-sc-B}
Let Assumptions \ref{chapter8-1}, \ref{chapter8-2} and \ref{chapter8-3}  hold. Take $\eta_t={1\over \alpha t}$, $\delta=\left({2c_3(1+\ln(T)) \over c_2 T}\right)^{1/3}$, and $\xi={\varepsilon \over \pi}$ with $$ c_3:= { d^2 C^2 \over  2 \alpha   }  \left( 1   +  {6\rho (1+\sqrt{n}) \over 1-\rho}   \right)  .
$$
Then the Distributed Online Random-Graph Bandit Gradient Descent guarantees for each $j\in \mathcal{V},$
\begin{align*}
&\mathbb{E} \big[\Nreg(j,T) \big ] \leq 3 n d^{2/3}T^{2/3} (1+\log T)^{1/3} \\
&\hspace{7em} \times \left({   C^2(G+C/r)^2 \over  2\alpha    }  \Big( 1   +  {6\rho (1+\sqrt{n}) \over 1-\rho}   \Big) \right) ^{1/3}.
\end{align*}
\end{theorem}
\begin{proof}
Recall by \eqref{bd-git} that $G = {d C\over \varepsilon }  $. We can  obtain  from Theorem \ref{chap8-thm-random-sc} and the definition of regret that  for each $j\in \mathcal{V}:$
\begin{align*}
&\mathbb{E} \left[ \sum_{t=1}^T \sum_{i=1}^n \widetilde{\ell}_{i,t}(\mathbf{x}_{j}(t) \right] -\min_{\mathbf{x} \in (1-\pi)\calX}\sum_{t=1}^T \sum_{i=1}^n \widetilde{\ell}_{i,t}(\mathbf{x} ) \\
&\leq   {n d^2 C^2 \over  2 \alpha \varepsilon^2 }  \left( 1   +  {6\rho (1+\sqrt{n}) \over 1-\rho}   \right)(1+\log T).
\end{align*}
Then by taking a  similar procedure as the proof of Theorem \ref{chap8-thm-random-c-B} after  \eqref{bco-bd1}, we have that
\begin{align*}
\mathbb{E} \big[ \Nreg(j,T) \big ]
&\leq   {n d^2 C^2 \over  2 \alpha \varepsilon^2 }  \left( 1   +  {6\rho (1+\sqrt{n}) \over 1-\rho}   \right)(1+\log T) \\
&\quad+
2\delta n G T + 2\varepsilon n C T  /r \\
&=  n \left({ c_3 \over  \varepsilon^2 }  (1+\log T)+c_2\varepsilon  T\right) .
\end{align*}
Then we obtain the result  by the definitions of $ c_2,c_3$ and $\varepsilon$.
\end{proof}

\section{Bibliographic Remarks}
The algorithm presented in Section 8.2 extends the standard distributed projected decent algorithm in \cite{nedic2010constrained} to an online setting and the proof of the results is based on \cite{nedic2010constrained}, while Section 8.3 is collected from \cite{jinlong}. Multi-agent online optimization has drawn much research attention in online learning over time-varying networks.   \cite{mateos2014distributed} considered multi-agent online optimization over the communication networks that are jointly connected and designed a distributed online primal-dual algorithm with the regrets $\mathcal{O}(\log T)$  (or $\mathcal{O}(\sqrt{T})$) for strongly convex (or convex) losses.  In addition, \cite{akbari2015distributed} considered multi-agent online optimization over unbalanced time-varying digraphs and proposed a distributed online subgradient push-sum algorithm,  and obtained a regret  $\mathcal{O}\big(\log T^2\big)$  for strongly convex losses. \cite{lee2016distributed} further designed a consensus-based primal-dual method for multi-agent online optimization with global coupling constraints, and obtained a regret    $\mathcal{O}(\sqrt{T})$ for weight-balanced and jointly connected networks. 

\cite{nedic2015distributed} considered multi-agent online optimization over a time-varying sequence of directed graphs that is uniformly strongly connected, and proposed a distributed subgradient-push algorithm that removes the need for doubly stochastic weight matrices. \cite{hosseini2016online} considered multi-agent online optimization over dynamic networks and proposed a distributed algorithm that changes the weights on the communication links to adapt to the varying reliability of neighboring agents, and established the convergence rate of the algorithm as a function of the underlying network topology. It is worth mentioning that all aforementioned works are restricted to deterministically switching graphs. \cite{jinlong} explored the multi-agent online optimization over  Erd\H{o}s-R\'enyi  graphs and obtained the same regret bounds as previous multi-agent online optimization schemes, e.g.,   \cite{lee2016distributed}  and  \cite{mateos2014distributed}, while further characterizes how the regrets are influenced by the link probability $p$ of the Erd\H{o}s-R\'enyi  graphs (or the algebraic network connectivity).

The above deterministically or randomly varying communication networks view the sequence of node-to-node communication links as a function of time, independent of the node states. The communication networks may also depend on the node states, in which case the behaviors of a distributed algorithm may become fundamentally different. For example, the  Hegselmann-Krause model (\cite{HKmodel}) of opinions dynamics, which adds a state-dependent communication rule to the standard averaging algorithm, demonstrates bifurcation and clustering that are not seen under time-varying communications. For distributed optimization, \cite{stategraph2011} and \cite{stategraph2021} studied convergence conditions under state-dependent communication networks. Extension of this research to multi-agent online optimization remains open.

\backmatter
\printbibliography
 
\end{document}